\documentclass[reqno,english]{amsart}
\usepackage{amssymb,amsthm,array}
\IfFileExists{lmodern.sty}{\usepackage{lmodern}}{}
\IfFileExists{microtype.sty}{\usepackage{microtype}}{}
\usepackage[unicode=true,colorlinks=true,allcolors=black,hypertexnames=false,
  bookmarksnumbered,bookmarksdepth=3,bookmarksopen=true,
  bookmarksopenlevel=1]{hyperref}
\hypersetup{
  pdftitle={The regular polygon maximizes \unichar{955}\unichar{8322}/\unichar{955}\unichar{8321} among polygons},
  pdfsubject={Dirichlet eigenvalue ratios of polygons}}

\allowdisplaybreaks[2]

\numberwithin{equation}{section}
\newtheorem{theorem}{Theorem}[section]
\newtheorem{corollary}{Corollary}[section]
\newtheorem{proposition}{Proposition}[section]
\newtheorem{lemma}{Lemma}[section]
\newtheorem*{claim}{Claim}
\newtheorem*{numlemma}{Numerical lemma}
\renewcommand{\Re}{\operatorname{Re}}
\renewcommand{\Im}{\operatorname{Im}}

\newcommand{\smhead}[1]{\par\smallskip\noindent\emph{#1.}\enspace}
\newcommand{\proofmark}[3][2]{\par\penalty-150\begingroup
  \dimen0=4\baselineskip
  \ifdim\pagegoal<\maxdimen
    \ifdim\dimexpr\pagegoal-\pagetotal\relax<\dimen0\newpage\fi
  \fi
  \endgroup\pdfbookmark[#1]{#2}{#3}\nobreak}

\begin{document}
\begingroup\setbox0=\hbox{\small $0$\footnotesize $0$}\endgroup

\title[The fundamental ratio of polygons]{\bf
The regular polygon maximizes $\displaystyle\frac{\lambda_2}{\lambda_1}$ among polygons}
\author{Kaixin Deng}
\author{Senping Luo}
\author{Bingbing Xie}
\address{School of Mathematics and Statistics, Jiangxi Normal University,
330022 Nanchang, P. R. China}
\email[K. Deng]{Dengkaixin1999@163.com}
\email[S. Luo]{luosp1989@163.com}
\email[B. Xie]{xiebb2074@163.com}
\hypersetup{pdfauthor={Kaixin Deng, Senping Luo, Bingbing Xie}}
\date{26 December 2026}
\renewcommand{\subjclassname}{\textup{2020} Mathematics Subject Classification}

\begin{abstract}
Let $R_n$ be a regular $n$-gon, $n\ge5$. We prove that
$\lambda_2(P)/\lambda_1(P)\le\lambda_2(R_n)/\lambda_1(R_n)$
for every simple polygon $P$ with at most $n$ sides. Equality holds
if and only if the polygon is similar to the regular $n$-gon.
Thus for five or more sides we prove the polygonal
Payne--P\'olya--Weinberger conjecture of Antunes and Freitas
\cite[Conjecture~13]{AF} and Siudeja \cite[Conjecture~1.2, (1.13)]{Siu},
posed also as Open Problem~4 at the 2020 Miniconference on Sharp
Eigenvalue Estimates \cite{Illinois}.
For convex $n$-gons we prove a quadratic stability inequality with
an explicit coefficient of order $n^{-5}$. We measure the distance
to the regular $n$-gon of circumradius one by minimizing the maximum
displacement of the vertices over similarities. If a polygon has
fewer than $n$ convex vertices, the deficit admits a lower bound of
order $n^{-6}$, irrespective of the number of reflex vertices.
Both powers of $n$ are sharp. We also prove strict monotonicity
of the optimal ratios and give their asymptotic expansion through
order $n^{-8}$. The longer rational comparisons are computer-assisted.
\end{abstract}
\maketitle
\pdfbookmark[0]{I. Proof of the polygonal inequality}{mainpart}
\section{Introduction and main results}\label{sec:intro}

Let $\Omega$ be a bounded domain in $\mathbb R^2$. We denote by
$0<\lambda_1(\Omega)<\lambda_2(\Omega)\le\cdots$ the eigenvalues,
counted with multiplicities, of
\begin{equation}\label{eq:dirichlet}
 -\Delta u=\lambda u\quad\hbox{in }\Omega,\qquad
 u=0\quad\hbox{on }\partial\Omega .
\end{equation}
Let $B$ be the unit disk and $R_n$ a regular $n$-gon. We consider
the fundamental ratio
\begin{equation}\label{eq:ratio}
 \rho(\Omega)=\frac{\lambda_2(\Omega)}{\lambda_1(\Omega)} .
\end{equation}
The ratio is invariant under similarities. The Payne--P\'olya--Weinberger
conjecture \cite{PPW}, proved by Ashbaugh and Benguria \cite{AB},
asserts that $\rho(\Omega)\le\rho(B)$.

The disk bound is independent of the number of sides. For polygons
the conjectured sharp inequality is $\rho(P)\le\rho(R_n)$ for every
$n$-gon $P$. This is Conjecture~13 of Antunes and Freitas
\cite{AF} and the last of the four inequalities in Siudeja's
Conjecture~1.2 \cite[(1.13)]{Siu}. It is also Conjecture~6.31 of
Laugesen and Siudeja \cite{LS} and Conjecture~1.1 of Arbon
\cite{Arbon}. The list of open problems from the 2020 Miniconference
on Sharp Eigenvalue Estimates for Partial Differential Operators
records this question as the \emph{polygonal Ashbaugh--Benguria--PPW}
problem \cite[Open Problem~4]{Illinois}.

We prove the conjecture for five or more sides and characterize
equality. We allow polygons with fewer sides and do not assume
convexity. By a simple polygon we mean the interior
of a simple closed polygonal curve. Each maximal straight segment
of its boundary counts as one side.

\proofmark{Theorem 1.1. The polygonal inequality}{main-inequality}
\begin{theorem}\label{thm:main}
Let $n\ge5$. For every simple polygon $P$ with at most $n$ sides,
\[
 \frac{\lambda_2(P)}{\lambda_1(P)}
 \le\frac{\lambda_2(R_n)}{\lambda_1(R_n)} .
\]
Equality holds if and only if $P$ is similar to $R_n$.
\end{theorem}

In the quantitative form of Theorem~\ref{thm:main} we distinguish
the displacement of the vertices from the loss of a convex vertex.
If $P$ has $n$ sides, let $Z_0,\ldots,Z_{n-1}$ be its vertices
in counterclockwise order. We measure their distance from the vertices
of a regular polygon of circumradius one by
\[
 d_n(P)=\inf_{\substack{a,b\in\mathbb C\\ a\ne0}}
             \max_{0\le j<n}|aZ_j+b-e^{2\pi i j/n}|.
\]
Changing the initial vertex amounts to a rotation of the regular
polygon and leaves the distance unchanged. Letting $a$ tend to
zero gives the upper bound one. The distance vanishes precisely
for a regular polygon, since the images of two distinct vertices
determine a similarity.

\proofmark{Theorem 1.2. Quantitative comparison}{main-stability}
\begin{theorem}\label{thm:stability}
Let $P$ be a simple polygon with at most $n$ sides, $n\ge5$. Then
\begin{equation}\label{eq:stability}
 \frac{\lambda_2(R_n)}{\lambda_1(R_n)}
 -\frac{\lambda_2(P)}{\lambda_1(P)}
 \ge
 \begin{cases}
 \dfrac{d_n(P)^2}{1000n^5},&\text{if $P$ is a convex $n$-gon},\\[5pt]
 \dfrac{1}{1000n^6},&\text{otherwise}.
 \end{cases}
\end{equation}
\end{theorem}

Both powers of $n$ in \eqref{eq:stability} are optimal even among
polygons with exactly $n$ sides. At the
\hyperref[pf:sharpness]{end of Section~\ref*{sec:trials}} we give
a convex and a nonconvex sequence for which the vertex distance
tends to one and the deficits have the respective orders in the
theorem. We do not seek the best constant. In the proof we write
\[
 \mathcal D_n(P)=\rho(R_n)-\rho(P),\qquad
 \epsilon_n=\frac1{1000n^5}.
\]

For the second estimate it suffices to count the convex vertices.
We call a vertex convex or reflex according as its interior angle is
less than or greater than $\pi$. In fact, Theorem~\ref{thm:corners} gives
\[
 \#\{\text{convex vertices of }P\}<n
       \quad\Longrightarrow\quad \mathcal D_n(P)>\frac1{1000n^6}.
\]
Here the number of reflex vertices is arbitrary. The same estimate
also proves strict monotonicity of the optimal ratios. Taking
$P=R_{n-1}$, we obtain
\[
 \frac52=\rho(R_4)<\rho(R_5)<\rho(R_6)<\cdots<\rho(B).
\]
We can also determine the rate at which the optimal ratios tend
to $\rho(B)$. Put $a_0=\lambda_1(B)$, $a_1=\lambda_2(B)$ and
$\zeta(s)=\sum_{j\ge1}j^{-s}$ for $s>1$.

\proofmark{Corollary 1.1. The asymptotic expansion}{main-expansion}
\begin{corollary}\label{cor:asymptotic}
As $n\to\infty$,
\begin{equation}\label{eq:asymptotic}
 \begin{aligned}
 \frac{\rho(R_n)}{\rho(B)}
 &=1-\frac{2(a_1-a_0)\zeta(5)}{n^5}
       +\frac{4(a_1-a_0)\zeta(3)^2}{n^6}\\
 &\quad-\left(12(a_1-a_0)+\frac{a_1^2-a_0^2}{2}+2a_1\right)
       \frac{\zeta(7)}{n^7}\\
 &\quad+\left(16(a_1-a_0)+2(a_1^2-a_0^2)+8a_1\right)
       \frac{\zeta(3)\zeta(5)}{n^8}+O(n^{-9}).
 \end{aligned}
\end{equation}
In particular,
\begin{align*}
 \lim_{n\to\infty} n^6\big(\rho(R_n)-\rho(R_{n-1})\big)
 &=10\rho(B)(a_1-a_0)\zeta(5),\\
 \lim_{n\to\infty} n^7\big(\rho(R_{n+1})-2\rho(R_n)+\rho(R_{n-1})\big)
 &=-60\rho(B)(a_1-a_0)\zeta(5).
\end{align*}
\end{corollary}

The first limit gives the exact order of the deficit for $R_{n-1}$.
By the second limit, $\rho(R_n)$ is strictly concave in $n$
for all sufficiently large $n$.

To prove Corollary~\ref{cor:asymptotic}, we expand the reciprocal
eigenvalues in each fixed rotation sector
(Proposition~\ref{prop:sector-asymptotic}). With the conformal radius
normalized to one, the terms of orders five and six are independent
of the mode. They therefore cancel in the difference of two
reciprocal eigenvalues. The first term which distinguishes the modes
is of order seven. In the quotient, however, the common correction
of order five survives since the leading terms are different.
An upper bound of order seven also occurs in the mass comparison
\eqref{eq:finite-mass85} at the level $\rho(R_n)$.
For the stability inequality we need the dependence of this
estimate on the level.

\smhead{Related problems}
For triangles, Siudeja \cite[Theorem~1.1]{Siu} proved the inequality
in the acute case. Arbon, Mannan, Psenka and Ragavan
\cite[Theorem~1.1]{AMPR} proved it for all triangles. Arbon
\cite[Theorem~1.2]{Arbon} gave another proof including uniqueness
and studied the local maximality of the square. A proof of the
quadrilateral case is proposed in the unrefereed manuscript
\cite{Square}. Our argument is independent of both cases.

The second and third authors studied two other eigenvalue problems for
simple polygons with at most $n$ sides. Let $\mu_1$ and $\sigma_1$ denote the first positive
Neumann and Steklov eigenvalues, respectively. They proved that
\begin{align*}
 |P|\mu_1(P)&\le |R_n|\mu_1(R_n)
 &&(n\ge3)\quad\text{\cite{LXN}},\\
 \sqrt{|P|}\,\sigma_1(P)&\le\sqrt{|R_n|}\,\sigma_1(R_n)
 &&(n\ge5)\quad\text{\cite{LXS}},
\end{align*}
with equality in each inequality if and only if the polygon is similar to
$R_n$.

The trial functions in these two problems have mean zero with
respect to area and arc length, respectively. For $\lambda_2(P)$
we need orthogonality to the first Dirichlet eigenfunction, which
varies with $P$. We impose this condition by varying the trial
function in a plane. We cannot reduce to convex polygons by
taking the convex hull. Both eigenvalues decrease under inclusion,
which gives no direct comparison of their quotients.

The polygonal Faber--Krahn problem concerns the minimization of $\lambda_1$
at fixed area. P\'olya and Szeg\H{o} \cite{PS} settled the cases of three
and four sides. Bogosel and Bucur \cite{BB} reduced the problem to a finite
verification for fixed $n$, and Cheng, Gui, Hu and Li \cite{CGHL} treated
convex polygons with sufficiently many sides. Wang \cite{Wang} and Li
\cite{Li} address the general case. For the first eigenvalue of a regular polygon
of fixed area, see Berghaus, Georgiev, Monien and Radchenko \cite{BGMR} for the
asymptotic expansion and Dahne, G\'omez-Serrano and Pech-Alberich
\cite{DGP} for monotonicity in $n$. For stability of the fundamental ratio at
the disk, see Huang, Zhou and Zou \cite{HZZ}.

\subsection*{The two inequalities in the proof}
Fix $n\ge5$. We first show that $P$ has at least $n$ convex vertices
whenever $\rho(R_n)-\rho(P)\le1/(1000n^6)$.
Let $F\colon B\to P$ be a conformal map. By a similarity we may
assume that $F(0)=0$, $F'(0)=1$. Denote by $\xi_i$ the prevertices
and by $2\pi w_i$ the corresponding signed exterior angles.
By the Schwarz--Christoffel formula \cite{DT},
\begin{equation}\label{eq:turn-function}
 H(z)=\frac{zF''(z)}{2F'(z)}=\sum_i w_i\frac{z}{\xi_i-z},
 \qquad \sum_i w_i=1.
\end{equation}
For the centered map onto $R_n$ we have $H=z^n/(1-z^n)$ after a
rotation. Let $\phi_0$ be the positive first eigenfunction on $B$
of unit Dirichlet energy and let $dA$ denote area measure.
Suppose to the contrary that $P$ has at most $n-1$ convex vertices.
For a suitable choice of the center the two estimates for the
conformal mass give
\[
 \frac{n^2-6}{(n-1)^2}
 \le\frac{n^5}{2\zeta(5)}\int_B |F'(z)-1|^2\phi_0(z)^2\,dA(z)
 <1+\frac1{2(n-1)} .
\]
This is impossible, since the left endpoint exceeds the right one by
$(3n-13)/(2(n-1)^2)>0$. For the lower bound we reflect the zeros
of $H-\eta$ counted by Wang \cite{Wang}. This bound holds for every
choice of the center. We may therefore choose the center which
maximizes the mass of the transplanted first disk mode. At this
center the residuals of the first two disk modes give the upper
bound. This settles the case of fewer than $n$ sides and that of
nonconvex polygons.

Since $d_n(P)\le1$, we need only consider a convex
$n$-gon satisfying $\rho(R_n)-\rho(P)\le1/(1000n^5)$. We call such
a polygon a \emph{competitor}. On $H^1_0(P)$ put
\[
 Q_t(u,v)=\int_P \nabla u\cdot\overline{\nabla v}\,dA
               -t\int_P u\bar v\,dA .
\]
If $\lambda_1(P)<t\le\lambda_2(P)$, the form $Q_t$ has negative
index one. Fix a real function $u$ with $Q_t(u,u)<0$. We first
maximize $Q_t(v+cu,v+cu)$ over $c$ and then minimize the resulting
quadratic form over $v=\Re(e^{-i\varphi}z)$, where $z$ is a complex
trial function. The minimum is nonnegative in the indicated range
of $t$. Hence a negative minimum at a level
$\lambda_1(P)<t\le\rho(R_n)\lambda_1(P)$ implies $t>\lambda_2(P)$.
The size of the negative minimum and the masses of
the trial functions give a lower bound for the deficit.

For $n\ge9$ we keep the remainder in the reflection identity for
$\log F'$. This remainder controls both the distortion of the angle
and the displacement of the vertices. If $n^7\mathcal D_n(P)>6$,
the mass estimate suffices. In the remaining case we correct the
two regular modes simultaneously. The terms linear in the change
of angle cancel in the energy. For an irregular competitor the
trace of the resulting form is negative, and it suffices to bound
the smaller trial value by the mean.

For $5\le n\le8$ we first apply the trial plane inequality to the disk modes. The Schur
parameters of $H/(1+H)$ then give bounds for the positions of the
vertices. In these coordinates we estimate both the mean and the
difference of the two trial values. For an irregular competitor
we thus obtain a strictly negative upper bound for the smaller
one. Both arguments use the same trial plane inequality of
Section~\ref{sec:variational}.

We combine these estimates in the \hyperref[pf:main]{proof of Theorems~\ref*{thm:main}
and~\ref*{thm:stability}} in Section~\ref{sec:trials}.
In Part~II, Section~\ref{sec:mass-proofs} gives the mass estimates for all $n$.
Sections~\ref{sec:separation}--\ref{sec:interactions} treat the
transported modes for $n\ge9$, and Sections~\ref{sec:location}
and~\ref{sec:trialproofs} give the vertex and trial function estimates
for $5\le n\le8$. Throughout, $s_+=\max(s,0)$.

\begin{center}
\begingroup
\small
\setlength{\unitlength}{.00248\linewidth}%
\begin{picture}(400,173)
\put(0,172){\line(1,0){400}}
\put(200,159){\makebox(0,0){\textsc{Proof of the polygonal inequality and stability}}}
\put(0,148){\line(1,0){400}}
\put(63,131){\makebox(0,0){\shortstack{\itshape Fewer sides or\\\itshape a nonconvex polygon}}}
\put(200,131){\makebox(0,0){\shortstack{\itshape Convex competitors\\\itshape with nine or more sides}}}
\put(337,131){\makebox(0,0){\shortstack{\itshape Convex competitors\\\itshape with five to eight sides}}}
\put(63,116){\vector(0,-1){11}}
\put(200,116){\vector(0,-1){11}}
\put(337,116){\vector(0,-1){11}}
\put(63,84){\makebox(0,0){\shortstack{Convex vertices and\\conformal mass\\[2pt]Propositions~\ref{lem:three-corner-mom} and~\ref{prop:mass-ceiling}}}}
\put(200,84){\makebox(0,0){\shortstack{Circle inequality and\\transport of the modes\\[2pt]Sections~\ref{sec:sharp-log}--\ref{sec:comparison}}}}
\put(337,84){\makebox(0,0){\shortstack{Vertex localization and\\the minimizing direction\\[2pt]Sections~\ref{sec:turns} and~\ref{sec:trials}}}}
\put(63,64){\vector(0,-1){10}}
\put(200,64){\vector(0,-1){10}}
\put(337,64){\vector(0,-1){10}}
\put(63,45){\makebox(0,0){Theorem~\ref{thm:corners}}}
\put(200,45){\makebox(0,0){Theorem~\ref{thm:effective-phase}}}
\put(337,45){\makebox(0,0){Theorem~\ref{thm:four-small}}}
\put(63,36){\line(0,-1){8}}
\put(337,36){\line(0,-1){8}}
\put(63,28){\line(1,0){274}}
\put(200,36){\vector(0,-1){17}}
\put(200,11){\makebox(0,0){\bfseries Theorems~\ref{thm:main} and~\ref{thm:stability}}}
\put(0,0){\line(1,0){400}}
\end{picture}\par
\smallskip
\begin{picture}(400,22)
\put(63,14){\makebox(0,0){Proposition~\ref{prop:sector-asymptotic}}}
\put(120,14){\vector(1,0){28}}
\put(200,14){\makebox(0,0){Corollary~\ref{cor:asymptotic}}}
\put(252,14){\vector(1,0){28}}
\put(337,14){\makebox(0,0){\hyperref[pf:sharpness]{Sharpness of the powers}}}
\put(0,0){\line(1,0){400}}
\end{picture}
\endgroup
\end{center}

\smhead{Finite comparisons}\phantomsection\label{finite-scope}
We reduce the estimates to rational inequalities. All
terminating decimals in inequalities denote rational numbers.
We used a computer for the longer comparisons. The data, recurrences
and error bounds given here suffice to repeat them without auxiliary
files or external verification routines. The parameters in \eqref{eq:rational-eigenvalues} occur in two
approximations. In Appendix~\ref{guide:A} the errors of the rational
trial functions at a vertex are controlled by the signs of three
polynomials of degree at most five. In Section~\ref{sec:trialproofs}
the same parameters determine two polynomial corrections of degree
five on each triangle. By reflection we can use the ground state
equation separately on each triangle, as in
\eqref{eq:exact-subtraction}. The same symmetry reduces the linear
systems for the corrections to a real algebraic field of degree
at most three by \eqref{eq:reflection-schur}. A single rational
Gram matrix \eqref{eq:master-moment} gives all the mixed products
of the two approximations.

For $5\le n\le8$ we combine Appendix~\ref{guide:A} with the disk
estimates of Section~\ref{sec:mass-proofs} to bound the Schur
parameters in Section~\ref{sec:location}. By \eqref{eq:gram-schur}
it suffices to verify three polynomial inequalities for the tail
and to complete $n-1$ squares successively. Appendix~\ref{guide:C}
converts the resulting inequalities into bounds for the vertices.
The trial equations of Section~\ref{sec:trialproofs} give a quartic
polynomial whose coefficients satisfy \eqref{eq:ray-data}.
The elimination in Appendix~\ref{guide:D} uses
\eqref{eq:block-elimination} for a matrix of order at most three.

For $n\ge9$ we use the polynomial comparison in
\eqref{eq:mass-review}, the radial and Fourier estimates of
Sections~\ref{sec:phase-estimates} and~\ref{sec:interactions}
and the integral comparison of Appendix~\ref{guide:B}.
Appendix~\ref{guide:E} gives the details of the moment
calculations and the final comparisons.

\section{Convex vertices and variational estimates}\label{sec:disks}
The geometric lower bound for the conformal mass increases as the
number of convex vertices decreases. If even one convex vertex is
missing, this lower bound exceeds the spectral upper bound at the
level in the following theorem.

\proofmark{Theorem 2.1. The number of convex vertices}{vertex-count}
\begin{theorem}[Convex vertices]\label{thm:corners}
Let $n\ge5$. If a simple polygon $P$ has fewer than $n$ convex
vertices, then
\[
 \mathcal D_n(P)>\epsilon_n/n=\frac1{1000n^6}.
\]
\end{theorem}

\smallskip\noindent\emph{Choosing the center.}
Let $\phi_0$ be the positive ground state on $B$ of unit Dirichlet energy.
For a conformal bijection $F\colon B\to P$, the test function
$\phi_0\circ F^{-1}$ has energy one and mass
\[
 A(F):=\int_P|\phi_0(F^{-1}(x))|^2\,dA(x)
 =\int_B|F'(z)|^2\phi_0(z)^2\,dA(z) .
\]
Fix a conformal map $F_0$ and write $F=F_0\circ\psi$, where $\psi$ is an
automorphism of the disk. As $|\psi(0)|\to1$, for each fixed $w=F_0^{-1}(x)$
we have
\[
 1-|\psi^{-1}(w)|^2=
 \frac{(1-|\psi(0)|^2)(1-|w|^2)}{|1-\overline{\psi(0)}w|^2}\longrightarrow0 .
\]
Since $\phi_0$ vanishes on the unit circle, dominated convergence
gives $A(F)\to0$. The remaining parameters range over a compact set.
Thus $A$ attains its maximum. A similarity multiplies all the masses
by the same factor, so at a maximum we may assume that $F'(0)=1$.
We call this the \emph{maximizing normalization}.

For any map with this normalization of the derivative, we write
\[
 F'(z)=1+\sum_{j=1}^\infty b_jz^j,\qquad
 D_p=\int_B |z|^{2p}\phi_0(z)^2\,dA(z)\quad(p\ge0).
\]
Since $\phi_0$ is radial, distinct powers of $z$ are orthogonal. Recalling
that $D_0=1/\lambda_1(B)$, we obtain
\begin{equation}\label{eq:quad-E}
 E:=A(F)-\frac1{\lambda_1(B)}
 =\int_B|F'(z)-1|^2\phi_0(z)^2\,dA(z)
 =\sum_{j=1}^\infty D_j|b_j|^2 .
\end{equation}
In particular $E>0$, since $F'\equiv1$ would make $P$ a disk.

The same lower bound for $E$ will be needed with $F'-1$ replaced by
$\log F'$. For this purpose we choose the branch for which $\log F'(0)=0$ and write
\[
 L_\beta=\frac{(F')^\beta-1}{\beta}\quad(0<\beta\le1),\qquad
 L_0=\log F',\qquad L_\beta(z)=\sum_{j=1}^\infty b_j(\beta)z^j .
\]
Thus $b_j(1)=b_j$. We use $\beta=1$ for the mass and $\beta=0$
for the rigidity argument in Section~\ref{sec:sharp-log}.

\proofmark{Propositions 2.1 and 2.2. Two bounds for the same integral}{two-bounds}
\begin{proposition}[Geometric lower bound]\label{lem:three-corner-mom}
Suppose $P$ has at most $k$ convex vertices, $k\ge3$. For every
conformal bijection $F\colon B\to P$ with $F'(0)=1$ and every
$0\le\beta\le1$,
\begin{equation}\label{eq:count-mass}
 \int_B|L_\beta(z)|^2\phi_0(z)^2\,dA(z)
 \ge\sum_{l=1}^\infty\frac{4D_{kl}}{(kl)^2}
 \ge\frac{2\zeta(5)}{(k+1)^5}\frac{(k+1)^2-6}{k^2}.
\end{equation}
The first inequality is strict for $\beta>0$.
\end{proposition}

\begin{proposition}[Spectral upper bound]\label{prop:mass-ceiling}
Let $n\ge5$ and let $P$ have at most $n$ convex vertices.
If $\mathcal D_n(P)\le\epsilon_n/n$, then in the maximizing normalization
\begin{equation}\label{eq:upper-corners}
 \frac{n^5 E}{2\zeta(5)}<1+\frac1{2(n-1)} .
\end{equation}
\end{proposition}

\begin{proof}[Reduction to the mass estimates of Section~\ref{sec:diskplus}]\phantomsection\label{pf:ceiling}
For $n\ge9$ the assertion follows from the stronger estimate
$n^5E<2\zeta(5)$ in Proposition~\ref{prop:betterElarge}. For $5\le n\le8$,
\eqref{eq:regular-thresholds} allows us to apply Proposition~\ref{prop:betterE}. By
\eqref{eq:plus-mass-list}, we obtain
\[
 \frac{2(n-1)n^5 E}{2n-1}
 < \frac{2(n-1)n^5}{(2n-1)10^6}(742,259,114,57)_{n-4}
 \le\frac{371}{180}<\frac{33}{16}<2\zeta(5).
\]
The largest of the four rational numbers corresponds to $n=5$. The last
inequality follows by retaining only $1+2^{-5}$ in the series for
$\zeta(5)$. Both estimates require only the stated upper bound on the number
of convex vertices.
\end{proof}

\proofmark{Proof of Theorem 2.1}{convex-proof}
\hypertarget{convexproof}{}
\begin{proof}[Proof of Theorem~\ref{thm:corners}]\phantomsection\label{pf:corners}
Suppose $\mathcal D_n(P)\le\epsilon_n/n$ and $P$ has at most $n-1$
convex vertices. We apply
\eqref{eq:count-mass} with $k=n-1$ and $\beta=1$ to the maximizing map. By
\eqref{eq:quad-E}, the integral on the left-hand side is $E$. Combining this
estimate with \eqref{eq:upper-corners}, we obtain
\[
 1+\frac1{2(n-1)}
 >\frac{n^5 E}{2\zeta(5)}
 \ge\frac{n^2-6}{(n-1)^2}
 =1+\frac1{2(n-1)}+\frac{3n-13}{2(n-1)^2}.
\]
Since $3n-13>0$ for $n\ge5$, this is impossible.
\end{proof}

\subsection{Counting turns and reflecting zeros}\label{sec:regular-ratio}
The identity on circles below gives both estimates. We include
the proof of Wang's zero count \cite[Lemma~16.3]{Wang}. For a related
count at zero, see Chuaqui and Pommerenke \cite[Theorem~2]{CP}.
When $\beta=0$, \eqref{eq:circle-budget} gives Wang's estimate
\cite[Theorem~16.11]{Wang}. The second and third authors
\cite[Lemma~5.2]{LXN} obtained the corresponding estimate for $\beta=1$.

\begin{proof}[Proof of Proposition~\ref{lem:three-corner-mom}]\phantomsection\label{pf:geom}
Let $N$ be the number of vertices of $P$. Denote their prevertices by
$\xi_i\in\partial B$ and their signed exterior angles by $2\pi w_i$. Then
$m=\#\{i:w_i>0\}\le k$ is the number of convex vertices. There is no
restriction on the number $N-m$ of reflex vertices. By the
Schwarz--Christoffel formula \cite{DT}, we have
\[
 F'(z)=\prod_{i=1}^N(1-z/\xi_i)^{-2w_i},\qquad
 H(z):=\frac{zF''(z)}{2F'(z)}
 =\sum_{i=1}^N w_i\frac{z}{\xi_i-z},\qquad \sum_i w_i=1 .
\]

\smallskip\noindent\emph{Counting the zeros.}
For $\eta>0$ write
\[
 H(z)-\eta=-(1+\eta)\frac{\prod_{i=1}^N(z-a_i)}
                                  {\prod_{i=1}^N(z-\xi_i)} .
\]
Here $H(\infty)=-1$, and none of the poles cancels since $w_i\ne0$. Away
from the poles, each $z/(\xi_i-z)$ has real part $-1/2$ on the unit circle.
Hence no zero crosses the unit circle. Counting multiplicities, we see
that the number of zeros in the disk is constant for
$\eta>0$. To find this number, take $\eta$ large, put $t=1/\eta$ and solve
$\xi_i-z=t(\xi_i-z)H(z)$ near $\xi_i$. The right-hand side is analytic
there, and the root at $t=0$ is simple. Since $(\xi_i-z)H(z)$ takes the
value $w_i\xi_i$ at $\xi_i$, it follows from the implicit function theorem
that the $N$ roots satisfy $a_i=\xi_i(1-tw_i+O(t^2))$. Precisely the $m$
positive turns correspond to zeros in the disk. We relabel the zeros so that
$|a_i|<1$ for $i\le m$ and $|a_i|>1$ for $i>m$.

\smallskip\noindent\emph{One identity on every circle.}
For $0<r<1$ we take $\eta=r^{2k}/(1-r^{2k})$. Since $|z|=1$ implies
$|rz-a|=|r-\bar a z|$, we reflect the first $m$ factors and set
\[
 G_{\beta,r}(z)=
 -(1+\eta)(F'(rz))^\beta
 \frac{\prod_{i\le m}(r-\bar a_i z)\prod_{i>m}(rz-a_i)}
      {\prod_i(1-r\bar\xi_i z)} .
\]
This function is analytic near $\overline B$. Its modulus on the
unit circle equals that of
\[
 (F'(rz))^\beta(H(rz)-\eta)
 =-\eta+\sum_{j\ge1}(j/2-\beta\eta)b_j(\beta)r^jz^j .
\]
This follows from $(F')^\beta=1+\beta L_\beta$ and $zL_\beta'=2H(F')^\beta$,
which hold also for $\beta=0$. At the center we have
$|G_{\beta,r}(0)|=(1+\eta)r^m\prod_{i>m}|a_i|$. Here $\|\cdot\|_2$ denotes
the norm with respect to normalized arc length. By Parseval's identity and
the relation $(1+\eta)^2r^{2k}=\eta(1+\eta)$, we obtain
\begin{equation}\label{eq:circle-budget}
 \begin{aligned}
 &\sum_{j\ge1}(j/2-\beta\eta)^2|b_j(\beta)|^2 r^{2j}-\eta\\
 &\quad=\|G_{\beta,r}-G_{\beta,r}(0)\|_2^2+
 \eta(1+\eta)\left(r^{2(m-k)}\prod_{i>m}|a_i|^2-1\right)\ge0 .
 \end{aligned}
\end{equation}
The two terms on the right are nonnegative separately. In the last
term the power of the radius exceeds one if $m<k$, and the product
exceeds one if there is a reflex vertex.

\smallskip\noindent\emph{Recovering the mass.}
For $p>0$ integration by parts gives
\[
 16\int_0^R r^{2p}\log(R/r)\,\frac{dr}{r}=\frac{4R^{2p}}{p^2}.
\]
We apply this formula to \eqref{eq:circle-budget} with $R=|z|$ and then
integrate with respect to $\phi_0(z)^2\,dA(z)$ on $B$. Using the expansions
$\eta=\sum_{l\ge1}r^{2kl}$ and $\eta^2=\sum_{l\ge1}(l-1)r^{2kl}$, we obtain
\begin{equation}\label{eq:circle-integrated}
 \sum_{j=1}^\infty D_j|b_j(\beta)|^2\ge \sum_{l=1}^\infty \frac{4D_{kl}}{(kl)^2}
 +4\beta\sum_{j=1}^\infty |b_j(\beta)|^2\sum_{l=1}^\infty
 [j-\beta(l-1)]\frac{D_{j+kl}}{(j+kl)^2}.
\end{equation}
By \eqref{eq:regular-M} in Section~\ref{sec:regular-sector},
\begin{equation}\label{eq:ground-moments}
 1-\frac6{(p+1)^2}\le 2(p+1)^3 D_p\le1 \qquad (p\ge0).
\end{equation}
To justify the integrations, we use the upper bound to estimate the
sum of the absolute values in the inner series by
$\tfrac12\sum_{l\ge1}(j+kl)^{-4}\le1/(6kj^3)$. Also,
$\sum_{j\ge1}|b_j(\beta)|^2/(j+1)<\infty$ since $L_\beta\in L^2(B)$. For
$\beta>0$ the latter inclusion follows from $\int_B|F'|^2\,dA=|P|$, and for
$\beta=0$ it follows from the logarithmic singularities at the prevertices.

The summands in the inner series need not have the same sign.
Fix $j,l\ge1$ and put $p=j+kl$. Since $p\ge4$, we have
$2(p+1)^3D_p\ge3/4$. Thus
\[
 \sum_{u\ge1}\frac{D_{p+ku}}{(p+ku)^2}
 \le\frac{4D_p}{3p^2}\int_0^\infty
          \left(1+\frac{kx}{p+1}\right)^{-5}dx
 =\frac{(p+1)D_p}{3kp^2}.
\]
Summing over $l\ge1$ counts $D_{j+kl}/(j+kl)^2$ exactly $l-1$
times on the left. Since $p+1=j+k+1+k(l-1)$, we obtain
\[
 2k\sum_{l\ge1}(l-1)\frac{D_{j+kl}}{(j+kl)^2}
 \le(j+k+1)\sum_{l\ge1}\frac{D_{j+kl}}{(j+kl)^2} .
\]
Since $j+k+1<2kj$, the inner sum in \eqref{eq:circle-integrated} is
positive. Orthogonality identifies the left-hand side with the integral in
\eqref{eq:count-mass}. As $L_\beta$ is nonconstant, the first inequality is
strict for $\beta>0$. The second inequality follows from
\eqref{eq:ground-moments} and $kl+1\le(k+1)l$.
\end{proof}

\subsection{The first two eigenvalues of a regular polygon}\label{sec:regular-sector}
To count the convex vertices we need the lower bounds
$\rho(R_n)-\epsilon_n>518/205$ for $5\le n\le8$ and
$\rho(R_n)-\epsilon_n>2537/1000$ for $n\ge9$.
For the latter range we also need a bound for the difference
between the ratios of the disk and the regular polygon. We obtain
it by estimating the first two reciprocal eigenvalues in the
same way.

\smallskip\noindent\emph{Mass and reciprocal eigenvalues.}
For functions of unit energy, minimizing the Rayleigh quotient is equivalent
to maximizing the mass. We equip $H^1_0(B)$ with the energy inner product
and take the inner product to be linear in the first argument.
Denote by $T$ the operator representing the mass form,
\begin{align*}
 \langle u,v\rangle=\mathcal E(u,v)
 &=\int_B\nabla u(z)\cdot\overline{\nabla v(z)}\,dA(z),
 \qquad \|u\|^2=\langle u,u\rangle,\\
 \langle Tu,v\rangle
 &=\int_B |F'(z)|^2u(z)\overline{v(z)}\,dA(z)\\
 &=\int_P u(F^{-1}(x))\overline{v(F^{-1}(x))}\,dA(x).
\end{align*}
By the chain rule and a change of variables, we have
$\|\nabla(u\circ F^{-1})\|_{L^2(P)}=\|u\|$ for every smooth function $u$ of
compact support. By density and the same argument applied to $F^{-1}$, we
obtain an isometry between the two energy spaces. Composing this isometry
with the compact embedding into $L^2(P)$, we obtain an operator $J$. Then
$T=J^*J$. For $\mu\ne0$ the equation $Tu=\mu u$ is the weak formulation of
the Dirichlet eigenvalue problem on $P$ with eigenfunction $u\circ F^{-1}$
and eigenvalue $1/\mu$. Hence
\begin{equation}\label{eq:mass-spectrum}
 \operatorname{spec}(T)\setminus\{0\}
 =\left\{\frac1{\lambda_j(P)}:j\ge1\right\},\qquad
 \max_{\|u\|=1}\langle Tu,u\rangle=\frac1{\lambda_1(P)} .
\end{equation}
For the disk we write $T_B$ for the operator obtained by taking $F(z)=z$.

\smallskip\noindent\emph{Separation by rotation.}
We consider either the ordinary mass on the disk or the mass on the regular
polygon pulled back by the centered map. Both are invariant under rotation
through $2\pi/n$. For $\omega=e^{2\pi i/n}$ the decomposition
\[
 u=\sum_{m=0}^{n-1}u_m,\qquad
 u_m(z)=\frac1n\sum_{k=0}^{n-1}\omega^{-mk}u(\omega^k z),
 \qquad u_m(\omega z)=\omega^m u_m(z)
\]
follows by summing the geometric series. Since rotation preserves both the
mass and the Dirichlet energy, distinct sectors are orthogonal with respect
to both forms. The angular frequencies in sector $m$ are precisely $m+jn$,
$j\in\mathbb Z$. We denote by $\lambda_j^{(m)}$ the $j$th Dirichlet
eigenvalue in this sector on $R_n$.

\begin{lemma}\label{lem:bessel}
For $n\ge5$ the regular $n$-gon of circumradius $R_{\rm circ}$ satisfies
\[
 \lambda_1(R_n)<\lambda_2(R_n)=\lambda_3(R_n)
 <\frac{26}{R_{\rm circ}^2}<\lambda_4(R_n).
\]
The ground state lies in sector $0$. Over $\mathbb C$, the second
eigenspace is the direct sum of two lines, one in each of sectors
$1$ and $-1$.
\end{lemma}

\begin{proof}
Since extension by zero preserves each sector, we compare the eigenvalues in
that sector with those on the inscribed and circumscribed disks of radii
$R_{\rm circ}\cos(\pi/n)$ and $R_{\rm circ}$, respectively. Let $j_{m,k}$ be
the $k$th positive zero of the Bessel function $J_m$ of the first kind. By
separation of variables, $a_m=j_{m,1}^2$ is the lowest eigenvalue on the
unit disk at frequency $m$. At the end of Section~\ref{sec:regularproofs} we
prove the estimates
\begin{equation}\label{eq:disk-gaps}
 a_1<15,\qquad j_{2,1}^2>26,\qquad
 \min\{j_{m,2}^2,j_{4,1}^2\}>\beta_m\quad(m=0,1),
 \qquad (\beta_0,\beta_1)=(30,49).
\end{equation}
For a disk mode $v(r)e^{im\theta}$ the Rayleigh quotient is
\[
 \frac{\int_0^1\big(|v'(r)|^2+m^2|v(r)|^2/r^2\big)r\,dr}
      {\int_0^1|v(r)|^2r\,dr}.
\]
For a fixed nonzero radial factor, the quotient decreases as $|m|$
decreases. Hence
\[
 R_{\rm circ}^2\lambda_1^{(m)}
 \begin{cases}
 \le a_1/\cos^2(\pi/n)<26 & (m=0,\pm1),\\
 \ge j_{2,1}^2>26 & (m\not\equiv0,\pm1\bmod n).
 \end{cases}
\]
In sectors $0$ and $1$, all frequencies other than the principal frequency
have absolute value at least four. Comparing the second eigenvalue in each
sector with that of the circumscribed disk, we obtain
\begin{equation}\label{eq:sector-separation}
 R_{\rm circ}^2\lambda_2^{(m)}
 \ge \min\{j_{m,2}^2,j_{4,1}^2\}>\beta_m\qquad(m=0,1).
\end{equation}
By simplicity, the normalized positive ground state is invariant under
rotation. Complex conjugation interchanges sectors $1$ and $-1$. Their first
eigenvalues therefore coincide. Together with the first eigenvalue of the
polygon, these are precisely the three eigenvalues below
$26/R_{\rm circ}^2$.
\end{proof}

\smallskip\noindent\emph{Comparison with the disk.}
For each $n\ge5$ we choose the scale of $R_n$ so that the centered map $F_*$
satisfies $F_*(0)=0$ and $F_*'(0)=1$. Thus the polygon has
\emph{conformal radius one}. Since the prevertices are equally spaced, the
Schwarz--Christoffel formula gives, after a rotation,
\[
 F_*'(z)=(1-z^n)^{-2/n},\qquad
 R_{\rm circ}\cos(\pi/n)=\int_0^1(1+r^n)^{-2/n}\,dr\le1 .
\]
Integrating along the ray $\arg z=\pi/n$ gives the distance from the center
to the midpoint of a side. We denote the mass operator associated with $F_*$
by $T_{R_n}$. Recall that the ratio is independent of the normalization of
scale.

\begin{lemma}\label{lem:regular-mass}
If $n\ge9$ and $R_n$ has conformal radius one, then
\begin{equation}\label{eq:regular-small}
 0\le\frac1{\lambda_j(R_n)}-\frac1{\lambda_j(B)}
 <\frac{2\zeta(5)}{n^5}-\frac7{3n^6}\qquad(j=1,2).
\end{equation}
\end{lemma}

Let $\phi_m$ be the first disk mode of frequency $m$, with unit energy
and positive radial factor. For $m=0,1$, Lemma~\ref{lem:bessel}
and \eqref{eq:mass-spectrum} give
\[
 A_m(F_*)=\langle T_{R_n}\phi_m,\phi_m\rangle
     =\int_B\frac{|\phi_m(z)|^2}{|1-z^n|^{4/n}}\,dA(z),\qquad
 \mu_m=\max_{\substack{\|v\|=1\\v\text{ in sector }m}}\langle T_{R_n}v,v\rangle
     =\frac1{\lambda_{m+1}(R_n)} .
\]

Here $A_0(F_*)=A(F_*)$. For either mode,
\[
 \mu_m-\frac1{a_m}=
 \left(A_m(F_*)-\frac1{a_m}\right)+\big(\mu_m-A_m(F_*)\big).
\]
The first term is the change in mass when we keep the disk mode
fixed. Maximizing the mass in its rotation sector gives the second
term. We estimate the two terms separately.

\begin{lemma}[Mass of the disk modes]\label{lem:diskfixed}
For $n\ge9$ and $m=0,1$,
\[
 0\le A_m(F_*)-\frac1{a_m}<\frac{2\zeta(5)}{n^5}-\frac{31}{6n^6}.
\]
\end{lemma}
\begin{lemma}[Gain in a rotation sector]\label{lem:diskfree}
For $n\ge9$ and $m=0,1$,
\[
 0\le\mu_m-A_m(F_*)<\frac{45}{n^7}\left(1-\frac4n\right).
\]
\end{lemma}
\begin{proof}[Proof of Lemma~\ref{lem:regular-mass}]
For $n\ge9$ we have
\[
 \frac{45}{n}\left(1-\frac4n\right)\le\frac{25}9<\frac{31}6-\frac73,
\]
since the left side decreases for $n>8$. Adding the two estimates
gives the assertion.
\end{proof}

We use the lower bound in \eqref{eq:regular-small} for the numerator
of $\mu_0/\mu_1$ and the upper bound for the denominator.
Since $\zeta(5)\le\sum_{k=1}^{10}k^{-5}+1/(4\cdot10^4)<1037/1000$,
\eqref{eq:disk-first} gives $2a_1\zeta(5)<31$. Hence
\begin{equation}\label{eq:regular-deficit}
 \rho(R_n)=\frac{\mu_0}{\mu_1}
 \ge\frac{\rho(B)}{1+2a_1\zeta(5)/n^5}
 >\rho(B)\left(1-\frac{31}{n^5}\right)>\frac{2537}{1000}+\epsilon_n.
\end{equation}

The radial moments which occur in the two estimates satisfy a common
recurrence. We derive it here for use in Section~\ref{sec:regularproofs}.

\smallskip\noindent\phantomsection\label{pf:moment}\emph{Moments of the two disk modes.}
Write $z=e^{-t+i\theta}$ with $0<t<\infty$ and $0\le\theta<2\pi$.
Then $t=0$ corresponds to the boundary, $t\to\infty$ to the center,
and $dA(z)=e^{-2t}\,dt\,d\theta$. Define
\[
 \phi_m(z)=\frac{e^{im\theta}}{\sqrt\pi}\,g_m(t),\qquad
 M_m(x)=\int_B|z|^{2x-2}|\phi_m(z)|^2\,dA(z)
       =2\int_0^\infty e^{-2xt}g_m(t)^2\,dt\quad(x>0).
\]
We claim that
\begin{equation}\label{eq:regular-M}
 1-\frac{a_m-m^2}{x^2}\le 2x^3 M_m(x)\le1.
\end{equation}
This implies \eqref{eq:ground-moments} since $D_p=M_0(p+1)$ and $a_0<6$. The
last inequality is strict since $1-|z|^2$ has Rayleigh quotient $6$
and is not an eigenfunction.

We obtain the boundary derivative and the recurrence for the moments from
the same identity. Multiplying the radial equation by $2g_m'$, we have
\begin{align*}
 g_m''&=(m^2-a_m e^{-2t})g_m,\qquad g_m(0)=0,\\
 \frac{d}{dt}\big(g_m'^2+(a_me^{-2t}-m^2)g_m^2\big)
 &=-2a_me^{-2t}g_m^2 .
\end{align*}
By regularity at the center the expression in parentheses tends to zero. The
normalization of the energy gives
$g_m'(0)^2=2a_m\int_0^\infty e^{-2t}g_m(t)^2\,dt=1$, and positivity
determines the sign. The function $g_0$ is concave, whereas $g_1$ is first
concave and then convex. On the interval of convexity the latter is
decreasing since it tends to zero. Both functions lie below their common
tangent $t$. Integrating $g_m''(t)\ge-(a_m-m^2)t$ twice, we obtain
\begin{equation}\label{eq:regular-g}
 t-\frac{a_m-m^2}{6}t^3\le g_m(t)\le t .
\end{equation}
It follows that $0\le t^2-g_m(t)^2\le(a_m-m^2)t^4/3$. We obtain
\eqref{eq:regular-M} by using $\int_0^\infty t^q e^{-2xt}\,dt=q!/(2x)^{q+1}$
for $q=2,4$.

We also have
\begin{equation}\label{eq:radial-order}
 0<g_1(t)<g_0(t),\qquad \frac{d}{dt}\frac{g_1(t)}{g_0(t)}<0
 \qquad(t>0).
\end{equation}
Indeed, $g_1'g_0-g_1g_0'$ vanishes at both endpoints and
\[
 (g_1'g_0-g_1g_0')'=\big(1-(a_1-a_0)e^{-2t}\big)g_0g_1 .
\]
The derivative changes sign once, from negative to positive. Hence
$g_1'g_0-g_1g_0'<0$ on $(0,\infty)$, and $g_1/g_0$ decreases
from one. To derive the recurrence, we use the identity
\[
 g_m'^2+(a_me^{-2t}-m^2)g_m^2
 =\tfrac12(g_m^2)''+2(a_me^{-2t}-m^2)g_m^2 .
\]
We integrate the derivative identity against $e^{-2xt}\,dt$ on $(0,\infty)$.
At zero the expression in parentheses equals one, and both $g_m^2$ and its
first derivative vanish. Thus
$\int_0^\infty e^{-2xt}(g_m^2)''(t)\,dt=2x^2M_m(x)$. Integrating by parts,
we obtain
\begin{equation}\label{eq:disk-moment-identity}
 2x(x^2-m^2)M_m(x)+a_m(2x+1)M_m(x+1)=1\qquad(x>0).
\end{equation}
In addition to the ground state moment $D_j=M_0(j+1)$, we use the moment of
the first angular mode,
\[
 D^{(1)}_j=\int_B |z|^{2j}|\phi_1(z)|^2\,dA(z)=M_1(j+1).
\]
Taking $x=j$ in \eqref{eq:disk-moment-identity} gives
\begin{equation}\label{eq:radial-integers}
 D_j=\frac{1-2j^3 D_{j-1}}{(2j+1)a_0},\qquad
 D^{(1)}_j=\frac{1-2j(j^2-1)D^{(1)}_{j-1}}{(2j+1)a_1}
 \qquad(j\ge1).
\end{equation}

\subsection{Two variational lemmas}\label{sec:variational}
In comparing a polygon with $R_n$, we have to estimate the deficit
from below and the error of a trial ground state from above. Both
estimates follow by completing the same square. For the deficit we vary
the coefficient of a single function. To estimate the error we
vary the component orthogonal to the trial ground state.

On $H^1_0(P)$ we use the same convention as on the disk.
If $\mathfrak q$ is the bilinear extension of a real symmetric
form, its Hermitian extension is $Q(v,w)=\mathfrak q(v,\bar w)$.

The following elementary identity will be used several times.
Suppose $W$ is a subspace and $w_0\in W$ satisfies
$Q(y+w_0,w)=0$ for all $w\in W$. Then
\begin{equation}\label{eq:elimination}
 Q(y+w,y+w)=Q(y,y)-Q(w_0,w_0)+Q(w-w_0,w-w_0)
 \quad(w\in W).
\end{equation}
This follows by expansion. If $Q$ is bounded on a Hilbert space,
$W$ is closed and $-Q$ is coercive on $W$, there is a unique
$w_0$ by the Riesz representation theorem. It gives the maximum
over $W$.

For example, let $A$ be a positive definite Hermitian matrix,
$b$ a column vector and $c$ real. Then
\begin{equation}\label{eq:block-elimination}
 \min_x\big(x^*Ax+2\Re(x^*b)+c\big)
   =c-b^*A^{-1}b
   =\frac1{\det A}\det\begin{pmatrix}A&b\\ b^*&c\end{pmatrix}.
\end{equation}
The minimum is attained at $-A^{-1}b$. We shall use this form of
\eqref{eq:elimination} in Section~\ref{sec:location} and
Appendix~\ref{guide:D}.

\proofmark[3]{Lemma 2.5. The trial plane and the loss in the ratio}{proof-trial-plane}
\begin{lemma}[The trial plane]\label{lem:trial-plane}
Let $Q$ be a Hermitian form which is real on real vectors.
Suppose $u$ is real and $D=-Q(u,u)\ge A>0$. Put
\[
 q_A(v)=Q(v,v)+\frac{|Q(v,u)|^2}{A},\qquad
 \mathfrak d_A(Q;u,z)=\min_{\varphi\in\mathbb R}
               q_A\big(\Re(e^{-i\varphi}z)\big).
\]
If $Q$ is nonnegative on a complex subspace of codimension one, then
\begin{equation}\label{eq:plane}
 0\le\max_{c\in\mathbb C} Q(v+cu,v+cu)=q_D(v)\le q_A(v).
\end{equation}
For every $z$, writing $p=Q(z,z)/2$, $h=Q(z,\bar z)/2$ and
$c=Q(z,u)$, we have
\begin{align}
 \mathfrak d_A(Q;u,z)
 &=p+\frac{|c|^2}{2A}-\left|h+\frac{c^2}{2A}\right|
       \label{eq:plane-phase}\\
 &\le\min\left\{\frac{q_A(z)}2,\ p-|h|+\frac{|c|^2}A\right\}.
       \label{eq:two-tests}
\end{align}

Let $\Lambda_1,\Lambda_2$ be the first two eigenvalues of the
energy and mass forms $\mathcal E,\mathfrak m$. Take
$Q=\mathcal E-\alpha\Lambda_1\mathfrak m$, $\alpha>1$, and
$m(y)^2=\Lambda_1\mathfrak m(y,y)$. If
$\mathfrak d_A(Q;u,z)\le-\delta<0$ and $v$ attains the minimum,
then
\begin{equation}\label{eq:quantitative-plane}
 \alpha-\frac{\Lambda_2}{\Lambda_1}
 \ge\frac{\delta}{\delta\,m(u)^2/D+
         \big(m(v)+|Q(v,u)|m(u)/D\big)^2}.
\end{equation}
\end{lemma}

\begin{proof}
By \eqref{eq:elimination} the maximum in \eqref{eq:plane}
is attained at $c=Q(v,u)/D$. The affine line $v+cu$ meets the
given subspace of codimension one, since $u$ lies outside it.
The maximum is therefore nonnegative, proving \eqref{eq:plane}.
For $v=\Re(e^{-i\varphi}z)$, we have
\[
 q_A(v)=p+\frac{|c|^2}{2A}
        +\Re\left[e^{-2i\varphi}\left(h+\frac{c^2}{2A}\right)\right],
 \qquad c=Q(z,u).
\]
Minimizing in $\varphi$ and applying the triangle inequality
give \eqref{eq:plane-phase} and \eqref{eq:two-tests}.

For the last assertion put $y=v+Q(v,u)u/D$. Then $Q(y,u)=0$ and
$Q(y,y)=q_D(v)\le-\delta$. In particular $u,y$ are independent.
For $w=au+by$, Cauchy's inequality gives
\[
 m(w)^2\le\left(\frac{m(u)^2}D+\frac{m(y)^2}{\delta}\right)
       (D|a|^2+\delta|b|^2)
 \le\left(\frac{m(u)^2}D+\frac{m(y)^2}{\delta}\right)(-Q(w,w)).
\]
The minimum principle on this plane and the triangle inequality
for $m(y)$ give \eqref{eq:quantitative-plane}.
\end{proof}

For $Q=Q_t$ with $Q_t(u,u)<0$, it follows that $t\le\lambda_2(P)$
if and only if $\mathfrak d_A(Q_t;u,z)\ge0$ for every $z$.
For the direct implication take the mass-orthogonal complement
of the first eigenfunction in \eqref{eq:plane}. Conversely, if $t>\lambda_2(P)$, the real span of the first two
eigenfunctions contains a nonzero $z$ with $Q_t(z,u)=0$.
For this choice $\mathfrak d_A(Q_t;u,z)=Q_t(z,z)<0$.

We shall use the first bound of \eqref{eq:two-tests} in
Section~\ref{sec:circle-plane} and the second in
Section~\ref{sec:trials}. In both cases we take $\alpha=\rho(R_n)$
and use the following consequence of \eqref{eq:quantitative-plane}
when $\mathfrak d_A\le-\delta<0$,
\begin{equation}\label{eq:loss-criterion}
 \left.\begin{aligned}
 D&\ge\tfrac43m(u)^2\\
 m(v)+|Q(v,u)|m(u)/D&\le K
 \end{aligned}\right\}
 \quad\Longrightarrow\quad
 \mathcal D_n(P)\ge\frac{\delta}{3\delta/4+K^2}.
\end{equation}

For the first eigenvalue we apply \eqref{eq:elimination} on the orthogonal complement of a prescribed
trial function.

\proofmark[3]{Lemma 2.6. The error of one trial function}{proof-weighted-gap}
\begin{lemma}[The error of one trial function]\label{lem:weighted-gap}
Let $S$ be a nonnegative compact self-adjoint operator with first
two eigenvalues $x_1\ge x_2$, in decreasing order. For $\|u\|=1$
put $m=\langle Su,u\rangle$ and $R=Su-mu$. Then
\begin{equation}\label{eq:trace-gap}
 \langle Sv,v\rangle\le(x_1+x_2-m)\|v\|^2\qquad(v\perp u).
\end{equation}
For $x_2\le b\le x_1$ and $c\in\mathbb R$,
\[
 (x_1-m)(m-b)\le\|R\|^2
 \le\min\{m(x_1-m),\|(S-cI)u\|^2\}.
\]
If $m>b$, then
\[
 x_1-m=\max_{v\perp u}
 \big\{2\Re\langle R,v\rangle-\langle(x_1I-S)v,v\rangle\big\}.
\]
\end{lemma}

\begin{proof}
For a unit vector $v\perp u$, take the trace of the compression of
$S$ to $\operatorname{span}\{u,v\}$. Its two eigenvalues are at most
$x_1,x_2$, respectively, which proves \eqref{eq:trace-gap}. Also
\[
 \|R\|^2-(x_1-m)(m-b)=\langle(S-x_1 I)(S-bI)u,u\rangle\ge0 ,
\]
since the open interval $(b,x_1)$ is disjoint from the spectrum.
The upper bounds follow from $S^2\le x_1 S$ and
$\|(S-cI)u\|^2=\|R\|^2+(m-c)^2$.

For $m>b$, \eqref{eq:trace-gap} gives $x_1I-S\ge(m-b)I$ as forms
on $u^\perp$. Hence a first eigenvector has a nonzero component along $u$.
After rescaling, this eigenvector belongs to $u+u^\perp$.
Thus the maximum in \eqref{eq:elimination} is
\[
 \max_{v\perp u}\langle(S-x_1I)(u+v),u+v\rangle=0.
\]
Expanding the left side gives the last identity.
\end{proof}

\smhead{A common correction for the two modes}
In the notation of Lemma~\ref{lem:weighted-gap}, let $s=x_1$,
$0<\gamma<1$ and $x_2\le\gamma s<m$. For any $g,y$ put
\[
 \mathfrak T_\gamma(g,y)
   =\langle(S-\gamma s)y,y\rangle-\gamma\langle(S-s)g,g\rangle ,
\]
where we omit the identity operator in scalar shifts. By
\eqref{eq:plane} with $Q=\gamma s-S$,
\begin{equation}\label{eq:common-trials}
 Sg=sg\quad\Longrightarrow\quad
 \mathfrak T_\gamma(g,y)\le
    \frac{|\langle(S-\gamma s)y,u\rangle|^2}{m-\gamma s}.
\end{equation}
Keeping $g$ in the inequality, we write $g=v_0+w$ and
$y=v_1+\gamma Vw$. The choice of $V$ makes the two terms linear
in $w$ nearly cancel. In Section~\ref{sec:reciprocal-proofs}
we take $v_0-u\perp u$ and normalize $g$ as in
Lemma~\ref{lem:weighted-gap}, so that $w\perp u$.
For the transported modes in Section~\ref{sec:circle-plane}
we impose a different linear condition on $w$.

\smhead{Residual estimates}
Let $S$ represent the mass in the energy inner product. We shall use
the following two estimates together.
First, if the Rayleigh quotient of $u$ is $s<\beta$ and
the second eigenvalue of the Dirichlet problem is at least
$\beta$, then
\begin{equation}\label{eq:two-residuals}
 \left(\frac{s}{\lambda_1}-1\right)(1-s/\beta)\le\|(I-sS)u\|^2,
 \qquad
 1-|\langle u,u_1\rangle|^2\le\frac{\|(I-sS)u\|^2}{(1-s/\beta)^2}.
\end{equation}
Here $u,u_1$ have unit energy and $u_1$ is a first eigenfunction.
The first bound follows from Lemma~\ref{lem:weighted-gap} with
$m=1/s$, $b=1/\beta$ and
$x_1=1/\lambda_1$. For the second, $I-sS\ge(1-s/\beta)I$
on $u_1^\perp$.

For the second estimate we project a vector field to bound the
error of a trial function. Let $D$ be an isometry
of the energy space $V$ into a Hilbert space of fields. Suppose
a functional $L$ (conjugate-linear over $\mathbb C$) is given by
$L(v)=\langle Z,Dv\rangle$ and $W$ is a closed subspace
orthogonal to $D V$. Then
\begin{equation}\label{eq:field-dual}
 \|L\|_{V^*}^2=\|\operatorname{proj}_{D V}Z\|^2
 \le\min_{Y\in W}\|Z-Y\|^2
 =\|Z\|^2-\|\operatorname{proj}_W Z\|^2 .
\end{equation}
Indeed the functional depends only on the projection onto $D V$,
and the last equality is \eqref{eq:elimination} for the negative
inner product. We use rotated gradients for $W$ both in
Section~\ref{sec:moments} and in Appendix~\ref{guide:A}.

\section{Rigidity for nine or more sides}\label{sec:sharp-log}

We now consider a convex polygon with exactly $n$ sides. For the
regular polygon the arcs between consecutive prevertices all have
length $2\pi/n$. To compare an arbitrary convex polygon with the
regular one, we change the angular variable on each circle. The
remainder in the circle inequality below enters the estimate for
the distortion of the angle.

\begin{theorem}\label{thm:effective-phase}
For $n\ge9$ every convex $n$-gon $P$ with
$\rho(P)\ge\rho(R_n)-\epsilon_n$ satisfies
\[
 \rho(R_n)-\rho(P)\ge\frac{d_n(P)^2}{972n^5} .
\]
\end{theorem}

\proofmark{Proposition 3.1. Equality on one circle}{one-circle}
\begin{proposition}[Sharp comparison on circles]\label{prop:log-rigidity}
Let $n\ge3$ and let $F$ map $B$ conformally onto a simple polygon
with at most $n$ convex vertices. If $F'(0)=1$ and $\log F'(0)=0$,
then for $0<r<1$,
\begin{equation}\label{eq:log-circle}
 \frac1{2\pi}\int_0^{2\pi}|\log F'(re^{i\theta})|^2\,d\theta
 \ge\frac4{n^2}\sum_{j=1}^\infty\frac{r^{2nj}}{j^2}.
\end{equation}
Equality at one radius holds precisely when
$F'(z)=(1-e^{i\alpha}z^n)^{-2/n}$ for some $\alpha\in\mathbb R$.
\end{proposition}

\begin{proof}
Let $m_j=\sum_i w_i\bar\xi_i^j$. Since
$\log F'(z)=2\sum_{j=1}^\infty m_jz^j/j$, the difference between the two
sides of \eqref{eq:log-circle} is
\[
 16\int_0^r\left(\sum_{j=1}^\infty |m_j|^2u^{2j}
           -\sum_{l=1}^\infty u^{2nl}\right)\log(r/u)\,\frac{du}{u}.
\]
The expression in parentheses is nonnegative by \eqref{eq:circle-budget}
with $\beta=0$ and $k=n$. Since the logarithmic weight is strictly positive in the interior, equality at a single radius forces the expression to vanish for every $0<u<r$.
The vanishing of the last term in \eqref{eq:circle-budget} then gives exactly $n$ positive turns and no
negative turns. Comparing coefficients, we obtain $m_1=\cdots=m_{n-1}=0$ and
$|m_n|=1$. Since the weights $w_i$ are positive and sum to one, equality in
the triangle inequality implies that all the numbers $\bar\xi_i^n$ coincide.
Hence, up to rotation, the prevertices are the $n$th roots of unity. Applying finite
Fourier inversion to the vanishing moments, we obtain $w_i=1/n$.
The formula for the derivative now follows from the Schwarz--Christoffel
product. Conversely, expanding the logarithm of this derivative gives
equality at every radius.
\end{proof}

\smhead{An identity for finite Blaschke products}
We need an orthogonality relation both at the points $r\xi_i$ and
at the prevertices $\xi_i$. We use the first case for the change
of angle in Section~\ref{sec:transport} and the second for the
Gram matrix in Section~\ref{sec:ratio-turns}.

Write $\langle u\rangle$ for the mean on the unit circle and
$\langle u,v\rangle=\langle u\bar v\rangle$. Let $\Theta$ be a
finite Blaschke product of degree $n$ with $\Theta(0)=0$.
Put $N=z\partial_z/n$ and
\[
 K_a(z)=\frac{1-\overline{\Theta(a)}\Theta(z)}{1-\bar a z}
 \qquad (a\in\overline B).
\]
If $|a|=1$, the singularity at $a$ is removable. Let
$\mathcal K_\Theta$ be the span of the $K_a$. In particular
$1=K_0\in\mathcal K_\Theta$.

\begin{lemma}\label{lem:circle-kernel}
For $Y,Z\in\mathcal K_\Theta$ and $b$ continuous on the circle,
\begin{equation}\label{eq:kernel-average}
 \langle Y,K_a\rangle=Y(a),\qquad
 \langle b(\Theta)Y,Z\rangle=\langle b\rangle\langle Y,Z\rangle .
\end{equation}
For $j,k\ge1$ we have
\begin{equation}\label{eq:kernel-degree}
 \langle\Theta^j,\Theta^k\rangle=\delta_{jk},\qquad
 \langle N\Theta^j,\Theta^k\rangle=j\delta_{jk}.
\end{equation}
\end{lemma}
\begin{proof}
For $a\in B$ and $v$ analytic near $\overline B$, Cauchy's
formula and $|\Theta|=1$ give
\[
 \langle\Theta v,K_a\rangle=\Theta(a)v(a)-\Theta(a)v(a)=0.
\]
This holds also at $a\in\partial B$ by taking radial limits.
Indeed $K_{ra}$ is uniformly bounded on the circle since
$|\Theta(z)-\Theta(ra)|\le C|z-ra|=C|1-r\bar a z|$ there.
Applying Cauchy's formula again gives $\langle Y,K_a\rangle=Y(a)$
in the disk, and hence on the circle. For the second identity
it now suffices to take $b(z)=z^l$ with $l\in\mathbb Z$. If
$l>0$, then $\Theta^lY$ is orthogonal to $Z$. For $l<0$
interchange $Y,Z$ and take conjugates.

Taking $Y=Z=1$ gives the first equality in \eqref{eq:kernel-degree}.
For the second, the argument $\varphi$ of $\Theta$ increases
by $2\pi n$ in one turn. Thus
\[
 \langle N\Theta^j,\Theta^k\rangle
 =\frac j{2\pi n}\int_0^{2\pi n}e^{i(j-k)\varphi}\,d\varphi
 =j\delta_{jk}.\qedhere
\]
\end{proof}

\smhead{The two projections}
For a convex polygon the remainder in \eqref{eq:circle-budget}
with $\beta=0$ is the squared norm of an orthogonal component.
We identify this component and the corresponding one for the
logarithm. For a related comparison of moments with positive
weights, see \cite[Theorem~4.3(i)]{CGHL}.

Throughout the remainder of
Sections~\ref{sec:sharp-log}--\ref{sec:comparison}, we assume that $P$ is a
convex $n$-gon with $n\ge9$ and use the maximizing normalization of
Section~\ref{sec:disks}. We order the prevertices cyclically and sum over
them from $1$ to $n$. Thus $m_k=\sum_{i=1}^n w_i\bar\xi_i^{\,k}$ with
$w_i>0$. Let $h=1/n$, $s=-n\log r$ and $q=r^n=e^{-s}$. Expanding
\eqref{eq:turn-function} at $rz$ and integrating, we obtain
\begin{align*}
 f_s(z)&=\frac n2\log F'(rz)
 =-n\sum_{i=1}^n w_i\log(1-r\bar\xi_i z)
 =n\sum_{k=1}^\infty\frac{m_k}k r^k z^k,\\
 H_s(z)&=-\partial_s f_s(z)=\sum_{k=1}^\infty m_k r^k z^k .
\end{align*}
Write $\|u\|_2^2=\langle u,u\rangle$ and
$\|u\|_{\mathcal E}^2=\mathcal E(u,u)$. Since
\[
 1+H_s(z)=\sum_i\frac{w_i}{1-r\bar\xi_i z},\qquad
 \langle v,1+H_s\rangle=\sum_i w_i v(r\xi_i)
\]
for $v$ analytic near $\overline B$, we seek a Blaschke product
taking the same value at all $r\xi_i$. Put
\begin{equation}\label{eq:phase-B}
 U_s(z)=\prod_{i=1}^n\frac{r-\bar\xi_i z}{1-r\bar\xi_i z},\qquad
 B_s(z)=\frac{q-U_s(z)}{1-qU_s(z)} .
\end{equation}
We have $B_s(0)=0$, $B_s(r\xi_i)=q$. For the $n$th roots of unity,
$B_s=z^n$. By \eqref{eq:kernel-average} with $\Theta=B_s$ and
$Y=Z=1$, we have $\langle b(B_s)\rangle=\langle b\rangle$.

At fixed $s$ we project onto the closed span of $B_s^j$, $j\ge1$,
in two inner products. In addition to the circle inner product we
use the Dirichlet inner product $\langle Nu,v\rangle$ on analytic
functions vanishing at zero. By Parseval's identity,
\[
 \|N^{1/2}v\|_2^2
 =\sum_{k\ge1}\frac{k}{n}|v_k|^2
 =\frac1{\pi n}\int_B |v'|^2\,dA,\qquad v(z)=\sum_{k\ge1}v_kz^k .
\]
Define
\[
 H_s^*=\frac{qB_s}{1-qB_s},\qquad f_s^*=-\log(1-qB_s),\qquad
 Z_s=H_s-H_s^*,\qquad P_s=f_s-f_s^* .
\]

\begin{lemma}[Two orthogonal projections]\label{lem:phaseexact}
The circle projection of $H_s$ is $H_s^*$ and the Dirichlet
projection of $f_s$ is $f_s^*$. Moreover,
\begin{align}
 E_s&:=\|H_s\|_2^2-\frac1{e^{2s}-1}
     =\|Z_s\|_2^2,\label{eq:moment-projection}\\
 \|N^{1/2}P_s\|_2^2&=2\int_s^\infty E_u\,du,\label{eq:phase-energy}\\
 \Delta_s&:=\|f_s\|_2^2-\|f_s^*\|_2^2
     =4\int_s^\infty(u-s)E_u\,du .\label{eq:allreflex-log}
\end{align}
For $Y=(1-qB_s)Z_s$ and every continuous $b$ on the circle,
\begin{equation}\label{eq:model-identity}
 \langle b(B_s)Y\rangle=0,\qquad
 \langle b(B_s)|Y|^2\rangle=(1-q^2)E_s\langle b\rangle .
\end{equation}
\end{lemma}

\begin{proof}
Evaluating at $r\xi_i$, we obtain
$\langle Nf_s,B_s^j\rangle=\langle H_s,B_s^j\rangle=q^j$ for
$j\ge1$. Thus the projection coefficients are $q^j$ for $H_s$
and $q^j/j$ for $f_s$ by \eqref{eq:kernel-degree}. The sums of these
series are $H_s^*,f_s^*$. In particular
\[
 \|Z_s\|_2^2=E_s
 =\sum_{k\ge1}|m_k|^2 e^{-2khs}-\sum_{j\ge1}e^{-2js}.
\]
Integrating the series term by term with the respective weights
$2\,du$ and $4(u-s)\,du$ on $s<u<\infty$, we obtain
\eqref{eq:phase-energy} and \eqref{eq:allreflex-log}. The first identity
uses orthogonality and the second follows from the series
expansions of the two squared norms.

Finally, taking $\Theta=B_s$ in Lemma~\ref{lem:circle-kernel},
\[
 Y=(1-qB_s)(1+H_s)-1=\sum_i w_i K_{r\xi_i}-1\in\mathcal K_{B_s},
 \qquad Y(0)=0 .
\]
By \eqref{eq:kernel-average} this gives \eqref{eq:model-identity}
with $\|Y\|_2^2$ in place of $(1-q^2)E_s$. Taking
$b(z)=|1-qz|^{-2}$ in the second identity gives
$E_s=\|Y\|_2^2/(1-q^2)$.
\end{proof}

The two descriptions of $E_s$ agree with the reflected product
of Section~\ref{sec:regular-ratio}. In fact, for $\eta=q^2/(1-q^2)$
all $n$ zeros of $H-\eta$ are in the disk. On $|z|=1$ we have
$r-\bar a z=z\overline{rz-a}$. Applying this identity to each zero
and each pole and using \eqref{eq:phase-B} gives
\[
 G_{0,r}=U_s\overline{H_s-\eta},\qquad
 G_{0,r}(0)=-(1+\eta)q,\qquad H_s^*=\eta-(1+\eta)qU_s.
\]
Hence $G_{0,r}-G_{0,r}(0)=U_s\overline{Z_s}$ on the circle.

Recall that $\phi_0(e^{-hs})=g_0(hs)/\sqrt\pi$. In polar coordinates
the mass and the mean square of the logarithm have the same radial
weight $W(s)=n^2e^{-2hs}g_0(hs)^2$. More precisely,
\begin{align*}
 \frac{n^5 E}{8}
 &=\frac{n^2}4\int_0^\infty W(s)\|F'(e^{-hs}\,\cdot)-1\|_2^2\,ds,\\
 M&:=\int_B\big(|\log F'(z)|^2-4h^2|\log(1-z^n)|^2\big)
                      \phi_0(z)^2\,dA(z)
   =\frac{8}{n^5}\int_0^\infty W(s)\Delta_s\,ds .
\end{align*}
We call $M$ the \emph{logarithmic excess} and set $J=n^5M/8$ for comparison
with $n^5E/8$. Since $W(s)>0$ for $s>0$, it follows from
Proposition~\ref{prop:log-rigidity} that $M\ge0$, with equality only if $P$
is regular.

\subsection{From the circle inequality to a trial plane}\label{sec:circle-plane}

\smallskip\noindent\emph{Changing the angle.}
Let $F_*$ be the centered map onto $R_n$ with $F_*'(z)=(1-z^n)^{-2/n}$. For
$m=0,1$ let $v_m^0$ be the pullback under $F_*$ of a first eigenfunction in
sector $m$ on $R_n$, normalized to have unit Dirichlet energy. Its
frequencies are of the form $m+kn$, $k\in\mathbb Z$. We keep the factor
$e^{im\theta}$ and replace $e^{in\theta}$ by $B_s(e^{i\theta})$. Thus at
$z=e^{-hs+i\theta}$, with $\phi=\arg B_s(e^{i\theta})$, we pass from
\begin{equation}\label{eq:mode-transfer}
 v_m^0=\frac h{\sqrt\pi}e^{im\theta}G_m(s,n\theta)
 \quad\text{to}\quad
 v_m=\frac h{\sqrt\pi}e^{im\theta}G_m(s,\phi).
\end{equation}
In particular, the factors $1,e^{in\theta},e^{-in\theta}$ in a profile
become $1,B_s(e^{i\theta}),\overline{B_s(e^{i\theta})}$. Orthogonality shows
that the periodic factor has the same mean and mean square after
the substitution. By Lemma~\ref{lem:binomial-seven} we may take $G_0$ to be
real and choose both profiles to have nonnegative Fourier coefficients. In
Proposition~\ref{prop:transport-energy} we show that the functions $v_m$ belong to $H^1_0(B)$ and
that the linear terms in the difference of the energies cancel.

\smallskip\noindent\emph{Correcting the first mode.}
Recall that $T$ is the mass operator in \eqref{eq:mass-spectrum}. Write
$\nu_0=1/\lambda_1(P)$, $r_*=1/\rho(R_n)$ and
$t=1/(r_*\nu_0)$. Suppose $A(F)=\mathcal E(T\phi_0,\phi_0)>r_*\nu_0$.
Then $Q_t(\phi_0,\phi_0)<0$. If $t\le\lambda_2(P)$, we
apply \eqref{eq:common-trials} with $S=T$, $\gamma=r_*$,
$u=\phi_0$ and $g=0$. For every $y\in H^1_0(B)$ we obtain
\begin{equation}\label{eq:plane-in-disk}
 \mathcal E((T-r_*\nu_0)y,y)
 \le\frac{|\mathcal E((T-r_*\nu_0)y,\phi_0)|^2}{A(F)-r_*\nu_0}.
\end{equation}
The left-hand side minus the right-hand side equals $-q_A(y)/t$,
where $A=-Q_t(\phi_0,\phi_0)$. By the first bound in
\eqref{eq:two-tests}, a strict reversal of \eqref{eq:plane-in-disk}
therefore gives a negative minimum on the trial plane.

The transported first mode need not be a ground state. We therefore add a
real correction $w$ to a multiple of $v_0$ so that the sum is either a
ground state or zero. We use this same correction for the second mode
by shifting all its nonzero frequencies by one. For real $w\in H^1_0(B)$, let
\[
 w_{\rm rad}(r)=\frac1{2\pi}\int_0^{2\pi}w(re^{i\theta})\,d\theta,\qquad
 w_\perp=w-w_{\rm rad},\qquad \mathcal U w=e^{i\theta}w_\perp.
\]
We subtract the mean to ensure that the energy is finite. By Parseval's
identity,
$\langle w_\perp^2\rangle\le\langle|\partial_\theta w_\perp|^2\rangle$.
Since $w_\perp$ is real, differentiation gives
\[
 \|\mathcal U w\|_{\mathcal E}^2=\|w_\perp\|_{\mathcal E}^2+
 \int_B\frac{|w_\perp(z)|^2}{|z|^2}\,dA(z)\le2\|w_\perp\|_{\mathcal E}^2 .
\]
For smooth $w$ of compact support, $w_\perp$ is $O(r)$ at the origin. Hence
the derivative computed above is also the weak derivative across the origin.
By density, $\mathcal U w\in H^1_0(B)$.

For later use we give the identity for two shifts. Write
$w_j=w_j^++w_j^-$ for the frequencies $j,-j$ of a real function,
$j\ge1$, and put
\[
 \mathcal U_a w_j=e^{i\theta}\big((1+a)w_j^++(1-a)w_j^-\big),
 \qquad
 \mathcal B(v,w)=\int_B\frac{vw}{|z|^2}\,dA \quad(a\in\mathbb R).
\]
Since $w_j^-=\overline{w_j^+}$, the real part of
$e^{-i\theta}\mathcal U_a w_j$ is $w_j$. For two real pairs,
\begin{equation}\label{eq:pair-shifts}
 \begin{aligned}
 \Re\mathcal E(\mathcal U_a v_j,\mathcal U_b w_j)
   ={}&(1+ab)\mathcal E(v_j,w_j)\\
      &+(1+ab+2j(a+b))\mathcal B(v_j,w_j).
 \end{aligned}
\end{equation}
Indeed the two angular frequencies become $1+j,1-j$.
The radial derivatives give the first factor, and averaging
$(1\pm a)(1\pm b)((1\pm j)^2-j^2)$ gives the second.
Also $0\le\mathcal B(w_j,w_j)\le\|w_j\|_{\mathcal E}^2/j^2$.
Here we use $a=b=0$. In Section~\ref{sec:reciprocal-proofs}
we choose $a+b=-1/(2j)$.

For $a\in\mathbb R$ we consider the corrected pair
\[
 av_0+w,\qquad y=av_1+r_*\mathcal U w .
\]
We choose $a$ and $w$ simultaneously. The constraint
\eqref{eq:phase-scale} below cancels the mixed terms in $a\nu_0$.

\proofmark{Proposition 3.2. A common correction}{correction}
\begin{proposition}[A common correction for both modes]\label{lem:corrections}
Let $P$ be a competitor with $n\ge9$, $n^7\mathcal D_n(P)\le6$
and $M>0$. Then
$A(F)>r_*\nu_0$. Let $a\in\mathbb R$ and real $w\in H^1_0(B)$
satisfy $(a,w)\ne(0,0)$ and
\begin{equation}\label{eq:phase-scale}
 \mathcal E(v_0,w)=r_*\Re\mathcal E(v_1,\mathcal U w).
\end{equation}
Then $y=av_1+r_*\mathcal U w$ satisfies
\begin{equation}\label{eq:quadratic-test}
 \begin{aligned}
 &\mathcal E((T-r_*\nu_0)y,y)
 -r_*\mathcal E((T-\nu_0)(av_0+w),av_0+w)\\
 &\qquad\ge
 \frac{|\mathcal E((T-r_*\nu_0)y,\phi_0)|^2}{A(F)-r_*\nu_0}
 +\frac1{1000}\left(7a^2M+\tfrac1{20}\|w\|_{\mathcal E}^2\right).
 \end{aligned}
\end{equation}
\end{proposition}

\proofmark{Proof of Theorem 3.1}{transport-proof}
\hypertarget{transportproof}{}
\begin{proof}[Proof of Theorem~\ref{thm:effective-phase}]\phantomsection\label{pf:transport}
By Lemma~\ref{lem:vertex-J},
\[
 \frac M6=\frac{4J}{3n^5}\ge\frac{d_n(P)^2}{972n^5}.
\]
It suffices to prove $\mathcal D_n(P)\ge M/6$. The case $M=0$
follows from Proposition~\ref{prop:log-rigidity}, and the case
$n^7\mathcal D_n(P)>6$ follows from \eqref{eq:log-far} below.

Let $M>0$ and $n^7\mathcal D_n(P)\le6$. Take a nonzero real
first eigenfunction $g$ pulled back to the disk. Put
$w=\gamma g-av_0$. Then
\eqref{eq:phase-scale} is a single homogeneous real equation in the two unknowns
$a,\gamma$. It has a nonzero solution, and every such solution satisfies $(a,w)\ne(0,0)$ and
$(T-\nu_0 I)(av_0+w)=0$. Normalize the solution by
$a^2+25\|w\|_{\mathcal E}^2=1$. Let $t=1/(r_*\nu_0)$ and
$A=-Q_t(\phi_0,\phi_0)$. By \eqref{eq:two-tests} and
\eqref{eq:quadratic-test},
\[
 \mathfrak d_A(Q_t;\phi_0,y)\le\tfrac12 q_A(y)
 \le-\frac{t}{2000}\big(7a^2M+\tfrac1{20}\|w\|_{\mathcal E}^2\big)
 \le-\frac M{20}.
\]
Here $M=8J/n^5<10^{-5}$ by \eqref{eq:masswindows} and
$t>1000/69$ by \eqref{eq:comparison-scale}.

To use \eqref{eq:loss-criterion} we take $u=\phi_0$, $D=A$.
By the Rayleigh principle $m(\phi_0)\le1$. Since $A(F)\ge1/a_0$,
\eqref{eq:comparison-scale} gives
$A=t(A(F)-r_*\nu_0)>104t/1000>4/3$.
Take $v=\Re(e^{-i\varphi}y)$ attaining the minimum. The real
part of $e^{-i\varphi}\phi_1$ has energy $1/2$ and disk mass
$1/(2a_1)$. Since $\lambda_1(P)\le a_0$, \eqref{eq:auxnorm}
and the shift estimate give
\[
 m(v)\le\left(\sqrt{\tfrac{a_0}2(1/a_1+1/65)}+0.0105\right)|a|
        +0.395\sqrt2\,\|w\|_{\mathcal E}.
\]
For the projection term use \eqref{eq:projection-plane} below.
Thus
\begin{align*}
 m(v)+\frac{|Q_t(v,\phi_0)|m(\phi_0)}A
 &\le m(v)+\frac{16|a|\sqrt M+21.5\|w\|_{\mathcal E}}{104}\\
 &\le 0.51|a|+0.77\|w\|_{\mathcal E}<0.54 .
\end{align*}
For the last inequality we use
$0.51^2+(0.77/5)^2<0.54^2$ and Cauchy's inequality with the
weights in the normalization. Now \eqref{eq:loss-criterion}
and Lemma~\ref{lem:vertex-J} give
\[
 \rho(R_n)-\rho(P)
 \ge\frac{M/20}{3M/80+0.54^2}
 \ge \frac M6=\frac{4J}{3n^5}\ge\frac{d_n(P)^2}{972 n^5}.
\]
\end{proof}

To prove Proposition~\ref{lem:corrections} we have to compare the
increase in energy with the gain in mass. We first express the
geometric quantities which enter this comparison in terms of the
logarithmic excess.

\subsection{Three nonnegative parts of the excess}\label{sec:log-separation}

To decompose $E_s$ into three nonnegative terms, we set
$t_{ij}=\Re(\xi_i\bar\xi_j)$ and introduce the Poisson and Fej\'er kernels
\[
 \mathcal P_b(t)=\frac{\sinh b}{\cosh b-t}\quad(b>0),\qquad
 F_n(\cos\theta)=\left|\sum_{j=0}^{n-1}e^{ij\theta}\right|^2
 =\sum_{|l|<n}(n-|l|)e^{il\theta}.
\]
The Poisson kernel gives the sum of the squared moduli of the moments in
\eqref{eq:moment-projection}. The second kernel vanishes for every pair of
distinct $n$th roots of unity. Indeed,
\[
 F_n(\cos\theta)=\frac{1-\cos(n\theta)}{1-\cos\theta},\qquad
 F_n(1)=n^2,\qquad F_n(\cosh(2hs))=\frac{\cosh(2s)-1}{\cosh(2hs)-1},
\]

where we define the first quotient by continuity and obtain the last
identity by evaluating the same polynomial at $\cosh(2hs)$. The diagonal terms
measure the deviation from equal turns. We separate them from the
low Fourier modes and the interactions between distinct prevertices.
\begin{align*}
 E_{\rm first}(s)&=\sum_{j=1}^{n-2}\sigma_j(s)|m_j|^2,\qquad
 \sigma_j(s)=\frac{\sinh(2(n-j)hs)-(n-j)\sinh(2hs)}{\cosh(2s)-1},\\
 E_{\rm diag}(s)&=\frac{n^2\sinh(2hs)}{2(\cosh(2s)-1)}
                 \sum_{i=1}^n(w_i-1/n)^2,\\
 E_{\rm pair}(s)&=\tfrac12\sum_{\substack{1\le i,j\le n\\i\ne j}}w_iw_j \mathcal P_{2hs}(t_{ij})
                        \frac{F_n(t_{ij})}{F_n(\cosh(2hs))} .
\end{align*}
We use the common weight $\eta(s)=s/(\cosh(2s)-1)$.

\begin{lemma}[Decomposition of the excess]\label{lem:positiveexcess}
For every $s>0$,
\begin{equation}\label{eq:positiveexcess}
 E_s=E_{\rm first}(s)+E_{\rm diag}(s)+E_{\rm pair}(s).
\end{equation}
The functions
\[
 \frac{E_{\rm first}(s)}{s^2\eta(s)},\qquad
 \frac{E_{\rm diag}(s)}{\eta(s)},\qquad
 \frac{E_{\rm pair}(s)}{\eta(s)}
\]
are nonnegative and nondecreasing.
\end{lemma}

\begin{proof}
Expanding $\mathcal P_{2hs}(\cos\theta)$ in powers of $e^{i\theta}$ and
summing over the prevertices, we obtain
\[
 \sum_{i,j=1}^{n} w_iw_j\mathcal P_{2hs}(t_{ij})
 =1+2\sum_{k=1}^\infty e^{-2khs}|m_k|^2=1+2\|H_s\|_2^2.
\]
For equally spaced points with equal weights, only the frequencies divisible
by $n$ contribute to this sum. Half the difference between the two sums
equals $E_s$ by \eqref{eq:moment-projection}. To separate the low frequencies, we subtract from the kernel a term
which vanishes on every pair of distinct prevertices of the regular
polygon. The remaining term is a polynomial of low degree. In fact, we have
\[
 \mathcal P_{2hs}(t)=\mathcal P_{2hs}(t)\left(1-\frac{F_n(t)}{F_n(\cosh(2hs))}\right)
          +\mathcal P_{2hs}(t)\frac{F_n(t)}{F_n(\cosh(2hs))}.
\]
The first term is a polynomial of degree $n-2$ since the zero at
$\cosh(2hs)$ cancels the pole. Its Fourier coefficient at $1\le j\le n-2$ is
\begin{align*}
 e^{-2jhs}-\frac{\sum_{|l|<n}(n-|l|)e^{-2|j-l|hs}}{F_n(\cosh(2hs))}
 &=\frac{2\sum_{l=j+1}^{n-1}(n-l)\sinh(2(l-j)hs)}{F_n(\cosh(2hs))}=\sigma_j(s).
\end{align*}
To obtain the last equality, we multiply by $\cosh(2hs)-1$
and sum the second differences
\[
 2\big(\cosh(2hs)-1\big)\sinh(2khs)
 =\sinh(2(k+1)hs)-2\sinh(2khs)+\sinh(2(k-1)hs).
\]
The constant term cancels when we subtract the sum for the regular polygon.
Since the corresponding moments of the regular polygon vanish, the terms of
frequencies $\pm j$ give $E_{\rm first}$. In the second part of the kernel,
the terms with $i\ne j$ give $E_{\rm pair}$, while those with $i=j$ give
\[
 \frac{\mathcal P_{2hs}(1)n^2}{2F_n(\cosh(2hs))}
 \left(\sum_{i=1}^n w_i^2-\frac1n\right)
 =\frac{n^2\sinh(2hs)}{2(\cosh(2s)-1)}\sum_{i=1}^n(w_i-1/n)^2 .
\]
This proves \eqref{eq:positiveexcess}. In $\sigma_j/(s^2\eta)$ the linear
terms of the two hyperbolic sines cancel. Dividing by $s^3$ leaves a
power series in $s^2$ with positive coefficients, which gives the
first monotonicity assertion. The other two
ratios are nonnegative linear combinations of products of the increasing
functions
\[
 \frac{\sinh(2hs)}{2hs},\qquad\frac{\cosh(2hs)-1}{\cosh(2hs)-t}
 \qquad(-1\le t<1).\qedhere
\]
\end{proof}

It follows from \eqref{eq:allreflex-log} and a change in the order of
integration that
\begin{align*}
 If(t)&=\int_0^t f(s)\,ds,\qquad G(t)=4I^2W(t)=4\int_0^t(t-s)W(s)\,ds,\\
 J&=\int_0^\infty G(t)E_t\,dt=J_{\rm first}+J_{\rm diag}+J_{\rm pair},\\
 J_\ell&=\int_0^\infty G(t)E_\ell(t)\,dt
 \qquad(\ell={\rm first},{\rm diag},{\rm pair}).
\end{align*}
The last two integrals have the same radial weight. To see this,
write $\xi_j=e^{i\theta_j}$ and put
\[
 B_{ij}=\frac{F_n(t_{ij})}{n^2},\qquad
 C_{ij}=\frac{n^2}2(1-t_{ij}),\qquad
 \tau(s)=n^2\sinh^2(hs).
\]
Thus $B_{ii}=1$ and $B_{ij}C_{ij}=\sin^2(n(\theta_i-\theta_j)/2)$.
Set
\[
 d\mu(s)=G(s)\frac{\sinh(2hs)}{2h(\cosh(2s)-1)}\,ds,\qquad
 L(C)=\int_0^\infty\frac{\tau(s)}{\tau(s)+C}\,d\mu(s).
\]
Substitution into Lemma~\ref{lem:positiveexcess} yields
\begin{equation}\label{eq:pair-form}
 \begin{aligned}
 nJ_{\rm diag}&=L(0)\sum_i(nw_i-1)^2,\\
 nJ_{\rm pair}&=\sum_{i\ne j}(nw_i)(nw_j)B_{ij}L(C_{ij}).
 \end{aligned}
\end{equation}

\begin{lemma}[The radial weight of a pair]\label{lem:pair-weight}
For $n\ge9$ we have
\begin{equation}\label{eq:phase32gap}
 L(0)>I_0:=\frac{301}{250}-\frac{27h}{10},\qquad
 L(C)\ge\frac5{8+C}\quad(C\ge0).
\end{equation}
\end{lemma}

We prove this lemma in Section~\ref{sec:gaps}. The first bound
measures the departure from equal turns. The second one controls
both the displacements of the prevertices and the change in
the Fourier coefficients when we replace $w_i$ by $1/n$.

\section{Transport of the regular eigenfunctions}\label{sec:transport}

We compute the change in Dirichlet energy when we replace
$n\theta$ by $\phi$ in \eqref{eq:mode-transfer}. The radial
part of a profile is unchanged. For the remaining part we separate
the derivatives of $\phi$ from the angular derivative of the
regular mode. Throughout this section we assume $n\ge9$, use the
maximizing normalization for $P$ and take $R_n$ to have conformal
radius one.

\subsection{The cost of changing the angle}\label{sec:phase-transplant}
Recall that $h=1/n$, $q=e^{-s}$ and $z=e^{-hs+i\theta}$. The boundary of the
disk corresponds to $s=0$, and we approach the center as $s\to\infty$. We
choose a smooth argument $\phi(s,\theta)$ of $B_s(e^{i\theta})$ for $s>0$
and $\theta\in\mathbb R$. Set
\[
 \nu=h\partial_\theta\phi,\qquad \tau=\partial_s\phi,\qquad
 D=(\nu-1)^2+\tau^2 .
\]
For the $n$th roots of unity we have $B_s(z)=z^n$, so we may take
$\phi=n\theta$. In this case $\nu=1$ and $\tau=0$. Even for arbitrary
prevertices the terms linear in $\nu-1$ and $\tau$ vanish upon averaging over each
circle. The change in energy is therefore quadratic in the changes of the two
derivatives.
We denote by $\varphi$ the angular variable of $G_m$ and evaluate the
angular derivative at $\varphi=\phi(s,\theta)$.

\proofmark{Proposition 4.1. Cancellation in the energy}{energy-cancellation}
\begin{proposition}[Energy under a change of angle]\label{prop:transport-energy}
Let $P$ be a competitor with $n^7\mathcal D_n(P)\le6$. Then the
functions $v_m$ in \eqref{eq:mode-transfer} belong to $H^1_0(B)$. For $m=0,1$ we have
\begin{equation}\label{eq:phase-transplant}
 \begin{aligned}
 \int_B|\nabla v_m(z)|^2\,dA(z)-1
 &=2h\int_0^\infty
    \big\langle D\,|(\partial_\varphi G_m)(s,\phi)|^2\big\rangle\,ds\\
 &\le 2\left(\tfrac{23}{25}\lambda_{m+1}(R_n)\right)^2h^8.
 \end{aligned}
\end{equation}
Moreover, $\|v_0-\phi_0\|_{\mathcal E}\le1/250$ and
$\|v_1-\phi_1\|_{\mathcal E}\le21/2000$.
\end{proposition}

We first work on annuli. We then pass to the disk provided that the
integral on the right of \eqref{eq:phase-transplant} is finite.\par
\smallskip\noindent\emph{Cancellation of the linear terms.}
Write $H_s^0$ for $H_s$ with all weights equal to $1/n$.
For every continuous $2\pi$-periodic function $b$,
\begin{equation}\label{eq:phase-averages}
 \langle b(\phi)\rangle=\langle\nu b(\phi)\rangle=\langle b\rangle,\qquad
 \langle\tau b(\phi)\rangle=0,\qquad
 D=\frac{4|H_s^0-H_s^*|^2}{(1+2\Re H_s^*)^2}.
\end{equation}
For $z=e^{i\theta}$ we have
\[
 (h\partial_\theta-i\partial_s)q=iq,\qquad
 (h\partial_\theta-i\partial_s)B_s=i(\nu-i\tau)B_s .
\]
Logarithmic differentiation of the product for $U_s$ and of
$U_s=(q-B_s)/(1-qB_s)$ gives
\[
 1+2H_s^0=\frac{(h\partial_\theta-i\partial_s)U_s}{iU_s}
 =\frac{2}{1-qB_s}-1+(\nu-1-i\tau)\frac{1-q^2}{|1-qB_s|^2}.
\]
In differentiating the product we use
$r-\bar\xi_i z=-\bar\xi_i z\,\overline{1-r\bar\xi_i z}$ and
$(h\partial_\theta-i\partial_s)(r\bar z)=0$. Subtracting $1+2H_s^*$ gives
\[
 \nu-1-i\tau
 =\frac{2(1-q\overline{B_s})}{1-q^2}\,(1-qB_s)(H_s^0-H_s^*) .
\]
The product of the last two factors is $Y$ of \eqref{eq:model-identity}
with equal weights. Hence the mean of the right-hand side
against $b(\phi)$ vanishes. For real $b$ the real and imaginary parts give the linear identities,
which extend to complex functions by linearity. Taking squared moduli
and using $1+2\Re H_s^*=(1-q^2)/|1-qB_s|^2$ gives the last identity.

The Dirichlet integrand is
$(|\partial_s v_m|^2+h^2|\partial_\theta v_m|^2)/h$ with respect to
$ds\,d\theta$ on $(0,\infty)\times[0,2\pi)$. Differentiating \eqref{eq:mode-transfer} and expanding
about $(\tau,\nu)=(0,1)$, we find that each linear term is of the form
$\tau b(\phi)$ or $(\nu-1)b(\phi)$. Hence by \eqref{eq:phase-averages},
\begin{equation}\label{eq:transport-cancel}
 \begin{aligned}
 &\left\langle |(G_m)_s+\tau (G_m)_\varphi|^2
        +|imhG_m+\nu(G_m)_\varphi|^2\right\rangle\\
 &\qquad=\left\langle |(G_m)_s|^2+|imhG_m+(G_m)_\varphi|^2\right\rangle
       +\left\langle D |(G_m)_\varphi|^2\right\rangle .
 \end{aligned}
\end{equation}
The first mean on the right is unchanged on replacing $\phi$ by
$n\theta$. After multiplication by $2h$ and integration in $s$ over
$[a,b]\subset(0,\infty)$, it gives the energy of $v_m^0$
on $e^{-hb}<|z|<e^{-ha}$. The last term thus accounts for the entire increase in energy on the annulus.

Suppose that the integral of this last term over $(0,\infty)$ is finite.
Letting the annuli increase to the punctured disk gives the equality
in \eqref{eq:phase-transplant}, since $v_m^0$ has unit energy.
To show that $v_m\in H^1_0(B)$, we use $G_m(0,\cdot)=0$,
\eqref{eq:phase-averages} and Cauchy--Schwarz to obtain
\[
 \langle|v_m|^2\rangle
 =\frac{h^2}\pi\|G_m(s,\cdot)\|_2^2
 \le\frac{h^2s}\pi\int_0^s\|\partial_uG_m(u,\cdot)\|_2^2\,du
 \le\frac{hs}{2\pi}.
\]

Here we used the radial part of the energy of $v_m^0$. The bound tends to
zero as $s\downarrow0$ and is integrable against $e^{-2hs}\,ds$.
Thus $v_m$ has zero boundary trace and belongs to $L^2(B)$. To extend the
weak derivatives across the origin, we multiply a test function by a
cutoff which vanishes for $|z|\le\varepsilon$ and equals one for
$|z|\ge2\varepsilon$. Its gradient has bounded $L^2$ norm, so the error is
$O(\|v_m\|_{L^2(|z|<2\varepsilon)})=o(1)$.

\smallskip\noindent\emph{Separation of the two factors.}
Recall that $B_s$ is independent of the weights. Let
$E_s^0=\|H_s^0-H_s^*\|_2^2$. Taking the squared modulus of the expression
for $\nu-1-i\tau$ and applying the second identity in
\eqref{eq:model-identity}, we obtain
\begin{equation}\label{eq:phaseDav}
 \langle D b(\phi)\rangle
 =\frac{4E_s^0}{1-q^2}\langle |1-qe^{i\varphi}|^2 b(\varphi)\rangle ,
 \qquad \langle D\rangle=4\coth(s)E_s^0 .
\end{equation}
For $b$ with Fourier coefficients $b_j$ define
\[
 \|b\|_s^2=\frac{\langle |1-qe^{i\varphi}|^2 |b(\varphi)|^2\rangle}{1+q^2}
 =\|b\|_2^2-\frac{2q}{1+q^2}\sum_{j\in\mathbb Z}\Re(b_{j+1}\overline{b_j})\le2\|b\|_2^2 .
\]
For $b=\partial_\varphi G_m$, the products of adjacent coefficients are
$j(j+1)(G_m)_{j+1}(G_m)_j\ge0$ by Lemma~\ref{lem:binomial-seven}. Thus
\begin{equation}\label{eq:transport-product}
 \langle D|b(\phi)|^2\rangle
 =\langle D\rangle\|b\|_s^2\le\langle D\rangle\|b\|_2^2.
\end{equation}
This separates the two estimates. Only $\langle D\rangle$ depends
on the prevertices. For the other factor we use the radial weight
$s^2e^{-s}$.

\begin{lemma}[Angular variation of the regular modes]\label{lem:angular12}
For $m=0,1$ and $s>0$,
\[
 \|\partial_\varphi G_m(s,\cdot)\|_2
 \le \tfrac{23}{25}\lambda_{m+1}(R_n)h^3se^{-s/2}.
\]
If $\int_0^\infty s^2e^{-s}\langle D\rangle\,ds\le h$, then the
two distance estimates in Proposition~\ref{prop:transport-energy} hold.
\end{lemma}

To estimate $\langle D\rangle$ we first bound the logarithmic excess
$J$ for the actual turning weights of $P$.

\begin{proposition}[The logarithmic excess]\label{thm:log12}
Let $P$ be a competitor in the maximizing normalization, $n\ge9$.
Put
\[
 U_n=\frac{n(85429n-414801)}{80(303n^2-3205)},\qquad
 B_n=(n^7\mathcal D_n(P)-6)_+ .
\]
Then
\begin{equation}\label{eq:log12-global}
 n\big((n-\tfrac{11}5)J+\tfrac{11}{10}J_{\rm first}\big)
 < U_n+\tfrac1{40}B_n .
\end{equation}
In particular, if $B_n>0$ then
\begin{equation}\label{eq:log-far}
 \mathcal D_n(P)>\frac{5J}{3n^5}.
\end{equation}
If $B_n=0$ we have
\begin{align}
 n\big((n-\tfrac{11}5)J+\tfrac{11}{10}J_{\rm first}\big)&< U_n,
       \label{eq:log12-gain}\\
 nJ_{\rm first}<0.237,\qquad nJ&<0.275 .
       \label{eq:masswindows}
\end{align}
\end{proposition}

For the rest of this section let $n^7\mathcal D_n(P)\le6$.
The terms on the left of \eqref{eq:log12-gain} control
different parts of the change of angle. We use the Poisson kernel
for the first harmonics. The remaining
terms control the turning angles and the distances between
successive prevertices.
In passing from the turning weights to equal weights, we need both the
unweighted integral and the integral with weight $(1-e^{-s})^{-8h}$, the
square of the maximum of the regular density on the circle.
Put $r=J_{\rm pair}/(J_{\rm diag}+J_{\rm pair})$, with $r=0$
if the denominator vanishes. For $0\le t\le8h$ define
\begin{equation}\label{eq:distortion-price}
 \begin{aligned}
 \mathsf{a}_t&=\tfrac{16}5-7h+\tfrac t2,\qquad \mathsf{c}_t=\tfrac{475}{811}(3+2t),\\
 \Gamma_t(h,r)&=\mathsf{a}_t(1-r)(1.1175+0.47r)+\mathsf{c}_t r(1-r/2).
 \end{aligned}
\end{equation}

\begin{lemma}[The phase integral]\label{lem:phaseD}
If the turns are positive and satisfy \eqref{eq:log12-gain}, then
for $0\le t\le8h$,
\[
 \int_0^\infty\frac{s^2e^{-s}\langle D\rangle}{(1-e^{-s})^t}\,ds
 \le\tfrac12 J_{\rm first}+\Gamma_t(h,r)(J_{\rm diag}+J_{\rm pair}).
\]
Moreover, for $0\le r\le1$,
\[
 \Gamma_t(h,r)\le3.7,\quad \Gamma_0(h,r)\le3.6,\quad
 (9h)^2\Gamma_0(h,r)\le2.75.
\]
\end{lemma}

\begin{proof}[Proof of Proposition~\ref{prop:transport-energy}]\phantomsection\label{pf:energy}
Take $t=0$. Proposition~\ref{thm:log12}
and Lemma~\ref{lem:phaseD} give
\[
 n\int_0^\infty s^2e^{-s}\langle D\rangle\,ds
 \le3.6 nJ<3.6\cdot0.275<1 .
\]
By Lemma~\ref{lem:angular12} and \eqref{eq:transport-product}, the last
integral in \eqref{eq:phase-transplant} is finite. The annular identity
\eqref{eq:transport-cancel} and the extension argument above now give
$v_m\in H^1_0(B)$ and \eqref{eq:phase-transplant}. The distance estimates
follow from the same lemma.
\end{proof}

We prove Proposition~\ref{thm:log12} and Lemma~\ref{lem:phaseD}
in Sections~\hyperref[pf:log]{\ref*{sec:distribution}}
and~\hyperref[pf:phase]{\ref*{sec:distortion}}, respectively.
In Section~\hyperref[pf:angular]{\ref*{sec:angular12}} we prove
Lemma~\ref{lem:angular12} and compare the two regular modes.

\smhead{A second cancellation}
The same orthogonality controls a linear term in the mass.
For every continuous $2\pi$-periodic $b$ we have
\begin{equation}\label{eq:phase-linear}
 \langle P_s b(\phi)\rangle
   =\langle (1-\nu)P_s (b(\phi)-\langle b\rangle)\rangle .
\end{equation}
Differentiating the two logarithms, we obtain
\[
 -ih\partial_\theta P_s=H_s-\nu H_s^*
 =Z_s+(1-\nu)H_s^* .
\]
Both terms have mean zero against any continuous function of $\phi$. For the
first term we use \eqref{eq:model-identity} with
$Z_s=Y/(1-qB_s)$, and for the second we use \eqref{eq:phase-averages} with
$H_s^*$. Since $b-\langle b\rangle$ has mean zero, its primitive
is periodic. Integration by parts gives
\[
 \langle P_s\nu(b(\phi)-\langle b\rangle)\rangle
 =-h\left\langle(\partial_\theta P_s)
       \int_0^\phi (b(v)-\langle b\rangle)\,dv\right\rangle=0.
\]
Since $\langle P_s\rangle=0$, this proves \eqref{eq:phase-linear}. The term which was linear
in the logarithmic error is now a product of two errors, with $|1-\nu|\le\sqrt D$.

\section{Strict comparison by completing squares}\label{sec:comparison}

We prove Proposition~\ref{lem:corrections} for a competitor with $n\ge9$,
$n^7\mathcal D_n(P)\le6$ and $M>0$. We recall the notation
$\|u\|^2=\mathcal E(u,u)$, $\mu_m=1/\lambda_{m+1}(R_n)$ for $m=0,1$,
$r_*=\mu_1/\mu_0=1/\rho(R_n)$ and $\nu_0=1/\lambda_1(P)$.
We write $w_{\pm1}$ and $w_{\ge2}$ for the projections of $w$
onto frequencies of modulus one and at least two, respectively.
We keep the first harmonics separate because $\mathcal U$
shifts the frequency $-1$ to zero.
The bounds along rays in Section~\ref{sec:couplings} and
Proposition~\ref{prop:transport-energy} give
\begin{equation}\label{eq:auxnorm}
 \|T-T_B\|\le\tfrac1{65},\qquad
 \|v_0-\phi_0\|\le\tfrac{1}{250},\qquad \|v_1-\phi_1\|\le\tfrac{21}{2000}.
\end{equation}

Set $p=J_{\rm first}/J$. For the three frequency groups and
their sum off the radial subspace put
\begin{equation}\label{eq:correction-norm}
 \begin{aligned}
 U&=(\|w_{\rm rad}\|,\|w_\perp\|,\|w_{\pm1}\|,\|w_{\ge2}\|),\\
 \ell&=\big(50,46.5-12p,7.9(2-3p/8),7.9\sqrt{19+39p}\big).
 \end{aligned}
\end{equation}
\begin{lemma}[Comparison of the transported modes]\label{lem:one-tangent}
The diagonal terms satisfy
\begin{equation}\label{eq:eff-phase-mix}
 \mathcal E((T-r_*\nu_0)v_1,v_1)-r_*\mathcal E((T-\nu_0)v_0,v_0)
 \ge\frac{90+4p}{1000}M .
\end{equation}
For the mixed terms we have
\[
 |\mathcal E((T-r_*\nu_0)v_1,\phi_0)|\le\tfrac{2}{125}\sqrt M
\]
and, for every real $w\in H^1_0(B)$,
\begin{equation}\label{eq:eff-phase-diff}
 2000r_*\left|\Re\left(\mathcal E((T-\mu_1)v_1,\mathcal U w)
             -\mathcal E((T-\mu_0)v_0,w)\right)\right|
 \le\sqrt M\,\ell\cdot U.
\end{equation}
\end{lemma}

We prove the estimates for the mixed terms in Section~\ref{sec:couplings}
and the diagonal estimate in Sections~\ref{sec:diag-gain}
and~\ref{sec:fourier-remainder}. We can estimate the mixed terms and the
cost of the projection in a single quadratic form. Its positivity
reduces to two endpoint inequalities.

\begin{lemma}[Reduction to the two endpoint forms]\label{lem:endpoint-forms}
Let $\ell=\ell(p)$ be as in \eqref{eq:correction-norm}, $0\le p\le1$,
$c=(0,5/2,19,0)$ and $d=(46,14,12,27)$. For $X\in\mathbb R$ and
$U\in\mathbb R^4$ we have
\[
 (90+4p)X^2-X\ell\cdot U+\sum_i d_i U_i^2
 -\frac{(16X+c\cdot U)^2}{104}\ge 7X^2 .
\]
\end{lemma}
\begin{proof}
Subtract $7X^2$ and write the last term on the left as the minimum
of $104Y^2-2Y(16X+c\cdot U)$ over $Y\in\mathbb R$.
For fixed values of the two scalar variables the four squares
can be completed independently. Minimizing first in $U$ leaves $A X^2-2BXY+C Y^2$, where
\[
 A=83+4p-\sum_i\frac{\ell_i^2}{4d_i},\qquad
 B=16+\sum_i\frac{\ell_i c_i}{2d_i},\qquad
 C=104-\sum_i\frac{c_i^2}{d_i}=\frac{12343}{168}.
\]
Only the last component of the vector of mixed coefficients can
fail to be affine. Its square $\ell_4^2$ is affine, and $c_4=0$
removes this component from the cross term. Hence $A$ is concave
and $B$ is affine. Since the coefficient of the last square is a
positive constant, the determinant $AC-B^2$ is concave. Its minimum
is attained at an endpoint. The values at $p=0,1$ are, respectively,
\[
 \frac{62845697}{8346240}>0,\qquad
 \frac{2801283727597}{10683187200}>0 .
\]
Thus the determinant and the coefficient of the last square are
positive throughout the interval. The remaining form is positive
definite, as required.
\end{proof}
\proofmark{Proof of Proposition 3.2}{correction-proof}
\begin{proof}[Proof of Proposition~\ref{lem:corrections}]\leavevmode\phantomsection\label{pf:correction}
Denote by $\mathcal Q(a,w)$ the left-hand side of
\eqref{eq:quadratic-test} multiplied by $1000$. In the coefficient
of $a$ the terms containing $\nu_0$ cancel by \eqref{eq:phase-scale}.
We may therefore replace $\nu_0$ by $\mu_0$ in that coefficient.
Since $\mu_1=r_*\mu_0$, Lemma~\ref{lem:one-tangent} gives
\[
 \mathcal Q(a,w)\ge(90+4p)a^2 M-|a|\sqrt M\,\ell\cdot U+\mathcal Q(0,w).
\]
We estimate the last term on the three frequency groups.

\smallskip\noindent\emph{The available spectral gaps.}
Since $A(F)=1/a_0+E$, it follows from
\eqref{eq:regular-small}, \eqref{eq:regular-deficit},
\eqref{eq:finite-mass85} and Proposition~\ref{prop:quad-universal} that
\begin{gather*}
 \frac{393}{1000}<\frac{1/a_1}{1/a_0+2\zeta(5)/n^5}\le r_*<\frac{1000}{2537}<\frac{79}{200},\\
 E<2.08/n^5,\qquad A(F)<0.173,\qquad
 0\le\frac{\nu_0-A(F)}{A(F)}
 <2\left(\frac{1000}{2537}-\frac{a_0}{a_1}\right)<0.00054 .
\end{gather*}
Thus $\nu_0-A(F)<10^{-4}$ and, using \eqref{eq:disk-first},
\begin{equation}\label{eq:comparison-scale}
 \nu_0<\frac1{a_0}+\frac3{20000},\quad r_*\nu_0<\frac{69}{1000},\quad
 52<500(1/a_0-r_*\nu_0)<53,\quad 393<1000a_0r_*\nu_0<395 .
\end{equation}

\smallskip\noindent\emph{The three frequency groups.}
Since $|\mathcal U w|=|w_\perp|$, we have
\[
 \frac{\mathcal Q(0,w)}{1000r_*}
 =\nu_0(\|w\|^2-r_*^2\|\mathcal U w\|^2)
 -\mathcal E(Tw,w)+r_*\mathcal E(Tw_\perp,w_\perp).
\]
The shift identity in Section~\ref{sec:circle-plane} gives
$\|\mathcal U w\|^2\le2\|w_{\pm1}\|^2+5\|w_{\ge2}\|^2/4$, since the added term at
frequency $j\ne0$ is $1/j^2$ times its angular energy.
As the Fourier coefficient of $\mathcal U w$ at $+1$ vanishes, \eqref{eq:phase-scale}
and \eqref{eq:auxnorm} imply
\[
 |\mathcal E(\phi_0,w)|
 \le\|v_0-\phi_0\|\|w\|+r_*\|v_1-\phi_1\|\|\mathcal U w\|
 \le\|w\|/100 .
\]
On the radial subspace orthogonal to $\phi_0$, the eigenvalues of the disk
are greater than $30$. Hence by \eqref{eq:disk-gaps} we have
\[
 \mathcal E(T_Bw,w)-r_*\mathcal E(T_Bw_\perp,w_\perp)
 \le\frac{\|w_{\rm rad}\|^2}{30}+\frac{\|w\|^2}{10^4a_0}
       +(1-r_*)\left(\frac{\|w_{\pm1}\|^2}{a_1}+\frac{\|w_{\ge2}\|^2}{26}\right).
\]
By self-adjointness, the difference between the left-hand sides for $T$
and $T_B$ is
\[
 \Re\mathcal E\big((T-T_B)(w+\sqrt{r_*}\,w_\perp),
                            w-\sqrt{r_*}\,w_\perp\big).
\]
By \eqref{eq:auxnorm} and $uv\le u^2/5+5v^2/4$, its absolute value is at most
\begin{align*}
 &\frac1{65}\left(\frac15\|w+\sqrt{r_*}\,w_\perp\|^2
                   +\frac54\|w-\sqrt{r_*}\,w_\perp\|^2\right)\\
 &\qquad\le\frac{29}{1300}\|w_{\rm rad}\|^2+\frac{18}{1625}\|w_\perp\|^2 .
\end{align*}
Here we use $w_{\rm rad}\perp w_\perp$ and $5/8<\sqrt{r_*}<2/3$.
On this interval $(1+s)^2/5+5(1-s)^2/4$ decreases from a
value strictly less than $18/25$.

Combining these bounds with $\nu_0\ge1/a_0$ and
$0.393<r_*<0.395$, we obtain the following lower bounds
for the coefficients of $\|w_{\rm rad}\|^2$, $\|w_{\pm1}\|^2$
and $\|w_{\ge2}\|^2$ in the lower estimate for $\mathcal Q(0,w)$, respectively,
\begin{align*}
 393\left(\frac{1-10^{-4}}{a_0}-\frac1{30}-\frac{29}{1300}\right)
   &>46+\frac1{20},\\
 393\left(\frac{1-10^{-4}-2(0.395)^2}{a_0}
              -\frac{0.607}{a_1}-\frac{18}{1625}\right)
   &>26+\frac1{20},\\
 393\left(\frac{1-10^{-4}-\tfrac54(0.395)^2}{a_0}
              -\frac{0.607}{26}-\frac{18}{1625}\right)
   &>41+\frac1{20}.
\end{align*}
For these comparisons we use the upper endpoint for $a_0$ and
the lower endpoint for $a_1$ in \eqref{eq:disk-first}.
Since $\|w_\perp\|^2=\|w_{\pm1}\|^2+\|w_{\ge2}\|^2$, it follows that
\begin{equation}\label{eq:three-gaps}
 \mathcal Q(0,w)\ge\|w\|^2/20+46U_1^2+14U_2^2+12U_3^2+27U_4^2 .
\end{equation}

\smallskip\noindent\emph{The cost of the trial plane.}
Since $0\le\nu_0 I-T\le\nu_0 I$, Cauchy--Schwarz for the associated form gives
\[
 |\mathcal E((\nu_0 I-T)\mathcal U w,\phi_0)|
 \le\sqrt{\nu_0(\nu_0-A(F))}\,\|\mathcal U w\|
 \le \frac{\sqrt{2\nu_0}}{100}\,\|w_\perp\| .
\]
Only the frequency $-1$ of $w$ contributes to $\mathcal E(\mathcal U w,\phi_0)$.
Since $w$ is real, that frequency has energy $\|w_{\pm1}\|^2/2$ and disk mass
at most $\|w_{\pm1}\|^2/(2a_1)$. Consequently
\[
 |\mathcal E(\mathcal U w,\phi_0)|
 =a_0\left|\int_B(\mathcal U w)\phi_0\,dA\right|
 \le\sqrt{a_0/(2a_1)}\,\|w_{\pm1}\| .
\]
Writing $T-r_*\nu_0 I=(1-r_*)\nu_0 I-(\nu_0 I-T)$ and using
the preceding bounds on $r_*$ and $\nu_0$, we obtain
\begin{align*}
 &1000r_*|\mathcal E((T-r_*\nu_0)\mathcal U w,\phi_0)|\\
 &\qquad\le395\left(0.607\left(\frac1{a_0}+\frac3{20000}\right)
      \sqrt{\frac{a_0}{2a_1}}\,\|w_{\pm1}\|
      +\frac1{100}\sqrt{\frac2{a_0}+\frac3{10000}}\,\|w_\perp\|\right)\\
 &\qquad\le19\|w_{\pm1}\|+\tfrac52 \|w_\perp\| .
\end{align*}
We have $1000(A(F)-r_*\nu_0)>104$ by \eqref{eq:comparison-scale}.
The mixed term estimates yield precisely the linear bound
needed in Lemma~\ref{lem:endpoint-forms}, namely,
\begin{equation}\label{eq:projection-plane}
 1000|\mathcal E((T-r_*\nu_0)y,\phi_0)|
 \le16|a|\sqrt M+\tfrac52\|w_\perp\|+19\|w_{\pm1}\| .
\end{equation}
Apply Lemma~\ref{lem:endpoint-forms} with $X=|a|\sqrt M$
to the lower bound for $\mathcal Q(a,w)$. By \eqref{eq:three-gaps} and
\eqref{eq:projection-plane} we obtain
\begin{equation}\label{eq:strict-transport}
 \mathcal Q(a,w)
 -\frac{1000|\mathcal E((T-r_*\nu_0)y,\phi_0)|^2}{A(F)-r_*\nu_0}
 \ge 7a^2M+\frac{\|w\|^2}{20}>0 .
\end{equation}
This is \eqref{eq:quadratic-test}.
\end{proof}

\smhead{From the logarithmic excess to the vertices}
To pass from the logarithmic excess to the vertices, we need
an estimate valid for every convex polygon. In particular, we
cannot assume a lower bound for the gaps between prevertices.

\begin{lemma}\label{lem:vertex-J}
Let $n\ge9$ and let $F$ map $B$ conformally onto a convex
$n$-gon $P$, with $F'(0)=1$. Then
\[
 d_n(P)\le36\sqrt J .
\]
\end{lemma}
\begin{proof}
By Proposition~\ref{prop:log-rigidity} and $d_n(P)\le1$ it suffices
to consider $0<\sqrt J<1/36$. Order the arguments $\theta_i$ of
the prevertices increasingly and set $\theta_{i+n}=\theta_i+2\pi$.
Put
\[
 2v_i=n(\theta_{i+1}-\theta_i),\qquad
 u_i=2(\pi-v_i)_+,\qquad b=\sqrt{90J}.
\]

\smhead{The gaps and the turning measure}
We first deduce from \eqref{eq:pair-form} that
\begin{equation}\label{eq:two-gaps}
 nJ\ge\frac9{10}\sum_i(nw_i-1)^2+\sum_i\frac{u_i^2 n^2 w_iw_{i+1}}{45+3v_i^2}.
\end{equation}
Indeed $L(0)>0.9$. For $v=v_i<\pi$ we have
$C_{i,i+1}\le v^2$ and $B_{i,i+1}\ge(\sin v/v)^2$.
Since $\sin v\ge v(1-v/\pi)$, Lemma~\ref{lem:pair-weight}
gives, counting both orders,
\[
 2 B_{i,i+1}L(C_{i,i+1})
 \ge\frac{10}{8+v^2}\frac{u_i^2}{4\pi^2}
 \ge\frac{u_i^2}{45+3v^2}.
\]
The sine inequality follows from $\sin v\ge v-v^3/6$ on
$[0,\pi/2]$ and reflection. If $v_i\ge\pi$ the corresponding term
on the right of \eqref{eq:two-gaps} vanishes.

For $0\le v\le\pi$ we have
\[
 \frac{4(\pi-v)^2}{45+3v^2}<\frac9{10},\qquad
 45+3v^2+\frac{40}9(\pi-v)^2<90,
\]
where the second inequality follows by convexity. Completing squares,
we find that
\[
 \frac9{20}\big((X-1)^2+(Y-1)^2\big)+\frac{4(\pi-v)^2XY}{45+3v^2}
 \ge\frac{4(\pi-v)^2}{45+3v^2+40(\pi-v)^2/9}
 \ge\frac{4(\pi-v)^2}{90}.
\]
We apply this inequality with $v=v_i$, $X=nw_i$ and $Y=nw_{i+1}$
on each short gap.
Nonnegativity suffices for the other gaps. Since a vertex belongs
to just two consecutive gaps, each diagonal term occurs at most twice. Thus \eqref{eq:two-gaps} gives
\begin{equation}\label{eq:angle-vertex}
 \sum_i u_i^2\le nb^2,\qquad
 \left|\theta_i-\theta_*-\frac{2\pi i}{n}\right|\le \frac b2 .
\end{equation}
To see the second assertion, note that $\sum_i(2\pi-2v_i)=0$. The total increase therefore equals the total decrease, so the oscillation of
$\theta_i-2\pi i/n$ is at most $\sum_i u_i/n\le b$.
Take $\theta_*$ to be the midpoint of its range.

If an arc $I$ contains $np$ prevertices, then
\[
 p-\frac{|I|}{2\pi}\le\frac1n+\frac{b\sqrt p}{2\pi},\qquad
 \sum_{\xi_i\in I}w_i-p\le\sqrt{(10J/9)p(1-p)} .
\]
For the first inequality sum the gaps in $I$ and use
\eqref{eq:angle-vertex}. For the second apply Cauchy's inequality
to $nw_i-1$ and $\mathbf1_I(\xi_i)-p$ and use \eqref{eq:two-gaps}.
It follows, also by considering the complementary arc, that
\begin{equation}\label{eq:arc-discrepancy}
 \left|\sum_{\xi_i\in I}w_i-\frac{|I|}{2\pi}\right|
 \le\frac1n+\sqrt{\frac{90}{4\pi^2}+\frac{10}9}\sqrt J
 <\frac16 .
\end{equation}
Here we bounded $\sqrt{p(1-p)}$ by $\sqrt{1-p}$ and used
Cauchy's inequality again. The function $-\log|1-te^{i\varphi}|$,
$0<t<1$, has mean zero, its upper level sets are arcs and its
oscillation is $\log((1+t)/(1-t))$. Integrating
\eqref{eq:arc-discrepancy} over its levels gives, by the
Schwarz--Christoffel formula,
\begin{equation}\label{eq:vertex-log}
 |F'(t\xi_i)|\le\left(\frac2{1-t}\right)^{1/3}.
\end{equation}

\smhead{The derivative at a prevertex}
At $t\xi_i$ we compare the logarithm of the derivative with
$-(2/n)\log(1-t^n)$. First give all prevertices weight $1/n$.
The term at $i$ then agrees with the regular one. For
$1\le k\le n/2$ put $x=2\pi k/n$ and write the two angles to
$\xi_{i\pm k}$, measured in the respective
directions, as $x-a_\pm$. We have
\begin{equation}\label{eq:arc-comparison}
 a_\pm\le b\sqrt{k/n},\qquad |a_+|+|a_-|\le\sqrt2 b .
\end{equation}
For the first bound, $na_\pm$ is the sum of $2\pi-2v_j$ over $k$
consecutive gaps. This gives the first inequality, and
$|a_++a_-|\le b$. For $a_+-a_-$ add the zero sum over all
gaps. The coefficients are now $2,0,1$ on the two arcs
and the complement. We retain the positive parts $u_j$ and apply
Cauchy's inequality with sum of squares $n+2k\le2n$.
Interchanging the arcs bounds the other sign. Since
$|a_+|+|a_-|=\max\{|a_++a_-|,|a_+-a_-|\}$, this proves
\eqref{eq:arc-comparison}.

The modulus of the angular derivative of $\log(1-te^{iv})$ is
$K(v)=t/|1-te^{iv}|$. On $[0,\pi]$, $K(v)$ decreases and $vK(v)$
increases, the latter since $\sin(v/2)/v$ decreases.
Write $A(x)=\int_0^xK(v)\,dv$. If $0\le a=a_\pm\le x$, then
\[
 \int_{x-a}^x(K(v)-K(x))\,dv
 \le\frac ax\int_{x-a}^xK(v)\,dv
 \le\frac{a^2}{x^2}A(x)\le\frac{b^2}{2\pi x}A(x).
\]
For $a<0$ we integrate from $x$ to $x+|a|$. On this arc
$K(v)\le K(x)/\cos(b/2)$, even if the arc passes $\pi$.
Indeed $|a|\le b$ by \eqref{eq:angle-vertex}, and beyond $\pi$
we have $\sin(v/2)\ge\cos(b/2)$. As $b^2<5/72$,
$\cos(b/2)\ge1-b^2/8>7\sqrt2/10$.
By \eqref{eq:arc-comparison} the two absolute changes at
distance $x$ therefore have sum at most
\[
 \tfrac{10}{7}bK(x)+\frac{b^2}\pi\frac{A(x)}x .
\]
When $n$ is even we may count the opposite vertex twice.

Both $K(x)$ and $A(x)/x$ decrease. Multiplying by $2/n$ and
summing over $k$ therefore gives the bound
\[
 \frac b\pi\left(\tfrac{10}{7} A(\pi)+\frac b\pi\int_0^\pi\frac{A(x)}x\,dx\right).
\]
Put $s=1-t$ and $\ell=\log(1/s)$. The binomial series gives
\[
 \pi t\le A(\pi)=\pi t\sum_{j\ge0}\frac{\binom{2j}j^2}{16^j}t^{2j}
 \le\pi t(1+\ell/3),
\]
since $\binom{2j}j^2/16^j\le1/(3j+1)$ by induction. Moreover
$A(x)\le\min(xt/s,A(\pi))$. Splitting the integral at $\pi s$
gives $\int_0^\pi A(x)\,dx/x\le(1+\ell)A(\pi)$.

Changing the weights costs at most $2b\ell/9$ by
\eqref{eq:two-gaps} and the power series for the logarithm.
Using $b/\pi<1/11$, we obtain
\begin{equation}\label{eq:log-to-vertex}
 \left|\log F'(t\xi_i)+\frac2n\log(1-t^n)\right|
 \le b\left[(1-s)\left(1+\frac{\ell}3\right)
       \left(\frac{10}7+\frac{1+\ell}{11}\right)+\frac29\ell\right].
\end{equation}

\smhead{Integration along a radius}
Integrating the derivative of the exponential along the segment
joining the two arguments and using convexity of the real exponential,
we obtain
\begin{equation}\label{eq:vertex-chord}
 |e^z-e^w|\le\tfrac12|z-w|(e^{\Re z}+e^{\Re w}).
\end{equation}
We use \eqref{eq:vertex-log} and $(1-t^n)^{-2/n}\le s^{-2/9}$.
Since $\int_0^1 \ell^j s^{a-1}\,ds=j!/a^{j+1}$ for $a>0$,
\begin{align*}
 &\int_0^1\left[(1-s)\left(1+\frac{\ell}3\right)
       \left(\frac{10}7+\frac{1+\ell}{11}\right)+\frac29\ell\right]s^{a-1}\,ds\\
 &\qquad=\frac{117}{77}\left(\frac1a-\frac1{a+1}\right)
 +\frac{46}{77}\left(\frac1{a^2}-\frac1{(a+1)^2}\right)
 +\frac2{33}\left(\frac1{a^3}-\frac1{(a+1)^3}\right)+\frac2{9a^2}.
\end{align*}
At $a=2/3$ and $a=7/9$ the integral is less than $16/5$ and
$12/5$, respectively.
Take the similarity $e^{-i\theta_*}(Z-F(0))/R_{\rm circ}$,
where $R_{\rm circ}=\int_0^1(1-t^n)^{-2/n}\,dt\ge1$.
Integrating \eqref{eq:vertex-chord} with the two logarithms
in \eqref{eq:log-to-vertex} and using \eqref{eq:angle-vertex}
for their directions yields
\[
 d_n(P)\le\frac b2\left(1+2^{1/3}\frac{16}5+\frac{12}5\right)
 <36\sqrt J .
 \qedhere
\]
\end{proof}

\section{Localization in vertex coordinates}\label{sec:turns}
For this section and the next, let $5\le n\le8$ and let
$P$ be a convex $n$-gon. We normalize $R_n$ to have circumradius
one and vertices $1,\omega,\ldots,\omega^{n-1}$. The discrete Fourier
expansion of the vertices of $P$ separates the affine deformation
from the remaining modes.

\proofmark{Theorem 6.1. Rigidity for five to eight sides}{stability}
\begin{theorem}[Rigidity for five to eight sides]\label{thm:four-small}
For $5\le n\le8$ every convex $n$-gon $P$ with
$\rho(P)\ge\rho(R_n)-\epsilon_n$ satisfies
\[
 \rho(R_n)-\rho(P)\ge\frac{d_n(P)^2}{2500} .
\]
\end{theorem}

We identify the plane with $\mathbb C$. Let $Z_0,\ldots,Z_{n-1}$ be
the vertices of $P$, ordered counterclockwise. For
$\omega=e^{2\pi i/n}$ define
\begin{equation}\label{eq:fit}
 \widehat Z_k=\frac1n\sum_{j=0}^{n-1}Z_j\omega^{-kj}
 \qquad(0\le k<n).
\end{equation}

\smhead{Separating the affine deformation}
The modes $1$ and $n-1$ together describe a real linear map,
\[
 L(z)=\widehat Z_1 z+\widehat Z_{n-1}\bar z,\qquad
 L(\omega^j)=\widehat Z_1\omega^j+\widehat Z_{n-1}\omega^{-j}.
\]
To see that this map preserves orientation, regard $Z_j$ and
$\omega^j$ as real column vectors with two entries and $L$ as a matrix.
Summation of the geometric series gives
\[
 \det\!\left(\sum_{j=0}^{n-1}
 \begin{pmatrix}1\\Z_j\end{pmatrix}(1,(\omega^j)^\top)\right)
 =\det\begin{pmatrix}n&0\\n\widehat Z_0&nL/2\end{pmatrix}
 =\frac{n^3}{4}\big(|\widehat Z_1|^2-|\widehat Z_{n-1}|^2\big)>0.
\]
By the Cauchy--Binet formula, the first determinant is a sum over
$0\le i<j<k<n$. Each summand is four times the product of the oriented areas
of $(Z_i,Z_j,Z_k)$ and $(\omega^i,\omega^j,\omega^k)$. Convexity and the ordering
of the vertices give both triangles the counterclockwise orientation.
Every summand is therefore positive. This proves the inequality and gives $|\widehat Z_1|>|\widehat Z_{n-1}|$.

After a translation and the application of $L^{-1}$, the two selected modes
reduce to $\omega^j$. Since complex conjugation interchanges $k$ and $n-k$,
the remaining frequencies stay in the same range. We write
\begin{equation}\label{eq:all-affine-shapes}
 L^{-1}(Z_j-\widehat Z_0)=\omega^j+\sum_{k=2}^{n-2}X_k\omega^{kj}
 \quad(0\le j<n),\qquad R=\sum_{k=2}^{n-2}|X_k|.
\end{equation}
For a fixed ordering of the vertices, an orientation-preserving affine
transformation of $P$ leaves $X$ unchanged. To compute the change in energy,
we set $a=\widehat Z_{n-1}/\widehat Z_1$ and $S_a z=a\bar z$. Then $L$ is
$I+S_a$ followed by a similarity. Since $S_a$ is symmetric and
$S_a^2=|a|^2I$, normalizing the matrix acting on the gradients to have trace
two gives
\[
 \frac{2L^{-1}L^{-\top}}{\operatorname{tr}(L^{-1}L^{-\top})}=I+S_\sigma,
 \qquad \sigma=-\frac{2a}{1+|a|^2},\qquad
 a=-\frac{\sigma}{1+\sqrt{1-|\sigma|^2}} .
\]
The last identity uses $|a|<1$. We call $\sigma$ the strain.
Under the relabeling $Z_j\mapsto Z_{j+p}$, the coefficient
$\widehat Z_k$ is multiplied by $\omega^{kp}$. Hence $L(z)$ is
replaced by $L(\omega^p z)$, $X_k$ by $\omega^{(k-1)p}X_k$ and
$\sigma$ by $\omega^{-2p}\sigma$. Thus the moduli of the coefficients are
independent of the first vertex.

\subsection{A region containing every competitor}\label{sec:competitors}
\proofmark{Proposition 6.1. Localization of the vertices}{localization}
\begin{proposition}[Localization of the vertices]\label{prop:vertex-reduction}
Let $R_*=7/(20(n-3))$ and
\[
 10^3(B_2,\ldots,B_{n-2})=
 \begin{cases}
  (132,85)          & (n=5),\\
  (85,55,35)       & (n=6),\\
  (60,40,25,20)    & (n=7),\\
  (50,32,21,14,13) & (n=8).
 \end{cases}
\]
Assume $\rho(P)\ge\rho(R_n)-\epsilon_n$. Then
\begin{equation}\label{eq:vertex-limits}
 |\sigma|<\frac3{50},\qquad R<R_*,\qquad
 |X_k|<B_k\quad(2\le k\le n-2).
\end{equation}
\end{proposition}

We first bound the exterior angles and the positions of their
prevertices simultaneously. Integration of $F'$ along the
corresponding radii then gives the positions of the vertices.

\smallskip\noindent\emph{Encoding the exterior angles.}
Recall the maximizing map $F$ of Section~\ref{sec:disks}.
A similarity of the range allows us to take $F(0)=0$, $F'(0)=1$,
without changing $X$ or $\sigma$. For $0\le i<n$, set
$\xi_i=F^{-1}(Z_i)$ and denote by $2\pi w_i$ the exterior angle at $Z_i$.
The weights $w_i$ are positive and sum to one. Expanding \eqref{eq:turn-function} and
integrating with the normalization $\log F'(0)=0$, we obtain
\[
 \log F'(z)=2\sum_{j\ge1}\frac{m_j}jz^j,\quad
 m_j=\sum_{i=0}^{n-1}w_i\bar\xi_i^j,\quad
 F'(z)=\sum_{j\ge0}b_jz^j,\quad 1/F'(z)=\sum_{j\ge0}k_jz^j,\quad b_0=k_0=1.
\]
To obtain a function which takes the value one at every pole of $F''/F'$, we
set
\[
 \mathcal F(z)=\frac{zF''(z)}{2F'(z)+zF''(z)},\qquad
 \mathcal B_\alpha(G)(z)=\frac{\alpha+zG(z)}{1+\bar\alpha zG(z)}.
\]

\begin{lemma}[Schur parameters]\label{lem:schur-majorant}
The function $\mathcal F$ is a finite Blaschke product of degree $n$
with $\mathcal F(\xi_j)=1$ at every prevertex. After a rotation of
the disk,
\begin{equation}\label{eq:schur-pent}
 \mathcal F=z(\mathcal B_{\alpha_1}\circ\cdots\circ\mathcal B_{\alpha_{n-1}})(1),
 \qquad |\alpha_j|<1\quad(1\le j<n).
\end{equation}
\end{lemma}
\begin{proof}
By the expansion of $\log F'$,
\[
 \frac{1+\mathcal F(z)}{1-\mathcal F(z)}
 =1+\frac{zF''(z)}{F'(z)}
 =\sum_{i=0}^{n-1}w_i\frac{1+z\bar\xi_i}{1-z\bar\xi_i}.
\]
Each fraction has real part $(1-|z|^2)/|1-z\bar\xi_i|^2$. Hence $\mathcal F$
maps $B$ into itself, has modulus one on the unit circle and extends
continuously to the poles with value one. Clearing denominators gives degree at most
$n$. The $n$ distinct preimages of one give the reverse inequality. We divide out a factor $(z-a)/(1-\bar a z)$ for each zero
$a$ in $B$, counted with multiplicity. By the maximum principle applied to
the quotient and its reciprocal, the quotient is a constant of modulus one. This gives the finite Blaschke factorization.

Since $\mathcal F(0)=0$, we set $\mathcal F^{[1]}=\mathcal F/z$. At each
step we apply a disk automorphism sending the value at the origin to zero
and then divide by $z$. More precisely, for $1\le j<n$ we set
\[
 \alpha_j=\mathcal F^{[j]}(0),\qquad
 \mathcal F^{[j+1]}=\frac{\mathcal F^{[j]}-\alpha_j}
 {z(1-\bar\alpha_j\mathcal F^{[j]})}.
\]
At each step the degree decreases by one. Thus $\mathcal F^{[j]}$ has degree
$n-j$ and $|\alpha_j|<1$ for $j<n$. The last iterate is a constant of
modulus one. Replacing $F(z)$ by $e^{-i\theta}F(e^{i\theta}z)$ preserves the
normalization $F'(0)=1$. By induction, the corresponding iterate is
$e^{ij\theta}\mathcal F^{[j]}(e^{i\theta}z)$. We choose
$e^{in\theta}=\overline{\mathcal F^{[n]}}$. Solving the recurrence
backwards, we obtain
$\mathcal F^{[j]}=\mathcal B_{\alpha_j}(\mathcal F^{[j+1]})$, which proves
\eqref{eq:schur-pent}.
\end{proof}

The relation to \eqref{eq:phase-B} can be seen directly.
For equal weights put $H^0(z)=n^{-1}\sum_i z/(\xi_i-z)$.
Then $U_s=1-s(1+2H^0)+O(s^2)$ locally uniformly in $B$, so
$B_s\to H^0/(1+H^0)$ as $s\downarrow0$. For the actual weights,
$H=zF''/(2F')=\sum_i w_i z/(\xi_i-z)$ and
$\mathcal F=H/(1+H)$. With $\Theta=\mathcal F$ in
Lemma~\ref{lem:circle-kernel}, put
$K_i(z)=(1-\mathcal F(z))/(1-\bar\xi_i z)$. Then
\begin{equation}\label{eq:boundary-kernels}
 \sum_i w_i K_i=1,\qquad
 \langle K_i,K_j\rangle=K_i(\xi_j)=\delta_{ij}/w_i .
\end{equation}
Indeed the first identity is $(1-\mathcal F)(1+H)=1$.
At $\xi_j$ all terms except $w_j K_j$ vanish. The second identity
now follows from \eqref{eq:kernel-average}.

For the centered map of the regular polygon, $F'(z)=(1-z^n)^{-2/n}$, we have
$\mathcal F(z)=z^n$ and $\alpha_j=0$ for every index. We take
$\rho_-=\rho_-(n)$ from \eqref{eq:regular-thresholds}, so that
\[
 \rho(R_n)-\epsilon_n>\rho_->518/205.
\]
We take the following three bounds for $5\le n\le8$,
\[
 L_*=\frac1{2n-3},\qquad L_1=\frac{24}{n^5},\qquad L_2=\frac{105}{n^5}.
\]

\begin{proposition}[An ellipsoid for the Schur parameters]\label{prop:joint-turns}

If $\rho(P)\ge\rho_-$, then in the maximizing normalization
\begin{equation}\label{eq:all-turns}
 \sum_{j=1}^{n-1}\mu_j|\alpha_j|^2<L_*,
 \qquad \mu_j=\left(\frac{2n}{n-3}\right)^{n-1-j}\quad (3\le j<n),
\end{equation}
where $\mu_2=2\mu_3-\mu_4$, $\mu_1=2\mu_2-\mu_3$.
The first two parameters also satisfy
\begin{equation}\label{eq:octsharpbox}
 |\alpha_1|<L_1,\qquad |\alpha_2|<L_2 .
\end{equation}
\end{proposition}

\proofmark{Proof of Proposition 6.1}{bb-local}
\begin{proof}[Proof of Proposition~\ref{prop:vertex-reduction}]\phantomsection\label{pf:local}
By \eqref{eq:regular-thresholds}, the hypothesis gives
$\rho(P)\ge\rho(R_n)-\epsilon_n>\rho_-$. Proposition~\ref{prop:joint-turns}
and Lemma~\ref{lem:schur-to-vertices} now give \eqref{eq:vertex-limits}.
\end{proof}

\section{Strict comparison in vertex coordinates}\label{sec:trials}
Fix $5\le n\le8$ and assume \eqref{eq:vertex-limits}. To apply
the second bound in \eqref{eq:two-tests} we keep the displacement
$X$ and the strain $\sigma$ independent. We first bound the error
in the ground state and then minimize with respect to the direction
in the trial plane.

\smhead{The minimizing direction}
Take real $f_0,f_1,f_2\in H^1_0(R_n)$ with $f_0\ne0$.
We consider the plane spanned by $f_0$ and a real combination
of $f_1,f_2$. Writing $f=f_1+if_2$, we put
\[
 v=f_1\cos\varphi+f_2\sin\varphi=\Re(e^{-i\varphi}f)
 \qquad(0\le\varphi\le 2\pi).
\]
For a real symmetric form $\mathfrak q$ we use its bilinear
extension and write
\[
 p(\mathfrak q)=\tfrac12\mathfrak q(f,\bar f),\qquad
 h(\mathfrak q)=\tfrac12\mathfrak q(f,f),\qquad
 c(\mathfrak q)=\mathfrak q(f_0,f).
\]
These are precisely the three quantities in \eqref{eq:plane-phase}
with $Q(y,z)=\mathfrak q(y,\bar z)$, $u=f_0$ and $z=f$.
In particular,
\begin{equation}\label{eq:best-direction}
 \mathfrak q(v,v)=p+\Re(e^{-2i\varphi}h),\qquad
 \min_\varphi\mathfrak q(v,v)=p-|h|.
\end{equation}
Thus $p$ is the mean of the two extreme values and $|h|$ is half
their difference. In particular the smaller value of
$\mathfrak q(v,v)$ is determined by these two quantities.

\smallskip\noindent\emph{Reduction to the regular polygon.}
We pull the energy and mass integrals back to the regular polygon so
that we can use the same trial functions for different polygons. Dividing both integrals by
$2\sin(2\pi/n)$ leaves the Rayleigh quotient unchanged. For $z=x+iy$, let
$dA_n(z)=dx\,dy/(2\sin(2\pi/n))$ and set
\[
 \mathcal E_n(u,v)=\int_{R_n}\nabla u(z)\cdot\nabla v(z)\,dA_n(z),\qquad
 M_n(u,v)=\int_{R_n}u(z)v(z)\,dA_n(z).
\]
We write $\|u\|_{\mathcal E_n}^2=\mathcal E_n(u,\bar u)$ and
$\|u\|_2^2=M_n(u,\bar u)$ and use the corresponding norms componentwise for
vector fields. The second and third authors \cite[(1.4)]{LXS} used the
following piecewise linear extension. We set $X(0)=0$ and extend
$X(\omega^j)=\sum_{k=2}^{n-2}X_k\omega^{jk}$ linearly on each
$\triangle(0,\omega^j,\omega^{j+1})$, $0\le j<n$. For the single mode
$X(\omega^j)=\omega^{jk}$, write
$X(z)=(\partial_z X)z+(\partial_{\bar z}X)\bar z$ on the first triangle.
Solving for the coefficients from the values at $1,\omega$ gives
\begin{equation}\label{eq:sector-sines}
 (\partial_z X,\partial_{\bar z}X)
 =\frac{(\omega^k-\bar\omega,\omega-\omega^k)}{\omega-\bar\omega},
 \qquad
 (|\partial_z X|,|\partial_{\bar z}X|)
 =\frac{(\sin((k+1)\pi/n),\sin((k-1)\pi/n))}{\sin(2\pi/n)}.
\end{equation}
Rotation preserves these moduli. The operator norm of
$z\mapsto az+b\bar z$ is $|a|+|b|$, by choosing the two
summands to have the same argument. Using
$\csc(\pi/n)\le\sqrt{4+2\sqrt2}<131/50$, we obtain
\[
 \|\nabla X\|_\infty
 \le\sum_{k=2}^{n-2}|X_k|\frac{\sin(k\pi/n)}{\sin(\pi/n)}
 \le\tfrac{131}{50}R<1.
\]
The distance between any two points therefore changes by a factor
between $1-\|\nabla X\|_\infty$ and $1+\|\nabla X\|_\infty$ under $I+X$.
The lower bound gives injectivity and a Lipschitz inverse. The map
$z\mapsto\widehat Z_0+L(z+X(z))$ takes $\partial R_n$ onto $\partial P$ and
hence $R_n$ onto $P$.

The area element is multiplied by $\det L\det(I+\nabla X)$, and each
gradient is transformed by the inverse transpose of $L(I+\nabla X)$.
Canceling the constant factors as in Section~\ref{sec:turns}, we obtain
\begin{gather*}
 \mathcal E_\sigma(u,v)=\int_{R_n}(\mathcal A_\sigma(z)\nabla u(z))\cdot\nabla v(z)\,dA_n(z),\qquad
 M_X(u,v)=\int_{R_n}\mathcal B(z)u(z)v(z)\,dA_n(z),\\
 \mathcal A_\sigma=
 \frac{\operatorname{adj}(I+\nabla X)(I+S_\sigma)\operatorname{adj}(I+\nabla X)^\top}
      {\mathcal B},\qquad
 \mathcal B=\det(I+\nabla X).
\end{gather*}
Here $\operatorname{adj}$ denotes the transpose of the cofactor matrix. For
fixed $X$ the mass is independent of $\sigma$, while the energy is affine in
$\Re\sigma,\Im\sigma$. The eigenvalues $\Lambda_j$ of $\mathcal E_\sigma$
with respect to $M_X$ satisfy
\[
 \lambda_j(P)=\tfrac12\operatorname{tr}(L^{-1}L^{-\top})\Lambda_j,
 \qquad \Lambda_2/\Lambda_1=\rho(P).
\]

\smhead{The first direction}
For this section let $\lambda_*=\lambda_1(R_n)$ and
$\mu_*=\lambda_2(R_n)$. The same function $f_0$ gives an estimate for
$\Lambda_1$ and the first direction in the trial plane.
Put
\[
 m_g=\lambda_*M_X(f_0,f_0),\quad
 (m_p,m_h,m_c)=\mu_*\big(p(M_X),h(M_X),c(M_X)\big),\quad
 \theta_0=\frac{\Lambda_1}{\lambda_*},\quad
 \theta=\frac{\mathcal E_\sigma(f_0,f_0)}{m_g}.
\]
Thus $\theta_0\le\theta$. For a real parameter $e$ set
\[
 Q_e=\mathcal E_\sigma-(\theta-e)\mu_* M_X.
\]
At $e=\theta-\theta_0$ we recover the form at the level of comparison,
\begin{equation}\label{eq:trial-ground-comparison}
 Q_{\theta-\theta_0}=\mathcal E_\sigma-\rho(R_n)\Lambda_1 M_X .
\end{equation}
To estimate $e$, take a real shift $\xi$ and let
\[
 \mathcal R=\sup_{0\ne v\in H^1_0(R_n;\mathbb R)}
 \frac{|(1-\xi)\mathcal E_\sigma(f_0,v)-\lambda_*M_X(f_0,v)|^2}
      {\mathcal E_\sigma(v,v)} .
\]
We shall verify the following three inequalities for the trials
of Section~\ref{sec:trialproofs}.
\begin{equation}\label{eq:wide-temple}
 \frac{47}{50}<\theta<\frac{41}{40},\qquad m_g>\frac{24}{25},\qquad
 \frac{5\theta^2}{3m_g}\mathcal R\le\varepsilon\le\frac1{125}.
\end{equation}

\proofmark{Lemma 7.1. Elimination of the first direction}{trial-directions}
\begin{lemma}[Elimination of the first direction]\label{prop:one-plane}
Suppose that \eqref{eq:vertex-limits} holds and $\rho(P)\ge5/2$.
Then \eqref{eq:wide-temple} implies, with $e=\theta-\theta_0$,
\begin{equation}\label{eq:geom-plane}
 0\le e\le\varepsilon,\qquad
 -Q_e(f_0,f_0)\ge\tfrac43\max\{1,\Lambda_1 M_X(f_0,f_0)\}.
\end{equation}
\end{lemma}
\begin{proof}
The area estimate in Section~\ref{sec:poly-endpoints} gives
$\theta_0>47/50$, so $1\le\theta/\theta_0<(41/40)/(47/50)<3/2$.
In the energy inner product $\mathcal E_\sigma$, the operator representing
$\theta\lambda_*M_X$ has largest eigenvalue $\theta/\theta_0$. The second
is at most $2\theta/(5\theta_0)$ since $\rho(P)\ge5/2$.
At the unit vector $f_0/\sqrt{\theta m_g}$ the mean is one, and the squared
residual at $\theta(1-\xi)$ is $\theta\mathcal R/m_g$.
Lemma~\ref{lem:weighted-gap} gives
\[
 \left(\frac{\theta}{\theta_0}-1\right)
 \left(1-\frac{2\theta}{5\theta_0}\right)\le\frac{\theta\mathcal R}{m_g}.
\]
Since $x(1-2x/5)\ge3/5$ on $[1,3/2]$, we obtain
\[
 0\le\theta-\theta_0\le\frac{5\theta^2}{3m_g}\mathcal R\le\varepsilon.
\]
By \eqref{eq:regular-thresholds}, $\rho(R_n)>2.52$. Hence
\[
 -Q_e(f_0,f_0)
 =\big(\rho(R_n)-1-e/\theta_0\big)\theta_0m_g
 >\tfrac32\theta_0m_g .
\]
This proves \eqref{eq:geom-plane}, since
$\theta_0m_g=\Lambda_1 M_X(f_0,f_0)>(47/50)(24/25)>8/9$.
\end{proof}

\smhead{Two values of the strain}
We choose the center $\sigma_c$ so that the terms of first and second order in the splitting cancel in the polynomial trial equations. Let
$\nu=\sigma-\sigma_c$, $t=|\nu|$ and
$\mathbf x=(|X_2|,\ldots,|X_{n-2}|)$. Our trials at $X=0$
are the regular modes. Then $\sigma_c=0$ and $h(Q_e)=\kappa\nu$
by rotation, with $\kappa$ given in \eqref{eq:curl-splitting}.
We seek a transition point $0\le t_0\le\tau=1/8$ satisfying
\begin{equation}\label{eq:strain-origin}
 |\sigma-\sigma_c|\le\tau,\qquad \sigma_c=t_0=0\quad\text{if }X=0,
\end{equation}
and bounds
\begin{equation}\label{eq:strain-majorants}
 \begin{aligned}
 |h(Q_e)-\kappa\nu|&\le\mathcal S(t),\\
 p(Q_e)+\tfrac34|c(Q_e)|^2&\le\mathcal M(t).
 \end{aligned}
\end{equation}
When $t\le t_0$ the two trial values may coincide, so the estimate
for their mean must suffice. For $t\ge t_0$ the lower bound for half the difference offsets
the possible increase in the mean.

\proofmark{Proposition 7.1. Two endpoint estimates}{trial-endpoints}
\begin{proposition}[Two endpoint estimates]\label{prop:trial-ends}
For each $X$ as in \eqref{eq:vertex-limits} we can choose the trials, the shift $\xi$
and the center $\sigma_c$ independently of $\sigma$.
We may take $|\sigma_c|\le1.15|X_3|+2.1R^2$.
There are $0\le t_0\le R/14<\tau=1/8$ and a bound $\varepsilon(t)$
such that \eqref{eq:wide-temple} and \eqref{eq:strain-origin} hold
for every $\sigma$ satisfying \eqref{eq:vertex-limits}.
For each such $\sigma$ and $0\le e\le\varepsilon(t)$ we have
\eqref{eq:strain-majorants} and
\begin{equation}\label{eq:trial-plane-mass}
 |m_p-1|+|m_h|+3|c(Q_e)|<1/5 .
\end{equation}
The functions $\mathcal S,\mathcal M$ can be chosen nondecreasing
and convex on $[0,\tau]$, with
\begin{equation}\label{eq:two-endpoints}
 \begin{aligned}
 \mathcal S(t)&\le t_0/3+t/8 &&(t=t_0,\tau),\\
 \mathcal M(t)&\le-R^2/1000+(t-t_0)/6
          &&(t=t_0,\tau).
 \end{aligned}
\end{equation}
The splitting coefficient satisfies $\kappa>0.476$.
\end{proposition}

The construction of the trial functions and the proof of the two
endpoint estimates are given in Section~\ref{sec:trialproofs}.
We deduce the theorem from the proposition.
\proofmark{Proof of Theorem 6.1}{stability-proof}
\begin{proof}[Proof of Theorem~\ref{thm:four-small}]\phantomsection\label{pf:stability}
By Proposition~\ref{prop:vertex-reduction}, \eqref{eq:vertex-limits}
holds. Take the trials in Proposition~\ref{prop:trial-ends}.
By the hypothesis of Theorem~\ref{thm:four-small} and
\eqref{eq:regular-thresholds},
$\rho(P)\ge\rho(R_n)-\epsilon_n>518/205>5/2$.
In particular $\rho(R_n)>2.52$. Take $e=\theta-\theta_0$.
By Lemma~\ref{prop:one-plane}, $0\le e\le\varepsilon(t)$.
Let $Q$ be the Hermitian form associated with $Q_e$.
Taking $A=4/3$ in the second bound of \eqref{eq:two-tests}, we obtain
\[
 \mathfrak d_{4/3}(Q;f_0,f)
 \le\mathcal M(t)-(\kappa t-\mathcal S(t))_+ .
\]
Up to $t_0$ we use monotonicity of the bound for the mean and
nonnegativity of the positive part. On $[t_0,\tau]$ each convex
majorant lies below the chord joining its endpoint bounds.
Combining the two intervals, we obtain
\[
 \mathcal M(t)\le-\frac{R^2}{1000}+\frac{(t-t_0)_+}6,\qquad
 (\kappa t-\mathcal S(t))_+\ge\frac{(t-t_0)_+}3
\]
since $\kappa-1/8>1/3$. Consequently
\begin{equation}\label{eq:small-deficit}
 \mathfrak d_{4/3}(Q;f_0,f)\le-\delta,\qquad
 \delta=\frac{R^2}{1000}+\frac{(t-t_0)_+}6<\frac1{40} .
\end{equation}
If $\delta=0$, then $X=0$, so $t_0=\sigma_c=0$.
Thus $\sigma=0$ and $P$ is regular by \eqref{eq:all-affine-shapes}.
We may assume $\delta>0$.

Let $v$ minimize $q_{4/3}$ in Lemma~\ref{lem:trial-plane} and
put $m(z)^2=\Lambda_1 M_X(z,\bar z)$ and $D=-Q_e(f_0,f_0)$.
By \eqref{eq:geom-plane} we have $D\ge\tfrac43\max\{1,m(f_0)^2\}$
and $m(f_0)/D\le1$. Since $\theta_0\le\theta<41/40$, we also have
\[
 m(v)^2\le\frac{\theta_0}{\rho(R_n)}(m_p+|m_h|)\le\tfrac49(m_p+|m_h|).
\]
The tangent inequality $\sqrt{1+x}\le1+x/2$ and
\eqref{eq:trial-plane-mass} give
\[
 m(v)+\frac{|Q_e(v,f_0)|m(f_0)}D
 \le\frac{2+|m_p-1|+|m_h|}3+|c(Q_e)|<\frac34 .
\]
As $3\delta/4+(3/4)^2<5/8$, it follows from
\eqref{eq:loss-criterion} that
\[
 \rho(R_n)-\rho(P)\ge\frac{\delta}{3\delta/4+(3/4)^2}\ge\frac85\delta
 \ge\frac{R^2}{625}+\tfrac14(t-t_0)_+ .
\]

To estimate the distance in terms of the vertices, recall from
Section~\ref{sec:turns} that
$|\widehat Z_{n-1}/\widehat Z_1|\le0.501|\sigma|$.
Taking the similarity $(Z-\widehat Z_0)/\widehat Z_1$ gives
\[
 d_n(P)\le R+(1+R)\left|\frac{\widehat Z_{n-1}}{\widehat Z_1}\right|
 \le 2R+0.59(t-t_0)_+ .
\]
Indeed, by Proposition~\ref{prop:trial-ends},
\[
 |\sigma|\le(1.15+2.1R_*+1/14)R+(t-t_0)_+
 \le1.62R+(t-t_0)_+ ,
\]
with strict inequality in the last step for $R>0$.
Also $0.501(1+R_*)<0.59$ and $0.59\cdot1.62<1$. Multiplying
$d_n(P)-2R\le0.59(t-t_0)_+$ by $d_n(P)+2R\le1+2(0.175)<2$ gives
\[
 d_n(P)^2\le4R^2+1.18(t-t_0)_+\le2500\cdot\tfrac85\delta .
\]
This proves the theorem.
\end{proof}

\proofmark{Proof of Theorems 1.1 and 1.2}{proof-main-theorem}
\begin{proof}[Proof of Theorems~\ref{thm:main} and~\ref{thm:stability}]\phantomsection\label{pf:main}
If $P$ has fewer than $n$ sides or is nonconvex, the number of
convex vertices is at most $n-1$. Hence Theorem~\ref{thm:corners}
gives $\mathcal D_n(P)>\epsilon_n/n$.

Let $P$ be a convex $n$-gon. Since $d_n(P)\le1$, it remains to treat the case
$\mathcal D_n(P)\le\epsilon_n$. Theorems~\ref{thm:effective-phase}
and~\ref{thm:four-small} give
\[
 \mathcal D_n(P)\ge
 \begin{cases}
 d_n(P)^2/(972 n^5),& n\ge9,\\
 d_n(P)^2/2500,& 5\le n\le8.
 \end{cases}
\]
Both lower bounds imply the first case of \eqref{eq:stability}. In particular, equality in
Theorem~\ref{thm:main} requires $d_n(P)=0$, and hence $P$ is regular.
The converse follows by invariance under similarities.
\end{proof}

\proofmark{Sharpness of the powers of n}{sharp-powers}
\subsection*{Sharpness of the powers of \texorpdfstring{$n$}{n}}\label{pf:sharpness}
We construct two sequences of polygons with exactly $n$ sides.
In both constructions $d_n$ tends to one, while the deficits have
different orders. We take the regular polygons to have circumradius one.

\smhead{Convex polygons}
Let $n=2k$, $k\ge5$. On one side of $R_k$ replace the segment $AB$ by
a polygonal arc with $k$ new vertices on a parabola through
$A,B$ bending outwards. For example, in coordinates along the
side and the outward normal use the points
\[
 (s|AB|,\eta s(1-s)),\qquad s=\frac{j}{k+1},\quad 0\le j\le k+1 .
\]
For fixed $k$ and sufficiently small $\eta>0$ all the turns
are positive. The resulting polygon lies between $R_k$ and
$(1+\eta)R_k$ since the inradius is at least $1/2$.
By domain monotonicity and scaling we may choose $\eta$
so that $|\rho(P_n)-\rho(R_k)|<n^{-7}$.

In the definition of $d_n(P_n)$ take a similarity with
error at most $d_n(P_n)+1/n$. Since the original polygon contains the inscribed disk of the
regular polygon and the image has diameter
at most $4+2/n$, the scale factor is bounded independently
of $n$. The images of $A,B$ are therefore at distance $o(1)$.
Their indices differ by $k+1$, so the corresponding roots of
unity have distance tending to two. By the triangle inequality
$d_n(P_n)\to1$. Since $2(2^5-1)=62$, Corollary~\ref{cor:asymptotic} gives
\[
 \lim_{\substack{n\to\infty\\ n\ {\rm even}}}
 n^5\big(\rho(R_n)-\rho(P_n)\big)
 =62\rho(B)(a_1-a_0)\zeta(5).
\]

\smhead{Nonconvex polygons}
For $n\ge8$, on one side of $R_{n-3}$ replace a segment of length $\eta$,
centered at the midpoint, by the two other sides of an
isosceles triangle with outward height $n$. The two ends of
the segment are reflex vertices. This gives a simple polygon
$P_{n,\eta}$ with $n$ sides.

For fixed $n$ we claim that
$\lambda_j(P_{n,\eta})\to\lambda_j(R_{n-3})$ as $\eta\downarrow0$,
$j=1,2$. Domain monotonicity gives the upper bound. For the reverse
bound, extend an orthonormal pair of first and second eigenfunctions
by zero to a fixed ball. Their energies are bounded. Along a
subsequence realizing the lower limit we may assume weak convergence
in $H^1$ and strong convergence in $L^2$. The added triangles shrink
to a segment, so the limits vanish almost everywhere outside
$R_{n-3}$. Since $R_{n-3}$ is Lipschitz, the limits belong to
$H^1_0(R_{n-3})$. Strong convergence preserves orthonormality.
Applying weak lower semicontinuity to every linear combination
and using the minimum principle, we obtain the reverse inequality.

Choose $\eta$ so that $P_n=P_{n,\eta}$ satisfies
$|\rho(P_n)-\rho(R_{n-3})|<n^{-7}$. The diameter is at
least $n$, so the scale factor in the preceding argument is
$O(1/n)$. The $n-3$ old vertices occur consecutively in
cyclic order, and $n-4\ge\lfloor n/2\rfloor$.
Hence two old vertices whose indices differ by $\lfloor n/2\rfloor$
have images at distance $o(1)$. The same triangle inequality gives $d_n(P_n)\to1$.
Summing three successive differences
in Corollary~\ref{cor:asymptotic} yields
\[
 \lim_{n\to\infty}n^6\big(\rho(R_n)-\rho(P_n)\big)
 =30\rho(B)(a_1-a_0)\zeta(5).
\]
Thus neither power in Theorem~\ref{thm:stability} can be decreased.

\par\bigskip
\pdfbookmark[0]{II. Proofs of the estimates}{details}
\begin{center}\Large\bfseries Part II. Proofs of the estimates\end{center}

\noindent We retain the notation of Part~I.

\section{Disk modes and the conformal mass}\label{sec:mass-proofs}

\smhead{Polynomial comparisons}\phantomsection\label{guide:polynomials}
We compare coefficients in the same way for the frequencies
and for the continuous parameters. Let
$P(y)=\sum_{i=0}^d p_i y^i$, $Q(y)=\sum_{i=0}^d q_i y^i$,
with $q_i>0$. Then
\begin{equation}\label{eq:coefficient-ratio}
 \min_i\frac{p_i}{q_i}\le\frac{P(y)}{Q(y)}
 \le\max_i\frac{p_i}{q_i}\qquad(y\ge0),
\end{equation}
since the quotient is a weighted average with weights $q_i y^i$.
On $[a,\infty)$ we write $X=a+y$. For a bounded interval
$[a,b]$ we put $X=(a+by)/(1+y)$ and multiply both polynomials by $(1+y)^d$.
The coefficients of $y^d$ are $P(b),Q(b)$, so the comparison
extends to $b$ if $Q(b)>0$. To prove a rational lower bound $A/D$,
$D>0$, we clear a common positive denominator and check
$Dp_i-Aq_i\ge0$. In this form the comparison permits zero coefficients
of $Q$ provided $Q$ is positive on the interval.
In forming the coefficients, multiplication by $u+vy$ replaces
$c_i$ by $uc_i+vc_{i-1}$, with missing entries zero.

For a homogeneous polynomial $P$ of degree $m$ and a list $I$
of $m$ indices with repetitions, denote by $P[I]$ the coefficient
of $\prod_{i\in I} u_i$ divided by its multinomial coefficient.
If $P,Q$ have degrees $k,m-k$, then
\begin{equation}\label{eq:average-product}
 (PQ)[I]=\binom mk^{-1}
 \sum_{\substack{J\subseteq\{1,\ldots,m\}\\ |J|=k}}
 P[I_J]\,Q[I_{J^c}],
\end{equation}
where $I_J$ consists of the entries in positions $J$.
Summing over all orderings of $I$ gives this identity. On the
simplex $u_i\ge0$, $\sum_i u_i=1$, the multinomial theorem bounds $P$
between the extreme values of $P[I]$. We may raise the degree
by multiplying by a power of $\sum_i u_i$.

In particular put $B_i^m(x)=\binom mi x^i(1-x)^{m-i}$.
For a polynomial $F$ of degree at most $m$,
\begin{equation}\label{eq:bernstein-positive}
 F(p+(q-p)x)=\sum_{i=0}^m b_i B_i^m(x),\qquad
 b_i=\binom mi^{-1}[y^i](1+y)^m F\left(\frac{p+qy}{1+y}\right).
\end{equation}
Indeed, set $x=y/(1+y)$. On $[0,1]$ the coefficient of $x^s$
at index $i$ in this basis is $\binom is/\binom ms$ for $0\le s\le m$,
by \eqref{eq:average-product}.
To restrict the sum to $[a,1]$, set $b_i^{(0)}=b_i$ and
$b_i^{(j+1)}=(1-a)b_i^{(j)}+a b_{i+1}^{(j)}$ for $0\le i<m-j$.
Expanding $x+a(1-x)$ gives
\begin{equation}\label{eq:average-interval}
 \sum_{i=0}^m b_i B_i^m(a+(1-a)x)
 =\sum_{i=0}^m b_i^{(m-i)} B_i^m(x).
\end{equation}
On a product of intervals we apply \eqref{eq:bernstein-positive}
in each variable. The basis functions are nonnegative and sum
to one, so every lower bound common to the coefficients also
bounds the polynomial from below.
\subsection{Estimates in the two rotation sectors}\label{sec:regularproofs}
In the maximum of Lemma~\ref{lem:weighted-gap} we separate the
Fourier modes. In Section~\ref{sec:location} we prescribe part of
the correction in the same maximum and use it for both eigenvalues.

\begin{lemma}[Resolving the residual]\label{lem:resolve}
Use the notation of Lemma~\ref{lem:weighted-gap}. Suppose
$u^\perp$ is the orthogonal sum of finitely many subspaces with
projections $P_i$. If
$\langle Sv,v\rangle\le\sum_i c_i\|P_iv\|^2$ for $v\perp u$,
where $c_i<m$, then
\[
 0\le x_1-m\le\sum_i\frac{\|P_i R\|^2}{m-c_i}.
\]
Without assuming such a decomposition, if $x_2\le b<\alpha<m$,
then for every $Z\perp u$,
\[
 x_1-m\le 2\Re\langle R,Z\rangle-m\|Z\|^2
 +\frac{\|R-mZ\|^2}{m-\alpha}
 +\frac{\alpha}{\alpha-b}\langle SZ,Z\rangle .
\]
\end{lemma}
\begin{proof}
For both estimates we write $v=Z+w$ in the maximum of
Lemma~\ref{lem:weighted-gap}. The expression to be maximized becomes
\[
 2\Re\langle R,Z\rangle-m\|Z\|^2
 +2\Re\langle R-mZ,w\rangle-m\|w\|^2
 +\langle (S-(x_1-m)I)v,v\rangle .
\]
In the first case $x_2\le\max_i c_i<m$ by the min--max principle.
Taking $Z=0$, we bound the last term by $\sum_i c_i\|P_iw\|^2$
and maximize separately in each $P_iw$.

In the second case \eqref{eq:trace-gap} gives
$\lambda-(x_1-m)\le b$ for every spectral value $\lambda$ of the
compression of $S$ to $u^\perp$. For scalars $z,y$,
\[
 (\lambda-x_1+m)|z+y|^2
 \le\frac{\alpha}{\alpha-b}\lambda|z|^2+\alpha|y|^2 .
\]
If the coefficient on the left is nonpositive, the inequality follows
at once. Otherwise $b>0$, and we multiply
$|z+y|^2\le\alpha|z|^2/(\alpha-b)+\alpha|y|^2/b$
by this coefficient, which is bounded above by both $\lambda$ and $b$.
The spectral theorem therefore bounds the last term in the
expression to be maximized by
$\alpha\langle SZ,Z\rangle/(\alpha-b)+\alpha\|w\|^2$.
Maximizing in $w$ proves the second bound. Taking $Z=0$ and
letting $\alpha\downarrow b$ gives the estimate of Section~\ref{sec:trials}.
\end{proof}

\proofmark{The moments of the regular map}{regular-generating}
\smhead{The moments of the regular map}
Put $h=1/n$. By the binomial formula
\[
 F_*'(z)=\sum_{j=0}^\infty c_j z^{nj},\qquad
 c_j=\frac{(2h)_j}{j!},\qquad
 (a)_0=1,\quad (a)_j=a(a+1)\cdots(a+j-1).
\]
For both disk modes we bound the increase in mass by the same sum
\[
 S_h=\frac12\sum_{j=1}^\infty\frac{c_j^2}{(nj+1)^3}.
\]
Inversion in the unit circle gives a generating function for the
moments with odd powers in the denominator. For $-1<x<1$ we have
\begin{equation}\label{eq:odd-moments}
 \sum_{j=0}^\infty\frac{(nj+1)c_j^2}{(nj+1)^2-x^2}
 =\frac{G_h(x)}{1-x^2},\qquad
 G_h(x)=\frac{\Gamma(1-2h)}{\Gamma(1+2h)}
 \prod_\pm\frac{\Gamma(1+h(1\pm x))}{\Gamma(1-h(1\pm x))}.
\end{equation}
Indeed put $a=h(1+x)$, $b=h(1-x)$. The complex beta integral gives
\begin{align*}
 \sum_{j=0}^\infty c_j^2\left(\frac1{j+a}+\frac1{j+b}\right)
 &=\frac1\pi\int_{\mathbb C}|z|^{2a-2}|1-z|^{-4h}\,dA(z)\\
 &=\frac{\Gamma(a)\Gamma(b)\Gamma(1-2h)}
        {\Gamma(1-a)\Gamma(1-b)\Gamma(2h)} .
\end{align*}
The first equality follows by using $z\mapsto1/z$ outside the disk
and integrating the binomial series on circles. For the second
we write both factors as Laplace integrals. Multiplying by
$\Gamma(1-a)\Gamma(2h)$ and integrating the Gaussian in $z$
gives
\[
 \int_0^\infty\!\int_0^\infty
 \frac{u^{-a}v^{2h-1}}{u+v}\,e^{-uv/(u+v)}\,du\,dv
 =\Gamma(b)\int_0^1 t^{-2h}(1-t)^{a-1}\,dt ,
\]
by $u=st$, $v=s(1-t)$. All integrands are nonnegative.
Multiplication by $h/2$ proves \eqref{eq:odd-moments}.

The product for $\Gamma$ yields
\[
 \log G_h(x)=2\sum_{\substack{r\ge3\\r\ {\rm odd}}}
 \frac{\zeta(r)}r\big(2^r-(1+x)^r-(1-x)^r\big)h^r .
\]
Comparing the coefficients of $x^2$ in \eqref{eq:odd-moments}, we get
\begin{equation}\label{eq:mass-generator}
 1+2S_h=G_h(0)(1-B_h),\qquad
 B_h=2\sum_{\substack{r\ge3\\r\ {\rm odd}}}(r-1)\zeta(r)h^r .
\end{equation}
The expansions converge locally uniformly for $|x|<1$ since
$2h<1$.

\begin{proof}[Proof of Lemma~\ref{lem:diskfixed}]\phantomsection\label{pf:trial-mass}
Angular integration and \eqref{eq:radial-order} give
\[
 0\le A_m(F_*)-\frac1{a_m}=\sum_{j=1}^\infty c_j^2 M_m(nj+1)
 \le\sum_{j=1}^\infty c_j^2 D_{nj}=E_* .
\]
By \eqref{eq:regular-M}, $E_*\le S_h$. We improve the estimate of
the first summand by applying \eqref{eq:disk-moment-identity} twice. Since
$2(n+3)^3 D_{n+2}\le1$, we have
\[
 2(n+1)^3 D_n
 \le 1-h^2\frac{a_0(2+3h)}{2(1+2h)^3}
         \left(1-\frac{a_0h^2(2+5h)}{2(1+3h)^3}\right)
 \le 1-\tfrac72h^2 .
\]
Both factors multiplying $h^2$ decrease on $[0,1/9]$. At $1/9$
their product exceeds $7/2$ by $5.78<a_0<5.79$. Since $c_1=2h$,
\[
 E_*\le S_h-\frac{7h^7}{(1+h)^3}\le S_h-5.1h^7 .
\]

To estimate $S_h$ we first obtain by induction, for $j\ge1$,
\begin{equation}\label{eq:c-induction}
 1\le\left(\frac{jc_j}{2h}\right)^2
 =\prod_{l=1}^{j-1}(1+2h/l)^2
 \le\prod_{l=1}^{j-1}\left(1+\frac{9h}{2l}\right)
 \le1+\frac{9h}2(j-1)\le j .
\end{equation}
Thus $S_h\le2h^5\zeta(4)<3h^5$. Taking logarithms in
\eqref{eq:mass-generator}, we obtain
\[
 2S_h-2S_h^2\le\log G_h(0)-B_h-\tfrac12 B_h^2-\tfrac13 B_h^3 .
\]
The terms of order three cancel. By
$\zeta(3)>1.2$, $\zeta(5)>1.03$ and $\zeta(7)<1.01$,
\begin{align*}
 B_h&\ge4.8h^3+8.24h^5,\\
 \log G_h(0)-B_h
 &\le4\zeta(5)h^5+1.01h^7
 \left(24+98h^2+\frac{373h^4}{1-4h^2}\right)\\
 &<4\zeta(5)h^5+25.6h^7 .
\end{align*}
For the zeta bounds we sum through $10$ and compare the tail
with the integrals from $11$ and $10$. For odd $r\ge11$ we bound
$2(2^r-2)/r-2(r-1)$ above by $2^{r+1}/11$. Consequently
\[
 n^5 E_*<2\zeta(5)-h(5.76-7.7h+19.75h^2+17h^3)
       <2\zeta(5)-\tfrac{31}6 h .
\]
The cubic decreases on $[0,1/9]$ and exceeds $31/6$ at $1/9$.
\end{proof}

\proofmark{The residual in the regular sectors}{bb-sector-gain}
\begin{proof}[Proof of Lemma~\ref{lem:diskfree}]\phantomsection\label{pf:sector-gain}
The maximizer may differ from the disk mode in its radial profile
at frequency $m$ and in its components at frequencies $m+jn$, $j\ne0$.
Let $h=1/n$ and let $\Pi_m$ be the energy projection onto frequency
$m$. We estimate these two contributions separately and show that
\begin{equation}\label{eq:plus-mu}
 0\le\mu_m-A_m(F_*)\le
 \frac{\|\Pi_m T_{R_n}\phi_m-A_m(F_*)\phi_m\|^2}{1/a_m-1/\beta_m-6/n^3}
 +\frac{\|(I-\Pi_m)T_{R_n}\phi_m\|^2}{1/a_m-(n+2)^{-2}} .
\end{equation}

\noindent
The numerators are the squared norms of the two components of the
residual. The denominators come from upper bounds for the mass
on the corresponding subspaces orthogonal to $\phi_m$.

\smallskip\noindent\emph{Frequencies other than $m$.}
In the coordinates $z=e^{-t+i\theta}$ the radial weight drops out of
the energy,
\[
 |\nabla v(z)|^2\,dA(z)=(|v_t|^2+|v_\theta|^2)\,dt\,d\theta,\qquad
 |F_*'(z)|^2\,dA(z)=e^{-2t}|F_*'(z)|^2\,dt\,d\theta .
\]
For the mass density we use
\[
 e^{-2t}|F_*'|^2\le e^{-2t}(1-e^{-nt})^{-4/n}=(2\sinh(nt/2))^{-4/n}.
\]
In each sector $m=0,1$ the frequencies other than $m$ have modulus
at least $n-1$. We treat both signs of the shift by one.
Let $\sigma=\pm1$ and $K=n+\sigma$. For $|k|\ge K$ and
$v\in H^1_0(0,\infty)$ we claim
\begin{equation}\label{eq:radial-comparison}
 (K+3)^2\int_0^\infty\frac{|v(t)|^2}{(2\sinh(nt/2))^{4/n}}\,dt
 \le\int_0^\infty\big(|v'(t)|^2+k^2|v(t)|^2\big)\,dt .
\end{equation}
For the radial profiles write $\|v\|_2^2=\int_0^\infty|v(t)|^2\,dt$.
For $c>0$ and smooth $v$ of compact support in $(0,\infty)$,
integration by parts gives
\[
 0\le\|v'+(c-1/t)v\|_2^2
 =\|v'\|_2^2+c^2\|v\|_2^2-2c\int_0^\infty |v(t)|^2\,\frac{dt}{t}.
\]
Minimizing in $c$ and using density gives the first inequality
below. The arithmetic--geometric mean inequality gives the second,
\begin{gather*}
 \int_0^\infty |v(t)|^2\,\frac{dt}{t}\le\|v'\|_2\|v\|_2,\\
 2\sinh(x/2)\ge x(1+x^2/24)\ge C x^{6/5},
 \qquad C=(10/9)^{9/10}(5/12)^{1/10}.
\end{gather*}
Put $\beta=12h/5$, $b=3+\sigma$ and $y=\|v'\|_2/(n\|v\|_2)$
for $v\ne0$. Since $2\beta<1$, H\"older's inequality gives
\[
 \int_0^\infty\frac{|v(t)|^2}{(2\sinh(nt/2))^{4/n}}\,dt
 \le C^{-4h}\int_0^\infty |v(t)|^2(nt)^{-2\beta}\,dt
 \le C^{-4h}\|v\|_2^2y^{2\beta}.
\]
It suffices to show
\[
 C^{4h}\frac{y^2+(1+\sigma h)^2}{(1+bh)^2 y^{2\beta}}
 \ge H_\sigma(h):=\frac{C^{4h}\beta^{-\beta}}{(1+bh)^2}
 \left(\frac{(1+\sigma h)^2}{1-\beta}\right)^{1-\beta}\ge1.
\]
Minimizing in $y$ gives the first inequality. For the second we use
the concavity of the logarithm of the minimum,
\[
 h(\log H_\sigma)''\le-\frac{12}5
 +\frac{48h}{5(1-h)}\mathbf1_{\{\sigma=-1\}}
 +\frac{2b^2h}{(1+bh)^2}<0 .
\]
Indeed the last term is at most $8/9$ for $b=2$ and at most
$2$ for $b=4$. At zero $H_\sigma=1$ by continuity, and
\[
 H_\sigma(1/9)^{45}
 = (10/9)^{18}(5/12)^2(15/4)^{12}
   \left(\frac{5(9+\sigma)^2}{297}\right)^{33}
   \left(\frac9{12+\sigma}\right)^{90}>1
\]
for both signs. This proves \eqref{eq:radial-comparison}.

\smallskip\noindent\emph{The original frequency and the gain in mass.}
For $v\perp\phi_m$ of frequency $m$ the disk contributes at most
$\|v\|^2/\beta_m$ by \eqref{eq:disk-gaps}. Since $v$ vanishes at
$t=0$, integrating $v_t$ and applying Cauchy--Schwarz gives
$\int_0^{2\pi}|v(t,\theta)|^2\,d\theta\le t\|v\|^2$.
We bound the extra mass using $(4/n)_j/j!\le(4/n)(13/18)$ for $j\ge2$,
\begin{equation}\label{eq:mass-operator-norm}
 \int_0^\infty t\big((1-e^{-nt})^{-4/n}-1\big)\,dt
 =\sum_{j=1}^\infty \frac{(4/n)_j}{j!\,(nj)^2}
 \le\frac4{n^3}\left(1+\frac{13}{18}(\zeta(2)-1)\right)<\frac6{n^3}.
\end{equation}
Suppose that $w$ contains only the remaining frequencies in the
sector. Since the majorant of the density is radial, the mixed
term between $v$ and $w$ vanishes by orthogonality. Thus \eqref{eq:radial-comparison} gives
\[
 \langle T_{R_n}(v+w),v+w\rangle
 \le\left(\frac1{\beta_m}+\frac6{n^3}\right)\|v\|^2
       +\frac{\|w\|^2}{(n+2)^2}.
\]
Both coefficients are less than $1/a_m$ by \eqref{eq:disk-gaps} and $n\ge9$.
Applying Lemma~\ref{lem:resolve} with $u=\phi_m$ and using
$A_m(F_*)\ge1/a_m$ in both denominators proves \eqref{eq:plus-mu}.

For $m=1$ we may keep the two signs of the shifted frequencies separate.
The majorant is radial, so the components at $1+jn$ and $1-ln$
are orthogonal for $j,l\ge1$. In the second term of
\eqref{eq:plus-mu} we may therefore replace $n+2$ by $n+4$
in the sum over $1+jn$, $j\ge1$.

\smallskip\noindent\emph{The error in the eigenvalue equation.}
We estimate the numerators in \eqref{eq:plus-mu} one frequency at a time.
For $v(t)e^{ik\theta}/\sqrt{2\pi}$, integration by parts gives the first identity
below. Solving the first-order equation recovers $v$ from $v'+|k|v$
and gives the second,
\[
 \begin{aligned}
 \int_0^\infty(|v'(t)|^2+k^2|v(t)|^2)\,dt&=\|v'+|k|v\|_2^2,\\
 v(t)&=\int_0^te^{-|k|(t-s)}(v'+|k|v)(s)\,ds \quad(v(0)=0).
 \end{aligned}
\]
These identities give an isometry onto $L^2(0,\infty)$. For $k\ne0$ the inverse
is convolution with an integrable kernel. Hence both $v$ and $v'$
belong to $L^2$. For $k=0$ only $v(0)=0$ and $v'\in L^2$ are required.
If $\int_0^\infty\sqrt t\,|f(t)|\,dt<\infty$, the bound
$\int_0^t |v'(s)+|k|v(s)|\,ds\le\sqrt t\,\|v'+|k|v\|_2$
justifies interchanging the integrals. Cauchy--Schwarz now gives
\[
 \sup_{\|v'+|k|v\|_2=1}\left|\int_0^\infty f(t)\overline{v(t)}\,dt\right|
 =\left(\int_0^\infty\left|\int_s^\infty e^{-|k|(t-s)}f(t)\,dt\right|^2\,ds\right)^{1/2}
 =:\|f\|_{\rm dual}
\]
with equality when $v'+|k|v$ is proportional to the inner integral.
For nonnegative sources the dual norm is monotone. The same
isometry holds for every real parameter $p=|k|\ge0$. In particular,
the dual inner product of two exponentials is
\begin{equation}\label{eq:mass-load-kernel}
 K_p(C,D)=\langle e^{-Ct},e^{-Dt}\rangle_{\rm dual}
 =\frac1{(C+D)(C+p)(D+p)}\qquad(C,D>0).
\end{equation}
Denote by $J_g(p;C,D)$ the dual inner product of
$\sqrt2\,g(t)e^{-Ct}$ and $\sqrt2\,g(t)e^{-Dt}$ at parameter $p$.
For $g(t)=t$ this product is $2\partial_C\partial_D K_p(C,D)$. Consequently
\begin{align*}
 \|\sqrt2\,t e^{-Ct}\|_{\rm dual}^2
 &=\frac{5C^2+4|k|C+k^2}{2C^3(C+|k|)^4}
 \\
 &=\frac{5}{2C^2(C+|k|)^3}-\frac{|k|(C-|k|)}{2C^3(C+|k|)^4}
 \\
 &\le\frac{5}{2C^2(C+|k|)^3}\quad(|k|\le C).
\end{align*}

For both modes we prove the residual estimate used in Section~\ref{sec:angular12},
\begin{equation}\label{eq:regular-res}
 \|(T_{R_n}-a_m^{-1}I)\phi_m\|^2\le N_n,\qquad
 N_n=h^7\left(\frac{13}{5}-\frac{207}{20}h\right),
 \qquad m=0,1.
\end{equation}
Since $T_B\phi_m=a_m^{-1}\phi_m$, the residual comes from
$(|F_*'|^2-1)\phi_m$. We expand $|F_*'|^2$ by multiplying the series for $F_*'$
by its conjugate. Each pair of indices $l,j+l$ contributes
angular frequency $\pm jn$ and radial power $n(j+2l)$. Thus at
$k=m\pm jn$, $j\ge0$, the radial source of the residual is
\[
 \sqrt2\,g_m(t)\sum_{\substack{l\ge0\\j+l>0}}c_lc_{j+l}e^{-(n(j+2l)+2)t},
\]
where $m$ occurs only once. The factor $\sqrt2$ comes from the
angular normalization. All the radial summands are nonnegative,
so we may apply the dual norm formula to finite sums and pass
to the limit by monotone convergence.
We bound $g_m(t)$ by $t$ and set
$C=n(j+2l)+2\ge |k|$. For $l>0$ the estimate $c_l\le2h/\sqrt l$
gives the following upper bound for the norm of each term,
\begin{equation}\label{eq:one-load-tail}
 \frac{\sqrt5}{n^{9/2}\sqrt l\,(j+2l)(j+l)^2}
 \le\frac{\sqrt5}{2n^{9/2}l^{7/2}}.
\end{equation}
In particular, for $L\ge1$ the tail $l>L$ at a fixed frequency has
squared norm at most
\[
 \frac5{4n^9}\left(\int_L^\infty x^{-7/2}\,dx\right)^2
 =\frac1{5n^9L^5}.
\]
For $j=0$ the full squared norm is at most
$5\zeta(7/2)^2/(4n^9)<13/(8n^9)$ since
$\zeta(7/2)\le1+2^{-7/2}+3^{-7/2}+2/(5\cdot3^{5/2})$.
For positive $j$ we separate the first summand and bound the norm by
\[
 \frac{\sqrt5}{2n^{7/2}j^3}
 \left(\frac{(1+(1\pm m/2)h/j)^{-3/2}}{1+2h/j}
 +2h\sum_{l=1}^\infty \frac{j^3}{\sqrt l\,(j+2l)(j+l)^2}\right).
\]
Replacing $j+2l$ by $j+l$ and comparing the resulting sum with
an integral gives the upper bound
\[
 \sqrt j\int_0^\infty x^{-1/2}(1+x)^{-3}\,dx
 =2\sqrt j\int_0^{\pi/2}\cos^4\theta\,d\theta=3\pi\sqrt j/8 .
\]
Thus the sum of squared norms for both signs and $j\ge J$ is at most
\begin{equation}\label{eq:one-load-pairs}
 \frac{5}{2n^7}(1/\sqrt J+\tfrac{12}{5}h)^2\sum_{j\ge J}j^{-5}\qquad(J\ge1).
\end{equation}
The midpoint inequality for $j\ge3$ gives
$\sum_{j=2}^\infty j^{-5}\le2^{-5}+1/(4(5/2)^4)$. Thus the right side of \eqref{eq:one-load-pairs}
at $J=2$ is less than $9/(100n^7)$. For the first pair we use
\[
 \sum_{l=1}^\infty \frac1{\sqrt l(1+2l)(1+l)^2}
 \le\sum_{l=1}^3\frac1{\sqrt l(1+2l)(1+l)^2}
 +\frac1{5\cdot3^{5/2}}<\frac3{25}.
\]
Hence
\begin{align*}
 n^7\|(T_{R_n}-a_m^{-1}I)\phi_m\|^2
 &\le \frac{13h^2}8+\frac9{100}
 +\frac54\sum_\pm\left(\frac{(1+(1\pm m/2)h)^{-3/2}}{1+2h}
                                   +\frac{6h}{25}\right)^2 .
\end{align*}
The two fractions are positive and logarithmically convex, so the
right side is convex in $h$. Its value at $h=0$ is $2.59$.
At $h=1/9$ the sum is even and convex in $m$, so its maximum
occurs at $m=1$ on $[0,1]$. Using $(18/19)^{3/2}<923/1000$ and
$(6/7)^{3/2}<794/1000$, we bound the right side by a number less than $29/20$.
The chord joining $13/5$ to $29/20$ now gives \eqref{eq:regular-res}.

By \eqref{eq:disk-first} and $h\le1/9$, the denominators
in \eqref{eq:plus-mu} exceed $0.039$ and
$0.059$, respectively. The sum of the numerators is at most
$N_n$, and the first one is at most $13h^9/8$ by the estimate
at $j=0$. Hence
\[
 n^7(\mu_m-A_m(F_*))
 \le\frac{13/5-207h/20}{0.059}
    +\frac{13h^2}{8}\left(\frac1{0.039}-\frac1{0.059}\right)
 <45(1-4h).
\]
By convexity it suffices to make the last comparison at $0$ and $1/9$.
\end{proof}

\proofmark{Asymptotics in a fixed rotation sector}{asymptotic}
\begin{proposition}\label{prop:sector-asymptotic}
Let $R_n$ have conformal radius one at its center. Fix integers
$m\ge0$ and $k\ge1$. Put $a=j_{m,k}^2$. Then, as $n\to\infty$,
\begin{equation}\label{eq:two-expansions}
 \frac1{\lambda_k^{(m)}(R_n)}
 =\frac1a+\mathcal Z_n+\left(\frac a2+2m^2\right)\mathcal W_n
   +O_{m,k}(n^{-9}),
\end{equation}
where, with $h=1/n$,
\[
 \begin{aligned}
 \mathcal Z_n&=2\zeta(5)h^5-4\zeta(3)^2h^6+12\zeta(7)h^7
                  -16\zeta(3)\zeta(5)h^8,\\
 \mathcal W_n&=\zeta(7)h^7-4\zeta(3)\zeta(5)h^8 .
 \end{aligned}
\]
\end{proposition}

\begin{proof}
Put $h=1/n$, $\mu=1/\lambda_k^{(m)}(R_n)$ and
\[
 P_r=\sum_{j=1}^\infty\frac{c_j^2}{(nj+1)^r}\qquad(r\ge1).
\]
We shall prove
\begin{equation}\label{eq:odd-cancellation}
 \mu=\frac1a+\frac{P_3}2+\frac{a+4m^2}8 P_5+O(h^9).
\end{equation}
The contributions of $P_6$ to the mass of the disk eigenfunction
and to the gain from the other modes cancel.
By \eqref{eq:c-induction}, $P_r=O(h^{r+2})$ for fixed $r$.
In particular $P_6=4\zeta(8)h^8+O(h^9)$, since the relative error
in replacing $c_j^2$ by $4h^2/j^2$ is $O(hj)$. All constants
below may depend on $m,k$.

\smhead{The mass of the disk eigenfunction}
Let $\phi=e^{im\theta}g(t)/\sqrt\pi$ be the disk eigenfunction of unit energy
for $a$ at frequency $m$. The proof of \eqref{eq:disk-moment-identity}
applies to every radial index. In particular $g'(0)^2=1$, so we may
choose $g'(0)=1$.
The differential equation gives $g(t)=t+O(t^3)$ at zero and
$|g(t)|=O(t)$ on the half-line. Thus for
$M(x)=2\int_0^\infty e^{-2xt}g(t)^2\,dt$ we have
$2x^3 M(x)=1+O(x^{-2})$. Substituting this estimate for $M(x+1)$ in
\eqref{eq:disk-moment-identity} with $a$ in place of $a_m$ gives
\[
 2x^3 M(x)=1-\frac{a-m^2}{x^2}+\frac{5a}{2x^3}+O(x^{-4}).
\]
Consequently, for $T=T_{R_n}$,
\begin{equation}\label{eq:mass-fixed-sector}
 A:=\langle T\phi,\phi\rangle
 =\frac1a+\sum_{j\ge1}c_j^2M(nj+1)
 =\frac1a+\frac{P_3}2-\frac{a-m^2}2 P_5+\frac{5a}4P_6+O(h^9).
\end{equation}

\smhead{Elimination of the other modes}
Let $R=T\phi-A\phi$ and let $C,C_B$ denote the compressions of
$T,T_B$ to $\phi^\perp$ in sector $m$. We have
$\|T-T_B\|\le6h^3$ by \eqref{eq:mass-operator-norm}, since
$\big||F_*'|^2-1\big|\le(1-e^{-nt})^{-4h}-1$ by the binomial series.
Every frequency in this sector other than $m$ has modulus at least
$n-m$. On the sum of the corresponding subspaces the angular part
of the energy bounds the norm of the disk operator by $(n-m)^{-2}$.
At frequency $m$ the disk eigenvalues are simple. Thus for large
$n$, $1/a$ is the $k$th largest eigenvalue of $T_B$ in this sector,
at a fixed positive distance from the spectrum of $C_B$.

By the min--max principle, $\mu=1/a+O(h^3)$. Hence $\mu-C$ is invertible
with uniformly bounded inverse. An eigenvector for $\mu$ cannot
be orthogonal to $\phi$, since otherwise $\mu$ would belong to
the spectrum of $C$. Normalize it as $\phi+w$ with $w\perp\phi$.
Then $(\mu-C)w=R$, so that
\[
 \mu-A=\langle(\mu-C)^{-1}R,R\rangle
      =\langle(a^{-1}-C_B)^{-1}R,R\rangle+O(h^3\|R\|^2).
\]
The last equality follows from the resolvent identity.

We use the radial sources preceding \eqref{eq:one-load-tail}, with $g$
in place of $g_m$. Since $g$ may change sign, we take absolute values
before summation. At frequency $m\pm nj$, $j\ge1$, the term $l=0$
has norm $O(h^{7/2}j^{-3})$. For either sign and $j\ge0$, the terms
with $l\ge1$ together have norm at most
\[
 O(h^{9/2})\sum_{l\ge1}\frac1{\sqrt l\,(j+l)^3}
 =O\big(h^{9/2}(1+j)^{-5/2}\big).
\]
Indeed we use $|g(t)|=O(t)$ in the dual norm and bound the kernel by
the kernel at parameter zero. Projection off $\phi$ preserves these
bounds. Summing over the frequencies gives $\|R\|^2=O(h^7)$ and
$\|\Pi_m R\|^2=O(h^9)$. The disk compression preserves each
frequency. Its resolvent $(a^{-1}-C_B)^{-1}$ is bounded at
frequency $m$ and equals $aI+O(h^2)$ on the other frequencies.
Replacing it by $aI$ therefore introduces an error of size
$O(\|\Pi_m R\|^2+h^2\|(I-\Pi_m)R\|^2)=O(h^9)$. Thus
\begin{equation}\label{eq:fixed-sector-gain}
 \mu-A=a\|R\|^2+O(h^9).
\end{equation}

\smhead{The mixed products}
By the preceding estimates we need retain only the products with
at least one index $l=0$.
For $j\ge1$ put $p=nj$, $U=p+2$, $V=n(j+2l)+2$.
Uniformly for $l\ge0$,
\[
 J_g(p\pm m;U,V)=J_t(p\pm m;U,V)\big(1+O(p^{-2})\big).
\]
In fact $|g(t)g(s)-ts|\le {\rm const.}\,ts(t^2+s^2)$.
By positivity of the kernel the absolute error is bounded by
a constant times $(\partial_U^2+\partial_V^2)J_t$.
By \eqref{eq:mass-load-kernel}, $J_t=2\partial_U\partial_V K_{p\pm m}$
is a sum of positive products of reciprocal linear factors. Each
such factor is $O(1/p)$, and each differentiation introduces one
more factor. This proves the estimate.

For $l=0$ the diagonal formula gives
\[
 \sum_\pm J_g(p\pm m;U,U)=\frac5{8(p+1)^5}-\frac{11}{8(p+1)^6}+O(p^{-7}).
\]
For $l\ge1$, by homogeneity of $J_t$ and the same
product formula,
\[
 J_g(p\pm m;U,V)
 =h^5 J_t(j;j,j+2l)(1+O(h/j))
 =h^5\frac{5j+2l}{16j^2(j+l)^4}(1+O(h/j)).
\]
Each sign contributes the mixed product with coefficient $2c_jc_lc_{j+l}$.
By \eqref{eq:c-induction},
\[
 c_jc_lc_{j+l}=\frac{8h^3}{jl(j+l)}\big(1+O(h(j+l)^{3/2})\big).
\]
Indeed the ratio to $8h^3/(jl(j+l))$ lies between $1$ and
$(1+9h(j+l)/2)^{3/2}$. By the mean value theorem the latter differs
from $1$ by $O(h(j+l)^{3/2})$. Summing the products, we obtain
\[
 \|R\|^2=\frac58 P_5-\frac{11}8 P_6+
 h^8\sum_{j,l\ge1}D_{jl}+O(h^9),\qquad
 D_{jl}=\frac{2(5j+2l)}{j^3 l (j+l)^5}.
\]
The error is summable since
$(j+l)^{3/2}D_{jl}\le 10/(j^3 l(j+l)^{5/2})$.

The cancellation follows from the identity
\[
 D_{jl}+D_{lj}=\frac1{j^4l^4}-\frac1{j^4(j+l)^4}
                            -\frac1{l^4(j+l)^4}.
\]
The last two terms sum over the two strict orderings of the
indices and together give $\zeta(4)^2-\zeta(8)$.
Thus $\sum D_{jl}=\zeta(8)/2$ and
\[
 \|R\|^2=\frac58 P_5-\frac54 P_6+O(h^9).
\]
Combining this with \eqref{eq:fixed-sector-gain} and
\eqref{eq:mass-fixed-sector} proves \eqref{eq:odd-cancellation}.

\smhead{The two odd moments}
Write $\log G_h(x)=L_h-B_hx^2-C_hx^4+O(x^6)$. By
\eqref{eq:odd-moments},
\[
 1+P_3=e^{L_h}(1-B_h),\qquad
 1+P_5=e^{L_h}(1-B_h-C_h+B_h^2/2).
\]
The series for $\log G_h$ gives
\begin{align*}
 B_h&=4\zeta(3)h^3+8\zeta(5)h^5+12\zeta(7)h^7+O(h^9),\\
 L_h-B_h&=4\zeta(5)h^5+24\zeta(7)h^7+O(h^9),\\
 C_h&=4\zeta(5)h^5+20\zeta(7)h^7+O(h^9).
\end{align*}
Hence $P_3/2=\mathcal Z_n+O(h^9)$ and
$P_5/4=\mathcal W_n+O(h^9)$. This proves the proposition.
\end{proof}

\begin{proof}[Proof of Corollary~\ref{cor:asymptotic}]\phantomsection\label{pf:asym}
By Lemma~\ref{lem:bessel} we take $k=1$ and $m=0,1$ in
\eqref{eq:two-expansions}. Since $\mathcal Z_n=O(n^{-5})$
and $\mathcal W_n=O(n^{-7})$, division gives
\[
 \frac{\rho(R_n)}{\rho(B)}
 =1-(a_1-a_0)\mathcal Z_n
   -\left(\frac{a_1^2-a_0^2}{2}+2a_1\right)\mathcal W_n
   +O(n^{-9}).
\]
Substitution of the two polynomials in $1/n$ gives \eqref{eq:asymptotic}.
For a term $n^{-r}$ the first difference
$(n-1)^{-r}-n^{-r}$ is $r n^{-r-1}+O(n^{-r-2})$, and the centered
second difference is $r(r+1)n^{-r-2}+O(n^{-r-4})$.
Both differences of the remainder are still $O(n^{-9})$. Thus
only the term of order $n^{-5}$ contributes to either limit.
\end{proof}

For comparison with \cite{BGMR}, let $\widehat R_n$ have area
$\pi$. By \eqref{eq:odd-moments} at $x=0$, the area at conformal
radius one is $\pi G_h(0)$. Thus
$\lambda_k^{(m)}(\widehat R_n)=G_h(0)\lambda_k^{(m)}(R_n)$.
Writing $b=a^2/2+2am^2$ and using the series for $\log G_h(0)$,
we obtain
\begin{align*}
 \frac{\lambda_k^{(m)}(\widehat R_n)}a
  ={}&1+4\zeta(3)h^3+(12-2a)\zeta(5)h^5+(8+4a)\zeta(3)^2h^6\\
     &+(36-12a-b)\zeta(7)h^7
       +(48+8a+4b)\zeta(3)\zeta(5)h^8+O_{m,k}(h^9).
\end{align*}
For $m=0$ these coefficients agree with the first eight in
\cite[Table~1]{BGMR}. For general $m$ the dependence on $m$, apart
from that through $a$, enters through $b$.

For the estimate in Lemma~\ref{lem:regular-correction} we keep
the conformal radius equal to one. From
\eqref{eq:mass-fixed-sector} with $m=0$, $k=1$, we have
\[
 E_*=A_0(F_*)-1/a_0=\mathcal Z_n-2a_0\zeta(7)h^7+O(h^8).
\]
Subtracting the terms of orders five and six in
\eqref{eq:two-expansions} gives
\begin{equation}\label{eq:order-seven}
 \lim_{n\to\infty} n^7
 \left[\frac{1/\rho(R_n)-1/\rho(B)}{a_0}
       -\left(1-\frac1{\rho(B)}\right)E_*\right]
 =\left(\frac52\left(a_1-\frac{a_0^2}{a_1}\right)
       -2(a_1-1-a_0)\right)\zeta(7).
\end{equation}

\proofmark{Disk eigenvalues and the radial profiles}{disk-series}
\begin{lemma}[Separation of the disk eigenvalues]\label{lem:disk-zeros}
\phantomsection\label{pf:disk-data}The gaps \eqref{eq:disk-gaps} hold.
For $m=0,1$ we have $l_m<a_m<u_m$, where
\begin{equation}\label{eq:disk-brackets}
 l_0=\frac{578318596}{10^8},\quad
 l_1=\frac{1468197064}{10^8},\qquad u_m=l_m+10^{-8}.
\end{equation}
In particular,
\begin{equation}\label{eq:disk-first}
 \frac{578318}{10^5}<a_0<\frac{578319}{10^5},\qquad
 \frac{1468197}{10^5}<a_1<\frac{1468198}{10^5}.
\end{equation}
\end{lemma}
\begin{proof}
Conjugating the radial operator and applying the min--max principle give
\[
 \sqrt r\left(-\partial_r^2-r^{-1}\partial_r+m^2/r^2\right)\frac1{\sqrt r}
 =-\partial_r^2+\frac{m^2-1/4}{r^2},\qquad
 j_{m,k}^2\ge k^2\pi^2+m^2-1/4\quad(m\ge1).
\]
For $m\ge1$ the transformed radial function vanishes at both endpoints.
The potential is bounded below by $m^2-1/4$, so comparison with the
Dirichlet problem on the interval gives the inequality. To locate
the first few zeros we remove the factor $(\sqrt{x}/2)^m/m!$ from $J_m(\sqrt{x})$.
The remaining function $f_m$ has positive zeros $j_{m,k}^2$ and partial sums
\[
 f_{m,N}(x)=\sum_{i=0}^N(-x/4)^i m!/(i!(m+i)!),\qquad f_m=f_{m,\infty}.
\]
For $x=p/q$ with $q>0$ we determine the signs by integer arithmetic.
Starting with $N_N=D_N=1$, take, for $j=N,\ldots,1$,
\[
 D_{j-1}=4qj(m+j)D_j,\qquad N_{j-1}=D_{j-1}-pN_j .
\]
Then $f_{m,N}(x)=N_0/D_0$ by nested multiplication. In particular,
\[
 \min\{f_{2,7}(26), f_{4,7}(49)\}>0>
 \max\{f_{1,10}(49),f_{1,10}(30),f_{0,10}(30)\}.
\]
In each tail the ratio of the absolute values of consecutive terms is
$x/(4(i+1)(i+m+1))<1$. Thus the odd partial sums give lower bounds and the even
partial sums give upper bounds. For orders two and four the min--max
estimate allows at most one zero up to the given argument. Since
the zeros are simple, the signs exclude a zero in either case.
For order one there are at most two zeros up to $49$, so the signs
give exactly one, below $30$. Thus $f'_0=-f_1/4$ changes sign once
before $30$. It follows that $j_{0,2}^2>30$ since $f_0(30)<0$.

At the endpoints in \eqref{eq:disk-brackets} the same recurrence gives,
for $m=0,1$,
\[
 10^{12}f_{m,11}(l_m)>50,\qquad 10^{12}f_{m,12}(u_m)<-210 .
\]
By alternation and the bounds for the second zeros we obtain
$l_m<a_m<u_m$. This proves \eqref{eq:disk-first} and completes
\eqref{eq:disk-gaps}.
\end{proof}

\smhead{A common estimate for the radial profiles}
For the comparison on circles and the reciprocal test we expand
both profiles at the boundary. In this way we retain their common
zero as a factor in every estimate. The normalization is
\begin{equation}\label{eq:disk-series}
 g_m(t)=-\frac{J_m(\sqrt{a_m}e^{-t})}{\sqrt{a_m}\,J'_m(\sqrt{a_m})},
 \qquad g_m(0)=0,\quad g_m'(0)=1 .
\end{equation}
At radius $\sigma$ write
\begin{equation}\label{eq:disk-boundary}
 z=1-\sigma^2,\qquad
 g_m(-\log\sigma)=\tfrac12\sigma^m z \widetilde g_m(z),\qquad
 \widetilde g_m(z)=\sum_{k=0}^\infty b_{m,k}z^k .
\end{equation}
\begin{lemma}[Bounds for both radial profiles]\label{lem:radial-disk-profiles}
For $0\le z\le1$ we have
\begin{equation}\label{eq:disk-polynomial-enclosures}
 \begin{aligned}
 \widetilde g_0&\in1+z/2+10^{-5}z^2([9236,9238]+[903,904]z+[54,60]z^2),\\
 \widetilde g_1&\in1+z+10^{-5}z^2([38825,38826]+[8237,8239]z+[1112,1242]z^2).
 \end{aligned}
\end{equation}
\end{lemma}
\begin{proof}
By the Bessel series, $\widetilde g_m$ is entire. The boundary slope and the radial
equation give
\begin{gather*}
 b_{m,-1}=0,\qquad b_{m,0}=1,\qquad b_{m,1}=(1+m)/2,\\
 k(k+1)b_{m,k}=k(k+m)b_{m,k-1}-a_m b_{m,k-2}/4\qquad(k\ge1).
\end{gather*}
Since $z\widetilde g_m(z)$ is proportional to $f_m(a_m(1-z))$,
expansion at $a_m$ gives, for $k\ge1$,
\[
 0<\frac{b_{m,k+1}}{b_{m,k}}
 =\frac{a_m f_{m+k+2}(a_m)}
 {4(k+2)(m+k+2)f_{m+k+1}(a_m)}
 \le\frac{a_m}{(k+2)(4(m+k+2)-a_m)} .
\]
Here $1-a_m/(4(\nu+1))\le f_\nu(a_m)\le1$ for $\nu\ge m+2$ by alternation.
For $k\ge4$ the two ratios are therefore less than $3/50$ and $23/125$,
respectively. The recurrence and \eqref{eq:disk-first} give
$10^5(b_{0,4},b_{1,4},b_{1,5})<(56,1113,105)$ componentwise. Hence
\[
 \sum_{k=4}^\infty (k+1)b_{0,k}<31/10000,\qquad
 10^5\sum_{k=4}^\infty  b_{1,k}<1113+\frac{105}{1-23/125}<1242 .
\]
Substituting the first four coefficients and bounding the tails
on $0\le z\le1$ gives \eqref{eq:disk-polynomial-enclosures}.
\end{proof}
We denote the resulting lower and upper polynomials for
$g_m(-\log\sigma)$, including the factor $\sigma^m z/2$, by
$g_m^-(\sigma)$ and $g_m^+(\sigma)$.

\subsection{Centering and the spectral gap}\label{sec:nonconvexquad}
For a general polygon $P$ let $\nu_0=1/\lambda_1(P)$.
We write $\nu_0-1/\lambda_1(B)$ as the sum of the excess $E$ and the gain
$\nu_0-A(F)$ from replacing the trial function by the ground state.
A lower bound $\rho_-$ for $\rho(P)$ controls both terms.

\begin{proposition}[The mass and the spectral gap]\label{prop:quad-universal}
Suppose $2.524\le \rho_-\le\rho(P)$. In the maximizing normalization,
\[
 \frac{\nu_0-A(F)}{A(F)}+\frac{2E}{5A(F)}
 <2\left(\frac1{\rho_-}-\frac1{\rho(B)}\right),\qquad
 \frac{E}{A(F)}<5\left(\frac1{\rho_-}-\frac1{\rho(B)}\right).
\]
In particular $E/A(F)<0.012$, and $E/A(F)<0.01$ if $\rho_-\ge518/205$.
\end{proposition}

In the \hyperref[pf:spectral]{proof} we choose the center of the disk in two ways.
We first impose orthogonality to the ground state to obtain a
preliminary bound for $\nu_0/A(F)$ in Lemma~\ref{lem:quad-hersch}.
At the maximizing center the stationarity of the mass allows us
to compare the two disk modes in Lemma~\ref{lem:quad-variance}.

For every conformal bijection $G\colon B\to P$, \eqref{eq:mass-spectrum} gives
\[
 \frac{|G'(0)|^2}{a_0}\le\int_B\phi_0(z)^2|G'(z)|^2\,dA(z)
 =A(G)\le A(F)\le\nu_0 .
\]
The first inequality follows by retaining only the constant term in the power
series for $G'$. Precomposing $G$ with $w\mapsto(w+z)/(1+\bar z w)$
changes the derivative at zero to $(1-|z|^2)G'(z)$. Hence
\begin{equation}\label{eq:quad-max}
 (1-|z|^2)^2|G'(z)|^2\le a_0 A(F) .
\end{equation}

Since \eqref{eq:quad-max} holds for every $G$, we may choose the center
so that the ground state yields a trial function for the second eigenvalue.
\begin{lemma}[Centering the ground state]\label{lem:quad-hersch}
If $\rho(P)\ge2.524$, then
\[
 1\le\frac{\nu_0}{A(F)}<\frac{33}{25}.
\]
\end{lemma}
\begin{proof}
Let $u$ denote the positive ground state of $P$ composed with
$G$, normalized to have unit energy. To make the trial function $zu$ orthogonal
to $u$ with respect to the weight $|G'|^2$, we consider the map
\[
 w\mapsto\nu_0^{-1}\int_B\frac{z-w}{1-\bar w z}\,u(z)^2|G'(z)|^2\,dA(z).
\]
For $|w|=1$ the fraction equals $-w$, and for $|w|<1$ its modulus
is at most one. By dominated convergence the map extends continuously
to the boundary, where it is $w\mapsto-w$. This boundary curve has
winding number one about the origin. Contracting the circle to a
point, we see that its image must pass through the origin. Choose
such a zero $w$ and precompose $G$ with the inverse of $z\mapsto(z-w)/(1-\bar w z)$.
In these coordinates,
\[
 \int_B z u(z)^2|G'(z)|^2\,dA(z)=0 .
\]
Thus $zu$ is an admissible trial function for the second eigenvalue.
We test the ground state equation against $|z|^2u$ and subtract
the resulting identity from the Rayleigh inequality for $zu$.
The mixed terms cancel and $|\nabla z|^2=2$, so
\begin{align*}
 &(\lambda_2(P)-\lambda_1(P))\int_B |z|^2u(z)^2|G'(z)|^2\,dA(z)\\
 &\qquad\le\int_B\big(|\nabla(zu)|^2-\nabla u\cdot\nabla(|z|^2u)\big)\,dA(z)
 =2\int_B u(z)^2\,dA(z).
\end{align*}
We combine the estimate for the mass with weight $r^2$ and the bound
\eqref{eq:quad-max} for the mass with weight $(1-r^2)^2$. Since
$16(1-r^2)^2+24r^2=15+(4r^2-1)^2$, we obtain
\[
 \nu_0=\int_B u(z)^2|G'(z)|^2\,dA(z)
 \le\left(\frac{16a_0 A(F)}{15}+\frac{16\nu_0}{5(\rho(P)-1)}\right)
       \int_B u(z)^2\,dA(z).
\]
On the disk, the component of $u$ orthogonal to $\phi_0$ has
mass at most $1/a_1$ times its energy. On $P$, the component of
$\phi_0\circ G^{-1}$ along the ground state contributes at most
the full mass. Thus
\begin{align*}
 \int_B u(z)^2\,dA(z)
 &\le \frac1{a_1}+\left(\frac1{a_0}-\frac1{a_1}\right)|\langle u,\phi_0\rangle|^2,\\
 \nu_0|\langle u,\phi_0\rangle|^2&\le A(G)\le A(F).
\end{align*}
Combining these bounds, we find that $s_P=\nu_0/A(F)\ge1$ satisfies
\[
 1\le\left(\frac{16}{15s_P}+\frac{16}{5a_0(\rho(P)-1)}\right)
       \left(\frac{a_0}{a_1}+\frac{1-a_0/a_1}{s_P}\right).
\]
The right side decreases with $s_P$. At $s_P=33/25$ it is less
than one since \eqref{eq:disk-first} gives
\[
 \left(\frac{16}{15\cdot1.32}+\frac{16}{5\cdot5.78\cdot1.524}\right)
 \left(0.394+\frac{0.606}{1.32}\right)<1.
\]
\end{proof}

\smallskip\noindent\emph{The maximizing center.}
For the maximizing map $F$ set $b_0=1$. In the basis
$\phi_0,\phi_1$ the diagonal entries of the compression of $T$
involve only the moments in \eqref{eq:radial-integers}. The mixed entry
depends on the first angular frequency of $|F'|^2$. To estimate
this frequency we vary the center. For $z=re^{i\theta}$ put
\[
 C(r)=-\tfrac12(1-r^2)(\phi_0^2)'(r),\qquad
 \partial_w=(\partial_x-i\partial_y)/2,\quad w=x+iy.
\]
As a function of the center $w$, the mass attains its maximum at
$w=0$. For $w$ near zero the derivatives of the integrand are
bounded by a constant times $|F'|^2$. This majorant is integrable
since $P$ has finite area. Differentiating gives
\begin{equation}\label{eq:quad-center}
 0=\left.\partial_w\right|_0\int_B
 \left|\phi_0\left(\frac{z-w}{1-\bar w z}\right)\right|^2|F'(z)|^2\,dA(z)
 =\int_B e^{-i\theta} C(r)|F'(z)|^2\,dA(z).
\end{equation}
It follows that in the mixed entry we may subtract $(C_{\rm mix}/K_0)e^{-i\theta}C(r)$
from $\phi_0\overline{\phi_1}$. To cancel the term linear in $b_1$, we take
\[
 K_0=\int_B |z|C(|z|)\,dA(z),\qquad
 C_{\rm mix}=\int_B\bar z\phi_1(z)\phi_0(z)\,dA(z).
\]

The following lemma gives a pointwise bound for this difference.
\begin{lemma}[Comparison of the disk modes]\label{lem:disk-center-analytic}
For $0<r=e^{-t}<1$ we have
\[
 (1-r)^2\le1-\frac{g_1(t)}{g_0(t)}\le\tfrac{33}{25}(1-r)^2,
 \qquad r\left(1-\frac{g_1(t)}{g_0(t)}\right)\le\tfrac9{50}.
\]
Moreover, $K_0=(a_0+4)/(3a_0^2)$, $C_{\rm mix}=4/(a_1-a_0)^2$, and
\[
 0\le C\le2\phi_0^2,\qquad
 \left|e^{-i\theta}\phi_1\phi_0-\frac{C_{\rm mix}}{K_0} C\right|
 \le\tfrac{37}{1000}\phi_0^2 .
\]
\end{lemma}
\smallskip\noindent\emph{Shifting the angular frequency.}
Lemma~\ref{lem:disk-center-analytic} compares the radial profiles.
To account for the shift in angular frequency, observe that
multiplication by $e^{ij\theta}$ sends $\phi_0,\phi_1$ to frequencies $j,j+1$.
We first compare the profiles at the same frequency, writing
$Z_{jl}$ for the squared norm of their difference. By the radial
isometry preceding \eqref{eq:mass-load-kernel} and Fubini's theorem,
\begin{align*}
 J_g(k;c,d)&=2\int_0^\infty\!\int_0^\infty e^{-cv-dw}g(v)g(w)
 \left(\int_0^{\min(v,w)}e^{-k(v+w-2u)}\,du\right)\,dv\,dw,\\
 Z_{jl}&=J_{g_0-g_1}(j;j+2l+2,j+2l+2).
\end{align*}
At frequency $m$ the Riesz representative of the density
$\sqrt2 e^{-(2l+2)v}g_m(v)$ has image
\[
 U_{ml}(t)=\sqrt2\int_t^\infty e^{-m(v-t)-(2l+2)v}g_m(v)\,dv .
\]
The disk equation identifies $\phi_m$ with $a_mU_{m0}$. Since
$\int_0^\infty U_{ml}(t)a_mU_{m0}(t)\,dt=M_m(l+1)$, removing the component
along $\phi_m$ replaces $U_{ml}$ by $U_{ml}-a_m M_m(l+1)U_{m0}$.

\smallskip\noindent\phantomsection\label{pf:sign-comparison}\emph{Comparison of moments.}
The comparison of moments used here and in
Sections~\ref{sec:separation} and~\ref{sec:location} depends on the
changes of sign of the integrand. In a weighted integral of $U$
we subtract from the weight a constant or a line interpolating
its values at the zeros of $U$. We take a positive measure $\mu$
on an interval and assume absolute convergence of the integrals.

If $U\ge0$ to the left of $a$ and $U\le0$ to the right, then
for every nondecreasing $v$,
\[
 \int vU\,d\mu\le v(a)\int U\,d\mu ,
\]
since $(v-v(a))U\le0$. For two changes of sign, suppose
$U\ge0$ on $(a,b)$ and $U\le0$ outside. If $v$ is concave
and $A+Bx$ is its chord through $a,b$, then
\[
 \int v(x)U(x)\,d\mu(x)\ge
 A\int U(x)\,d\mu(x)+B\int xU(x)\,d\mu(x).
\]
Indeed, between the two points $v$ lies above its chord and
elsewhere it lies below the line. The comparison also applies
after an increasing change of variable.

\begin{lemma}[Monotonicity of the radial moments]\label{lem:disk-order-Z}
For every integer $j\ge1$,
\[
 \frac{D^{(1)}_{j+1}}{D_{j+1}}>\frac{D^{(1)}_j}{D_j},\qquad
 \frac{Z_{j+1,0}}{D_{j+1}}<\frac{Z_{j0}}{D_j}.
\]
\end{lemma}
\begin{proof}
Divide a positive decreasing weight by its mean and subtract one.
The resulting function changes sign at most once, from positive
to negative. By the first comparison, reweighting can only decrease
the mean of an increasing function and increase that of a decreasing
function. Here replacing $j$ by $j+1$ multiplies the probability
density $2e^{-2(j+1)t}g_0(t)^2/D_j$ by $e^{-2t}$ before normalization.
The comparison is strict for a strictly monotone integrand.

The quotient $D^{(1)}_j/D_j$ is the weighted average of
$(g_1/g_0)^2$, which is strictly decreasing by \eqref{eq:radial-order}.

For $Z_{j0}$ we use the same weights. In its triple integral put
$u=r$, $v=r+y(t-r)$, $w=t-y(t-r)$, with $0<r<t<\infty$ and
$0<y<1$. The Jacobian is $t-r$ and
$v+w=t+r$, so the exponential factor becomes $e^{-2(j+1)t-2r}$.
Thus $Z_{j0}/D_j$ is the weighted average of
\[
 \int_0^t e^{-2r}\left(\int_0^1
 (t-r)\frac{g_0(v)g_0(w)}{g_0(t)^2}
 \left(1-\frac{g_1(v)}{g_0(v)}\right)
 \left(1-\frac{g_1(w)}{g_0(w)}\right)\,dy\right)\,dr .
\]
The last two factors increase. For the preceding factor use
$v,w\le t$, $\partial_t v+\partial_t w=1$ and concavity,
\begin{gather*}
 (g_0'/g_0)'\le0,\qquad tg_0'\le g_0,\\
 \partial_t\log\left(\frac{(t-r)g_0(v)g_0(w)}{g_0(t)^2}\right)
 \ge \frac1{t-r}-\frac{g_0'(t)}{g_0(t)}\ge0 .
\end{gather*}
As $t$ increases, the integrand increases and the interval of
integration expands. Hence the function being averaged is strictly
increasing, so its average is strictly decreasing in $j$.
\end{proof}

This monotonicity controls the diagonal entries. To estimate
the mixed entry we isolate the term linear in $b_1$. For radial $u$
with $|u|\le\phi_0^2$, angular integration and Cauchy--Schwarz give
\begin{equation}\label{eq:quad-K}
 \begin{aligned}
 &\left|\int_B\big(e^{-i\theta}|F'(z)|^2-b_1r\big)u(r)\,dA(z)\right|\\
 &\quad=\left|\int_B e^{-i\theta}u(r)(F'(z)-1-b_1z)
\overline{(F'(z)-1)}\,dA(z)\right|
 \le\sqrt{E(E-D_1|b_1|^2)} .
 \end{aligned}
\end{equation}
We measure the two moments in units of $D_j$. For $j\ge1$ put
\[
 r_j=\frac{D^{(1)}_j}{D_j},\qquad z_j=\frac{2a_0Z_{j0}}{D_j}.
\]
At frequency $j$ we project the error onto the load with profile
$g_0$. Denote by $[f,g]_j$ the dual inner product at frequency
$j$ of the loads with profiles $f,g$ and common exponential
factor $\sqrt2e^{-(j+2)t}$. Thus
\[
 \mathcal J_j=[g_0,g_0]_j,\quad
 \mathcal W_j=[g_0,g_0-g_1]_j,\quad Z_{j0}=[g_0-g_1,g_0-g_1]_j .
\]
With the mixed moment $\mathcal W_j$ we can apply the tangent
inequality $(1-b)^2\ge(1-u)(1+u-2b)$ without estimating a square root.
Since $g_0-g_1=O(t^3)$ as $t\to0$, we take $u$ of order $j^{-2}$. Set
\begin{equation}\label{eq:radial-weights}
 u_j=\frac4{(j+2)^2},\qquad
 v_j=\frac{2a_0}{D_j}(1-u_j)\big((1+u_j)\mathcal J_j-2.44\mathcal W_j\big).
\end{equation}
For use in the next subsection put
\begin{equation}\label{eq:radial-sharp}
 \ell_j=1-r_j+z_j,\qquad
 C(q,\sigma)=\frac{5q\sigma}{5q+2\sigma},\qquad
 \widehat\sigma_j=2.13-j^{-2}.
\end{equation}

\begin{lemma}[Radial estimates]\label{lem:quad-radial}
The normalized moments satisfy the componentwise bounds
\begin{equation}\label{eq:quad-linear}
 (r_j,-z_j)\ge
 \begin{cases}
  (301/500,-563/10000),&j=1,\\
  (361/500,-19/1250),&j=2,\\
  (199/250,-27/5000),&j\ge3
 \end{cases}.
\end{equation}
The errors from projecting off the original modes and from pairing
different frequencies satisfy, respectively,
\begin{align}
 \|U_{0l}-a_0D_lU_{00}-U_{1l}+a_1D^{(1)}_l U_{10}\|_2^2
 &<D_l^2/16 &&(l\ge1),\label{eq:quad-gamma-var}\\
 2\sum_{l=1}^{m-1}\frac{Z_{m-l,l}}{D_lD_m}&<9/256 &&(m\ge2).\label{eq:quad-rad}
\end{align}
For the projection onto the load with profile $g_0$ we have
\begin{equation}\label{eq:projection-gain}
 \ell_j<8/(j+1)^2,\qquad v_j>0\qquad(j\ge2)
\end{equation}
and the two estimates
\begin{equation}\label{eq:project-near}
 \begin{gathered}
 0.9992\,C(q,\widehat\sigma_j)v_j-\ell_j>
       \frac{c}{(j+5/2)^2}\qquad(j\ge j_0),\\
 (q,c,j_0)=(1.2,1.05,4),\quad (3.9,4.72,7).
 \end{gathered}
\end{equation}
For $q=1.2$ the left side is also positive at $j=2,3$.
Finally, for the quadratic weight $\psi$ we have
\begin{equation}\label{eq:project-parabola}
 0.99\,C(\psi(j),9/5)v_j-\ell_j>-0.056,\qquad
 \psi(j)=\frac{(9-j)_+(27-j)}{250}\qquad(j\ge2).
\end{equation}
\end{lemma}

We defer the proofs of Lemmas~\hyperref[pf:center]{\ref*{lem:disk-center-analytic}}
and~\hyperref[pf:radialbounds]{\ref*{lem:quad-radial}} to the end of
Section~\ref{sec:nonconvexquad}. With these estimates we first prove
Lemma~\ref{lem:quad-variance} and Proposition~\ref{prop:quad-universal}.

\smallskip\noindent\emph{Comparing the two residuals.}
We normalize $T$ by $A(F)$ so that $\phi_0$ has Rayleigh quotient one.
The residual of a unit vector is the component of its image orthogonal
to the vector itself. For the two disk modes we have
\begin{equation}\label{eq:normalized-residuals}
 S=\frac{T}{A(F)},\qquad b=\langle S\phi_1,\phi_1\rangle,\qquad
 R_0=(S-I)\phi_0,\qquad R_1=(S-bI)\phi_1 .
\end{equation}
We omit the identity operator $I$ in scalar shifts. By
\eqref{eq:quad-E} the normalized excess is a sum of nonnegative
contributions from the individual frequencies,
\[
 x_j=\frac{D_j|b_j|^2}{A(F)},\qquad
 x=\sum_{j=1}^\infty x_j=\frac{E}{A(F)}=1-\frac{1}{a_0 A(F)}\in(0,1),\qquad H=\sqrt{x(x-x_1)} .
\]
By \eqref{eq:disk-first}, $1/\rho(B)=a_0/a_1<197/500$.
Angular averaging and \eqref{eq:quad-linear} give
\[
 b=\frac1{\rho(B)}+\sum_{j=1}^\infty \left(r_j-\frac1{\rho(B)}\right)x_j
 \ge\frac1{\rho(B)}+\frac{41}{125}x-\frac{3}{25}x_1 .
\]
Lemma~\ref{lem:disk-center-analytic} allows us to apply \eqref{eq:quad-K}
first to $C/2$, then to $1000(e^{-i\theta}\phi_1\phi_0-(C_{\rm mix}/K_0)C)/37$.
For $C/2$ the integral against $|F'|^2$ vanishes by
\eqref{eq:quad-center}. In the second integral the term in $b_1$
cancels by our choice of $C_{\rm mix}/K_0$. Thus
\[
 K_0 |b_1|\le 2 A(F) H,\qquad
 |\langle S\phi_0,\phi_1\rangle|\le \tfrac{37}{1000}H,\qquad
 x_1\le\frac{11x^2}{4+7x}.
\]
The last bound follows from $x_1(1-x)\le4D_1H^2/(a_0K_0^2)\le11H^2/4$.

We compare the two residuals frequency by frequency.
\begin{lemma}[Comparison of the residuals]\label{lem:quad-variance}
In the maximizing normalization,
\[
 \|R_1\|^2\ge\tfrac{3}{5}\|R_0\|^2-\tfrac{3}{32}x^2-
 \tfrac{17}{10}\left(\sqrt{(1-x)\sum_{j=1}^\infty z_jx_j}+\tfrac{3}{16}H\right)^2 .
\]
\end{lemma}
\begin{proof}
At both the original and the shifted frequencies we use the same
inequality. For two vectors in an inner product space, completing
the square gives
\[
 a\|u\|^2-b\|v\|^2
 =\frac{ab}{b-a}\|u-v\|^2-\frac{\|au-bv\|^2}{b-a}
 \le \frac{ab}{b-a}\|u-v\|^2\qquad(0<a<b).
\]
By \eqref{eq:quad-gamma-var} the distance between the radial
representatives of $\Pi_0R_0$ and $\Pi_1R_1$ is at most $x/4$,
since $\sum_{l=1}^\infty |b_l|^2D_l=xA(F)$.
Taking $a=3/5$ and $b=1$ in the identity gives
\[
 \tfrac35\|\Pi_0R_0\|^2-\|\Pi_1R_1\|^2\le\tfrac3{32}x^2 .
\]

\smallskip\noindent\emph{Pairing the two signs.}
For the remaining frequencies we pair $m+j$ with $m-j$.
In the expansion of $|F'|^2$ the products with index difference $j$
determine the density at $m+j$, and their conjugates determine the
density at $m-j$. The first density is
\[
 \tfrac{\sqrt2}{A(F)} g_m(v)\sum_{l=0}^\infty  b_{l+j}\bar b_l e^{-(j+2l+2)v}\qquad(m=0,1,\ j\ge1).
\]
To compare the pair for $m=1$ with two copies at frequency $j$,
we test the densities $f,\bar f$ against a radial function and its
conjugate, respectively. For $0\ne v\in H^1_0(0,\infty)$ put
$\xi=\|v'\|_2/\|v\|_2$. We have
\begin{equation}\label{eq:shift-factor}
 \frac12\left(\frac1{\xi^2+(j-1)^2}+\frac1{\xi^2+(j+1)^2}\right)\ge\frac{\gamma_j}{\xi^2+j^2},
 \qquad\gamma_j=\tfrac12(1+\sqrt{1-1/(4j^2)})>\tfrac{93}{100}.
\end{equation}
On clearing denominators, the numerator of the difference is
\[
 (1-\gamma_j)(\xi^2+j^2+1)^2-(\xi^2+j^2+1)+4\gamma_j j^2.
\]
As a quadratic in $\xi^2+j^2+1$ it has zero discriminant and
positive leading coefficient. We multiply the inequality by
$|\int_0^\infty f(t)\overline{v(t)}\,dt|^2/\|v\|_2^2$
and take the supremum over $v$. Since the supremum of a sum is
at most the sum of the suprema, the mean of the squared dual norms
at $j-1,j+1$ is at least $\gamma_j$ times the squared dual norm at $j$.
This includes $j=1$, since $v$ is admissible at frequency zero.

Write $\mathcal Y_m$ for the sequence of pairs. We take the dual norm
of each member at frequency $j$ and sum the squares over $j\ge1$.
At this common frequency the densities differ only through
$g_0-g_1$. Separating the linear term $l=0$ from the remainder
$l\ge1$, we write
\[
 \mathcal Y_0-\mathcal Y_1=D_{\rm lin}+D_{\rm rem},\qquad \|D_{\rm lin}\|^2=2\sum_{j=1}^\infty |b_j|^2 Z_{j0}/A(F)^2=(1-x)\sum_{j=1}^\infty z_jx_j.
\]
By Cauchy--Schwarz and \eqref{eq:quad-rad},
\begin{align*}
 \|D_{\rm rem}\|^2
 &\le 2\sum_{j=1}^\infty \left(\sum_{l=1}^\infty
 \sqrt{\frac{x_l x_{l+j}Z_{jl}}{D_lD_{l+j}}}\right)^2\\
 &\le 2x\sum_{m=2}^\infty  x_m\sum_{l=1}^{m-1}
 \frac{Z_{m-l,l}}{D_lD_m}\le (3H/16)^2
\end{align*}
where we have grouped the terms with $m=l+j$. To justify the
summation we first use $F'(\tau z)$, $0<\tau<1$, in place of the
derivative. Its series converges uniformly on the closed disk.
Keeping the normalization $A(F)$ fixed, we use
\eqref{eq:quad-max} and $|\phi_m|\le\|\nabla\phi_m\|_\infty(1-|z|)$ to obtain
\[
 \big\|\big(|F'(\tau z)|^2-|F'(z)|^2\big)\phi_m\big\|_{L^2(B)}
 \le2\sqrt{a_0 A(F)}\,\|\nabla\phi_m\|_\infty
 \|F'(\tau z)-F'(z)\|_{L^2(B)}\to0\quad(\tau\uparrow1).
\]
The right side tends to zero by orthogonality of the powers of
$z$ and the identity $\int_B|F'(z)|^2\,dA(z)=|P|$. By Poincar\'e's
inequality the loads therefore converge in dual norm. The
nonnegative sums on the right of the estimates increase to their
stated limits. Thus $\|\mathcal Y_0\|=\|(I-\Pi_0)R_0\|$, while
\eqref{eq:shift-factor} gives $\|(I-\Pi_1)R_1\|^2\ge(93/100)\|\mathcal Y_1\|^2$.
Applying the same square identity with $a=3/5$ and $b=93/100$ gives
\[
 \tfrac35\|(I-\Pi_0)R_0\|^2-\|(I-\Pi_1)R_1\|^2
 \le \tfrac35\|\mathcal Y_0\|^2-\tfrac{93}{100}\|\mathcal Y_1\|^2
 \le \tfrac{17}{10}\|D_{\rm lin}+D_{\rm rem}\|^2.
\]
Adding the estimate at the original frequencies and using the triangle
inequality proves the assertion.
\end{proof}

We isolate the scalar inequality needed to combine the two
residual estimates.

\begin{lemma}[Lower bound for the excess after projection]\label{lem:scalar-excess}
Suppose $0<x<1$, $0\le y\le 11x/(4+7x)$, $\rho_->5/2$ and
$s=\rho_-t$. Write $r_B=1/\rho(B)$ and $H=x\sqrt{1-y}$.
Suppose also that
\[
 b-r_B\ge (0.328-0.12y)x,\quad
 t\ge b-2H^2/625,\quad
 0\le L^2\le 10^{-4}x(1-x)(152+411y),\quad L\ge0 .
\]
Then
\[
 \frac{1000}{x}\left[st(b-r_B)-\frac{x^2}{10}
   -\frac{3(s-1)x}{50}-\frac{17}{10}(L+3H/16)^2\right]
 \ge \frac{346-1279.5x+1269x^2}{4+7x}.
\]
The right side is positive, and is greater than $80$ for $x\le7/500$.
\end{lemma}
\begin{proof}
By \eqref{eq:disk-first},
$t>t_0=0.3938+(81-30y)x/250$. The affine function
$J(t)=(0.9t-0.2025)(0.328-0.12y)-0.06t$ is increasing and positive
for $t\ge0.3938$, since $0.328-0.12y\ge0.208$. Applying $t^2\ge0.9t-0.2025$,
$(u+v)^2\le3u^2/2+3v^2$ and $\rho_->5/2$, we bound the left side from below by
\[
 2500J(t_0)+60-100x
 -2550\left[\frac{(1-x)(152+411y)}{10^4}+\frac{9x(1-y)}{128}\right].
\]
For fixed $y$ the difference between this expression and
$86.5-56x-151(1-x)y$ is affine in $x$. At $x=0$ it exceeds $1/5$,
and at $x=1$ it exceeds $6-25y+32y^2>0$. Substituting the upper
bound for $y$ now gives the asserted estimate.
Its numerator has negative discriminant, and subtracting $80(4+7x)$
leaves at least $26-1839.5x>0$ for $x\le7/500$.
\end{proof}
Using the gap between the two largest eigenvalues of $S$, we
derive from Lemma~\ref{lem:quad-variance} an upper bound for $E$.
\begin{proof}[Proof of Proposition~\ref{prop:quad-universal}]\phantomsection\label{pf:spectral}
\emph{Using the spectral gap.}
The largest eigenvalue of $S$ is $s_P$ and the second is at most
$s_P/\rho_-$. By Lemma~\ref{lem:quad-hersch} we have
\[
s_P=\frac{\nu_0}{A(F)}\in[1,\tfrac{33}{25}),\qquad t_P=\frac{s_P}{\rho_-}<\tfrac{523}{1000},\qquad \delta_\rho=\frac1{\rho_-}-\frac1{\rho(B)}.
\]
Since only $s_P$ exceeds $t_P$, Lemma~\ref{lem:weighted-gap} with
$b=t_P$ applied to $S$ and the unit vector $v$ gives
\begin{equation}\label{eq:ground-compression}
 \|v\|^2=\langle Sv,v\rangle=1
 \quad\Longrightarrow\quad
 (s_P-1)(1-t_P)\le\|(S-I)v\|^2=\langle S^2v,v\rangle-1\le s_P-1 .
\end{equation}
Taking $v=\phi_0$, we bound $s_P-1$ in terms of $\|R_0\|^2$. In
Section~\ref{sec:trials} we use a different shift in the residual.

For $L=S-t_P$ and $L=S(S-t_P)$ the positive spectral subspace is
the top eigenspace, and $\langle L\phi_0,\phi_0\rangle>0$. Thus \eqref{eq:plane}
applies to $Q(u,v)=-\langle Lu,v\rangle$, which is nonnegative on the orthogonal
complement of the top eigenvector. We obtain
$\langle L\phi_0,\phi_0\rangle\langle LY,Y\rangle
 \le|\langle L\phi_0,Y\rangle|^2$.
Taking $L=S-t_P$ gives the first inequality below. The second
follows by setting $Y=\phi_1$,
\begin{equation}\label{eq:angular-compression}
 \langle(S-t_P)Y,Y\rangle\le
 \frac{|\langle(S-t_P)\phi_0,Y\rangle|^2}{1-t_P},\qquad
 b\le t_P+\frac{|\langle S\phi_0,\phi_1\rangle|^2}{1-t_P}
 \le t_P+\tfrac{2}{625}H^2 .
\end{equation}
For $L=S(S-t_P)$ the same determinant inequality, with
$S\phi_0=\phi_0+R_0$ and $S\phi_1=b\phi_1+R_1$, gives
\[
 (1-t_P+\|R_0\|^2)\big(b(b-t_P)+\|R_1\|^2\big)
 \le\big|(1+b-t_P)\langle S\phi_0,\phi_1\rangle
                +\langle R_0,R_1\rangle\big|^2.
\]
Since $(1+b-t_P)37/1000<19/500$, it follows that
\begin{equation}\label{eq:angular-square}
 b(b-t_P)+\|R_1\|^2\le\frac{(\tfrac{19}{500}H+\|R_0\|\|R_1\|)^2}{1-t_P+\|R_0\|^2}.
\end{equation}

\smallskip\noindent\emph{Eliminating the two residuals.}
Expanding both sides cancels the product $\|R_0\|^2\|R_1\|^2$.
We then use $19\|R_0\|\|R_1\|/250\le \|R_1\|^2/20+3\|R_0\|^2/100$ to obtain
\[
 (1-t_P+\|R_0\|^2)b(b-t_P)+(1-t_P-H/20)\|R_1\|^2
 \le(19H/500)^2+3H\|R_0\|^2/100 .
\]
By Lemma~\ref{lem:quad-variance} we can bound $\|R_1\|^2$ from below in
terms of $\|R_0\|^2$. Since $b(b-t_P)\ge-t_P^2/4$ and $H\le x<1$, the coefficient
of $\|R_0\|^2$ on the left is then at least $-t_P^2/4+3(1-t_P)/5-3/50>0$. We may
therefore apply \eqref{eq:ground-compression}. Dividing by $1-t_P$, we use
\begin{align*}
 s_P b(b-t_P)&\ge s_P t_P(b-t_P)=s_P t_P(b-1/\rho(B))-s_P t_P\delta_\rho-(s_P-1)t_P^2,\\
 \frac{(19H/500)^2}{1-t_P}+\frac{3x^2}{32}&<\frac{x^2}{10}.
\end{align*}
It follows that
\begin{equation}\label{eq:quad-scalar}
 \begin{aligned}
 (s_P-1)\big[\tfrac35(1-t_P)-t_P^2\big]+s_P t_P(b-1/\rho(B))&<s_P t_P\delta_\rho+R_{\rm err},\\
 R_{\rm err}&=\tfrac{x^2}{10}+\tfrac{3(s_P-1)x}{50}
                 +\tfrac{17}{10}\big(\|D_{\rm lin}\|+3H/16\big)^2 .
 \end{aligned}
\end{equation}

\smallskip\noindent\emph{Bounding the two increases in mass.}
Take $y=x_1/x$, $s=s_P$, $t=t_P$ and $L=\|D_{\rm lin}\|$ in
Lemma~\ref{lem:scalar-excess}. The bounds on $y$ and $b$ precede
Lemma~\ref{lem:quad-variance}. For the other hypotheses we use
\eqref{eq:angular-compression} and the bound
\[
 L^2=(1-x)\sum_j z_jx_j\le 10^{-4}x(1-x)(152+411y)
\]
by \eqref{eq:quad-linear}. In particular $s_Pt_P(b-1/\rho(B))>R_{\rm err}$.
By \eqref{eq:quad-scalar},
\[
 (s_P-1)[3(1-t_P)/5-t_P^2]-s_P t_P\delta_\rho<0 .
\]
Since $s_P\ge1$ and $3(1-t_P)/5-t_P^2>0$, this forces
$\delta_\rho>0$. Also $\delta_\rho<0.00231$ by \eqref{eq:disk-first}. For fixed $\rho_-$ the left side is
concave in $s_P$. At $s_P=1+2\delta_\rho$ we have $t_P<0.3981$,
$\tfrac35(1-t_P)-t_P^2>0.2$ and $s_Pt_P<0.4$. At the other endpoint $s_P=33/25$
we have $t_P<0.523$ and
$0.32(\tfrac35(1-0.523)-0.523^2)>1.32\cdot0.523\cdot0.00231$.
By concavity the left side is positive throughout this interval.
Using also $t_P>t_0$ from the proof of Lemma~\ref{lem:scalar-excess}, we obtain
\[
 s_P<1+2\delta_\rho,\qquad
 0.3938+\frac{x}{250}\left(81-\frac{330x}{4+7x}\right)
 <t_P<0.3981 .
\]
The lower bound increases with $x$, so $x<7/500$.
The second assertion of Lemma~\ref{lem:scalar-excess} now gives
$s_Pt_P(b-1/\rho(B))-R_{\rm err}>0.08x$.
Substitution in \eqref{eq:quad-scalar} yields
\[
 0.2(s_P-1)+0.08x<s_Pt_P\delta_\rho<0.4\delta_\rho .
\]
This proves both inequalities. For the last assertion use
$\delta_\rho<0.00231$ and, when $\rho_-\ge518/205$, $\delta_\rho<0.00187$.
\end{proof}

\smallskip\noindent\emph{Radial estimates for Proposition~\ref{prop:quad-universal}.}
The proofs of Lemmas~\ref{lem:disk-center-analytic} and~\ref{lem:quad-radial}
use the same pointwise comparison of the radial profiles.
\proofmark{Centering the first mode}{bb-center}
\hypertarget{proof-disk-center}{}\begin{proof}[Proof of Lemma~\ref{lem:disk-center-analytic}]\phantomsection\label{pf:center}
Put $z=1-\sigma^2$ as in \eqref{eq:disk-boundary}. In estimating the quotient
by \eqref{eq:disk-polynomial-enclosures}, we take opposite endpoints for the numerator
and denominator. By continuity at $z=0$ we obtain
\begin{equation}\label{eq:profiles-quotient}
 \tfrac9{200}\le\frac{\widetilde g_1/\widetilde g_0-1-z/2}{z^2}\le\tfrac2{25}.
\end{equation}
Clearing denominators in the upper bound gives a polynomial with
nonnegative coefficients. For the lower bound the coefficient
of $z^2$ is $87/10^5$. The only negative coefficients, those of
$z^5,z^6$, have absolute sum less than $74/10^5$. Since $z=1-\sigma^2$,
\begin{align*}
 1\le \frac{1-\sigma \widetilde g_1/\widetilde g_0}{(1-\sigma)^2}
 &=1+\frac{\sigma}2-
 \frac{\widetilde g_1/\widetilde g_0-1-z/2}{z^2}\,\sigma(1+\sigma)^2\\
 &\le 1+\frac{\sigma}2-\tfrac9{200}\sigma(1+\sigma)^2
 \le\tfrac{33}{25},
\end{align*}
since the last polynomial increases on $[0,1]$. Also
\[
 \max_{0\le\sigma\le1}\sigma(1-\sigma)^2(1+\sigma/2)=\frac{3\sqrt3}4-\tfrac98<\tfrac9{50}.
\]
Similarly,
\begin{gather*}
 \begin{aligned}
 0&<b_{1,2}-3b_{0,2}-4b_{0,3}-\tfrac{31}{10000}
 \le\frac{\widetilde g_1-(z\widetilde g_0)'}{z^2}\\
 &\le b_{1,2}-3b_{0,2}+b_{1,3}-4b_{0,3}+\tfrac{621}{50000}<\tfrac15 .
 \end{aligned}\\
 0\le C/\phi_0^2=2\sigma (z\widetilde g_0)'/\widetilde g_0\le2\sigma \widetilde g_1/\widetilde g_0\le2.
\end{gather*}
Integration by parts gives
\[
 K_0=-\pi\int_0^1 r^2(1-r^2)(\phi_0^2)'(r)\,dr
 =D_0-2D_1=\frac{a_0+4}{3a_0^2}
\]
by \eqref{eq:radial-integers}. For $C_{\rm mix}$ write
$\xi=x+iy$ and $\partial_-=\partial_x-i\partial_y$. Since
$(-\Delta-a_0)(\bar\xi\phi_0)=-2\partial_-\phi_0$ and
$\partial_-\phi_0=-\bar\xi/\sqrt\pi$, $\partial_\nu\phi_1=-\xi/\sqrt\pi$
on $\partial B$, we apply Green's identity twice to obtain, with
$d\ell$ denoting arclength,
\begin{align*}
 (a_1-a_0)C_{\rm mix}&=-2\int_B(\partial_-\phi_0)(\xi)\phi_1(\xi)\,dA(\xi),\\
 (a_0-a_1)\int_B(\partial_-\phi_0)\phi_1\,dA(\xi)
 &=\int_{\partial B}(\partial_-\phi_0)\partial_\nu\phi_1\,d\ell(\xi)=2.
\end{align*}
Thus $C_{\rm mix}=4/(a_1-a_0)^2$ and $259/500<C_{\rm mix}/K_0<5181/10000$ by
\eqref{eq:disk-first}. As $(z\widetilde g_0)'\ge1+z\ge2z^2$, we conclude
\begin{align*}
 -\tfrac{181}{5000}
 &\le -\left(2\frac{C_{\rm mix}}{K_0}-1\right)\frac{\sigma (z\widetilde g_0)'}{\widetilde g_0}\\
 &\le\frac{e^{-i\theta}\phi_1\phi_0-(C_{\rm mix}/K_0)C}{\phi_0^2}
 =\frac{\sigma}{\widetilde g_0}\left(\widetilde g_1-(z\widetilde g_0)'-\left(2\frac{C_{\rm mix}}{K_0}-1\right)(z\widetilde g_0)'\right)\\
 &\le\left(\tfrac15-\tfrac9{125}\right)\sigma z^2
 \le\tfrac{16}{125}\frac{16}{25\sqrt5}<\tfrac{37}{1000}.
 \qedhere
\end{align*}
\end{proof}

\smallskip\noindent\emph{A single bound for the radial integrals.}
To prove Lemma~\ref{lem:quad-radial} we bound the profiles before
integrating. This gives rational functions of the frequency.

\hypertarget{proof-radial-estimates}{}\begin{proof}[Proof of Lemma~\ref{lem:quad-radial}]\phantomsection\label{pf:radialbounds}
For the sum in \eqref{eq:quad-rad} we shall prove
\begin{equation}\label{eq:paired-indiv}
 \frac{2Z_{m-l,l}}{D_lD_m}<\frac7{200}\frac{2l+1}{m^2-1}
 \qquad(1\le l<m).
\end{equation}
Indeed $\sum_{l=1}^{m-1}(2l+1)=m^2-1$ and $7/200<9/256$.
For $u,v\ge0$ and $t>1$, the square identity in the proof of
Lemma~\ref{lem:quad-variance} with $a=1$, $b=t$ gives, when $u\ge v$,
\begin{equation}\label{eq:radial-square}
 (u-v)_+^2\ge(1-1/t)(u^2-tv^2),\qquad u_+=\max\{u,0\}.
\end{equation}
For $u<v$ the right side is negative, so the same inequality holds.

\smallskip\noindent\emph{Bounds before integration.}
We use \eqref{eq:disk-first} for $a_0,a_1$ and
\eqref{eq:disk-polynomial-enclosures} for the profiles.
The bounds $g_m^-$ and $g_m^+$ for $g_m$ include the factor
$\sigma^m(1-\sigma^2)/2$. They are polynomials of degree at most $11$ in
$\sigma=e^{-t}$. Since the preceding bound for $\widetilde g_1/\widetilde g_0$ used
opposite endpoints, we have
\[
 0\le g_0^- - g_1^+\le g_0-g_1\le g_0^+-g_1^- .
\]
The kernels in $D_j,D_j^{(1)},J_g$ and $U_{ml}$ are nonnegative.
Superscripts $-$ and $+$ indicate that we have substituted
the lower and upper profiles, respectively.

For $g(t)=\sum_{r=0}^\infty d_r e^{-rt}$ with absolutely summable real
coefficients, bilinearity and \eqref{eq:mass-load-kernel} give
\begin{equation}\label{eq:short-radial-product}
 J_g(k;c,d)=2\sum_{i,r=0}^\infty \frac{d_i d_r}
 {(c+i+k)(d+r+k)(c+d+i+r)} .
\end{equation}
For $M_m(j+1)$ the kernel is $2/(2j+2+i+r)$. The polynomial
bounds involve only $0\le i,r\le11$. Since the coefficients have
both signs, we bound the profiles before expanding them. We then
evaluate the sums, including those in \eqref{eq:finite-regular-mass}, by
exact rational arithmetic.

\smallskip\noindent\phantomsection\label{pf:single-loss}\emph{A direct bound for the loss at one frequency.}
Let $p=j+1\ge3$. To obtain the weight $e^{-2pt}g_0(t)^2$ we multiply the
probability density $4p^3t^2e^{-2pt}$ by the decreasing function
$(g_0(t)/t)^2$ and a constant. By the comparison in the proof
of Lemma~\ref{lem:disk-order-Z} the mean of an increasing function
with respect to the first weight is at most its mean with respect
to the second. Applying Lemma~\ref{lem:disk-center-analytic} and using
$(1-e^{-t})^2\le t(1-e^{-t})$, we obtain
\[
 1-r_j\le 2.64\cdot4p^3\int_0^\infty t^3 e^{-2pt}(1-e^{-t})\,dt
 =\frac{3.96}p\left(1-\left(\frac{2p}{2p+1}\right)^4\right)
 \le\frac{7.92}{p(p+1)} .
\]
The last step follows by expanding
$(1-2x)(1+x)^4\le1+2x$ at $x=1/(2p)$.

The energy at frequency $j$ dominates $j^2$ times the squared
$L^2(0,\infty)$ norm. Thus
\[
 \frac{Z_{j0}}{D_j}\le\frac{1.32^2}{j^2}
 \frac{\int_0^\infty e^{-2pt}g_0(t)^2 e^{-2t}(1-e^{-t})^4\,dt}
      {\int_0^\infty e^{-2pt}g_0(t)^2\,dt}
 \le\frac{1.32^2}{j^2}\min\left\{\frac{16}{729},\frac{45}{2p^4}\right\}.
\]
The first estimate uses the maximum of $r^2(1-r)^4$ on $[0,1]$,
and the second uses the preceding comparison of weights with $t^4$.
Consequently $p^2z_j<7.92/(p+1)$. For $3\le p\le6$ the first
bound gives $p^2z_j<1.01$, and for $p\ge6$ the second gives
$p^2z_j<455/(p^2(p-1)^2)$. Hence
\[
 p^2(1-r_j+z_j)<7.92 .
\]

\smhead{A lower bound for all the moments}
The recurrence gives a lower bound for all the moments.
For integers $s\ge2$ put $\Delta_s=2s^2+5s+12$. Then
\begin{equation}\label{eq:disk-mass-uniform}
 M_0(s)\ge L_s:=\frac{2s+5}{2s^2\Delta_s}\qquad(s\ge2).
\end{equation}
The monomial formula gives $D_1^->0.0377$ and $D_4^->0.00347$.
Put $A_s=2s^3M_0(s)$. Substituting $u=st$ and using the monotonicity
of $g_0(t)/t$, we see that $A_s$ increases with $s$. Hence
$A_s>13/15$ for $s\ge5$. By \eqref{eq:disk-moment-identity}
applied twice, for $s\ge3$,
\[
 A_s\ge1-\frac{29(2s+1)}{10(s+1)^3}
          \left(1-\frac{5(2s+3)}{2(s+2)^3}\right)
 >\frac{s(2s+5)}{\Delta_s}.
\]
Here $a_0<5.8$, $a_0 A_{s+2}>5$ and the last difference,
multiplied by $20(s+1)^3(s+2)^3\Delta_s$, has coefficients
$47325,70595,46450,15400,2598,216,8$ in increasing powers of $s-3$.
At $s=2$ use $D_1^->3/80$.

\smallskip\noindent\emph{The paired frequencies.}
Regard the profiles as functions of $r=e^{-t}$ and put
\[
 I_X(f)=\int_0^1r^{X-1}f(r)\,dr,\qquad
 T_Xf(r)=\int_0^1u^{X-1}f(ru)\,du,\qquad X>0.
\]
On $r^i$ these operators give $1/(X+i)$ and $r^i/(X+i)$,
respectively. Set $p=2m+2$, $q=2l+2$ and $U=g_0^+-g_1^-$.
By \eqref{eq:short-radial-product}, for $0\le l<m$,
\[
 Z_{m-l,l}\le 2I_{p+q}((T_p U)^2),\qquad
 D_m\ge D_m^-=2I_p((g_0^-)^2).
\]
Here $p-q$ is twice the frequency of the load.

For $m=1,2,3$ set $l=0$ in this formula and use the multiplier
$2\cdot5.78319/D_m^-$ for $Z_{m0}$. Combining the resulting bounds with
$D_m^{(1),-}/D_m^+$ gives
\[
 (z_1,z_2,z_3)<(0.05613,0.01515,0.00536),\qquad
 (r_1,r_2,r_3)>(0.60203,0.72231,0.79686).
\]
Lemma~\ref{lem:disk-order-Z} proves \eqref{eq:quad-linear}.
For \eqref{eq:paired-indiv} with $m\le3$, the same integrals give
\[
 \frac{2(m^2-1)Z_{m-l,l}}{(2l+1)D_m D_l}
 <0.0344,\ 0.0346,\ 0.0344\quad
 \text{for }(m,l)=(2,1),(3,1),(3,2),
\]
respectively.

For $m\ge4$ we use monotonicity along rays.
We claim that
\begin{equation}\label{eq:paired-inputs}
 g_0-g_1\le\tfrac75(1-r)^3,\qquad
 (q-1)(q^2+2q+12)D_l>4,\qquad p^3D_m/4>13/15 .
\end{equation}
In fact, by \eqref{eq:disk-polynomial-enclosures},
$\widetilde g_0\le1+z/2+z^2/9$, $z=1-r^2$. Thus
\[
 \frac{g_0}{1-r}\le1+\frac{r(1-r)}2,\qquad
 \frac{1-g_1/g_0}{(1-r)^2}\le1+\frac r2-\frac9{200}r(1+r)^2
\]
by \eqref{eq:profiles-quotient}. Since $(1+r)^2\ge 5/9+10r/3$,
the sum of the two right sides is at most
$2+39r/40-13r^2/20\le757/320$. Their product is less than $7/5$.
The last two bounds in \eqref{eq:paired-inputs} follow from
\eqref{eq:disk-mass-uniform} and its proof, since $p/2\ge5$ and
\[
 (q-1)(q^2+2q+12)(q+5)-q^2(q^2+5q+24)
 =q^3-9q^2+38q-60>0\qquad(q\ge4).
\]

Now
\[
 T_p((1-r)^3)=\frac6{(p)_4}\sum_{i=0}^3\frac{(p)_i}{i!}(1-r)^i .
\]
Integrating its square and using \eqref{eq:paired-inputs}, we obtain
\begin{align*}
 \frac{2(m^2-1)Z_{m-l,l}}{(2l+1)D_mD_l}
 &\le F(p,q):=\frac{15}{208}\left(\frac{42}5\right)^2
       \sum_{i,j=0}^3\binom{i+j}i F_{ij}(p,q),\\
 F_{ij}(p,q)&=\frac{p^4(p-4)(q^2+2q+12)}{(p)_4^2}
            \frac{(p)_i(p)_j}{(p+q)_{i+j+1}}.
\end{align*}
To prove that each $F_{ij}$ decreases along the rays from $(1,1)$
in the region $p\ge10$, $1\le q\le p$, let
$\mathcal D=(p-1)\partial_p+(q-1)\partial_q$. We have
\[
 \mathcal D\log F_{ij}\le\mathcal D\log F_{33}.
\]
For fixed $i+j$ the two sums arising from $(p)_i(p)_j$ are largest
when $|i-j|\le1$, since the summands decrease. Increasing the
smaller index, say $i\le j$, then adds
\[
 \frac{p-1}{p+i}-\frac{p+q-2}{p+q+i+j+1}\ge0
\]
because $(p-1)(j+2)\ge(q-1)(i+1)$. By convexity of the reciprocal,
$\sum_{i=0}^6(p+q+i)^{-1}\ge7/(p+q+3)$. Therefore
\begin{align*}
 \mathcal D\log F_{33}
 &\le-2-\frac4p+\frac3{p-4}+\frac8{p+3}
         -\frac{4q+26}{q^2+2q+12}+\frac{35}{p+q+3}\\
 &<-\frac54-\frac{4q+26}{q^2+2q+12}+\frac{35}{q+13}<0 .
\end{align*}
Here $-4/p+3/(p-4)+8/(p+3)$ decreases for $p\ge10$ and is
less than $3/4$ at $10$. The last sign follows from
$q(5q^2-49q+222)+452>0$.

Thus it suffices to check $F(10,q)<7/200$ for $1\le q\le10$.
Set $q=(1+10y)/(1+y)$. In increasing powers of $y$ the coefficients of
\[
 10^{-3}(1+y)^8(10+q)_7\big(7/200-F(10,q)\big)
\]
exceed, respectively,
\[
 38,\ 3611,\ 23265,\ 66883,\ 109326,\ 108035,\ 61562,\ 16143,\ 435 .
\]
These lower bounds follow from the binomial formula. The leading
coefficient covers the endpoint $q=10$. This proves \eqref{eq:paired-indiv}.

\smallskip\noindent\emph{One calculation for both projections.}
The gain estimate \eqref{eq:project-near} and the residual estimate
\eqref{eq:quad-gamma-var} involve the same disk moments. We retain the
mixed product in both estimates.

Put $X=2j+2$ and write $D=D_j$, $E=D_j^{(1)}$ in this calculation.
With the same operators $I_X,T_X$ we have
\begin{align*}
 D^\pm&=2I_X((g_0^\pm)^2),&
 E^\pm&=2I_X((g_1^\pm)^2),\\
 \mathcal J_j^-&=2I_{X+2}((T_Xg_0^-)^2),&
 Z_{j0}^+&=2I_{X+2}((T_X(g_0^+-g_1^-))^2).
\end{align*}
Write
\[
 \begin{aligned}
 \mathcal W_j^+&=2 I_{X+2}\big((T_Xg_0^+)\,T_X(g_0^+-g_1^-)\big),\\
 V_j^-&=(1-u_j)\big((1+u_j)\mathcal J_j^- -2.44\mathcal W_j^+\big),\\
 P_t(X)&=2\cdot5.78318\,t V_j^--(D^+-E^-+2\cdot5.78319\,Z_{j0}^+).
 \end{aligned}
\]
For $t>0$, positivity of $P_t$ implies $V_j^->0$ since $D\ge E$.
Once $V_j^->0$, we have $D(tv_j-\ell_j)\ge P_t(X)$.
For \eqref{eq:project-near} set
\[
 B_q(j)=5qj^2+2(2.13j^2-1),\qquad t=0.9992\,C(q,\widehat\sigma_j).
\]
Since $B_q(j)$ clears the denominator of $t$, it remains to
bound $(j+5/2)^2P_t(X)/D^+$ from below.

For \eqref{eq:quad-gamma-var} we use the Gram matrix $G$ of the
four functions
\[
 U_{0j},\quad U_{1j},\quad a_0U_{00},\quad a_1U_{10}
 \qquad\hbox{in }L^2(0,\infty).
\]
Here $G_{33}=G_{44}=1$, $G_{13}=D$ and $G_{24}=E$. The remaining entries
involve the same moments as before. Setting $X_l=2l+2$ and
$r=e^{-t}$, we obtain
\[
 U_{ml}=\sqrt2\,r^{X_l}T_{X_l+m}g_m,\qquad
 \langle U_{ml},U_{pk}\rangle
   =2 I_{X_l+X_k}\big((T_{X_l+m}g_m)(T_{X_k+p}g_p)\big).
\]
Write $G_{il}^\pm$ for the bounds obtained by using $g_m^\pm$
and the corresponding endpoints in \eqref{eq:disk-first} for
the factors $a_m$. Expanding the square on the left of
\eqref{eq:quad-gamma-var} with $l=j$ gives
\[
 G_{11}+G_{22}-2G_{12}+2DG_{23}+2EG_{14}
      -D^2-E^2-2DEG_{34}.
\]
Thus the difference between $D^2/16$ and this square is at least
\begin{equation}\label{eq:disk-cross}
 \begin{aligned}
 Q(X)={}&\tfrac{17}{16}(D^-)^2+(E^-)^2+2D^-E^-G_{34}^-+2G_{12}^-\\
        &-G_{11}^+-G_{22}^+-2D^+G_{23}^+-2E^+G_{14}^+ .
 \end{aligned}
\end{equation}

\smhead{The signs of the projections}
We reduce both estimates to the coefficient comparison \eqref{eq:coefficient-ratio}.
For $2\le j\le9$ write
$t_0=0.99\,C(\psi(j),9/5)$.
Put
\[
 L_1=(X)_{25}(X)_{12}(X+2)^4,\qquad
 L_2=(X)_{25}(2X)_{23}\prod_{i=0}^{11}(X+2i)
\]
and consider the pairs of polynomials
\[
 \begin{aligned}
 \mathcal A_q&=L_1 B_q(j)\big((j+5/2)^2P_t(X),\,D^+\big),\\
 \mathcal A_*&=L_1(5\psi(j)+18/5)\big(P_{t_0}(X)+0.056D^-,\,D^-\big),\\
 \mathcal B&=L_2\big(Q(X),\,(D^-)^2\big).
 \end{aligned}
\]
For $\mathcal A_q,\mathcal A_*$ the factors of the three inner products
are $X+i,X+l,X+2+i+l$ with $0\le i,l\le11$. The last shift
exceeds the first two and $(X+2)^4$ clears $u_j^2$.
For $\mathcal B$ the factors of $D^\pm,E^\pm$ are $X+2i$,
$i\le11$. In $G_{11},G_{12},G_{22}$ there are two factors
$X+2i$ with $0\le i\le6$ and one factor $2X+k$ with $0\le k\le22$.
The outer factor in $G_{23},G_{14}$ has the form $X+2+i+l$,
with a shift larger than the inner shift. Thus all the
denominators cancel.

For each pair we translate the half-lines to $[0,\infty)$ and
use \eqref{eq:bernstein-positive} on the bounded intervals. We write
$p_i,q_i$ for the resulting coefficients as in \eqref{eq:coefficient-ratio}.

\begin{numlemma}[Coefficient ratios for the two projections]
All $q_i$ are positive. For $\mathcal A_{1.2}$, $\mathcal A_{3.9}$ and $\mathcal A_*$ the common degree is $40$.
For $\mathcal A_{1.2}$ we have
\[
 \begin{aligned}
 \left\lfloor10^5\min_i\frac{p_i}{q_i}\right\rfloor
 &=\left\lfloor10^5\frac{p_0}{q_0}\right\rfloor=37634
 &&\text{on }[6,\infty),\\
 \left\lfloor10^5\min_i\frac{p_i}{q_i}\right\rfloor
 &=\left\lfloor10^5\frac{p_{40}}{q_{40}}\right\rfloor=109818
 &&\text{on }[10,\infty).
 \end{aligned}
\]
The indicated indices attain the minima before rounding.
For $\mathcal A_{3.9}$ on $[16,\infty)$ and $\mathcal A_*$ on
$[6,20]$ the minima occur at indices $40$ and $0$, with
$\lfloor10^5\min_i(p_i/q_i)\rfloor=472778$ and $5$, respectively.
For $\mathcal B$ the degree is $54$. On $[4,8]$ and $[8,\infty)$
the minima occur at indices $54$ and $2$, with
$\lfloor10^5\min_i(p_i/q_i)\rfloor=60$ and $24$, respectively.
\end{numlemma}
\begin{proof}[Proof of the numerical lemma]
We use \eqref{eq:short-radial-product} and the formula above for
$\langle U_{ml},U_{pk}\rangle$. In each summand we cancel the linear
factors of the denominator against $L_1$ or $L_2$ before multiplying.
For instance, $G_{12}^-$ gives
\[
 L_2 G_{12}^-=
 2\sum_{i,l=0}^{11}
 \frac{[r^i]g_0^-\,[r^l]g_1^-\,L_2}
 {(X+i)(X+1+l)(2X+i+l)} ,
\]
where only even $i$ and odd $l$ occur. The remaining factors are
linear. Multiplying them successively by the coefficient rule at
the beginning of this section gives positive denominator
coefficients. For each proposed minimizing index $k$ we obtain
$p_iq_k-p_kq_i\ge0$ at every index $i$. Dividing $10^5p_k$ by
$q_k$ gives the stated integer part.
\end{proof}
The bound on $[6,\infty)$ gives $V_j^->0$ for $j\ge2$. Those
on $[10,\infty)$ and $[16,\infty)$ give \eqref{eq:project-near}.
The comparison for $\mathcal A_*$ gives
$D(t_0v_j-\ell_j)\ge P_{t_0}>-0.056D^-$ for $2\le j\le9$.
In particular $\ell_9<0.056$. Since $\ell_j$ decreases by
Lemma~\ref{lem:disk-order-Z}, this proves \eqref{eq:project-parabola}.
The two estimates for $\mathcal B$ give \eqref{eq:quad-gamma-var}.
\end{proof}

\subsection{An upper bound for the conformal mass}\label{sec:diskplus}

Distinguishing $n$ from $n-1$ convex vertices requires the leading
constant in the bound of order $n^{-5}$ for $E$. We estimate the
frequencies separately, with weights depending on $n$.

For polygons with five to eight sides we also bound the first
two coefficients used in Section~\ref{sec:ratio-turns}. In increasing
order of $n$, set
\begin{equation}\label{eq:plus-mass-list}
 10^6(E_{\max})_{n=5}^8=(742,259,114,57),\qquad
 10^6(s_*-1)_{n=5}^8=(3000,1400,750,384).
\end{equation}

\begin{proposition}[The first two coefficients and the mass]\label{prop:betterE}
Suppose $518/205\le \rho_-\le\rho(P)$. In the maximizing normalization,
\begin{equation}\label{eq:quad-split}
 K_0|b_1|\le2E,\qquad |b_2|<\tfrac{273}{20}\big(1/\rho_--1/\rho(B)\big)+\tfrac{1053}{100}E .
\end{equation}
For $5\le n\le8$, take $\rho_-=\rho_-(n)$ from \eqref{eq:regular-thresholds}.
Then $E<E_{\max}$. If $P$ has at most
$n$ convex vertices, we also have
$\nu_0/A(F)<s_*$.
\end{proposition}

For $n\ge9$ we need an upper bound for $E$ in Proposition~\ref{prop:mass-ceiling}
and a finer bound for $E-E_*$ in Section~\ref{sec:distribution}.
Here $E_*$ is the excess for the centered map onto $R_n$,
\[
 E_*=\int_B\left|(1-z^n)^{-2/n}-1\right|^2\phi_0(z)^2\,dA(z)
 =\sum_{j=1}^\infty \left(\frac{(2/n)_j}{j!}\right)^2D_{nj}.
\]

\begin{proposition}[Comparison with the regular mass]\label{prop:betterElarge}
Let $n\ge9$ and suppose $P$ has at most $n$ convex vertices.
If $\rho(P)\ge\rho(R_n)-\varepsilon$ with
$0\le\varepsilon\le\epsilon_n$, then in the maximizing normalization
\begin{equation}\label{eq:finite-mass85}
 n^5 E<2.08,\qquad
 \frac{n^7}8(E-E_*)<U_n+\frac{(n^7\varepsilon-6)_+}{150},
 \qquad U_n=\frac{n(85429n-414801)}{80(303n^2-3205)} .
\end{equation}
If $\varepsilon\le\epsilon_n/n$, we also have $n^5E<2\zeta(5)$.
\end{proposition}

Together Propositions~\ref{prop:betterE} and~\ref{prop:betterElarge}
imply Proposition~\ref{prop:mass-ceiling}. We use their sharper
bounds in Sections~\ref{sec:distribution} and~\ref{sec:location}.

Propositions~\hyperref[pf:coefficients]{\ref*{prop:betterE}} and~\hyperref[pf:compare]{\ref*{prop:betterElarge}}
follow from the same inequality, \eqref{eq:all-frequencies}. We derive it by
completing the square at each frequency and estimating the mixed
terms by Lemma~\ref{lem:plus-radial}.

For $518/205\le \rho_-\le\rho(P)$ keep $t_P=s_P/\rho_-$ and $\delta_\rho=1/\rho_--1/\rho(B)$.
Using $\|R_0\|^2\le s_P-1$ in \eqref{eq:angular-square}, we obtain
\begin{align*}
t_P(b-t_P)+\|R_1\|^2&\le b(b-t_P)+\|R_1\|^2\le\frac{11(19H/500)^2+(11/10)\|R_0\|^2\|R_1\|^2}{1-t_P+\|R_0\|^2}\\
 &\le\frac{67}{1000}t_P x^2+\frac{11(s_P-1)}{10(1-t_P)}\|R_1\|^2 .
\end{align*}
The last inequality uses $0.3938<t_P<0.3981$. Consequently
\begin{equation}\label{eq:angular-gain}
 t_P-b\ge w\|R_1\|^2-\tfrac{67}{1000}x^2
 \qquad\left(w\le\frac{1-\tfrac{11}{10}(s_P-1)/(1-t_P)}{t_P}\right).
\end{equation}
We can take $w=5/2$ since Proposition~\ref{prop:quad-universal} gives
$s_P-1<2\delta_\rho<0.00374$ and $t_P<0.39724$.
If $\rho_-\ge2.537$, then
$s_P-1<0.00054$ and $t_P<0.39438$, so we can take $w=2.532$.

\smhead{The same correction in the two modes}
Let $Z$ be real with mean zero on every centered circle and
$Z_*=\mathcal U Z=e^{i\theta}Z$ as in Section~\ref{sec:circle-plane}.
Then $Z\perp\phi_0$, $Z_*\perp\phi_1$ and the two corrections have the same
mass. Here we estimate the residuals separately. In
Section~\ref{sec:reciprocal-proofs} we retain their mixed terms.

\begin{lemma}\label{lem:same-mass}
Put $r=1/\rho_-$ and let $w$ satisfy \eqref{eq:angular-gain}.
For $0\le\vartheta\le1$, $t_P<\alpha<1$ and $\lambda>0$,
put $Y=\phi_1+\lambda Z_*$. Then
\begin{equation}\label{eq:same-mass}
\begin{aligned}
 r-b\ \ge{}&
 \vartheta\big(w\|R_1\|^2-0.067x^2\big)
 -r\left(\|R_0\|^2+\frac{\alpha}{1-\alpha}\|R_0-Z\|^2\right)\\
 &+\left((1-\vartheta)\lambda^2-\frac{r\alpha}{\alpha-t_P}\right)
           \langle SZ,Z\rangle\\
 &+(1-\vartheta)\left(2\lambda\Re\langle R_1,Z_*\rangle
  -\lambda^2t_P\|Z_*\|^2-\frac{|\langle(S-t_P)\phi_0,Y\rangle|^2}{1-t_P}\right).
\end{aligned}
\end{equation}
\end{lemma}
\begin{proof}
Write $r-b=(t_P-b)-r(s_P-1)$. To bound $t_P-b$ we combine
\eqref{eq:angular-gain} with weight $\vartheta$ and \eqref{eq:angular-compression} at $Y$
with weight $1-\vartheta$. For $s_P-1$ we use the second inequality
of Lemma~\ref{lem:resolve} with $m=1$ and the upper bound $t_P$ for
the second eigenvalue. The identity
$2\Re\langle R_0,Z\rangle-\|Z\|^2=\|R_0\|^2-\|R_0-Z\|^2$
and $\langle SZ_*,Z_*\rangle=\langle SZ,Z\rangle$ give the result.
\end{proof}

\smallskip\noindent\emph{An estimate for each pair of frequencies.}
We retain part of the square omitted in the proof of
Lemma~\ref{lem:quad-variance}. At frequency $j$ the products $b_k\bar b_{k-j}$
with $k>j$ may cancel part of the term linear in $b_j$. Projecting
onto this linear term gives the coefficients
\[
 G_{jk}=\frac{J_{g_0}(j;j+2,2k-j+2)}
                   {\sqrt{\mathcal J_jD_{k-j}D_k}} .
\]
\begin{lemma}[Projection at each pair of frequencies]\label{lem:plus-residual}
Under the hypotheses of Proposition~\ref{prop:betterE} we have
\begin{equation}\label{eq:plus-residual}
 \begin{aligned}
 \delta_\rho\ge{}&\sum_{j=1}^\infty \left(r_j-\frac1{\rho(B)}-z_j\right)x_j-c_* x^2\\
 &+\sum_{j=2}^\infty \sigma_j
 \left(\sqrt{(1-x)v_j x_j}
 -\sqrt2\sum_{k=j+1}^\infty G_{jk}\sqrt{x_{k-j}x_k}\right)_+^2 ,
 \end{aligned}
\end{equation}
where $c_*=3/5$ and $\sigma_j=9/5$. If $\rho_-\ge2.537$ we may take
$\sigma_j=\widehat\sigma_j=2.13-j^{-2}$ for all $j\ge2$.
\end{lemma}
\begin{proof}
\smhead{The choice of $Z$}
As in the proof of Lemma~\ref{lem:quad-variance}, we identify each pair
of loads with its energy representatives at frequencies $\pm j$.
Write $Y_{mj}$ for the $j$th pair in $\mathcal Y_m$ and set
$D=Y_{0j}-Y_{1j}$ on this pair. The two members of $Y_{mj}$ are
conjugate. In \eqref{eq:same-mass} take
\[
 Z=\sum_{j\ge2}Y_{1j},\qquad
 \vartheta=\tfrac23,\quad \alpha=\tfrac12,\quad\lambda=\tfrac52 .
\]
This sum converges in energy by \eqref{eq:shift-factor}.
Since the shift changes only the angular exponent of each test,
\[
 \langle R_1,Z_*\rangle=\sum_{j\ge2}\|Y_{1j}\|^2,\qquad
 \|Z_*\|^2\le\sum_{j\ge2}(1+j^{-2})\|Y_{1j}\|^2 .
\]
Pairing the two signs in the energy as in Section~\ref{sec:comparison}
gives the second inequality. Omitting $j=1$ ensures that
$Z_*\perp\phi_0$. By \eqref{eq:ground-compression},
\[
 |\langle(S-t_P)\phi_0,Y\rangle|^2
 \le6(0.037x)^2+\tfrac65\lambda^2(s_P-1)\|Z_*\|^2.
\]
We have $r<0.396$, $t_P<0.39724$, and
$25/12-r/(1-2t_P)>0$. Dropping this positive multiple of
$\langle SZ,Z\rangle$ in \eqref{eq:same-mass} and putting
$t'=t_P+6(s_P-1)/(5(1-t_P))$, we obtain
\begin{align*}
 r-b\ge{}&
 \frac{2w}3\|R_1\|^2-r\big(\|R_0\|^2+\|R_0-Z\|^2\big)-\frac{x^2}{20}\\
 &+\sum_{j\ge2}\left(\frac53-\frac{25}{12}t'(1+j^{-2})\right)\|Y_{1j}\|^2 .
\end{align*}

\smhead{Keeping the square at each pair}
By \eqref{eq:shift-factor}, the contribution at $j\ge2$ is at least
\[
 \begin{aligned}
 &B_j\|Y_{1j}\|^2-2r\Re\langle Y_{1j},D\rangle-2r\|D\|^2\\
 &\qquad=B_j\|Y_{0j}-\eta_jD\|^2-(2r+r^2/B_j)\|D\|^2,\\
 &B_j=\frac{2w}3\gamma_j+\frac53-\frac{25}{12}t'(1+j^{-2})-r,
 \qquad \eta_j=1+r/B_j .
 \end{aligned}
\]
Here $1-\gamma_j<0.067/j^2$. For $w=5/2$ we have $t'<0.405$,
so $B_j>2.09-1/j^2\ge1.84$. If $\rho_-\ge2.537$ take
$w=2.532$. Then $t'<0.396$ and $B_j>2.13-1/j^2$.
In particular $1<\eta_j<1.22$ and $2r+r^2/B_j<22/25$.

At the original frequencies and at $j=1$ the correction $Z$
vanishes. By the square identity in Lemma~\ref{lem:quad-variance}
the respective losses are bounded above by
\[
 \frac{(5/3)\,2r}{5/3-2r}\left(\frac x4\right)^2<\frac{x^2}{10},
 \qquad
 \frac{1.55\cdot2r}{1.55-2r}\|D\|^2\le\frac53\|D\|^2 ,
\]
since $(2w/3)\gamma_1>1.55$. Write $D=D_{\rm lin}+D_{\rm rem}$
on each pair. Cauchy's inequality gives
\[
 \begin{aligned}
 \tfrac{22}{25}\|D\|^2&\le\|D_{\rm lin}\|^2+\tfrac{22}3\|D_{\rm rem}\|^2,\\
 \tfrac53\|D\|^2&\le2.16\|D_{\rm lin}\|^2+\tfrac{22}3\|D_{\rm rem}\|^2 .
 \end{aligned}
\]
Since $\|D_{\rm lin}\|^2=(1-x)z_jx_j$, the total loss in excess of
$\sum_j z_jx_j$ is at most
\[
 \left(\tfrac1{20}+\tfrac1{10}
   +1.16\cdot0.0563\cdot\tfrac{11}4+\tfrac{22}3\cdot\tfrac9{256}\right)x^2
 <0.60x^2
\]
by $x_1\le11x^2/4$ and the bound on the remainder in
Lemma~\ref{lem:quad-variance}. Adding $b-1/\rho(B)$ gives
the first line of \eqref{eq:plus-residual}.

For $j\ge2$ with $b_j\ne0$ we project each member of the pair
onto the linear term of $Y_{0j}$. The projection of the linear
part of $Y_{0j}-\eta_jD$ has squared norm
\[
 \frac{2|b_j|^2\mathcal J_j}{A(F)^2}
 \left(1-\eta_j\frac{\mathcal W_j}{\mathcal J_j}\right)^2
 \ge (1-x)v_jx_j .
\]
Here we apply the tangent inequality preceding \eqref{eq:radial-weights}
with $u=u_j$ and use $2\eta_j<2.44$.
The remaining terms have radial profile $g_0-\eta_j(g_0-g_1)$,
of absolute value at most $g_0$ since $0\le g_1\le g_0$. By positivity
of the Green kernel, the projection of the term in $b_k\bar b_{k-j}$
has norm at most $\sqrt2 G_{jk}\sqrt{x_{k-j}x_k}$ for the pair. The reverse triangle
inequality gives \eqref{eq:plus-residual}. For $b_j=0$ the bound is immediate.
By Lemma~\ref{lem:plus-radial} below, $G_{jk}$ is bounded uniformly in $k$
for fixed $j$. Thus the inner sums converge by Cauchy--Schwarz.
In the outer sum we may first retain finitely many nonnegative
squares and then pass to the limit.
\end{proof}

\begin{lemma}\label{lem:plus-radial}
For all integers $k>j\ge2$,
\begin{equation}\label{eq:plus-G}
 G_{jk}^2\le g_{jk}:=\frac{j+9/2}{5}
 \left(1-\frac{(j+1)^2}{(k+5/2)^2}\right)^3 .
\end{equation}
\end{lemma}
\begin{proof}
Put $p=j+1$, $q=k+1$, $s=q-p+1$. Thus $p\ge3$ and $s\ge2$.
To estimate the projection we divide one radial factor by its
boundary value. For $g=g_0$ put
\[
 W_p(t)=\int_0^\infty e^{-2pv}g(t+v)\,dv,\qquad w_p=W_p(0).
\]
The radial isometry gives
\begin{equation}\label{eq:two-fold-J}
 J_g(j;j+2,2k-j+2)=2\int_0^\infty e^{-2(q+1)t} W_p(t)W_q(t)\,dt .
\end{equation}
The same formula with $q=p$ gives $\mathcal J_j$.
We have
\[
 W_p'(0)=2p w_p,\qquad W_p''(t)=-a_0e^{-2t}W_{p+1}(t),\qquad
 \left(\frac{p}{p+1}\right)^2\le\frac{w_{p+1}}{w_p}\le\frac p{p+1}.
\]
The last bounds follow by scaling since $g(t)$ increases and
$g(t)/t$ decreases.

\smhead{A lower bound for the denominator}
In the variable $z=1-e^{-2t}$ the Taylor coefficients of $W_p(t)$
are nonnegative. Indeed the argument in \eqref{eq:disk-boundary}
for $g(t+v)$ is $1-e^{-2v}+ze^{-2v}$. The first three coefficients give
\[
 \frac{W_p(t)}{w_p}\ge1+pz+
 \left(\frac p2-\frac{a_0w_{p+1}}{8w_p}\right)z^2
 \ge1+pz+\tfrac5{16}p z^2 .
\]
Keeping terms up to $z^3$ in the square, we find
\begin{align*}
 \frac{\mathcal J_j}{w_p^2}
 &\ge\int_0^1(1-z)^p\big(1+2pz+(p^2+5p/8)z^2+5p^2z^3/8\big)\,dz\\
 &=\frac{5}{p+7/2}+\frac{7p^2+5p-72}{(p+2)(p+3)(p+4)(2p+7)}
 >\frac{5}{p+7/2}.
\end{align*}

\smhead{An affine bound for the numerator}
Since $g'(v)=a_0\int_v^\infty e^{-2u}g(u)\,du$,
we have $g'(t+v)\ge e^{-2t}g'(v)$. Consequently
\[
 W_{p+1}(t)\ge w_{p+1}\big(1+(p+1)(1-e^{-2t})\big).
\]
Integrating the equation for $W_p''$ twice and using
$a_0w_{p+1}/(4w_p)>4/5$, $p+1\ge4$, we obtain
\[
 \frac{W_p(t)}{w_p}
 \le 1+2pt-\tfrac45(5R_2(t)-R_4(t)),\qquad
 R_i(t)=it-1+e^{-it}.
\]
In \eqref{eq:two-fold-J} we use this bound for the first factor.
To estimate $W_q$ we replace $g(t)$ by
\[
 \tfrac12(z+z^2/2+0.103z^3)=\sum_{i=0}^3 h_i e^{-2it},
\]
an upper bound by \eqref{eq:disk-polynomial-enclosures}.
The result, after division by $w_p$, is at most
\begin{equation}\label{eq:projection-affine}
 A+pB=\sum_{i=0}^3\frac{h_i}{2(q+i)}
 \left(\frac{21}{5(q+i+1)}+\frac{p-12/5}{(q+i+1)^2}
      -\frac4{q+i+2}+\frac4{5(q+i+3)}\right).
\end{equation}
Here $B>0$ by its integral representation.

\smhead{Reduction to $p=3$}
Put $K_p=1-p^2/(q+3/2)^2$.
We use two scalar inequalities for $q\ge4$,
\begin{equation}\label{eq:mixed-q}
 2qB<3A,\qquad
 2q^2(A+3B)<\frac{q+5}{q^2+2q+7}<2q^2\sqrt{L_q L_{q-2}K_3^3}.
\end{equation}
The first inequality implies that $(A+pB)/(q+p+3/2)^{3/2}$ decreases for
$p\ge3$, whereas
\[
 \frac{L_sK_p^3}{(q+p+3/2)^3}
 =\frac{(s+1/2)^3L_s}{(q+3/2)^6}
\]
increases with $p$. In fact $(s+1/2)^3L_s$ decreases with $s\ge2$,
since its derivative has the sign of
$-(4s^3-12s^2-7s+40)<0$. We may therefore use the second comparison in
\eqref{eq:mixed-q} at the initial value of the parameter to deduce $(A+pB)^2\le L_qL_sK_p^3$.
Together with \eqref{eq:disk-mass-uniform} and the lower bound for
$\mathcal J_j$, this proves \eqref{eq:plus-G}.

It remains to prove \eqref{eq:mixed-q}.

\begin{numlemma}[Three positive polynomials]
In powers of $q-4$ the three polynomials
\[
 \begin{gathered}
 2500q(q+1)_4^2(q+5)(q+6)(3A-2qB),\\
 2500(q+1)_4^2(q+5)(q+6)
 \big[q+5-2q^2(q^2+2q+7)(A+3B)\big],\\
 (q-2)^2(2q+3)^6\Delta_q\Delta_{q-2}
 \big[4q^4 L_qL_{q-2}K_3^3(q^2+2q+7)^2-(q+5)^2\big]
 \end{gathered}
\]
have degrees $7,9,12$ and least coefficients $4375,3410,512$,
respectively.
\end{numlemma}
\begin{proof}[Proof of the numerical lemma]
Substitute \eqref{eq:projection-affine} and \eqref{eq:disk-mass-uniform}
and cancel the denominators. On expanding each power about four
by the binomial formula, we find that the least coefficient in
each polynomial is the leading coefficient.
\end{proof}
For $q\ge4$ the factors used to clear the denominators are
positive. The first two polynomials thus give the first two
inequalities in \eqref{eq:mixed-q}. Taking positive square roots
in the third comparison gives the last inequality.
\end{proof}

\smallskip\noindent\emph{Separating the frequencies.}
Since $\sum_{l\ge1}x_l=x$, Cauchy--Schwarz gives
\[
 \left(\sum_{k=j+1}^\infty G_{jk}\sqrt{x_{k-j}x_k}\right)^2
 \le x\sum_{k=j+1}^\infty g_{jk}x_k .
\]
To retain a fraction $0<\tau<1$ of the first square, we set $t=1/(1-\tau)$ in
\eqref{eq:radial-square} and obtain
$(u-v)_+^2\ge\tau u^2-\tau v^2/(1-\tau)$. This also holds for $\tau=0$.
Take any finitely supported weights $q_j\ge0$ with $q_1=0$.
Put $C_j=C(q_j,\sigma_j)$, with $C$ as in \eqref{eq:radial-sharp}.
Choosing $\tau=C_j/\sigma_j$ in the last bound gives
$2\sigma_j\tau/(1-\tau)=5q_j$. Thus \eqref{eq:plus-residual}
implies
\begin{equation}\label{eq:all-frequencies}
 \delta_\rho+c_*x^2\ge\sum_{k=1}^\infty x_k\left[
 1-\frac1{\rho(B)}-\ell_k+(1-x)C_kv_k
 -5x\sum_{j=2}^{k-1}q_jg_{jk}
 \right],
\end{equation}
where $C_1v_1$ is taken to be zero.
This gives a bound independent of $n$. For every
$\rho_-\ge518/205$ we have
\begin{equation}\label{eq:one-parabola}
 \delta_\rho>\underline\delta(x):=\tfrac{11}{20}x-24x^2 .
\end{equation}
Indeed take $\sigma_j=9/5$ and $q_j=\psi(j)$ in
\eqref{eq:all-frequencies}. Since $x<0.01$, we have by
\eqref{eq:project-parabola} for $k\ge2$,
\[
 1-1/\rho(B)-\ell_k+(1-x)C_k v_k>0.606-0.056=0.55 .
\]
Since $5g_{jk}\le j+9/2$ and
$\sum_{j=2}^8\psi(j)(j+9/2)=21.56$, we can use
\eqref{eq:quad-linear} at $k=1$ to obtain
\[
 \delta_\rho>0.55x-0.399x_1-(0.60+21.56)x^2 .
\]
Since $x_1\le11x^2/4$, this proves \eqref{eq:one-parabola}.
The function $\underline\delta$ is increasing on $[0,1/100]$.
\proofmark{Mass comparison for five to eight sides}{bb-coefficients}
\hypertarget{coeffmassproof}{}\begin{proof}[Proof of Proposition~\ref{prop:betterE}]\phantomsection\label{pf:coefficients}
Centering gives $K_0|b_1|\le2A(F)H\le2E$. For $b_2$ we use
the difference of the frequencies $1$ and $-1$, which is two.
Since $|F'|^2=2\Re F'-1+|F'-1|^2$, the compression of $S$ to the span of
$\phi_1,\overline{\phi_1}$ is bounded below by
\[
 \begin{pmatrix}(1-x)/\rho(B)&D^{(1)}_1 b_2/A(F)\\D^{(1)}_1\bar b_2/A(F)&(1-x)/\rho(B)\end{pmatrix}.
\]
For a unit eigenvector $Y$ of the larger eigenvalue, \eqref{eq:angular-compression} gives
\begin{align*}
 \frac{1-x}{\rho(B)}+\frac{D^{(1)}_1|b_2|}{A(F)}
 &\le\langle SY,Y\rangle
 \le t_P+\frac{|\langle S\phi_0,Y\rangle|^2}{1-t_P}\\
 &\le t_P+\frac{2|\langle S\phi_0,\phi_1\rangle|^2}{1-t_P}
 \le t_P+\tfrac4{625}x^2 .
\end{align*}
By Proposition~\ref{prop:quad-universal} and $A(F)=1/a_0+E$,
\begin{align*}
 D^{(1)}_1|b_2|
 &\le A(F)\left(\frac{s_P}{\rho_-}-\frac{1-x}{\rho(B)}+\tfrac4{625}x^2\right)\\
 &\le \frac{1+2/\rho_-}{a_0}\delta_\rho+
 \left(\frac{3/5+2\delta_\rho}{\rho_-}+\frac4{625}x\right)E .
\end{align*}
This proves \eqref{eq:quad-split} since $D^{(1)}_1=1/(3a_1)$,
$\delta_\rho<187/10^5$ and $x<1/100$.

For $5\le n\le8$ take the value in \eqref{eq:regular-thresholds} for $\rho_-$.
By \eqref{eq:one-parabola}, \eqref{eq:disk-first} and \eqref{eq:plus-mass-list},
\[
 \underline\delta\left(\frac{E}{1/a_0+E}\right)
 \le\delta_\rho<\underline\delta\left(\frac{E_{\max}}{1/a_0+E_{\max}}\right).
\]
For the strict inequality we use the following componentwise
bounds in increasing order of $n$,
\[
 \begin{aligned}
 10^6\delta_\rho &<(1856,736,342.4,177.9),\\
 10^6\underline\delta\left(\frac{E_{\max}}{1/a_0+E_{\max}}\right)
 &>(1893,766,351,178).
 \end{aligned}
\]
In the first row we use $1/\rho_--5.78318/14.68198$. In the second we substitute
$5.78318$ for $a_0$. Both arguments lie in $[0,1/100]$, so monotonicity
gives $E<E_{\max}$.
If $P$ has at most $n$ convex vertices, \eqref{eq:count-mass} at $\beta=1$ and
$\zeta(5)>33/32$ give $E>33((n+1)^2-6)/(16n^2(n+1)^5)$.
Using this lower bound in Proposition~\ref{prop:quad-universal} yields
\[
 s_P-1<2\delta_\rho-\frac25\frac{E}{1/a_0+E}
 <2\delta_\rho-\frac25\left(1+\frac{16n^2(n+1)^5}{33a_0((n+1)^2-6)}\right)^{-1}
 <s_*-1. \qedhere
\]
\end{proof}

For Proposition~\ref{prop:betterElarge} take
$\rho_-=\rho(R_n)-\varepsilon$, $0\le\varepsilon\le\epsilon_n$.
Put
\[
 e_n=2.08-\frac{5.22}{n},\qquad
 Q_n=15.75-\frac{49.5}{n}+q_n,\qquad
 q_n=\frac{(n^7\varepsilon-6)_+}{36}.
\]
In estimating the regular mass and the error from replacing
the regular modes by the disk modes, we need a separate
calculation only for the first pair of shifted frequencies.

\begin{lemma}[The regular correction]\label{lem:regular-correction}
For $n\ge9$ and $e_n,Q_n$ as above,
\begin{equation}\label{eq:one-mass-envelope}
 n^5 E_*<e_n,\qquad
 n^7\big[\delta_\rho/a_0-(1-1/\rho(B))E_*\big]<Q_n .
\end{equation}
\end{lemma}
\begin{proof}
Put $h=1/n$. The first inequality follows from Lemma~\ref{lem:diskfixed}
since $2\zeta(5)-31h/6<2.074-31h/6\le e_n$. Recall that
$E_*=\sum_{j\ge1} c_j^2 D_{nj}$ with $c_j=(2h)_j/j!$.

We first separate the change in the lower bound for the ratio. Set
$\delta_* = 1/\rho(R_n)-1/\rho(B)>0$ by
Proposition~\ref{prop:quad-universal}. By \eqref{eq:regular-deficit},
$a_0\rho_-\rho(R_n)>36$, so
\[
 0\le\frac{n^7}{a_0}(\delta_\rho-\delta_*)
 =\frac{n^7\varepsilon}{a_0\rho_-\rho(R_n)}
 \le q_n+\min\left\{\frac{n^2}{36000},\frac16\right\}
 \le q_n+0.225-2h .
\]
For the last inequality we use $1/6$ up to $h=1/36$. On
$[1/36,1/9]$ we compare the convex function $1/(36000h^2)$
with $0.225-2h$ at the endpoints. Since $\mu_0\ge1/a_0$, it remains to estimate
\begin{align*}
 \frac{\delta_*}{a_0}
 &\le\mu_1-\frac{\mu_0}{\rho(B)}\\
 &=\left(1-\frac1{\rho(B)}\right)E_*+(\mu_1-A_1(F_*))
 -\frac{\mu_0-A(F_*)}{\rho(B)}-\sum_{j=1}^\infty c_j^2(D_{nj}-D_{nj}^{(1)}).
\end{align*}
The differences are positive by Lemma~\ref{lem:disk-center-analytic}.
We estimate $\mu_1-A_1(F_*)$ by \eqref{eq:plus-mu}.
For the term to be subtracted, Lemma~\ref{lem:weighted-gap} applied
to $T_{R_n}$ and $\phi_0$ gives
\[
 \mu_0-A(F_*)\ge\|(T_{R_n}-A(F_*))\phi_0\|^2/A(F_*).
\]

\smhead{Reduction to the first pair of frequencies}
Put
\[
 b_\pm=3\pm1,\qquad
 d_\pm(n)=\left(\frac1{14.69}-\frac1{(n+b_\pm)^2}\right)^{-1}.
\]
By \eqref{eq:radial-comparison} and Lemma~\ref{lem:resolve}, the multiplier
of the squared residual at $1\pm nj$ in \eqref{eq:plus-mu} is bounded
by $d_\pm(n)<17$ for every $j\ge1$. At frequency one it is less than
$26$. For the ground state Lemma~\ref{lem:diskfixed} gives
\[
 \frac1{\rho(B)A(F_*)}
 >\frac{5.78318/14.68198}{1/5.78318+2.074/9^5}>2.27 .
\]
Recall the source at $1\pm nj$ preceding \eqref{eq:one-load-tail}.
For $j=1$ take first the term $l=0$ with coefficient $c_1=2h$.
In the corresponding expansion for the ground state, positivity
of the kernel gives a lower bound for the squared residual at $\pm n$
by retaining this term alone. For $M=n+2$, $k_\pm=n\pm1$, define
\begin{equation}\label{eq:finite-regular-mass}
 \begin{aligned}
 \mathcal A(n)=4n^5\bigg(&\sum_\pm d_\pm(n)J_{g_1^+}(k_\pm;M,M)
               -4.54J_{g_0^-}(n;M,M)\\
               &-D_n^-+D_n^{(1),+}\bigg).
 \end{aligned}
\end{equation}
By \eqref{eq:disk-polynomial-enclosures}, $\mathcal A(n)$
bounds the contribution of these terms to
$n^7[\delta_*/a_0-(1-1/\rho(B))E_*]$ from above.

For the second mode we estimate the terms $l\ge1$ at $j=0,1$.
We use $g_1(t)\le t$ and write $F=u+v$, $P=u+k$, $Q=v+k$.
By \eqref{eq:mass-load-kernel}, the dual inner product of
$\sqrt2\,t e^{-ut}$ and $\sqrt2\,t e^{-vt}$ at frequency $k$
equals
\[
 L(u,v;k)=\frac{2}{FPQ}
 \left(\frac2{F^2}+\frac1{PQ}+\frac1{PF}+\frac1{QF}\right).
\]
Set $M_j=nj+2$, $N_l=M_j+2nl$ and
\[
 s_l=j+l+2/9,\qquad p_l=s_1/s_l,\qquad
 w_l=\frac{c_l c_{j+l}}{c_1 c_{j+1}} .
\]
At $k=|1\pm nj|$ we have
\[
 L(M_j,N_l;k)\le p_l^3 L(M_j,N_1;k),\qquad
 L(N_l,N_l;k)\le p_l^5 L(N_1,N_1;k).
\]
Indeed $(M_j+N_1)/(M_j+N_l)$, $(N_1+k)/(N_l+k)$ and
$N_1/N_l$ are bounded by $p_l$. The powers in the two estimates
follow by counting these factors in $L$.

The mixed product and the norm admit a common bound,
\[
 \sum_{l\ge1}w_lp_l^{5/2}<S_j,\qquad (S_0,S_1)=(1.12,1.30).
\]
In fact $w_l/p_l^{3/2}$ decreases. For $l\ge2$ put $x=1/(j+l)$.
Then
\[
 \frac{w_l}{w_{l-1}}\le(1-7x/9)^2
 \le\left(\frac{1-7x/9}{1+2x/9}\right)^{3/2}
 =\left(\frac{p_l}{p_{l-1}}\right)^{3/2},
\]
since $(1-7x/9)(1+2x/9)^3\le1$ by the arithmetic--geometric
mean inequality. We sum through $l=3$ and apply the midpoint
bound to the remaining fourth powers. This gives the upper bound
\[
 1+w_2p_2^{5/2}
   +w_3p_3^{5/2}\left(1+\frac{s_3^4}{3(s_3+1/2)^3}\right)<S_j .
\]
Here it suffices to take $h=1/9$ in $w_2,w_3$. Upper bounds
for $10^3(\sqrt{p_2},\sqrt{p_3})$ are $(742,616)$ and $(831,726)$.

We drop the projection at frequency one and use the triangle
inequality for the norms at $1\pm n$. Since $c_1c_2=h^2(2+4h)$,
the additional contribution is at most
\begin{align*}
 \mathcal T(n)={}&26(4S_0)^2 n^3 L(2n+2,2n+2;1)\\
 &+n^4\sum_\pm d_\pm(n)(2+4h)S_1
 \big[4L(M,3n+2;k_\pm)\\
 &\hspace{45mm}{}+h(2+4h)S_1 L(3n+2,3n+2;k_\pm)\big].
\end{align*}

\smhead{One polynomial comparison}
We claim that
\begin{equation}\label{eq:mass-review}
 \mathcal A(n)+\mathcal T(n)<15.3-\frac{48.75}{n}.
\end{equation}
Multiply $15.3-48.75/n-\mathcal A(n)-\mathcal T(n)$ by
\[
 \begin{aligned}
 B(n)={}&n(n+1)(2n+1)^2(2n+3)^4(3n+2)^3(4n+1)^4(4n+3)^4\\
 &\cdot\prod_\pm\big((n+b_\pm)^2-14.69\big)
 \prod_{i=1}^{13}(n+i)\prod_{i=1}^7(n+i)
 \end{aligned}
\]
and denote the product by $P(n)$. For $\mathcal A$ the parity of the two
profiles determines the linear factors in \eqref{eq:short-radial-product}.
The factors for $\mathcal T$ follow from $M+(3n+2)=4(n+1)$ and the
denominators in $L$. We cancel each denominator against $B$
before expanding in powers of $y=n-9$. As in the proof of
\eqref{eq:disk-cross}, we obtain
\[
 \deg P=\deg B=43,\qquad
 \min_{0\le i\le43}\frac{[y^i]P(9+y)}{[y^i]B(9+y)}
 =\frac{P(9)}{B(9)}>\frac{189}{10^4} .
\]
Since all coefficients of $B(9+y)$ are positive,
\eqref{eq:coefficient-ratio} proves \eqref{eq:mass-review}.

\smhead{All the remaining pairs}
Let $j\ge2$, $p=nj$. We apply the preceding bound at $p$.
It remains to compare the multipliers $d_\pm(n)$ in the terms
$l=0$ with $d_\pm(p)$. Since
\[
 \sum_\pm(d_\pm(n)-d_\pm(p))<3.5,\qquad
 p^5 J_{g_1}(p\pm1;p+2,p+2)\le\tfrac5{16},
\]
the contribution for this pair, before including $l\ge1$, is
bounded above by
\[
 \frac{c_j^2}{4h^2j^5}\big(\mathcal A(p)+4\cdot3.5\cdot5/16\big)
 <\frac{c_j^2}{4h^2j^5}\left(20-\frac{48h}j\right).
\]
Here the first inequality for the multipliers uses
$d_\pm(p)>14.69$ and $n\ge9$. For the second bound use
$g_1(t)\le t$ in the differentiated kernel formula.
The sequence $\sqrt j\,c_j/(2h)$ decreases and is below
$0.87$ at $j=2$ and $0.79$ at $j=3$. Thus the sum is at most
\[
 \frac{(1+2h)^2}{128}\left(20-24h\right)
 +20(0.79)^2\left(3^{-6}+\frac1{5(7/2)^5}\right)<0.225 .
\]
The first term increases on $[0,1/9]$.

For each sign we multiply the norms of the sources by $n^{7/2}$.
The bounds preceding \eqref{eq:one-load-pairs} then give at most
$\sqrt5\cdot0.87/(2j^3)$ for $l=0$ and
$\sqrt5\cdot0.79h\,T_j$ for the sum over $l\ge1$, where
\[
 T_j=\sum_{l\ge1}\frac1{\sqrt l\,(j+2l)(j+l)^2}.
\]
We have $T_j\le T_2<0.046$ by summing through $l=4$ and
adding $\int_4^\infty s^{-7/2}\,ds/2$. Also
\[
 \sum_{j\ge2}T_j\le\frac12\sum_{l\ge1}\frac1{\sqrt l(l+1)^2}
 \le\frac18+\frac12\int_1^\infty\frac{ds}{\sqrt s(s+1)^2}
 =\frac{\pi-1}8<0.27 .
\]
For the first bound we replace $j+2l$ by $j+l$ and integrate
in $j$ from one to infinity. After squaring, the additional terms
for both signs contribute at most
\[
 170\cdot0.046 h\left(0.87\cdot0.79\cdot0.205
                       +(0.79)^2 h\cdot0.27\right)<1.25h ,
\]
since $\sum_{j\ge2} j^{-3}\le 2^{-3}+1/(2(5/2)^2)=0.205$.
Adding \eqref{eq:mass-review}, the two bounds for $j\ge2$
and the change of level gives
\[
 (15.3-48.75h)+0.225+1.25h+(q_n+0.225-2h)=Q_n .
\]
This proves \eqref{eq:one-mass-envelope}.
\end{proof}

\proofmark{Mass comparison for nine or more sides}{bb-compare}
For $n\ge9$ write $h=1/n$, $X=(12.1-21h)h^5$ and define
\[
 r=\frac{4n-5}{4n+5},\qquad \eta=\frac{r^{2n}}{1-r^{2n}},
 \qquad w_k=\frac{(k/2-\eta)^2r^{2k}}{\eta n^5D_k}.
\]
We interpolate between the two estimates in \eqref{eq:project-near}
by choosing the following weights near the first frequency of $F_*'$.
\begin{equation}\label{eq:one-window}
 \chi(u)=\left(1-\frac{(15u-16)^2}{36}\right)_+,\qquad
 q_j=1.2+2.7\chi(j/n),\qquad 2\le j<2n .
\end{equation}
Take $C_j=C(q_j,\widehat\sigma_j)$ on this range and put
$C_j=q_j=0$ elsewhere. Let
\[
 P_k=n^2X\left(1.9+5\sum_{j=2}^{k-1}q_j g_{jk}\right),\qquad
 P_\infty=\lim_{k\to\infty}P_k .
\]
\begin{lemma}[A common choice of frequency weights]\label{lem:common-weights}
Put $L=32/5$. For every $n\ge9$ the weights \eqref{eq:one-window} satisfy
\begin{equation}\label{eq:frequency-budget}
 P_\infty<L,\qquad
 12w_k+P_k+n^2\big(\ell_k-0.9992\,C_k v_k\big)<L
 \quad(k\ge2).
\end{equation}
\end{lemma}

\begin{proof}[Proof of Proposition~\ref{prop:betterElarge}]\phantomsection\label{pf:compare}
Take $\rho_-=\rho(R_n)-\varepsilon>2537/1000$ by \eqref{eq:regular-deficit},
and put $c=1-1/\rho(B)$, so $0.606<c<0.607$.
We first bound $y=\min\{x,X\}$. The bound will imply $y<X$.
By Proposition~\ref{prop:quad-universal} and \eqref{eq:one-mass-envelope},
\[
 x<5\delta_\rho<5\cdot5.78319\,h^5(0.607e_n+h^2 Q_n)
 <43h^5 .
\]
Here $h^2q_n\le1/36000$. In particular $x<0.0008$ and $x/X<5$.

\smhead{A bound on one circle}
By \eqref{eq:circle-budget} with $\beta=1$ we have
\[
 \sum_{k\ge1} w_kx_k\ge\frac{h^5}{A(F)}=a_0h^5(1-x).
\]
We apply Lemma~\ref{lem:common-weights} for $k\ge2$. The first
frequency and the quadratic error together contribute at most
\[
 0.60x^2+(\ell_1+12h^2w_1)x_1\le1.9x\sum_{k\ge2}x_k .
\]
Here $x_1\le11x^2/4$, $\ell_1<0.455$ and $w_1<0.025$, since
$D_1>0.037$ and $1/200<\eta<1/2$. For the bounds on the latter quantity,
the series for $\log((1+t)/(1-t))$ at $t=5/(4n)$ gives
\begin{equation}\label{eq:one-log-radius}
 0<-2n\log r-5\le \frac{4nt^3}{3(1-t^2)}
 =\frac{125}{3(16n^2-25)}<0.033 .
\end{equation}
Thus $e^{-5.033}<r^{2n}<e^{-5}$. Consequently \eqref{eq:all-frequencies} gives
\begin{align*}
 \delta_\rho
 &\ge cx+12h^2\sum_{k\ge1}w_kx_k\\
 &\quad-h^2\sum_{k\ge2}x_k
 \left[12w_k+\frac{x}{X}P_k+n^2\big(\ell_k-0.9992\,C_k v_k\big)\right].
\end{align*}
Since $P_k\le P_\infty$, \eqref{eq:frequency-budget} gives, with $L=32/5$,
\begin{equation}\label{eq:recur-lower}
 \begin{aligned}
 \delta_\rho
 &\ge(c-Lh^2)x+12a_0h^7(1-x)-Lh^2 x(x/X-1)_+\\
 &\ge(c-Lh^2)y+12a_0h^7(1-y).
 \end{aligned}
\end{equation}
For $x>X$ the difference between the two right sides is
$(x-X)(c-Lh^2(1+x/X)-12a_0h^7)>0$.

Put $E_y=y/(a_0(1-y))$. In passing from $y$ to $E_y$ we use
\[
 \alpha=L+1/100,\qquad \beta=12-3/1000,\qquad c_0=303/500 .
\]
Indeed $cn^2X<1/100$ and $12X<3/1000$ for $n\ge9$.
Since $y\le X$ and $c>c_0$, it follows that
\[
 \frac{\delta_\rho}{a_0}\ge (c-Lh^2)(1-y)E_y+12(1-y)h^7
   >(c-\alpha h^2)E_y+\beta h^7 .
\]
Subtracting \eqref{eq:one-mass-envelope} gives
\[
 (c-\alpha h^2)n^7(E_y-E_*)<Q_n+\alpha e_n-\beta .
\]
Since the right side is positive and $8(c_0-\alpha h^2)>25/6$, we obtain
\[
 \frac{n^7}8(E_y-E_*)<
 \frac{Q_n-q_n+\alpha e_n-\beta}{8(c_0-\alpha h^2)}
       +\frac6{25}q_n
 =U_n+\frac{(n^7\varepsilon-6)_+}{150}.
\]
In particular
\[
 y\le a_0 E_y<5.78319\,h^5
         \left(e_n+8U_nh^2+\frac8{150000}\right)<X .
\]
To verify the last inequality we multiply
$12.1-21h-5.78319(e_n+8U_nh^2+8/150000)$ by $80n(303n^2-3205)$.
The resulting cubic in $n-9$ has four positive coefficients.
Thus $x=y$ and $E=E_y$. Finally
$U_n<85429/24240<141/40$, so Lemma~\ref{lem:diskfixed} gives
\[
 n^5E<2\zeta(5)-\frac{31}{6n}+\frac{28.2}{n^2}
                    +\frac8{150}n^5\varepsilon<2.08 .
\]
For $\varepsilon\le\epsilon_n/n$ the last term is at most
$8/(150000n)$ and the bound is strictly less than $2\zeta(5)$.
\end{proof}

\begin{proof}[Proof of Lemma~\ref{lem:common-weights}]
\emph{Reduction to $k\le2n$.} By \eqref{eq:disk-mass-uniform},
\[
 w_k\le W_k:=\frac{k^2(k+1)^2r^{2k}}{2\eta n^5}
 \left(k+1+\frac{12}{2k+7}\right).
\]
Assume $P_\infty<L$. By \eqref{eq:projection-gain} the estimate for the
whole range $k\ge2n$ reduces to
\begin{equation}\label{eq:circle-tail}
 12W_{2n}+P_{2n}+\frac{8n^2}{(2n+1)^2}<L .
\end{equation}
Indeed put $m_k=k+5/2$. Then
$m_k^2(12W_k+8n^2/(k+1)^2)$ decreases for $k\ge2n$, since
$(1+1/k)^7 r^2<\exp(7/k-5/n)<1$.
The function $m_k^2(L-P_k)$ increases. Indeed, write
$L-P_k=(L-P_\infty)+(P_\infty-P_k)$. For
$2\le j<2n$, $z=(j+1)^2/m_k^2$, the expression
\[
 m_k^2\big[1-(1-z)^3\big]=(j+1)^2(3-3z+z^2)
\]
increases with $k$.

\smhead{The cost of all the weights}
Put $a=2/3$, $b=22/15$ and $d=1/9$. Thus $\chi$ in
\eqref{eq:one-window} is supported on $[a,b]$.
Since $C(q,\sigma)$ is increasing and concave in $q$ and $v_j>0$,
\eqref{eq:project-near} gives
\begin{equation}\label{eq:window-gain}
 n^2\big(0.9992\,C_kv_k-\ell_k\big)>
 \frac{1.05+3.67\chi(u)}{(u+5d/2)^2},\qquad
 u=k/n,\quad 4\le k<2n .
\end{equation}
Indeed $\chi(k/n)>0$ implies $k\ge7$.

We first estimate $P_\infty$. Put $G(v)=v^2/2+5hv$ and
$f(v)=(v+9h/2)\chi(v)$. By summation,
\[
 \frac{P_\infty}{(12.1-21h)h}
 =1.9h^2+1.2\big[G(2-h)-G(h)\big]+2.7h\sum_j f(jh).
\]
On $[a,b]$ we have $-f''<35$, and $f'$ jumps upwards at both
endpoints. Hence $f(v)+35v^2/2$ is convex. Consider the intervals
of length $h$ centered at $jh$ with $f(jh)>0$. There are fewer
than $1/h$ such intervals. Summing the midpoint inequalities gives
\[
 h\sum_j f(jh)
 \le\int_a^b f(v)\,dv+\frac{35h^2}{24}
 =\frac8{15}\left(\frac{16}{15}+\frac92h\right)+\frac{35h^2}{24}.
\]
Consequently
\[
 P_\infty\le(12.1-21h)h
 \left(\frac{492}{125}+\frac{402}{25}h-\frac{493}{80}h^2\right)
 <6.13
\]
by monotonicity up to $h=d$.

\smhead{Summation of the cubic weights}
It remains to treat $2\le k\le2n$. Put $u=k/n$,
$V_h=u+5h/2$, $V=V_d$ and
\[
 I_h(y)=\int_y^{V_h}(v+7h/2)(1-v^2/V_h^2)^3\,dv\qquad(0\le y\le V_h).
\]
For $a\le u\le2$ we have
\begin{equation}\label{eq:midpoint-cost}
 P_k\le(12.1-21h)h\left[
 (1.9+3.9\cdot\tfrac5{12})h^2+1.2 I_h(5h/2)
                  +2.7 I_h(a+5h/6)\right].
\end{equation}
We bound $q_j$ by $1.2+2.7\mathbf1_{\{j>an\}}$. The two sums have terms
$f(j+1)$ with $f(x)=(x+7/2)(1-x^2/m_k^2)^3$. On $[0,m_k]$, with $z=x/m_k$,
\[
 -m_k f''(x)=6(1-z^2)
 \left(z(3-7z^2)+\frac7{2m_k}(1-5z^2)\right)<10
\]
since $z(3-7z^2)\le2/\sqrt7$ and $m_k\ge9/2$.
Subtracting the tangent and integrating over the unit interval
centered at $j+1$ gives a lower bound $f(j+1)-10/(24m_k)$ for the integral.
Each sum contains fewer than $m_k$ terms. The left endpoints
are $5/2$ and at least $an+5/6$, since $j>2n/3$ implies
$j\ge2n/3+1/3$. Scaling by $h$ gives \eqref{eq:midpoint-cost}.
If $u<a$, increase $u$ to $a$ in the integral bound for the
first sum. The second sum is empty.

For $u\ge a$,
\begin{align*}
 I_h(5h/2)&\le V_h^2/8+8hV_h/5-10.5h^2,\\
 I_h(a+5h/6)&=\frac{V_h^2}8(1-z^2)^4+
       \frac{7hV_h}2\left(\frac{16}{35}-z+z^3-\frac{3z^5}5+\frac{z^7}7\right),
       \qquad z=\frac{a+5h/6}{V_h}.
\end{align*}
For the first bound we use $(1-t)^3\ge1-3t$ on the omitted interval.
This bounds the omitted integral from below by
$h^2(95/8-84h^2/V_h^2)>10.5h^2$ since $V_h/h\ge17/2$.
In the second formula $z$ decreases with $h$ for $u\le2$, so
the integral increases. The first bound combined with the term
$(1.9+3.9\cdot5/12)h^2$ in \eqref{eq:midpoint-cost} also increases,
as is seen by expanding $V_h=u+5h/2$. It follows that
\begin{align*}
 P_k&\le P(\max\{a,u\}),\\
 P(u)&=(12.1-21d)d\left[
 \tfrac{141}{40}d^2+1.2(V^2/8+8dV/5-10.5d^2)+2.7 I_d(a+5d/6)\right] .
\end{align*}

\smhead{The polynomial comparison}
By \eqref{eq:one-log-radius}, $1-r^{2n}<0.995$ and
$5<-2n\log r<5.033$. Using $e^{0.033}<1.04$ and convexity, we obtain
\[
 12W_k\le B(u)e^{5(1-u)},\quad
 B(u)=5.97u^2(u+d)^2\left(u+d+\frac{12d^2}{2u+7d}\right)
 (1+0.04(1-u)_+) .
\]
Here the algebraic factors with $h$ in place of $d$ increase
with $h$. For $0<u\le a$ the majorant increases with $u$, since
$2/u+2/(u+d)>5.04$ and $u+d+12d^2/(2u+7d)$ increases.
Put
\[
 T(u)=\sum_{i=0}^{11}\frac{(5u-5)^i}{i!}\le e^{5(u-1)} .
\]
By substitution,
\begin{align*}
 &T(5/9)>0,\qquad P(a)+B(5/9)/T(5/9)<6,\\
 &P(a)+B(a)/T(a)-1.05/(a+5d/2)^2<6.38,\qquad
 P(2)+B(2)/T(2)+2<L .
\end{align*}
For $u\le5/9$ the correction
$n^2(\ell_k-0.9992 C_kv_k)$ is negative by \eqref{eq:window-gain}
and the estimates at the two lowest frequencies. For $5/9<u\le a$
it is at most $-1.05/V^2$ since $k\ge6$. This proves \eqref{eq:frequency-budget}
up to $u=a$ and also gives \eqref{eq:circle-tail}.

For $a\le u<2$ apply \eqref{eq:window-gain}. Set
\[
 F(u)=(2u+7d)V^6\left[
 \left(L-P(u)+\frac{1.05+3.67\chi(u)}{V^2}\right)T(u)-B(u)\right].
\]
The polynomial has degree $20$ on each of $[a,1]$, $[1,b]$
and $[b,2]$, since $V^6 I_d(a+5d/6)$ has degree eight.

\begin{numlemma}[Bernstein coefficients for the frequency bound]
In \eqref{eq:bernstein-positive} the least coefficients of $F$ on
$[a,1]$, $[1,b]$ and $[b,2]$ are $b_0$, $b_3$ and $b_0$,
respectively. On these intervals, in the same order, we have
\[
 7\le1000b_0<8,\qquad
 551\le1000b_3<552,\qquad
 303740\le1000b_0<303741 .
\]
\end{numlemma}
\begin{proof}[Proof of the numerical lemma]
The two positive parts in the polynomial have fixed expressions
on each of the three intervals. Substituting these expressions,
we cancel the denominators and map each interval affinely onto
the unit interval. Expanding in powers of the new variable and
applying the binomial formula for the Bernstein coefficients
gives the three minima and their bounds.
\end{proof}
As $P(u)\le P(2)<2.85$, the positivity of $F$ implies $T(u)>0$.
Dividing by $T(u)$ proves \eqref{eq:frequency-budget} and completes
the proof.
\end{proof}

\section{Separation and projection estimates}\label{sec:separation}
\subsection{Gaps between prevertices}\label{sec:gaps}
\smhead{Bounds on the radial weight}
We first derive bounds for $G$ needed both in the proof of
Lemma~\ref{lem:pair-weight} and in the integral comparisons below. Write
$W(t)=t^2f(ht)$, with $W(t)=t^2$ at $h=0$ by continuity. Here
\[
 f(x)=e^{-2x}(g_0(x)/x)^2,\qquad
 g_0(x)/x=\int_0^1g_0'(sx)\,ds .
\]

Since $g_0$ is concave and $g_0(0)=0$, both $g_0(x)/x$ and $f(x)$ are
decreasing. For convexity, we differentiate the radial factor twice and
use $g_0''(x)=-a_0e^{-2x}g_0(x)$. As $s^2$ and $g_0'(sx)$ are monotone in
opposite directions, Chebyshev's integral inequality gives
\begin{align*}
 (g_0(x)/x)''
 &=a_0\int_0^1s^2e^{-2sx}\big(2g_0(sx)-g_0'(sx)\big)\,ds\\
 &\ge -a_0\int_0^1s^2g_0'(sx)\,ds
 \ge-\frac{a_0g_0(x)}{3x}.
\end{align*}
The cross term in the second derivative of $f$ is nonnegative,
so $f''\ge(4-2a_0/3)f>0$. Since $f(0)=1$ and $f'(0)=-2$, the
tangent at zero gives
\[
 1-2ht\le W(t)/t^2\le1,\qquad
 G(t)\ge4\int_0^t(t-s)s^2(1-2hs)\,ds
       =\tfrac13 t^4(1-\tfrac65ht).
\]
To compare $W$ at different radii, observe first that $g_0$ is positive
and concave on $(0,\infty)$, so $\log W$ is concave. For dilations we use
$g_0(x)\le x$ and
$g_0''(x)\ge-6x$. Hence
\begin{gather*}
 \max(0,1-3x^2)\le g_0'(x)\le\chi(x):=\frac{xg_0'(x)}{g_0(x)}\le1,\\
 x\chi'(x)=\chi(x)(1-\chi(x))-a_0x^2e^{-2x}
 \le\min(1/4,3x^2)\le\sqrt3\,x/2 .
\end{gather*}
Thus $t(\log W(t))'=2(\chi(ht)-ht)$ decreases with $ht$. Logarithmic
differentiation then shows that $W(yt)/W(t)$ increases with $ht$ for
$0<y<1$.

\begin{proof}[Proof of Lemma~\ref{lem:pair-weight}]
\smhead{The off-diagonal terms}
Since $\sinh(2hs)\ge 2hs$ and
$(\cosh(2s)-1)^{-1}=2e^{-2s}(1-e^{-2s})^{-2}$, we have
$d\mu\ge 2s e^{-2s}G(s)\,ds$. Combining $G\ge0$ with the tangent bound
and using $\tau(s)\ge s^2$ and $h\le1/9$, we obtain
\[
 L(C)\ge\int_0^\infty\frac{s^2}{s^2+C}\,d\nu(s),\qquad
 d\nu(s)=\frac23s^5 e^{-2s}(1-2s/15)_+\,ds .
\]
The first three moments satisfy
\[
 \int d\nu<\frac45,\qquad \int s\,d\nu\ge2,\qquad
 \int s^2\,d\nu<\frac{32}5 .
\]
Indeed, use $1-z\le(1-z)_+\le1-z+z^4/8$ for $z\ge0$ and
$\int_0^\infty s^k e^{-2s}\,ds=k!/2^{k+1}$. The upper bound
on the positive part follows by maximizing $(z-1)/z^4$ for $z\ge1$.
Cauchy's inequality now gives
\[
 L(C)\ge\frac{(\int s\,d\nu)^2}{\int(s^2+C)\,d\nu}
 \ge\frac5{8+C} .
\]

\smhead{The diagonal terms}
For any integer $m\ge1$, differentiation of the
geometric series gives
\begin{equation}\label{eq:four-tail}
 \eta(t)=2t\sum_{k=1}^m k e^{-2kt}+
 \big((m+1)e^{-2mt}-me^{-2(m+1)t}\big)\eta(t).
\end{equation}
For the diagonal terms we use the full series. By \eqref{eq:pair-form},
\[
 L(0)
 =\sum_{k=1}^\infty\frac{k}{2h}\int_0^\infty G(t)
 \big(e^{-2(k-h)t}-e^{-2(k+h)t}\big)\,dt .
\]
Since $G=4I^2W$, two integrations by parts against $e^{-2ut}$ replace $G$
by $W/u^2$. With $y=k/h$ and then $z=e^{-2ht}$, the $k$th summand becomes
\[
 \frac{y^6}{16k^5}\int_0^1 z^{y-1}(1-z)^2
 \left(\frac1{(y-1)^2}-\frac{z^2}{(y+1)^2}\right)
 \widetilde g_0(1-z)^2\,dz .
\]
The factor in parentheses is positive. By \eqref{eq:disk-polynomial-enclosures},
\[
 \widetilde g_0(v)^2\ge\sum_{l=0}^3 \beta_l v^l
 =1+v+\tfrac{217}{500}v^2+\tfrac{11}{100}v^3 \qquad(0\le v\le1).
\]
Using $\int_0^1z^{y-1}(1-z)^r\,dz=r!/\prod_{j=0}^r(y+j)$, we bound the
summand below by $\Phi(y)/k^5$, where
\[
 \Phi(y)=\frac{y^6}{16}\sum_{l=0}^3 \beta_l(l+2)!
 \left(\frac{1}{(y-1)^2\prod_{j=0}^{l+2}(y+j)}
       -\frac{1}{(y+1)^2\prod_{j=2}^{l+4}(y+j)}\right).
\]
We claim that $\Phi(y)>36/31-53/(20y)$ for $y\ge9$.
For $x=y-9\ge0$ put
\[
 P(x)=15500\,y(y^2-1)^2\prod_{j=2}^7(y+j)
 \left(\Phi(y)-\tfrac{36}{31}+\tfrac{53}{20y}\right).
\]
Expanding $P$, we find that all coefficients of degrees five through
eleven are positive, with least value $1375$. The first five coefficients
give
\[
\begin{aligned}
 10^{-10}P(x)&>700-480x-200x^2+120x^3+40x^4\\
 &=600\left(1-\tfrac25x-\tfrac14x^2\right)^2
       +100+4x^2+\tfrac52x^4.
\end{aligned}
\]
This proves the claim. Summing in $k$, we obtain
\[
 \frac{36}{31}\sum_{k=1}^\infty\frac1{k^5}
 -\frac{53h}{20}\sum_{k=1}^\infty\frac1{k^6}
 >\frac{301}{250}-\frac{27h}{10}=I_0 ,
\]
by retaining six terms of the first sum and bounding the second by
$1+2^{-6}+3^{-6}+1/(5\cdot3^5)$. This proves the lemma.
\end{proof}

Take the indices cyclically. Let $\delta_i$ be the positive
angle from $\xi_i$ to $\xi_{i+1}$ multiplied by $n$.

\begin{lemma}[Separation of successive prevertices]\label{lem:gap12}
For every $i$,
\begin{equation}\label{eq:gap12}
 n\ge9,\qquad nJ\le0.275\quad\Longrightarrow\quad \delta_i>\tfrac{33}{10}.
\end{equation}
\end{lemma}
\begin{proof}
Suppose that $\delta_i\le2c$, where $c=33/20$. Set
$x=nw_i$, $y=nw_{i+1}$ and $u=0.275$. We have
$C_{i,i+1}\le(\delta_i/2)^2$ and
$B_{i,i+1}\ge(\sin c/c)^2$ since $\sin v/v$ decreases on
$(0,\pi)$. Keeping both orders of the pair in \eqref{eq:pair-form},
we obtain by Lemma~\ref{lem:pair-weight}
\[
 \frac{nJ_{\rm pair}}{2xy}\ge
 \frac5{8+c^2}\left(1-\frac{c^2}6+\frac{c^4}{120}
                          -\frac{c^6}{5040}\right)^2
 >0.17>\frac{u I_0}{2I_0-u}.
\]
The last inequality follows from $I_0\ge0.904$. Adding the diagonal
estimate in \eqref{eq:pair-form} and using $J_{\rm first}\ge0$, we obtain
the contradiction
\begin{align*}
 0\ge nJ-u
 &>I_0\big((x-1)^2+(y-1)^2\big)+\frac{2uI_0xy}{2I_0-u}-u\\
 &=\frac{(I_0(x+y-2)+u)^2+I_0(I_0-u)(x-y)^2}{2I_0-u}\ge0 .
 \qedhere
\end{align*}
\end{proof}

For a competitor with $n^7\mathcal D_n(P)\le6$,
Proposition~\ref{thm:log12}, proved in Section~\ref{sec:distribution},
gives the bound on $nJ$ required in Lemma~\ref{lem:gap12}. This
separation allows us to bound the Poisson sum by a sum over a lattice.

\smallskip\noindent\emph{Lattice comparison.}
For $d>0$,
\begin{equation}\label{eq:phase32poisson}
\min_{1\le i\le n}\delta_i\ge2\pi/d\quad\Longrightarrow\quad
 h\sum_{i=1}^n \mathcal P_{hs}(\cos(\theta-\arg\xi_i))\le d\coth(ds/2).
\end{equation}
Expanding the Poisson kernel in a Fourier series, or equivalently summing the
translates of $2s/(s^2+x^2)$, we obtain
\[
 h\sum_{i=1}^n \mathcal P_{hs}(\cos(\theta-\arg\xi_i))=
 \sum_{i=1}^n\sum_{k\in\mathbb Z}\frac{2s}{s^2+n^2(\theta-\arg\xi_i+2\pi k)^2}.
\]
The numbers $n(\theta-\arg\xi_i+2\pi k)$ are at least $2\pi/d$ apart.
Choose two consecutive numbers whose closed interval contains zero. Move
them towards zero until their distance is $2\pi/d$. Then move the
remaining numbers towards zero to successive points of the same lattice.
Since $2s/(s^2+x^2)$ decreases with $|x|$, the sum can only increase. The
sum over the lattice is $d\mathcal P_{ds}(\cos\varphi)\le d\coth(ds/2)$,
where $\varphi$ gives the shift of the lattice.

\subsection{Orthogonality and the linear term}\label{sec:log-projections}

Proposition~\ref{prop:betterElarge} bounds $E-E_*$ from above. To deduce
the upper bound for $J$ needed for separation, we estimate the difference
between $n^5(E-E_*)/8$ and $J$.

Recall that $P_s=f_s-f_s^*$ and $e^{4h\Re f_s}=|F'(rz)|^2$.
The circular mean of $e^{4h\Re f_s^*}$ agrees with that for $R_n$ since $B_s$
preserves circular means. Hence
\[
 \frac{n^5}8(E-E_*)=\int_0^\infty W(s)
 \frac{\langle e^{4h\Re f_s}-e^{4h\Re f_s^*}\rangle}{4h^2}\,ds .
\]
Taylor's formula with integral remainder involves the weighted
average
\[
 \mathcal T=\int_0^1 2(1-t)e^{4h\Re(f_s^*+tP_s)}\,dt .
\]
The weight $2(1-t)$ has integral one and
$\int_0^1 2t(1-t)\,dt=1/3$. The tangent and chord inequalities
for the exponential give
\begin{equation}\label{eq:phase-jensen}
 \begin{aligned}
 e^{4h\Re f_s}-e^{4h\Re f_s^*}&=4he^{4h\Re f_s^*}(\Re P_s)+8h^2(\Re P_s)^2\mathcal T,\\
 e^{4h\Re(f_s+2f_s^*)/3}&\le\mathcal T\le\frac{e^{4h\Re f_s}+2e^{4h\Re f_s^*}}3 .
 \end{aligned}
\end{equation}
The analytic functions $P_s$, $P_s^2$, $f_s^2$ and $(f_s^*)^2$ vanish at
zero. Hence they have zero mean by the mean value property, and
\begin{align*}
 \langle \Re P_s\rangle&=0,\qquad 2\langle(\Re P_s)^2\rangle=\|P_s\|_2^2,\\
 \Delta_s&=2\langle (\Re f_s)^2-(\Re f_s^*)^2\rangle=4\langle (\Re f_s^*)(\Re P_s)\rangle+\|P_s\|_2^2 .
\end{align*}
Subtracting the constant and linear terms of the exponential at
$f_s^*$, we set
\[
 \mathcal L(s)=n^2\left\langle
    (e^{4h\Re f_s^*}-1-4h\Re f_s^*)P_s\right\rangle .
\]
Substitution gives the exact difference
\begin{equation}\label{eq:two-taylor}
 \frac{\langle e^{4h\Re f_s}-e^{4h\Re f_s^*}\rangle}{4h^2}-\Delta_s=h\Re\mathcal L+
                    2\langle(\Re P_s)^2(\mathcal T-1)\rangle .
\end{equation}
The first term is linear in $P_s$. In the second, the coefficient
$\mathcal T-1$ of the square may grow near $s=0$, that is, near the unit
circle. Write
Write
\[
 L_\gamma(s)=\max\{1,s^{-\gamma}\},\qquad
 \gamma\in\{0,5/8\},\qquad C_0=33/20,\quad C_{5/8}=5/2 .
\]
The following estimate holds uniformly for $n\ge9$. For $q=e^{-s}$ put
\begin{equation}\label{eq:beta16}
 \beta_f(s)=e^{-\min(s,4)/2},\qquad
 \beta(s)=\beta_f(s)+2\log(1+q),\qquad
 D_h(s)=\frac{1-e^{-4h\beta(s)/3}}h .
\end{equation}
We call a real measurable function $v$ admissible if
\begin{equation}\label{eq:v-admissible}
 |v|\le1,\qquad
 0.607v\ge\big(1-\tfrac{33}{25}(1-e^{-hs})^2\big)^2-0.395
 \quad(0<s<6),
\end{equation}
where the first condition is imposed for every $s>0$.

The same projection removes the linear term in both mass comparisons. For
the transported modes we must first retain the two lowest nonconstant
harmonics of the regular profiles. Put $z=\min(s,2)$ and
\begin{equation}\label{eq:angular-pair}
 \begin{aligned}
 p_1&=11+\tfrac{19}2z-\tfrac32 z^2,\qquad p_2=2+3z,\\
 P_\circ(s,\varphi)&=2p_1q\cos\varphi+2p_2q^2\cos(2\varphi),\\
 A(s,\varphi)&=|1-qe^{i\varphi}|^{-4h},\qquad
 \mathcal L_\circ(s)=\big\langle P_s(AP_\circ)(s,\phi)\big\rangle .
 \end{aligned}
\end{equation}
The two polynomials approximate the corresponding Fourier coefficients of
the difference of the squared profiles. We need only the error bound in
Lemma~\ref{lem:diag7}. Set $Y=(1-e^{-hs})^2$ and
\begin{equation}\label{eq:angular-cost}
 L(s)=\begin{cases}
 \big[((1-Y)^2-0.393)D_h+38h^2e^{-(1/2-h)s}(1-hD_h)\big]/0.607,
       &0<s<6,\\
 3/10,&s\ge6 .
 \end{cases}
\end{equation}
For $0\le\chi\le1$ write
$D_{h,\chi}=(1-\chi)D_h+\chi(L+h/0.607)$.

\begin{lemma}[The two errors in the mass]\label{lem:weighted-common}
Let $n\ge9$. For either choice of $\gamma$,
\begin{align}
 \int_0^\infty W L_\gamma^2\|P_s\|_2^2\,ds
     &\le C_\gamma J,\label{eq:sharp-phase-new}\\
 \int_0^\infty W|\mathcal L|\,ds
     &\le\tfrac{35}{16}J.\label{eq:lin12}
\end{align}
Moreover, for every admissible $v$ and $0\le\chi\le1$,
\begin{equation}\label{eq:joint-projection}
 \begin{aligned}
 &\int_0^\infty W\left(D_{h,\chi}\|P_s\|_2^2
       -v\Re\mathcal L-\frac{\chi h}{0.607}\Re\mathcal L_\circ\right)\,ds\\
 &\qquad\le(2.2+1.95\chi)J-(1.1+0.45\chi)J_{\rm first}.
 \end{aligned}
\end{equation}
\end{lemma}

For $\chi=0$, $v=1$ this gives the estimate for $J$ in
Proposition~\ref{thm:log12}. The choice $\chi=1$,
$0.607v=(d_1/d_0)^2-r_*$ gives the diagonal gain in
Lemma~\ref{lem:one-tangent}. To estimate the linear term we use
both projections of Lemma~\ref{lem:phaseexact}. Recall that
$N=z\partial_z/n$ and $N f_s=H_s$. The functions $B_s^j$ depend
on $s$, so we fix $s$ and differentiate with respect to $z$.

\smallskip\noindent\emph{Replacing a linear term by products of errors.}
Put $w=qB_s$. For a function $\Psi$ analytic in the disk with
$\Psi(0)=0$, set $T_\Psi(w)=(1-w)\Psi(w)/w$, with the value at
zero given by continuity. We claim that
\begin{equation}\label{eq:sharp-proj}
 \langle P_s,\Psi(w)\rangle
   =\langle P_s,T_\Psi(w)(NP_s-Z_s)\rangle .
\end{equation}
From $Nf_s=H_s$ and $Nf_s^*=Nw/(1-w)$ we obtain
$(1-w)(NP_s-Z_s)=w-Nw$. Multiplying by $\Psi(w)/w$ and taking the
inner product with $P_s$ eliminates the term containing $Nw$, since
\[
 \langle P_s,w^{j-1}Nw\rangle=j^{-1}\langle P_s,N(w^j)\rangle=0
 \qquad(j\ge1).
\]

Both $NP_s$ and $Z_s$ vanish for the regular configuration.
Thus \eqref{eq:sharp-proj} expresses the term linear in $P_s$ as a sum of
products of two errors. We can also change the coefficient
of $\|P_s\|_2^2$ by adding a multiple of
$g(w)=-\log(1-w)=f_s^*$ to $\Psi(w)$, since
\[
 2\Re\langle P_s,g(w)\rangle
 =\|P_s+g(w)\|_2^2-\|g(w)\|_2^2-\|P_s\|_2^2
 =\Delta_s-\|P_s\|_2^2 .
\]
The next lemma gives a single estimate for the linear combinations we
shall need.
Write $\Psi(w)=\sum_{j=1}^\infty \Psi_jw^j$. For real $d$
and $\tau>0$, put $R=d+\tau/2$ and $u=2R$.
We use the parameter $\tau$ in $2xy\le\tau x^2+y^2/\tau$.
For the two terms on the right of \eqref{eq:sharp-proj}, choose
real bounds $\ell,H$ such that
\[
 \ell\le\min_{|\zeta|\le q}\Re T_{\Psi+ug}(\zeta),\qquad
 H\ge\frac{1-q^2}{2\tau}\sum_{j=1}^\infty |\Psi_j+u/j|^2q^{2j-2}.
\]
These quantities may depend measurably on $s$. Successive integrations
relate $E_s$, $\|N^{1/2}P_s\|_2^2$ and $\Delta_s$, as in
\eqref{eq:phase-energy} and \eqref{eq:allreflex-log}. Reversing the order
of integration therefore combines their coefficients into a single
weight. For a constant $C$ write
\[
 Q_C=WH-2I(W\ell)+4I^2\big(W(R-C)\big).
\]

\begin{lemma}[Comparison of the two errors]\label{lem:projection-comparison}
For every $s>0$,
\[
 d\|P_s\|_2^2-\Re\langle P_s,\Psi(qB_s)\rangle
 \le H E_s+R\Delta_s-\ell\|N^{1/2}P_s\|_2^2 .
\]
Let $C_+,C_-$ be constants. Suppose all integrals converge absolutely and,
for every $z\ge0$,
\begin{equation}\label{eq:two-densities}
 \int_z^\infty Q_{C_+}(t)\eta(t)\,dt\le0,\qquad
 \int_z^\infty Q_{C_-}(t)t^2\eta(t)\,dt\le0 .
\end{equation}
Then the integral of the left side over $0<s<\infty$ against $W(s)\,ds$ is at most
$C_+(J-J_{\rm first})+C_-J_{\rm first}$.
\end{lemma}

\begin{proof}
Write $\mathcal K=T_{\Psi+ug}(qB_s)$. The function $\mathcal K NP_s$
is $N$ applied to the primitive of $\mathcal K P_s'$ vanishing at zero.
Thus the Dirichlet identity and \eqref{eq:model-identity} give
\begin{align*}
 \Re\langle P_s,\mathcal K NP_s\rangle
 &=\frac1{\pi n}\int_B |P_s'(z)|^2\Re\mathcal K(z)\,dA(z)
 \ge\ell\|N^{1/2}P_s\|_2^2,\\
 \|\mathcal K Z_s\|_2^2
 &=(1-q^2)E_s\sum_{j=1}^\infty |\Psi_j+u/j|^2q^{2j-2}
 \le2\tau HE_s .
\end{align*}
The second line follows from \eqref{eq:model-identity} applied to the
squared modulus of $(\Psi(q\,\cdot)+ug(q\,\cdot))/(q\,\cdot)$ and
Parseval's identity. Applying \eqref{eq:sharp-proj} to $\Psi+ug$ and
using Cauchy--Schwarz, we obtain
\begin{align*}
 \tfrac u2(\|P_s\|_2^2-\Delta_s)-\Re\langle P_s,\Psi(w)\rangle
 &=\Re\langle P_s,\mathcal K Z_s\rangle-\Re\langle P_s,\mathcal K NP_s\rangle\\
 &\le\|P_s\|_2\sqrt{2\tau HE_s}-\ell\|N^{1/2}P_s\|_2^2\\
 &\le\tfrac\tau2\|P_s\|_2^2+HE_s-\ell\|N^{1/2}P_s\|_2^2 .
\end{align*}
Since $u=2d+\tau$, this proves the first assertion.
For the second, we integrate against $W$. By \eqref{eq:phase-energy},
\eqref{eq:allreflex-log} and Fubini's theorem,
\[
 \int_0^\infty W(s)\big(R\Delta_s-\ell\|N^{1/2}P_s\|_2^2\big)\,ds
 =\int_0^\infty \big(4I^2(WR)-2I(W\ell)\big)(t)E_t\,dt .
\]
Hence the integral of the left side minus
$C_+(J-J_{\rm first})+C_-J_{\rm first}$ is at most
\[
 \int_0^\infty\!\left[Q_{C_+}(t)(E_{\rm diag}+E_{\rm pair})(t)
                         +Q_{C_-}(t)E_{\rm first}(t)\right]\,dt .
\]
Write $E_{\rm diag}+E_{\rm pair}=a\eta$ in the first term and
$E_{\rm first}=at^2\eta$ in the second. By
Lemma~\ref{lem:positiveexcess}, in either case $a$ is nonnegative and
nondecreasing. Thus each set $\{a>y\}$ is a tail interval, possibly
empty. With $f(t)=Q_{C_+}(t)\eta(t)$ or $f(t)=Q_{C_-}(t)t^2\eta(t)$,
respectively, Fubini's theorem gives
\[
 \int_0^\infty a(t)f(t)\,dt
 =\int_0^\infty\left(\int_{\{t\,:\,a(t)>y\}}f(t)\,dt\right)dy\le0
\]
by \eqref{eq:two-densities}. Tonelli's theorem gives the same identity with $|f|$
in place of $f$, and the integrals are finite by the absolute convergence
hypothesis.
\end{proof}

If $C_+=C_-=C$, it suffices to prove the first inequality
in \eqref{eq:two-densities}. Indeed, with
$K(z)=\int_z^\infty Q_C(t)\eta(t)\,dt$ the other integral is
\[
 z^2K(z)+2\int_z^\infty tK(t)\,dt
\]
by Fubini's theorem.

\proofmark{Proof of the projection estimates}{bb-weighted}
\begin{proof}[Proof of Lemma~\ref{lem:weighted-common}]\phantomsection\label{pf:weighted}
Each choice of $\Psi$ gives a projection estimate by
Lemma~\ref{lem:projection-comparison}. We prove the scalar inequalities
\eqref{eq:two-densities} for all three choices together in
Appendix~\ref{guide:B}.

\smallskip\noindent\emph{The square.}
Take $\Psi=0$, $d=L_\gamma^2$ and
\[
 \theta=\begin{cases}
  1/2,&s<1,\\ \theta_\gamma,&1\le s<4,\\3/10,&s\ge4,
 \end{cases}
 \quad (\theta_0,\theta_{5/8})=(3/5,2/3),\quad
 R=\frac d{1-\theta},\quad \tau=2\theta R .
\]
Then $u=2R$. Since all the nonconstant coefficients of
$T_g$ are negative, we have $\Re T_g(w)\ge T_g(q)$ for $|w|\le q$.
The comparison thus applies with
\begin{align*}
 \ell&=2Rb,\qquad b=(1-q)\sum_{j=1}^{10}\frac{q^{j-1}}j,\\
 H&=Rc/\theta,\qquad c=(1-q^2)\sum_{j=1}^{10}\frac{q^{2j-2}}{j^2}
                                     +q^{20}/121 .
\end{align*}
Indeed the last term bounds the geometric tail. Take
$C_+=C_-=C_\gamma$. This proves \eqref{eq:sharp-phase-new}
subject to the scalar inequalities.

\smallskip\noindent\emph{The linear term.}
To retain the sign of $\mathcal L$, we express it as an inner product
with a function of $qB_s$. Put
\[
 a=2h,\qquad (1-w)^{-a}=1+a\sum_{j=1}^\infty d_jw^j,\qquad
 d_j=\frac1j\prod_{l=1}^{j-1}(1+a/l),\qquad
 \mathcal C_j=\frac4a(d_j-1/j).
\]
The polynomials $d_j,\mathcal C_j$ in $a$ have nonnegative coefficients.
We multiply the series by its conjugate. On $|w|=q$ we have
$w^{l+j}\bar w^l=q^{2l}w^j$. In the average against $P_s$, the constant
and the positive powers of $w$ contribute zero since $P_s$ and $w$ are
analytic and vanish at zero. Thus
\begin{equation}\label{eq:proj-coef-series}
\begin{gathered}
 e^{4h\Re f_s^*}=|1-w|^{-2a},\qquad w=qB_s,\qquad
 \mathcal L=\Big\langle P_s,\sum_{j=1}^\infty V_jw^j\Big\rangle,\qquad
 \underline V_j\le V_j\le\bar V_j,\\
 \begin{aligned}
 V_j&=\mathcal C_j+4\sum_{l=1}^\infty d_l d_{l+j}q^{2l},\\
 \underline V_j&=\mathcal C_j+4\sum_{l=1}^{7}d_l d_{l+j}q^{2l},\qquad
 \bar V_j=\underline V_j+3q^{16}.
 \end{aligned}
\end{gathered}
\end{equation}
The same tail bound applies to the angular remainder. Since
$d_{l+1}/d_l=(l+a)/(l+1)$, we have
\[
 (l+1)d_l^2-(l+2)d_{l+1}^2
 =\left(1-2a+\frac{(1-a)(l+(l+2)a)}{(l+1)^2}\right)d_l^2 .
\]
Summing and using $a\le2/9$ gives
\begin{equation}\label{eq:eight-tail}
 \sum_{l=8}^\infty d_l d_{l+j}\le\sum_{l=8}^\infty d_l^2
 \le\frac{9d_8^2}{1-2a}<\frac34\qquad(j\ge0).
\end{equation}
For the last inequality it suffices to put $a=2/9$ in the product for $d_8$.

For $0<a\le2/9$ the three sequences $V_j,\underline V_j,\bar V_j$
decrease for $j\ge3$. Indeed $d_l\le e^al^{a-1}$, so $V_j\to0$ by
\eqref{eq:eight-tail} and dominated convergence. Moreover,
\[
 \frac{aj(j+1)}4(\mathcal C_{j+1}-\mathcal C_j)
 =1-(1-a)jd_j\le1-(1-a^2)(1+a/2)<0\qquad(j\ge3).
\]
The same expansion gives the coefficients for $\mathcal L_\circ$. Let
$t=q^2$, $c_0=1$, $c_i=2h d_i$ for $i\ge1$. The $j$th Fourier
coefficient of $A$ is $q^j a_j$ for $j\ge0$, where
\[
 a_j=\sum_{l\ge0} c_lc_{l+j}t^l .
\]
Multiplying by $P_\circ$ shifts the indices by one and two.
Consequently
\begin{equation}\label{eq:shifted-harmonics}
 \begin{aligned}
 \mathcal L_\circ&=\Big\langle P_s,\sum_{j\ge1} H_j^\circ w^j\Big\rangle,\\
 H_j^\circ&=p_1(a_{j-1}+ta_{j+1})
       +p_2\big(t^{(2-j)_+}a_{|j-2|}+t^2a_{j+2}\big).
 \end{aligned}
\end{equation}
These coefficients are nonnegative. Their monotonicity from $j=2$ on
follows from that of the binomial coefficients. For the first difference
we use
\[
 \sum_{l\ge1}c_l^2\le\frac{2c_1^2}{1-4h}\le\frac8{45},
 \qquad a_1\le c_1+\frac8{45}\le\frac25 ,
\]
by the same telescoping as in \eqref{eq:eight-tail}. Since
$3p_2\le p_1$, we have
$H_1^\circ-H_2^\circ\ge p_1(a_0-a_1)-p_2a_0\ge0$.
Write $\underline H_j^\circ,\bar H_j^\circ$ for the expressions
in \eqref{eq:shifted-harmonics} with $a_i$ replaced by
\[
 \underline a_i=\sum_{l=0}^7 c_lc_{l+i}t^l,\qquad
 \bar a_i=\underline a_i+3h^2t^8,
\]
respectively. These are lower and upper bounds by
\eqref{eq:eight-tail}.

We take $\Psi_j=vV_j+\kappa H_j^\circ$ with $|v|\le1$ and
$\kappa=\chi h/0.607$. For $u\ge0$ we may use
\begin{equation}\label{eq:projection-H}
 2\tau H=(1-q^2)\sum_{j=1}^7 \beta_j^2q^{2j-2}+\beta_8^2q^{14},
 \qquad \beta_j=\bar V_j+\kappa\bar H_j^\circ+u/j .
\end{equation}
Indeed $|\Psi_j+u/j|\le\beta_8$ for $j\ge8$.

First take $\chi=0$ and $|v|=1$ so that $-\Re(\bar v\mathcal L)=|\mathcal L|$.
Choose $d=-5/12$, $\tau=5/6$. Thus $u=R=0$.
The sequence $V_j-\mathcal C_j$ decreases and
\[
 \tfrac58 q^2\le 4(d_2-d_3)q^2
 \le (V_1-\mathcal C_1)-(V_2-\mathcal C_2)\le4q^2\sum_{l\ge1}(d_{l+1}-d_{l+2})=4d_2q^2 .
\]
Thus $5q^2/8\le (V_1-\mathcal C_1)-(V_2-\mathcal C_2)\le(22/9)q^2\le4-5q^2/8$.
Since $\mathcal C_2=2$, this gives $|V_2-V_1|\le2-5q^2/8$.
In $(1-w)\sum_{j\ge1}V_jw^{j-1}$, telescoping bounds the sum of the
moduli of the remaining terms from $V_j-\mathcal C_j$ by $q^2(V_2-\mathcal C_2)$. For $\mathcal C_j$
the increase from $j=2$ to $3$ contributes $2aq^2/3$, and the subsequent
differences contribute at most $q^3\mathcal C_3$ in modulus. Thus we may
take
\[
 -\ell=\bar V_1+q(2-5q^2/8)+q^2(2a/3+\bar V_2-2)+q^3\mathcal C_3 .
\]
Here $\mathcal C_3-\mathcal C_2=2a/3$.
For $C_+=C_-=3/2$ the integral of the left side of the projection
estimate is
$\int W(|\mathcal L|-\tfrac5{12}\|P_s\|_2^2)\,ds$.
Since $3/2+(5/12)(33/20)=35/16$, this gives \eqref{eq:lin12}.

\smallskip\noindent\emph{The sum with its sign.}
Let $v$ be admissible. The inequality in \eqref{eq:joint-projection}
is affine in $\chi$. For $\chi=0,1$ we take $d\ge D_{h,\chi}$ and
\[
 (C_+,C_-)=(2.2,1.1),\qquad (C_+,C_-)=(4.15,2.6),
\]
respectively. By \eqref{eq:proj-coef-series} and
\eqref{eq:shifted-harmonics}, the linear terms in
Lemma~\ref{lem:projection-comparison} and \eqref{eq:joint-projection}
agree. The choices of $d,\tau,\ell$
and the proof of \eqref{eq:two-densities} are given in
Appendix~\ref{guide:B}.

It remains to justify the changes of order of integration in
Lemma~\ref{lem:projection-comparison}.
At zero $E_s=O(s^{-1})$, $\Delta_s=O(1)$ and
$\|N^{1/2}P_s\|_2^2=O(1+|\log s|)$ by \eqref{eq:phase-energy}.
Also $\|P_s\|_2=O(1)$ by square summability of $1/j$.
In the last two estimates $V_j,H_j^\circ$ are bounded uniformly
in $s,j$ by \eqref{eq:eight-tail} and \eqref{eq:shifted-harmonics}.
Hence $\|\Psi(qB_s)\|_2=O(q/\sqrt{1-q^2})$. In all cases
$|R|+|\ell|+H=O(1+s^{-5/4})$. Since $W\le s^2$, the most singular product
$WHE_s$ is $O(s^{-1/4})$. The same bound holds for $|Q_C|(\eta+E_s)$ near
zero. At infinity the error functions decay exponentially, whereas the
primitives in $Q_C$ grow at most polynomially. This proves absolute
convergence.
\end{proof}

\section{Estimating the change of angle}\label{sec:phase-estimates}
\subsection{From the conformal mass to the logarithmic excess}\label{sec:distribution}
For the proof of Proposition~\ref{thm:log12} put
\begin{equation}\label{eq:log-YZ}
 Y_n=\frac{U_n}{n-11/10},\qquad Z_n=\frac{U_n}{n-11/5},
 \qquad X=nJ_{\rm first},\qquad t_*=\sqrt{X/Y_n}.
\end{equation}
The functions $Y_n,Z_n$ decrease with $n$ and
\[
 Y_9<0.237,\qquad Z_9<0.275,\qquad 1<U_n,\qquad nZ_n<18/5 .
\]
Indeed, on clearing the positive denominators in
$-Y_n',-Z_n',U_n-1,18/5-nZ_n$, we obtain polynomials in $n-9$ with
positive coefficients.

We shall show that positivity of the turns alone implies
\begin{equation}\label{eq:lower-preliminary}
 -\Re f_s\le\beta_f(s)+\tfrac14(t_*-1)_+
 \qquad(s>0).
\end{equation}
We first deduce the proposition from this estimate. Neither argument
requires separation of the prevertices.

\proofmark{Proof of Proposition 4.2}{logarithm-proof}
\begin{proof}[Proof of Proposition~\ref{thm:log12} assuming \eqref{eq:lower-preliminary}]\phantomsection\label{pf:log}
Proposition~\ref{prop:betterElarge} with
$\varepsilon=(\mathcal D_n(P))_+$ gives $n^5E<2.08$. In view of
\eqref{eq:quad-E} and $D_1>0.037$, we have $2|m_1|=|b_1|<1/25$. Thus for
$|z|=1$ the concavity of the logarithm gives
\[
 -\frac2n\Re f_s(z)
 =\sum_i w_i\log|1-r\bar\xi_i z|^2
 \le\log(1+r^2-2r\Re(m_1z))<\frac34 .
\]
Together with \eqref{eq:lower-preliminary} and
$-\Re f_s^*\le\log(1+q)$ this gives
\[
 -\Re(f_s+2f_s^*)\le\beta+\min\{3n/8,(t_*-1)_+/4\}.
\]
Thus by \eqref{eq:phase-jensen} and $1-e^{-1/2}<2/5$,
\[
 n(1-\mathcal T)\le D_h+\min\{2n/5,(t_*-1)_+/3\}.
\]
Integrating \eqref{eq:two-taylor} against $W$, taking $v=1$, $\chi=0$ in
\eqref{eq:joint-projection} and applying \eqref{eq:sharp-phase-new} with
$C_0=33/20$, we obtain
\begin{equation}\label{eq:global-log}
 \begin{aligned}
 U_n+\frac{B_n}{150}&>\frac{n^7}8(E-E_*)
 \ge(n-\tfrac{11}5-\alpha)nJ+\tfrac{11}{10}X,\\
 \alpha&=\min\{2n/3,\tfrac{11}{20}(t_*-1)_+\}.
 \end{aligned}
\end{equation}

The same inequality bounds $\alpha$. Indeed, since $n-11/5-\alpha>n/12$
and $nJ\ge X=t_*^2Y_n$, for $t_*\ge1$ we have
\begin{align*}
 \frac{B_n}{150}
 &>\big((n-\tfrac{11}{10}-\alpha)(t_*^2-1)-\alpha\big)Y_n\\
 &\ge\big(\tfrac n3-\tfrac{11}8\big)(t_*^2-1)Y_n
 \ge \tfrac15(t_*^2-1)U_n .
\end{align*}
Here $\alpha\le11(t_*^2-1)/40$. Hence $(t_*^2-1)_+\le B_n/(30U_n)$.
Using $B_n\le n^2/1000$ and $U_n>1$ we obtain
\[
 \alpha\le\min\left\{\frac{B_n}{100U_n},\frac n{300}\right\}.
\]
Indeed $(t_*-1)_+\le\min\{(t_*^2-1)_+/2,\sqrt{(t_*^2-1)_+}\}$.
By \eqref{eq:global-log},
\[
 \alpha nJ\le\frac{12}n\left(\frac{B_n}{100}+\frac{nB_n}{45000}\right)
 \le\left(\frac1{40}-\frac1{150}\right)B_n .
\]
This proves \eqref{eq:log12-global}. If $B_n>0$, then
\[
 n^2J<nZ_n+\frac{B_n}{30}<\frac{18}5+\frac{B_n}{30}
 <\frac35 n^7\mathcal D_n(P).
\]
If $B_n=0$, we have $X<Y_n$ and $nJ<Z_n$. This proves both assertions.
\end{proof}
\smallskip\noindent\emph{Weights of the first frequencies.}
To prove \eqref{eq:lower-preliminary} for arbitrary $J$, we estimate the
low frequencies of $\log F'$ in terms of $J_{\rm first}$. The same
argument compares the weights $\phi_0^2$ and $\lvert\phi_1\rvert^2$ as
required in Lemma~\ref{lem:one-tangent}.
Write $d_m(s)=g_m(hs)/h$, so $\phi_m=h e^{im\theta}d_m/\sqrt\pi$.
The first inequality below controls the low frequencies in the sum
\[
 \int_B|\log F'(z)|^2\phi_0(z)^2\,dA(z)
 =\sum_{j=1}^\infty\frac{4D_j|m_j|^2}{j^2},\qquad 2m_1=b_1 .
\]

\begin{lemma}[Weights of the disk modes]\label{lem:uniform-radial}
The first Fourier modes satisfy
\[
 \tfrac{49}{50}(D_1|b_1|^2+D_2|m_2|^2)
 +\tfrac{7}{10}\sum_{3\le j\le n/2}\frac{4D_j|m_j|^2}{j^2}
 \le 8h^5 J_{\rm first}.
\]
For the weight of the second disk eigenfunction we have
\[
 8h^5\int_0^\infty e^{-2hs}d_1(s)^2\Delta_s\,ds+\tfrac{117}{1000}D_1|b_1|^2
 \ge8h^5\big(0.718J_{\rm first}+0.923J_{\rm diag}
                     +0.88J_{\rm pair}\big).
\]
\end{lemma}
\begin{proof}
Applying Tonelli's theorem on $0<s<u<\infty$ in \eqref{eq:allreflex-log} and
setting $x=2hu$ and $y=2hs$, we obtain
\[
 8h^5\int_0^\infty e^{-2hs}d_m(s)^2\Delta_s\,ds
 =4\int_0^\infty \mathcal H_m(x)E_{x/(2h)}\,dx,\qquad
 \mathcal H_m(x)=\int_0^x(x-y)e^{-y}g_m(y/2)^2\,dy.
\]
We shall use Chebyshev's inequality in the following form. If $f,g$ are
decreasing on an interval $I$ with finite positive measure $\mu$, then
integration of $(f(x)-f(y))(g(x)-g(y))\ge0$ over $I\times I$ gives
\[
 \int_I fg\,d\mu\int_I d\mu\ge\int_I f\,d\mu\int_I g\,d\mu .
\]
The inequality is reversed for functions monotone in opposite directions,
and the same argument applies to sums. By the proof of
Lemma~\ref{lem:disk-order-Z}, $g_1/g_0$ is decreasing. Now the ratio
$\int_0^x f(y)\,dy\big/\int_0^x g(y)\,dy$ is the average of $f/g$ over
$[0,x]$ with weight $g>0$. Hence it decreases whenever $f/g$ decreases.
Applying this observation twice, we find that $\mathcal H_1/\mathcal H_0$
decreases. It remains to compare the averages of this ratio with respect
to the three weights in the decomposition of $E_s$.
For $k=n-j$ the formula for $\sigma_j$ becomes
\begin{gather*}
 \sigma_j(x/(2h))=\frac{e^{-jx}\mathcal A_k(x)}{(1-e^{-nx})^2},\qquad
 \mathcal A_k(x)=1-e^{-2kx}-2ke^{-kx}\sinh x,\\
 \sinh(kx)-k\sinh x=2(\cosh x-1)\sum_{i=1}^{k-1}(k-i)\sinh(ix).
\end{gather*}
The second identity follows by telescoping. It expresses
$\sigma_{j+1}/\sigma_j$ as the average of $(k-i-1)/(k-i)$ with weights
$(k-i)\sinh(ix)$ for $1\le i<k$. The logarithmic derivatives of the
weights with respect to $x$ increase with $i$. Indeed, $i\coth(ix)$
increases with $i$, whereas the sequence being averaged decreases with
$i$. Hence, by Chebyshev's inequality, $\sigma_{j+1}/\sigma_j$ decreases
with $x$. Applying the same inequality to $\mathcal H_1/\mathcal H_0$
with weight $\mathcal H_0\sigma_j$, we see that its average increases
with $j$.
Up to constant factors, we obtain the diagonal and pair weights from the
weight for $j=n-2$ by multiplying by $(\cosh x-1)^{-1}$ and
$(\cosh x-t_{ij})^{-1}$, respectively. Both factors are decreasing and
thus increase the average. For the last frequency and the diagonal, the
averages also increase with $n$ since for $n'>n$
\[
 \frac d{dx}\log\frac{\cosh(nx)-1}{\cosh(n'x)-1}
 =n\coth(nx/2)-n'\coth(n'x/2)<0 .
\]
For a lower bound on the denominator in \eqref{eq:rad-ratio-short} we
omit the factor $(1-e^{-nx})^{-2}\ge1$. Reversing the order of
integration on $0<y<x<\infty$ gives
$\int_0^\infty\mathcal H_0(x)e^{-jx}\,dx=D_j/j^2$. Hence
\begin{align*}
 S_1(D)&:=\int_0^\infty\mathcal H_0(x)e^{-jx}\mathcal A_k(x)\,dx\\
 &=\frac{D_j}{j^2}-\frac{D_{2n-j}}{(2n-j)^2}
   -k\left(\frac{D_{n-1}}{(n-1)^2}-\frac{D_{n+1}}{(n+1)^2}\right).
\end{align*}
On the other hand, $k\sinh x\ge1-e^{-kx}$ gives
$\mathcal A_k\le(1-e^{-kx})^2$, so $\sigma_j\le e^{-jx}$.
Applying this upper bound with $\mathcal H_0-\mathcal H_1\ge0$, we obtain
\begin{equation}\label{eq:rad-ratio-short}
 \frac{\int_0^\infty \mathcal H_1(x)\sigma_j(x/(2h))\,dx}
      {\int_0^\infty \mathcal H_0(x)\sigma_j(x/(2h))\,dx}
 \ge 1-\frac{D_j-D^{(1)}_j}{j^2 S_1(D)} .
\end{equation}

The quotient $j^2S_1(D)/D_j$ is the average of $\mathcal A_k(x)$ with
weight $e^{-jx}\mathcal H_0(x)$. With the other index fixed, this average
increases with $k$ and decreases with $j$. Indeed, $\mathcal A_k(y/k)$
increases with $k$ since $k\sinh(y/k)$ decreases, and
\[
 \partial_x \mathcal A_k=2k e^{-kx}(e^{-kx}-\cosh x+k\sinh x)\ge0
\]
by convexity of the exponential. For fixed $k$, increasing $j$ shifts the
weight $e^{-jx}\mathcal H_0(x)$ towards smaller $x$. Along $k=j$,
however, the average increases. Indeed, on putting $y=jx$, we see that
$\mathcal A_j(y/j)$ increases with $j$ and the weight
$e^{-y}\mathcal H_0(y/j)$ shifts towards larger $y$. For the latter
assertion, recall from the dilation comparison in Section~\ref{sec:gaps}
that $\mathcal H_0''(ax)/\mathcal H_0''(x)$ increases for $0<a<1$.
Integrating twice preserves this monotonicity.

\smallskip\noindent\emph{The diagonal and the pair for every $n\ge9$.}
A single polynomial comparison suffices for both terms. Since
$(1-e^{-nx})^{-2}$ decreases with $x$, omitting it can only decrease the
average of $\mathcal H_1/\mathcal H_0$. With $r=e^{-x}$ the remaining
weights are, up to positive constants, $r^{n-1}(1-r^2)$ for the diagonal
and $r^{n-2}(1-r)^3(1+r)$ for the last frequency.

Let $D^\pm$ and $D^{(1),\pm}$ denote the sequences obtained by
using the two bounds of \eqref{eq:disk-polynomial-enclosures}
for $g_0$ and $g_1$, respectively. Put
\[
 L_j(D)=D_j/j^2,\quad
 T_n(D)=L_{n-1}(D)-L_{n+1}(D),\quad
 P_n(D)=L_{n-2}(D)-2T_n(D)-L_{n+2}(D).
\]
The integrals defining $T_n$ and $P_n$ have the two weights just
obtained, multiplied by $\mathcal H_m$. Hence both are positive
functionals of $g_m^2$. The same holds for $S_1$ since
$\mathcal A_k\ge0$. We may therefore substitute a lower or upper profile
in the entire functional, retaining the signs in its expansion. By
\eqref{eq:short-radial-product},
\[
 \frac{T_9(D^{(1),-})}{T_9(D^+)}>0.923,\qquad
 \frac{P_9(D^{(1),-})}{P_9(D^+)}>0.881 .
\]
These bounds suffice for the diagonal and the pair, since the ratio for
the pair is at least that for the last frequency.

\smallskip\noindent\emph{The individual frequencies.}
For the low frequencies we need the two ratios separately.
\begin{numlemma}[Moment bounds at the initial frequencies]
For $S_1=L_j-L_{2n-j}-(n-j)T_n$ we have
\[
 \frac{S_1(D^-)}{L_j(D^+)}>
 \begin{cases}
 0.998 &(j,n)=(1,9),\\
 0.986 &(j,n)=(2,9),\\
 0.719 &(j,n)=(3,6).
 \end{cases}
\]
At $n=9$ we also have
\[
 1-\frac{L_j(D^+)-L_j(D^{(1),-})}{S_1(D^-)}
 >\begin{cases}0.601 &j=1,\\ 0.718 &j=2.\end{cases}
\]
\end{numlemma}
\begin{proof}[Proof of the numerical lemma]
Termwise integration gives
$L_j(D^\pm)=j^{-2}\sum_{k,l}a_ka_l/(j+1+(k+l)/2)$ for
$g_0^\pm(r)=\sum_k a_kr^k$ and the analogous formula for $g_1^\pm$.
Substitution in the signed differences gives the first three
bounds. In particular $S_1(D^-)>0$. Clearing this denominator and
subtracting gives the other two bounds.
\end{proof}
The first three bounds and monotonicity prove the first assertion
of the lemma on the weights. Indeed, when $3\le j\le n/2$,
we may first decrease $k$ to $j$ and then decrease $j=k$ to $3$.

By \eqref{eq:rad-ratio-short} and monotonicity in $j$, the
ratio of the two mode integrals is at least $0.718$ for $j\ge2$.
For $j=1$ the contribution to $8h^5 J$ is at most
$D_1|b_1|^2$ since $\sigma_1\le e^{-x}$. Its loss is therefore
at most $(0.718-0.601)D_1|b_1|^2$.
\end{proof}

The same moments yield pointwise estimates. Since
$h^4 G(u)=\mathcal H_0(2hu)$, we have
\begin{equation}\label{eq:radial-first-only}
 I_j:=\frac{n^5}2\,S_1(D^-)\le\int_0^\infty G(u)\sigma_j(u)\,du,\qquad
 \sum_{j=1}^{n-2}I_j|m_j|^2\le J_{\rm first}.
\end{equation}
Here and below one may take the integral itself in place of
$I_j$.
\smallskip\noindent\emph{Poisson comparison.}
Fix an integer $1<m<n$, put $\kappa=m/n$
and choose any $0<I_j\le\int_0^\infty G(u)\sigma_j(u)\,du$
for $1\le j<m$. With $\|v\|_I^2=\sum_{j=1}^{m-1}|v_j|^2/I_j$,
we claim that
\begin{equation}\label{eq:poisson-comparison}
 \begin{aligned}
 \pm \Re f_s&\le b_\pm+\sum_{j=1}^{m-1}|m_j|V_j^\pm
 \le b_\pm+\sqrt{J_{\rm first}}\,\|V^\pm\|_I,\\
 b_\pm(s)&=\mp\kappa^{-1}\log(1\mp e^{-\kappa s}),\qquad
 V_j^\pm(s)=\int_s^\infty
 \frac{e^{-jht}-e^{-(2m-j)ht}}{(1\mp e^{-\kappa t})^2}\,dt .
 \end{aligned}
\end{equation}
For the two signs we need an upper and a lower polynomial bound of degree
$m-1$ for the Poisson kernel. The factor in parentheses below cancels the
pole of the kernel. Summing the finite geometric series gives
\[
 \mathcal P_b(\cos\theta)\left(1-\frac{1\mp\cos(m\theta)}{1\mp\cosh(mb)}\right)
 =\sum_{|j|<m}\frac{\sinh((m-|j|)b)}{\cosh(mb)\mp1}e^{ij\theta}.
\]
The multiplier is at least one for the upper sign and at most one for the
lower sign. We replace $\theta$ by $\theta-\arg\xi_i$, sum with weights
$w_i$ and integrate with respect to $dt$ over $(s,\infty)$. Recall that
\[
 1+2\Re H_t(e^{i\theta})=\sum_{i=1}^n w_i \mathcal P_{ht}(\cos(\theta-\arg\xi_i)),
 \qquad \Re f_s=\int_s^\infty\Re H_t(e^{i\theta})\,dt .
\]
The constant term gives $b_\pm$ and the other terms give $V_j^\pm$.
Cauchy--Schwarz with weights $I_j$ gives the last inequality in
\eqref{eq:poisson-comparison}. The upper sign gives a common bound for
$|\Re f_s|$ and $|\Re f_s^*|$, since $b_-\le b_+$, $V_j^-\le V_j^+$ and
$|\Re f_s^*|\le-\log(1-q)\le b_+$.

\smhead{One family of moments for the two signs}
Take $m=n-1$, so that $\kappa=1-h\ge8/9$.
For $1\le j\le n-2$ put
\[
 x=jh,\qquad k=n-j,\qquad
 u_j=\frac{k-1}{n-1},\qquad L_j^*=\frac{2(\kappa-x)}{x(2\kappa-x)} .
\]
With the weights $I_j$ of \eqref{eq:radial-first-only} we can estimate
both Poisson integrals and the maximal turning angle by means of a single
positive functional. For $b$ on $[0,1]$ put
\[
 \mathfrak M(b)=\frac{Y_n}n\sum_{j=1}^{m-1}
                   \frac{(L_j^*)^2}{I_j}\,b(u_j).
\]

\begin{lemma}[Three evaluations]\label{lem:poisson-moments}
For $n\ge9$ we have $\mathfrak M((1-u^2)^2)<0.064$.
If $b(u)=\sum_{\ell\ge0}b_\ell u^{2\ell}$, $b_\ell\ge0$
and $b(1)<\infty$, then
\begin{equation}\label{eq:common-poisson}
 \mathfrak M(b)\le\mathfrak N(b):=
 \frac{77}{1000}b(3/8)+\frac7{1000}b(13/16)+\frac1{15625}b(1).
\end{equation}
\end{lemma}
\begin{proof}
\begin{numlemma}[Seven moment bounds]
For $n\ge9$,
\[
 \begin{aligned}
 10^6\mathfrak M((1-u^2)^2)&<64000,\\
 10^6\mathfrak M(1)&<84000,       & 10^6\mathfrak M(u^2)&<13200,\\
 10^6\mathfrak M(u^4)&<4550,      & 10^6\mathfrak M(u^6)&<2200,\\
 10^6\mathfrak M(u^{10})&<780,    & 10^6\mathfrak M(u^{26})&<64.
 \end{aligned}
\]
\end{numlemma}
We first deduce \eqref{eq:common-poisson}. Put $a=(13/16)^2$
and $\rho=183/250$. We need only show that
\[
 10^6\mathfrak M(u^{2j})\le77000(3/8)^{2j}+7000a^j+64.
\]
For $j=0,1,2,3$ this follows by substitution, and for $j\ge13$
it follows from $\mathfrak M(u^{2j})\le\mathfrak M(u^{26})$.

By H\"older's inequality for the positive functional $\mathfrak M$,
the moments are logarithmically convex. Thus
\[
 10^6\mathfrak M(u^8)\le
 10^6\sqrt{\mathfrak M(u^6)\mathfrak M(u^{10})}
 <\sqrt{2200\cdot780}<7000a^4+64 .
\]
Since $64<780\rho^8$, interpolation between $5$ and $13$ gives
\[
 10^6\mathfrak M(u^{2j})\le
 10^6\mathfrak M(u^{10})^{(13-j)/8}\mathfrak M(u^{26})^{(j-5)/8}
 \le780\rho^{j-5}\qquad(5\le j\le13).
\]
The sequence $(7000a^j+64)/\rho^{j-5}$ takes its minimum at
$j=9$, where it exceeds $780$. Indeed
$7000(\rho-a)a^9<64(1-\rho)<7000(\rho-a)a^8$.
This proves the comparison for all monomials, hence for their
nonnegative sums by monotone convergence.
\end{proof}

\begin{proof}[Proof of the seven moment bounds]
\emph{The weight at one frequency.}
Put
\[
 p(u)=\frac3{26}\big(2+27h+6(1+6h)u\big).
\]
We claim
\begin{equation}\label{eq:poisson-point-weight}
 \frac{(L_j^*)^2}{n I_j}
 \le\frac{k-1}{k(k+1)}\left(\frac{j+1}n\right)^2p(u_j)
 \qquad(1\le j\le n-2).
\end{equation}
Use the first three terms of the lower bound for
$\widetilde g_0^2$ in the proof of Lemma~\ref{lem:pair-weight}. Put
\[
 D(r)=r^2\prod_{i=1}^5(r+i),\qquad
 R(r)=\frac1{4D(r)}\sum_{\ell=0}^2\beta_\ell(\ell+2)!
                                  \prod_{i=\ell+4}^{5}(r+i).
\]
By positivity of $S_1$,
\[
 \frac{2I_j}{n^5}\ge S:=R(j)-R(n+k)-k\big(R(n-1)-R(n+1)\big).
\]
Hence it suffices to prove
\[
 Q:=n^2j^2(n+k-2)^2(j+1)^2p(u_j)S-8k(k^2-1)\ge0 .
\]
To clear the denominators we use the zeros in $k$. With $j=n-k$, the
function $S$ vanishes at $0,1,-1$. Thus
\[
 \frac{(n-1)^3D(n+1)D(n+k)\prod_{i=2}^5(j+i)}{k(k^2-1)}\,Q
\]
is a polynomial. Indeed $j^2(j+1)$ cancels in $D(j)$, and
the factor $n$ in $D(n-1)$ cancels against $n^2p(u_j)$.
Put $n=9+z$ and $k=2+(n-3)y$, so that $z\ge0$ and $0\le y\le1$.
Writing this polynomial as $\sum c_{rb}z^r y^b$, we find that its degrees
in $z,y$ are $21,16$, respectively. The coefficient test
\eqref{eq:bernstein-positive} takes the form
\[
 \sum_{b=0}^i\binom{16-b}{i-b}c_{rb}
 \begin{cases}
 \ge 1/13,&r+i\le34,\\
 =0,&r+i>34
 \end{cases}
 \qquad(0\le r\le21,\ 0\le i\le16).
\]
Indeed, replacing $y$ by $t/(1+t)$ and multiplying by $(1+t)^{16}$ gives
these coefficients. Six vanish and the least positive coefficient is
$1/13$. This proves \eqref{eq:poisson-point-weight}.

\smhead{Summation}
We multiply the right side of \eqref{eq:poisson-point-weight} by $b(u_j)$
and sum over $1\le k<n$, including the zero term at $k=1$. For $b$ of
degree $2d$ put
\[
 P(k)=26n(n-1)^{2d+1}(k-1)(n-k+1)^2p(u_j)b(u_j),\qquad
 \frac{P(k)}{k(k+1)}=Q(k)+\frac Ak+\frac B{k+1}.
\]
Thus $A=P(0)$ and $B=-P(-1)$. In the seven cases listed above, the least
coefficients of $A+B$ in powers of $n-9$ are
$6,6,42,186,762,12282,805306362$, respectively. Hence $A+B>0$.
For $H_r=\sum_{k=1}^r1/k$ we have
\[
 H_{n-1}\le H_*:=H_8+\frac{n-9}9-\frac{(n-9)(n-10)}{18(n-1)}
\]
by writing $1/k=1/9-(k-9)/(9k)$ for $k\ge9$.
It follows that
\[
 \mathfrak M(b)\le Y_n
 \frac{\sum_{k=1}^{n-1}Q(k)+(A+B)H_*+B(1/n-1)}
      {26n^3(n-1)^{2d+1}} .
\]
For each of the seven bounds we subtract this estimate from the
corresponding integer divided by $10^6$ and multiply by
\[
 2080 n^3(n-1)^{2d+2}(303n^2-3205)(n-1.1).
\]
We obtain a polynomial in $n-9$ of degree $2d+8$ whose least coefficient
in each case is the leading one. In the order of the seven
bounds, read from left to right, these coefficients are
\[
 \frac{889427}{75},\quad\frac{1834787}{75},\quad
 \frac{1039896}{125},\quad\frac{358449}{125},\quad
 \frac{173316}{125},\quad\frac{307242}{625},\quad
 \frac{126048}{3125}.
\]
To verify the coefficients, write $P=\sum_i p_i k^i$ and
$Q=\sum_i q_i k^i$. Starting with zero coefficients above the degree of
$Q$, we determine $q_i=p_{i+2}-q_{i+1}$ in descending order. We then use
$\sum_{k=1}^{n-1}Q(k)=\sum_i q_i S_i$, where
\[
 S_0=n-1,\qquad
 (i+1)S_i=n^{i+1}-1-\sum_{l<i}\binom{i+1}l S_l .
\]
The recurrence follows by summing $(k+1)^{i+1}-k^{i+1}$.
Expanding at $n=9$ gives the stated positive bounds.
\end{proof}

\smhead{The two Poisson integrals}
Put $z=8s/9$, $r=e^{-z}$ and
\[
 F(z,u)=e^{-z}\left(\cosh(zu)+\frac{\sinh(zu)}u\right),\qquad
 U_\pm(s)=b_\pm(s)+\sqrt{Y_n/n}\,\|V^\pm(s)\|_I .
\]
We use continuous values at $u=0$. We shall prove
\begin{equation}\label{eq:poisson-window}
 \begin{aligned}
 U_-(s)&\le e^{-\min(s,4)/2}&& (s\ge0),\\
 9(e^{4U_+(s)/9}-1)&\le a_\infty(s):=13e^{-s}+\tfrac7{15}e^{-2s/9}+\tfrac1{30}
       && (s\ge1).
 \end{aligned}
\end{equation}
For $u=u_j$ a change of variables gives
\[
 \frac{V_j^\pm(s)}{L_j^*}=(1-u^2)\int_{\kappa s}^\infty
             \frac{e^{-t}}{(1\mp e^{-t})^2}\frac{\sinh(ut)}u\,dt.
\]
Since replacing $\kappa s$ by $z$ increases the integrals, expansion of
the denominator for the upper sign gives
\begin{align*}
 \frac{V_j^+(s)}{L_j^*}
 &\le\sum_{\ell\ge1}\frac{\ell(1-u^2)}{\ell^2-u^2}F(\ell z,u/\ell)
 \le\sum_{\ell\ge1}\frac1\ell F(\ell z,u/\ell)\\
 &=-\log(1-r)\cosh(zu)+\frac r{1-r}\frac{\sinh(zu)}u=:F_+(z,u).
\end{align*}
For the lower sign at zero, integrate the linear term by parts,
\[
 \int_0^\infty\frac{te^{-t}}{(1+e^{-t})^2}\,dt=\log2 .
\]
Omitting the denominator for all higher terms gives
$V_j^-(0)/L_j^*\le\log2+(1-\log2)u^2$. Consequently, by
Lemma~\ref{lem:poisson-moments},
\begin{equation}\label{eq:poisson-endpoint}
 \begin{aligned}
 \sqrt{Y_n/n}\,\|V^-(0)\|_I
 &\le\sqrt{\mathfrak N((0.694+0.306u^2)^2)}<0.218,\\
 \sqrt{Y_n/n}\,\|V^+(1/2)\|_I
 &\le\sqrt{\mathfrak N(F_+(4/9,\cdot)^2)}<0.535,\qquad b_+(1/2)<1.154 .
 \end{aligned}
\end{equation}
For $0\le s\le1$ we have
\[
 e^{-s/2}-\tfrac98\log(1+e^{-8s/9})>0.219 .
\]
Indeed, the derivative has the sign of $2-e^{-s/2}-e^{7s/18}$. Since this
function is concave and vanishes at zero, the left side takes its minimum
at an endpoint. Both $b_\pm$ decrease with $\kappa$. Since $V_j^-$ also
decreases with $s$, the first inequality in \eqref{eq:poisson-window}
follows up to $s=1$.

\smhead{Two polynomials}
Let $s\ge1$. As $(1+y)^{-2}\le1-y$ for $0\le y\le1/2$,
\[
 \frac{V_j^-(s)}{L_j^*}
 \le F(z,u)-\frac{1-u^2}{4-u^2}F(2z,u/2)
 \le F(z,u)-\frac{1-u^2}4 F(2z,u/2)=:F_-(z,u).
\]
The last expression has nonnegative coefficients in $u^2$. Indeed, the
coefficient of $u^{2\ell}$ in $F(2z,u/2)$ is at most the corresponding
coefficient in $F(z,u)$, since $e^{-z}(2\ell+1+2z)\le2\ell+1+z$.

Write $H_-=r-r^2/2+r^3/3$, $H_+=r-r^2/2-r^3/6$.
By the logarithmic series,
$\log(1+r)\le H_-$ and $-(1-r)\log(1-r)\le H_+$.
Put
\[
 \begin{aligned}
 G_-&=F_-(z,u),&
 G_+&=H_+\cosh(zu)+r\,\sinh(zu)/u,\\
 P_-&=e^{-s/2}-9H_-/8,&
 P_+&=\tfrac92 a_\infty(s)(1-r)-\tfrac98(18+a_\infty(s))H_+ .
 \end{aligned}
\]
Thus $V_j^+(s)/L_j^*\le G_+/(1-r)$, and $G_+$ also has
nonnegative coefficients in $u^2$. By \eqref{eq:common-poisson},
it suffices to establish the following claim.

\begin{claim}[Signs in the two Poisson estimates]
On the indicated intervals we have
\[
 \begin{aligned}
 R_-&:=P_-^2-\mathfrak N(G_-^2)>0,\quad P_->0 &&(1\le s\le4),\\
 R_+&:=P_+^2-(18+a_\infty(s))^2\mathfrak N(G_+^2)>0,\quad P_+>0 &&(s\ge1).
 \end{aligned}
\]
\end{claim}
To see the implication, note that $U_-$ decreases beyond four.
For $U_+$ the second comparison yields
$U_+\le9 a_\infty(s)/(2(18+a_\infty(s)))\le(9/4)\log(1+a_\infty(s)/9)$,
where the last inequality follows by differentiation.

\begin{proof}[Proof of the claim]
To reduce both inequalities to polynomial inequalities, put
$x=e^{-s/18}$, so that $r=x^{16}$. At the three points defining
$\mathfrak N$ we have $16u=6,13,16$. In $G_\pm$ we replace
$\cosh(zu),\sinh(zu)$ by $(x^{-16u}\pm x^{16u})/2$, respectively. Thus
by \eqref{eq:bernstein-positive}, the degree $96$ expansion
of $R_-$ in $x$ on $[4/5,18/19]$ satisfies
$\min_{0\le i\le96}b_i=b_{96}>0.0013$.
For $R_+$ we expand in $x^2$ on $[0,9/10]$ to degree $82$
and obtain $\min_{0\le i\le82}b_i=b_0>0.0016$.
The intervals contain the required ranges since
$4/5<e^{-2/9}$ and $e^{-1/18}<18/19$.
Each of the functions $P_\pm$ is positive at the corresponding left
endpoint and cannot vanish by the strict inequalities just proved.
\end{proof}
This proves \eqref{eq:poisson-window}.

By \eqref{eq:poisson-comparison} and the lower sign in
\eqref{eq:poisson-window}, we have $-\Re f_s\le\beta_f$ for
$X\le Y_n$. For $t_*=\sqrt{X/Y_n}>1$ the additional term is at
most $(t_*-1)\sqrt{Y_n/n}\,\|V^-(0)\|_I<(t_*-1)/4$ by
\eqref{eq:poisson-endpoint}. This proves \eqref{eq:lower-preliminary}
and completes the proof of
Proposition~\ref{thm:log12}.

\smhead{The upper bound}
In the rest of Sections~\ref{sec:phase-estimates} and~\ref{sec:interactions}
we consider competitors with $n^7\mathcal D_n(P)\le6$.
By \eqref{eq:log12-gain} we have $X<Y_n$.
For Section~\ref{sec:couplings} we need
\begin{equation}\label{eq:point9}
 n\big(e^{4h\max(|\Re f_s|,|\Re f_s^*|)}-1\big)\le \mathfrak a(s):=
 \begin{cases}
 9s^{-5/8},&0<s<1/2,\\
 15-9.5s,&1/2\le s<1,\\
 a_\infty(s),&s\ge1 .
 \end{cases}
\end{equation}
The left side is at most $9(e^{4U_+(s)/9}-1)$ by
\eqref{eq:poisson-comparison} and monotonicity in $n$. Hence
\eqref{eq:point9} holds for $s\ge1$.
For $1/2\le s\le1$ we use the convexity of $U_+$ in $s$. Indeed, the
integrand in $V_j^+$ decreases since $t\coth t$ increases, and the
Euclidean norm of nonnegative convex functions is convex. Thus
$9(e^{4U_+/9}-1)$ is convex. Its value is less than $10.1$ at $1/2$ by
\eqref{eq:poisson-endpoint} and less than $5.2$ at one by
\eqref{eq:poisson-window}. The line $15-9.5s$ lies above the chord and
satisfies $(15-9.5s)\sqrt s<7.3$.

\smallskip\noindent\emph{The boundary interval.}
Let $C=\max_i nw_i$. By \eqref{eq:phase32gap} and the zero sum
of the deviations,
\[
 (C-1)^2\le(n-1)J_{\rm diag}/I_0,\qquad
 \frac{nJ_{\rm first}}{Y_n}+\frac{nJ_{\rm diag}}{Z_n}\le1 .
\]
Thus for a vector $c$ and $\lambda\ge0$,
\[
 \sqrt{J_{\rm first}}\|c\|_I+\lambda(C-1)
 \le\left(\frac{Y_n}n\|c\|_I^2+
           \frac{Z_n(1-h)}{I_0}\lambda^2\right)^{1/2}.
\]
We center the Fej\'er kernel $F_m/m$ at a prevertex of maximal weight.
Since the kernel is nonnegative and takes the value $m$ there, we have
\[
 C\le n/m+\sqrt{J_{\rm first}}\|c\|_I,\qquad
 c_j=\frac{2n(m-j)}{m^2}=\frac{2u_j}\kappa=L_j^*(1-u_j^2).
\]
Thus $(Y_n/n)\|c\|_I^2<0.064$ by Lemma~\ref{lem:poisson-moments}.
Also $Z_n(1-h)/I_0<0.27$ by taking $n=9$, since $Z_n$
decreases in $n$ and $(1-h)/(1.204-2.7h)$ increases in $h$.
Applying the square root bound to $(c,1/3)$ and $(V^+(1/2),1/2)$, we
obtain
\begin{align*}
 C-1&\le\tfrac34\big(\tfrac18+\sqrt{0.064+0.27/9}\big)<0.325,\\
 b_+(1/2)+\sqrt{J_{\rm first}}\|V^+(1/2)\|_I+(C-1)/2&<1.75 ,
\end{align*}
where in the second line we used \eqref{eq:poisson-endpoint}.

The boundary estimate is the first place in this proof where we use
separation of the prevertices. For $0<s<1/2$ put $z=-\log(2s)$. Since
$2\pi/1.91<33/10$, Lemma~\ref{lem:gap12} and
\eqref{eq:masswindows} allow us to use $d=1.91$ in
\eqref{eq:phase32poisson}. Since
$\log(\sinh(d/4)/\sinh(ds/2))\le z+d^2/96<z+0.04$,
integration of $\partial_s\Re f_s=-\Re H_s$ gives
\[
 \Re f_s\le b_+(1/2)+\sqrt{J_{\rm first}}\|V^+(1/2)\|_I
              +C(z+0.04)-(1-e^{-z})/4 .
\]
Here we used $\sinh t/t\le e^{t^2/6}$, which follows by comparing
coefficients. Since $(1-e^{-z})/4\ge\min(z,3)/13$, the two moduli in
\eqref{eq:point9} are bounded by
\[
 1.79+z+0.325(z-0.46)_+-\min(z,3)/13 .
\]
Indeed the bounds also dominate $1$ and $b_+(1/2)+z$.

For each affine piece $A+Bz$ let
$\theta=32B/(5n)<1$.
Maximizing in $z$ gives
\[
 n2^{-5/8}(e^{4(A+Bz)/n}-1)e^{-5z/8}
 \le n2^{-5/8}\theta(1-\theta)^{1/\theta-1}e^{4A/(n\theta)} .
\]
Since the left side decreases with $n$ for fixed argument, we need only
consider $n=9$. The right side is then less than $7.36$, $8.93$ and
$8.98$ on the three pieces, respectively. This proves \eqref{eq:point9}.
\smallskip\noindent\emph{The regular density.}
For the regular polygon we have the sharper estimate
\begin{equation}\label{eq:point10Y}
 e^{4h|\Re f_s^*|}-1\le A_+(s)-1
 =(1-e^{-s})^{-4h}-1\le4h L_{5/8}(s).
\end{equation}
For $s\ge1$ we also have $A_+(s)-1\le6he^{-s}$. Indeed,
$((1-x)^{-d}-1)/d$ increases with $d>0$ and is convex in $0\le x<1$. For
$x=e^{-s}\le e^{-1}$ we bound this quotient by its chord from zero to
$e^{-1}$ with $d=4/9$. The slope is less than the required bound since
$e((1-e^{-1})^{-4/9}-1)/(4/9)<3/2$. In particular the quotient is less
than one on this interval.

For $0<s\le1$ it suffices to take $d=4/9$ and $\gamma=5/8$.
Since $(1-2s/5)(1+s/2+s^2/6)\ge1$, the first four terms of $e^s$
give $(1-e^{-s})^{-1}\le1/s+3/5$. Put $b=\gamma-d>0$. Concavity
of $x^d$ gives
\[
 \frac{A_+(s)-1}{4hL_\gamma(s)}
 \le s^b\left(\frac{1-s^d}{d}+\frac{3s}{5}\right).
\]
On $0<s\le1/12$ the sum of the two separate maxima is at most
\[
 \frac{(b/\gamma)^{b/d}}{\gamma}
       +\frac35(1/12)^{1+b}
 <1.
\]
On $[1/12,1]$ the derivative of this upper bound with respect to $s$ has
the sign of $b+3d(1+b)s/5-\gamma s^d$. The latter expression is convex
and negative at both endpoints, hence negative throughout the interval.

\subsection{The distortion of the angle}\label{sec:distortion}

Since the distortion depends only on the prevertices, we may first take
equal weights. We use the superscript $0$ for the choice $w_i=1/n$. Then
$E_{\rm diag}^0=0$, and the other two terms in
Lemma~\ref{lem:positiveexcess} depend on pairs of prevertices and on the
moments $m_j^0=n^{-1}\sum_{i=1}^n\overline{\xi_i}^{\,j}$.
With $\omega_t(s)=s^2e^{-s}\coth s/(1-e^{-s})^t$,
\eqref{eq:phaseDav} gives
\begin{equation}\label{eq:equal-pair}
 \int_0^\infty\frac{s^2e^{-s}\langle D\rangle}{(1-e^{-s})^t}\,ds
 =4\int_0^\infty\omega_t(s)\left(E_{\rm pair}^0(s)+
 \sum_{j=1}^{n-2}\sigma_j(s)|m_j^0|^2\right)\,ds.
\end{equation}

The Fej\'er kernel in Lemma~\ref{lem:positiveexcess} enters both
estimates. Its values at pairs of prevertices occur in $J_{\rm pair}$,
and its Fourier coefficients control the change from $m_j$ to $m_j^0$. We
first establish the relation between these estimates.

Throughout this subsection we assume $n\ge9$ and
\eqref{eq:log12-gain}, and use $r$ as in Lemma~\ref{lem:phaseD}.
Put $x_i=nw_i-1$, $S=\sum_i x_i^2$ and recall $B_{ij},C_{ij}$
from \eqref{eq:pair-form}.
For $i\ne j$, Lemma~\ref{lem:gap12} gives
$C_{ij}\ge n^2\sin^2(33/(20n))>8/3$ and $B_{ij}\le1/C_{ij}$.

\begin{lemma}[The change of turning weights]\label{lem:pair-integrals}
We have
\begin{align}
 \frac1{(1+x_i)(1+x_j)}&\le\frac{19}8(1-r/2)\qquad(i\ne j),\label{eq:turn-pair-price}\\
 \sum_{i,j}B_{ij}x_i x_j&\le(1+0.47\sqrt r)S .\label{eq:weighted-fejer}
\end{align}
\end{lemma}
\begin{proof}
\smhead{Two turns}
Write $x_i=-z+v$, $x_j=-z-v$. The remaining deviations
sum to $2z$. By Cauchy's inequality and \eqref{eq:phase32gap},
\[
 \frac{2nz^2}{n-2}+2v^2\le S\le nJ_{\rm diag}/I_0,\qquad
 |z|\le u:=\sqrt{\frac{(n-2)S}{2n}} .
\]
Since $(1-2h)/I_0$ increases with $h$ and
$nJ_{\rm diag}\le0.275(1-r)$, we have $u\le0.35\sqrt{1-r}$.
Consequently
\[
 (1+x_i)(1+x_j)\ge(1-z)^2+\frac{n}{n-2}(z^2-u^2)\ge(1-u)^2=:c .
\]
The last quadratic decreases up to $u$. On $0\le y\le1$ we have
$(1-0.35y)^2(1+y^2)\ge16/19$ by evaluating the left side at the endpoints
and at the critical points $y=(10\pm\sqrt2)/14$. Taking $y=\sqrt{1-r}$
gives \eqref{eq:turn-pair-price}.

\smhead{The positive products}
We claim that
\begin{equation}\label{eq:same-sign}
 \sum_{\substack{i\ne j\\ x_ix_j>0}}
 \frac{x_i^2x_j^2}{(1+x_i)(1+x_j)}\le S^2 .
\end{equation}
First, $n(1-c)^2\le8c$. In fact, by \eqref{eq:log-YZ},
\[
 u^2\le\frac{(n-2)Z_n}{2n I_0}<\frac3{2n+5}.
\]
For the last inequality, clearing denominators leaves
$6n I_0\cdot80(303n^2-3205)(n-11/5)
 -(2n+5)(n-2)n(85429n-414801)$, with positive coefficients
in $n-9$. Thus
\[
 \frac{n(1-c)^2}c\le
 \frac{(3-5u^2)(2-u)^2}{2(1-u)^2}<8 .
\]
The middle expression increases up to $0.35$ since $3-10u+10u^2-5u^3>0$
there.

Write $S_\pm=\sum_{\pm x_i>0}x_i^2$. If $S>0$, both are
positive since $\sum_i x_i=0$. By H\"older's inequality,
\[
 S_-^3\le\left(\sum_{x_i<0}|x_i|\right)^2\sum_{x_i<0}x_i^4
 \le n S_+\sum_{x_i<0}x_i^4 .
\]
Hence the left side of \eqref{eq:same-sign} is at most
\[
 S_+^2+\frac1c\left(S_-^2-\frac{S_-^3}{nS_+}\right)
 \le(S_++S_-)^2.
\]
Indeed, with $t=S_-/S_+$ the last inequality reduces to
$t^2-n(1-c)t+2nc\ge0$, whose discriminant is nonpositive. The case $S=0$
is immediate.

\smhead{The pair integral}
Set $L_{ij}=L(C_{ij})$. For $i\ne j$, Lemma~\ref{lem:pair-weight}
and $C_{ij}>8/3$ give
\[
 \frac{B_{ij}}{L_{ij}}\le\frac{8+C_{ij}}{5C_{ij}}<\frac45 .
\]
In the quadratic form with entries $B_{ij}$ we retain the diagonal terms
with $B_{ii}=1$ and omit the negative products. By Cauchy's inequality,
\eqref{eq:pair-form} and \eqref{eq:same-sign}, we obtain
\[
 \sum_{i\ne j} B_{ij}x_i x_j
 \le\sqrt{nJ_{\rm pair}}\left(
 \sum_{\substack{i\ne j\\x_ix_j>0}}\frac{B_{ij}}{L_{ij}}
 \frac{x_i^2 x_j^2}{(1+x_i)(1+x_j)}\right)^{1/2}
 \le\sqrt{0.8\cdot0.275r}\,S .
\]
This proves \eqref{eq:weighted-fejer}.
\end{proof}
\proofmark{Distortion on the circle}{bb-phase}
\begin{proof}[Proof of Lemma~\ref{lem:phaseD}]\phantomsection\label{pf:phase}
\smhead{The two radial integrals}
The two terms in \eqref{eq:equal-pair} admit the same radial comparison.
For $R_a(s)=s^3 e^{-as}/(\cosh(2s)-1)$, $a\ge0$, the tangent bound for
$G$ in Section~\ref{sec:gaps} and the first two terms in
\eqref{eq:four-tail} give
\begin{equation}\label{eq:phase-laplace}
 \int_0^\infty G(s)R_a(s)\,ds
 \ge K_n(a):=3360\sum_{k=1}^2\frac{k}{(2k+a)^8}
                    \left(1-\frac{48h}{5(2k+a)}\right).
\end{equation}
The ratio $\omega_t/G$ decreases because
$\omega_t(s)e^{2hs}/s^2$ decreases whereas
\[
 \frac{G(s)e^{2hs}}{s^2}=4h^{-2}\int_0^1(1-x)e^{2hs(1-x)}g_0(hsx)^2\,dx
\]
increases. Thus, if $U\ge0$ and $U/R_a$ increases, we may apply the
comparison in Lemma~\ref{lem:uniform-radial} to $U/R_a$ and $\omega_t/G$
with weight $GR_a$. In view of \eqref{eq:phase-laplace}, we obtain
\[
 K_n(a)\int_0^\infty\omega_t(s)U(s)\,ds
 \le\left(\int_0^\infty\omega_t(s)R_a(s)\,ds\right)
     \left(\int_0^\infty G(y)U(y)\,dy\right).
\]
By Lemma~\ref{lem:positiveexcess}, $E_{\rm first}/R_0$ increases.
For $E_{\rm pair}/R_{2/3}$ each nonzero summand is proportional to
\[
 \frac{\sinh(2hs)}{2hs}\frac{e^{2s/3}}{s^2+C/H},
 \qquad H=\left(\frac{\sinh(hs)}{hs}\right)^2,\qquad
 C=\frac{n^2(1-t_{ij})}2\ge n^2\sin^2(\tfrac{33}{20n})>8/3 .
\]
Here $H$ increases, and $H\le(3\sinh(1/3))^2<26/25$ for
$s<3$. Thus
\[
 (\log(s^2+C/H))'\le\frac{2s}{s^2+C/H}
 \le\min\{2/s,\sqrt{H/C}\}\le\tfrac23 .
\]

To bound the numerator, we use concavity for the first estimate and
expand the hyperbolic functions in the second identity below.
\[
 (1-e^{-s})^{-t}\le1+t/(e^s-1)\le1+t e^{-s/2}/s,\qquad \frac{\coth s}{2\sinh^2s}=2\sum_{l=1}^\infty l^2e^{-2ls}.
\]
To estimate the tail with $l\ge4$, observe that for $m=4,5$ and
$0\le a\le13/6$ the function $x^2/(a+2x)^{m+1}$ is convex on $x\ge7/2$
since $a^2-4ma x+2m(m-1)x^2>0$ there. Averaging over the unit intervals
centered at the integers gives, with $L=a+7$,
\begin{equation}\label{eq:radial-midpoint}
 \sum_{l\ge4}\frac{l^2}{(a+2l)^{m+1}}
 \le T_m(a):=\frac18\int_L^\infty\frac{(y-a)^2}{y^{m+1}}\,dy
 =\frac18\left(\frac{L^{2-m}}{m-2}-\frac{2aL^{1-m}}{m-1}+\frac{a^2L^{-m}}m\right).
\end{equation}
Integrating term by term, we bound the integral of
$s^me^{-as}\coth s/(2\sinh^2s)$ by
$2m!(\sum_{l=1}^3 l^2/(a+2l)^{m+1}+T_m(a))$. Taking
$(m,a)=(5,1+b),(4,3/2+b)$ gives
\[
 \int_0^\infty\omega_t(s)R_b(s)\,ds
 <\begin{cases}
 3/20+t/10,& b=2/3,\\
 213/500+181t/1000,& b=0 .
 \end{cases}
\]
Combining $K_n(2/3)\ge K_9(2/3)>0.811$ with \eqref{eq:turn-pair-price},
we obtain
\begin{equation}\label{eq:pair-angle}
 4\int_0^\infty \omega_t E_{\rm pair}^0\,ds
 \le\mathsf{c}_t(1-r/2)J_{\rm pair} .
\end{equation}

\smhead{The Fourier coefficients}
For $1\le j\le n-2$ set
\[
 U_j=\int_0^\infty\omega_t\sigma_j\,ds,\qquad
 I_j=\int_0^\infty G\sigma_j\,ds .
\]
We shall prove
\begin{equation}\label{eq:distortion-integral}
 \frac{2U_j}{I_0(1-jh)}+8\mathsf{a}_t\frac{U_j}{I_j}\le \mathsf{a}_t .
\end{equation}
The form of this inequality follows by completing the square. For $A,B>0$
we have
\[
 A|z|^2+B|w-z|^2
   =(A+B)\left|z-\frac{B}{A+B}w\right|^2+
       \frac{AB}{A+B}|w|^2 .
\]
With $A=I_j/2$ and $B=2\mathsf a_t I_0(1-jh)$, inequality
\eqref{eq:distortion-integral} is equivalent to $4U_j\le AB/(A+B)$.
Consequently
\[
 4U_j|m_j^0|^2\le\tfrac12 I_j |m_j|^2
           +2\mathsf{a}_t I_0(1-jh)|m_j^0-m_j|^2 .
\]
The coefficient $1-jh$ is precisely the $j$th Fourier
coefficient of $F_n/n$. Since $\sum_i x_i=0$, we have
\[
 2\sum_{j=1}^{n-1}(1-jh)|m_j^0-m_j|^2
 =\frac1n\sum_{i,k} B_{ik}x_ix_k .
\]
Using \eqref{eq:weighted-fejer} and \eqref{eq:phase32gap}
and summing the preceding bound over $j$ gives
\[
 4\sum_{j=1}^{n-2}U_j|m_j^0|^2\le
 \tfrac12 J_{\rm first}+\mathsf{a}_t(1+0.47\sqrt r)J_{\rm diag}.
\]
Combining this with \eqref{eq:pair-angle} and using $\sqrt r\le1/4+r$, we
obtain the assertion of Lemma~\ref{lem:phaseD}. To bound
$\Gamma_t,\Gamma_0,(9h)^2\Gamma_0$, we replace the two coefficients in
\eqref{eq:distortion-price} by their respective upper bounds $(3.2,2.8)$,
$(3.2,1.76)$ and $(2.43,1.76)$ and maximize the resulting quadratics in
$r$. Here $h^2(3.2-7h)$ increases on $[0,1/9]$. For each pair $a,c$ the
resulting bound is
\[
 1.1175 a+\frac{(c-0.6475a)_+^2}{4(0.47a+c/2)} .
\]
This follows by completing the square on $r\ge0$.

\smhead{Proof of \eqref{eq:distortion-integral}}
Put $y=jh$. For $y\le1/2$, Lemma~\ref{lem:uniform-radial}
gives, term by term,
\[
 y^5 I_j\ge
 \begin{cases}
 0.018,&j=1,\\
 0.05,&j=2,\\
 0.06,&j\ge3 .
 \end{cases}
\]
Indeed, $y^5 I_j$ is at least $j^3D_j$ times $0.98/2$ or
$0.7/2$. By \eqref{eq:short-radial-product},
$D_1>0.037$, $8D_2>0.109$, $27D_3>0.172$, and
\[
 j^3D_j=2\int_0^\infty e^{-2s-2s/j}(jg_0(s/j))^2\,ds
\]
increases by concavity of $g_0$. For every frequency, $\sigma_j/R_0$
increases by the proof of Lemma~\ref{lem:positiveexcess}. Since
$K_9(0)>6.2$, the radial comparison above gives
\[
 U_j/I_j\le(0.426+0.181t)/6.2 .
\]

For a uniform upper bound on $U_j$, we make the following substitution in
$\sigma_j$. We replace $(n-j)\sinh(2hs)$ by $2(1-y)s$ and put
\[
 P(z)=\frac{10-9z+3z^2}{(1-z)^3},\qquad
 Q(z)=\frac{2-z}{(1-z)^2},\qquad z_b=\frac{4(1-y)^2}{b^2}.
\]
Integrating the same series as in \eqref{eq:radial-midpoint}
gives
\begin{align}
 U_j&\le(1-y)^3\big(F(y)+tV(y)\big),\label{eq:angle-majorant}\\
 F(y)&=0.024+32\sum_{k=1}^3\frac{k^2 P(z_{2k+1})}{(2k+1)^6},\qquad
 V(y)=0.0464+32\sum_{k=1}^3\frac{k^2 Q(z_{2k+3/2})}{(2k+3/2)^5}.\notag
\end{align}
In fact the integrals of $e^{-bs}(\sinh(As)-As)$ against
$s^2\,ds$ and $s\,ds$ are $2A^3P(z_b)/b^6$ and
$2A^3Q(z_b)/b^5$, respectively, with $A=2(1-y)$.
Both $P,Q$ have positive power series coefficients. For
$k\ge4$ use $P(4/81)<11.14$, $Q(16/361)<2.142$ and
\[
 32\cdot11.14\,T_5(1)<0.024,\qquad
 32\cdot2.142\,T_4(3/2)<0.0464 .
\]

Both $F$ and $V$ decrease and are convex. Write $z=9h$.
For $y\ge h$ the chords on $[0,1/9]$ give
\[
 F(y)\le1.861-0.540z=:F_*,\qquad
 V(y)\le0.362-0.036z=:V_* .
\]
Indeed the values at $1/9$ are less than $1.321,0.326$,
respectively. It follows that $F_*+tV_*<1.87$ and
\begin{equation}\label{eq:angle-chord}
 2(1-h)^2(F_*+tV_*)\le0.99 I_0 \mathsf{a}_t .
\end{equation}
To prove the latter inequality, substitute $I_0=1.204-0.3z$. The right
side minus the left is affine in $t$. It therefore suffices to consider
the endpoints. At $t=0$ expansion gives the lower bound $0.092-0.055z^2$
and at $t=8h$ the lower bound $0.092-0.085z+0.020z^2-0.009z^3$.

For $j=1$ we have
$8U_1/I_1\le8\cdot1.87h^5(1-h)^3/0.018<0.01$.
This and \eqref{eq:angle-chord} prove
\eqref{eq:distortion-integral}. For $j\ge2$ and $y\le0.3$ use
\[
 \frac{8U_j}{I_j}\le\frac{8\cdot1.87}{0.05}y^5(1-y)^3\le y,\qquad
 1-y\le(1-h)^2 .
\]
Here $y^4(1-y)^3$ increases up to $0.3$. Thus
\eqref{eq:angle-chord} bounds the first term of
\eqref{eq:distortion-integral} by $0.99\mathsf{a}_t(1-y)$.

For $0.3\le y\le4/9$ we have $j\ge3$ and
$F(y)+tV(y)\le F(0.3)+(8/9)V(0.3)<1.16$. Hence
\[
 \frac{2U_j}{I_0(1-y)(1-8U_j/I_j)}
 \le\frac{2(0.7)^2\cdot1.16}
 {0.904\big(1-(8\cdot1.16/0.06)(4/9)^5(5/9)^3\big)}
 <2.33<\mathsf{a}_t .
\]
Finally, if $y\ge4/9$, then $F(y)+tV(y)<1$.
By the radial comparison it suffices to check
\[
 \frac{2(5/9)^2}{0.904}\le
 \left(\frac{16}5-\frac79+\frac t2\right)
 \left(1-\frac{8(0.426+0.181t)}{6.2}\right).
\]
Since the right side is concave in $t$ and exceeds $0.69$ at both
endpoints $0,8/9$, this proves \eqref{eq:distortion-integral} and
completes the proof.
\end{proof}

\subsection{The regular modes and their cancellation}\label{sec:angular12}
In \eqref{eq:phase-transplant} only the nonconstant harmonics contribute
to the increase in energy. The distance to the disk mode also depends on
the mean. We choose the phase of each eigenfunction so that its Fourier
coefficients are nonnegative. To compare the modes we need both an upper
and a lower bound for the first harmonic, which decays most slowly. We
derive these bounds from the radial equations. In this harmonic the
decrease in the mean and the increase in the eigenvalue give terms of
opposite signs. We retain the signs when subtracting the two equations.

Let $A(s,\varphi)=|1-qe^{i\varphi}|^{-4h}$. For a periodic profile $v$
with Fourier coefficients $v_j(s)$ put
\[
 [v]=\sum_{j\in\mathbb Z}|v_j|,\qquad
 \mathcal E_p(v)=\int_0^\infty\sum_{j\in\mathbb Z}
 (|v_j'(s)|^2+(j+p)^2|v_j(s)|^2)\,ds .
\]
Recall from Section~\ref{sec:distribution} that $d_m(s)=g_m(hs)/h$.
The $j$th harmonic of $G_m$ corresponds to frequency $m+nj$ in
\eqref{eq:mode-transfer}, with $h(m+nj)=j+mh$. Thus $G_m$ and $d_m$
vanish at $s=0$ and have $\mathcal E_{mh}$-energy $1/(2h)$.
Writing $\lambda=\lambda_{m+1}(R_n)$, we obtain the equations
\[
 -(G_m)_j''+(j+mh)^2(G_m)_j=\lambda h^2 e^{-2hs}(AG_m)_j,\qquad
 -d_m''+(mh)^2d_m=a_m h^2e^{-2hs}d_m.
\]

\begin{lemma}[Fourier coefficients of the regular modes]\label{lem:binomial-seven}
The regular modes admit a choice of phase for which
\[
 (G_m)_j\ge0\quad(j\in\mathbb Z,\ m=0,1),\qquad
 (G_1)_{-j}\ge(G_1)_j\quad(j\ge1).
\]
With this choice $(G_m)_0(s)/s$ is bounded on $(0,\infty)$ and
\begin{equation}\label{eq:unif-mode}
 \mathcal E_0(G_0-d_0)^{1/2}\le9h^3,\qquad
 \mathcal E_h(G_1-d_1)^{1/2}\le28h^3.
\end{equation}
\end{lemma}

\begin{proof}
The binomial series for $(1-qe^{i\varphi})^{-2h}$ has positive decreasing
coefficients. Multiplication by its conjugate gives
$A_{-j}=A_j\ge A_{j+1}>0$ for $j\ge0$. Replacing each Fourier coefficient
by its modulus can therefore only increase the mass, and the energy
cannot increase since $|(|u_j|)'|\le |u_j'|$. For $m=1$ we also assign
the larger modulus in each pair to frequency $-j$. This preserves the
radial energy and pairs the larger modulus with the smaller weight
$(j-h)^2$. For two oppositely ordered pairs of a profile $u$, the gain in
mass is proportional to
\[
 (A_{j-k}-A_{j+k})\,\big||u_j|-|u_{-j}|\big|\,
 \big||u_k|-|u_{-k}|\big|\ge0\qquad(j,k>0).
\]
To justify the ordering, fix $s>0$ and first sum over $|j|,|k|\le N$. The
sums converge as $N\to\infty$ since $A(s,\cdot)$ is bounded and the
profiles converge in angular $L^2$. The formulas for the derivatives of
the minimum and maximum of two real Sobolev functions show that the
exchanges preserve the sum of the squared radial derivatives almost
everywhere. Integration gives the desired comparison.
Thus the new profile also minimizes the Rayleigh quotient in its
sector. Simplicity of the sector eigenvalue and the energy normalization imply
that the two profiles differ only by a constant phase. For $m=0$
the ground state is real and even by reflection symmetry.

By Cauchy's inequality $\|G_m(s,\cdot)\|_2\le\sqrt{s/(2h)}$.
Thus the equation for the mean gives
$(G_m)_0''=O(s^{1/2-4h})$ as $s\downarrow0$. Hence $(G_m)_0=O(s)$
at zero. For $s\ge1$ the same bound follows directly.

On the orthogonal complement of $v_m^0$ in its sector with respect to the energy inner product,
\eqref{eq:sector-separation}, $R_{\rm circ}\cos(\pi/n)\le1$ and $\cos^2(\pi/n)>1-10h^2$ give
\[
 a_m^{-1}-T_{R_n}\ge a_m^{-1}-((1-10h^2)\beta_m)^{-1}>\gamma_m,
 \qquad(\gamma_0,\gamma_1)=(67/500,11/250).
\]
Put $c=\langle\phi_m,v_m^0\rangle_{\mathcal E}>0$, where positivity
follows from the disk equation and positivity of the mean. Projecting
onto the orthogonal complement and applying \eqref{eq:regular-res}, we
obtain
\[
 \gamma_m^2(1-c^2)\le\|(a_m^{-1}-T_{R_n})\phi_m\|_{\mathcal E}^2
 \le N_n<\gamma_m^2/2500 .
\]
Hence $c>999/1000$ and
\[
 \mathcal E_{mh}(G_m-d_m)=\frac{1-c}h
 \le\frac{1000 N_n}{1999h\gamma_m^2}\le\frac{2600h^6}{1999\gamma_m^2}.
 \qedhere
\]
\end{proof}

For $j\ne0$ the mean contributes $\lambda h^2e^{-2hs}A_j(G_m)_0$, where
$A_j$ contains a factor $h$. To remove the eigenvalue from this term before
subtracting the two equations, put
\[
 Y_m=\frac{G_m-(G_m)_0}{h^3\lambda},\qquad Z=\frac{\Re(Y_1-Y_0)}h .
\]
We use $A_+=(1-q)^{-4h}$, $(r_0,r_1)=(1,3)$ and
$(u_0,u_1)=(579/100,1469/100)$, so that $\lambda\le u_m$.
Since the equation for the mean also involves $Y_m$, we introduce the
same factor $K$ in both bounds. Lemma~\ref{lem:profile-bounds} will show
that $K=1$ suffices.

\begin{lemma}[Comparison of the means]\label{lem:angular-average}
Suppose that for some $K\ge1$ and all $s>0$,
\[
 (G_m)_0\le K(1+3h^3)d_0,\qquad [Y_m]\le\tfrac75Kse^{-s/2}.
\]
Then
\[
 \mathcal E_{mh}((G_m)_0-d_m)^{1/2}\le \tfrac58K r_m h^3,\qquad
 |(G_m)_0-d_m|\le K r_m h^3 d_0 .
\]
\end{lemma}
\begin{proof}
We subtract the disk equation from the zeroth Fourier equation.
For $w=((G_m)_0-d_m)/(Kh^3)$ this gives
\begin{align*}
 -w''+(mh)^2w
 &=e^{-2hs}\left(\lambda h^2 w+\frac{(\lambda-a_m)d_m}{Kh}\right)+R,\\
 R&=\frac{\lambda e^{-2hs}}{hK}
 \big((A_0-1)(G_m)_0+\lambda h^3(AY_m)_0\big).
\end{align*}
By \eqref{eq:regular-small}, $|\lambda-a_m|\le\tfrac52u_m^2 h^5$.
The coefficients $c_j=(2h)_j/j!$ decrease, so
$A_j\le c_j q^j(1-q^2)^{-2h}$ for $j\ge0$ and $|(AY_m)_0|\le A_1[Y_m]$.
By $sq^2/(1-q^2)\le q/2$ and $(c_2/c_1)^2\le3/8$,
\begin{align*}
 s(1-q^2)^{-2h}&\le s+hq,\\
 s(A_0-1)&=s\sum_{j=1}^\infty c_j^2 q^{2j}
 \le4h^2sq^2\big(1+\tfrac38 q^2/(1-q^2)\big)
 \le4h^2q^2(s+\tfrac3{16}q),\\
 |R|&\le u_m e^{-2hs}\left[4h(1+3h^3)q^2(s+\tfrac3{16}q)
 +\tfrac{14}{5}u_m h^3q^{3/2}(s+hq)\right]=:u_m f .
\end{align*}
The normalization controls the component of $w$ along $d_m$, and the
spectral gap controls the orthogonal component. Taking $C=9,28$ for
$m=0,1$, respectively, we obtain from equality of the two energies and
\eqref{eq:unif-mode}
\[
 \frac{|\langle w,d_m\rangle_{\mathcal E_{mh}}|}
 {\sqrt{\mathcal E_{mh}(d_m)}}
 =\frac{\mathcal E_{mh}(G_m-d_m)}{2Kh^3\sqrt{\mathcal E_{mh}(d_m)}}
 \le C^2h^3\sqrt{h/2}.
\]
Here $2\Re\langle G_m-d_m,d_m\rangle_{\mathcal E_{mh}}
=-\mathcal E_{mh}(G_m-d_m)$, and only the mean contributes on the left.
We test the equation against the energy projection of $w$ onto
$d_m^\perp$. The term containing $e^{-2hs}d_m$ vanishes by the disk
equation. Hence the spectral gap on the disk gives, with a star denoting
the dual norm,
\[
 (\beta_0,\beta_1)=(30,49),\qquad
 \mathcal E_{mh}(w)\le C^4h^7/2+
 \left(\frac{u_m\|f\|_{\mathcal E_{mh}^*}}{1-u_m/\beta_m}\right)^2 .
\]
To evaluate this dual norm write $f(s)=\sum_i b_i s^{p_i}e^{-t_i s}$.
The four triples $(b_i,p_i,t_i)$ are
\[
 (B,1,2+2h),\quad(3B/16,0,3+2h),\quad
 (D,1,3/2+2h),\quad(hD,0,5/2+2h),
\]
where $B=4h(1+3h^3)$ and $D=14u_m h^3/5$. Thus
\[
 \|f\|_{\mathcal E_{mh}^*}^2=\sum_{i,j}b_i b_j
 \left[(-\partial_x)^{p_i}(-\partial_y)^{p_j}K_{mh}(x,y)\right]_{x=t_i,y=t_j}
 <(0.087)^2 .
\]
Put $A=x+mh$, $B'=y+mh$ and $D'=x+y$. By \eqref{eq:mass-load-kernel} the
derivative in brackets is
\[
 \frac{(1/A+1/D')^{p_i}(1/B'+1/D')^{p_j}+p_i p_j/(D')^2}
      {A B'D'}\qquad (p_i,p_j\in\{0,1\}).
\]
After multiplication by $b_i b_j$ each summand has a factor of at least
$h^2$ in the numerator and at most five linear factors in the
denominator. Each denominator factor has logarithmic derivative at most
$2$, whereas $2/h\ge18$. Thus the sum increases with $h$. Substitution of
$h=1/9$ and multiplication by $10^8$ give the respective upper bounds
$697598$ and $752845$.
In particular $\mathcal E_{mh}(w)^{1/2}<5r_m/8$. Hence
$|w(y)|=|\int_0^y w'(t)\,dt|\le5r_m\sqrt y/8$. This estimate suffices
away from the endpoints. Near zero we need linear vanishing, and for
large $y$ we need a uniform bound.

On $0<s<1$, comparison with $-\partial_s^2$ bounds the homogeneous
part by $s|w(1)|$ and the Green kernel by
$\min(s,y)-sy\le s(1-y)\le s(1+y)e^{-2y}$ for $0<y<1$.
Since $\int_0^1(1-y)y^\alpha\,dy=1/((1+\alpha)(2+\alpha))$
for $\alpha=1/2,1$, we get
\begin{align*}
 \frac{|w(s)|}{s}
 &\le \frac{5r_m}8+\frac{u_mr_m h^2}{6}+\frac5{12}u_m^2h^4+
 u_m\int_0^\infty(1+y)e^{-2y} f(y)\,dy\\
 &< r_m(1-h^2)\le r_m d_0(s)/s
\end{align*}
by \eqref{eq:regular-g} and the identity
\[
 \int_0^\infty(1+y)y^je^{-(t+2)y}\,dy=\frac{t+j+3}{(t+2)^{j+2}}\qquad(j=0,1).
\]
The maximum again occurs at $h=1/9$, since $h/(t+2)^{j+2}$ increases for
$j=0,1$ by $t\ge3/2$ and $dt/dh=2$. Substitution gives an upper bound for
$|w(s)|/s$ strictly less than $491r_m/500$.
For $1\le s\le n$, Lemma~\ref{lem:disk-center-analytic} gives
$d_0/\sqrt s\ge\sqrt s e^{-hs}\ge\min(e^{-h},\sqrt n/e)>5/8$.
For $s\ge n$,
\[
 d_0\ge n(1-q^{2h})(3-q^{2h})/4\ge3n/5,\qquad
 u_m f/(h^4se^{-2hs})\le75n^3e^{-3n/2}<1 .
\]
On $n<s<\infty$ the homogeneous equation has the finite energy solution
$e^{-mh(s-n)}w(n)$. We bound the Green kernel by that for $m=0$, namely
$\min(s,y)-n\le y-n$ for $y>n$. Hence
\begin{gather*}
 \sqrt y\le\sqrt h\,y\quad (y\ge n),\qquad \int_n^\infty(y-n)y e^{-2hy}\,dy=\frac1{2e^2 h^3},\\
 \frac{|w(s)|}n\le\frac{5r_m\sqrt h}8\left(1+\frac{u_m}{2e^2}\right)
 +\frac{(1+\tfrac52u_m^2)h^2}{2e^2}<\tfrac35r_m .
\end{gather*}
\end{proof}

To estimate $Y_m$ we solve separately for each nonzero harmonic. Write
$Y_m=U+ihV$ with $U,V$ real. For $a>0$ the inverse of $-\partial_s^2+a^2$
on the half-line with zero boundary values is
\[
 (\mathcal G_a f)(s)=\int_0^\infty \mathcal G_a(s,y)f(y)\,dy,\qquad
 \mathcal G_a(s,y)=\frac{e^{-a|s-y|}-e^{-a(s+y)}}{2a}
 =\frac12\int_{|s-y|}^{s+y}e^{-at}\,dt .
\]
The kernel vanishes at $s=0$ and at infinity. It solves the homogeneous
equation except at $y$, where its derivative has a jump of $-1$. For
$k\ne0$,
\begin{equation}\label{eq:angular-source}
 (Y_m)_k=\mathcal G_{|k+mh|}
 \left(e^{-2hs}\big(A_k(G_m)_0/h+\lambda h^2(AY_m)_k\big)\right).
\end{equation}
Let $\Pi_{\ge k}$ retain the frequencies $|j|\ge k$ and put
$\Delta=\partial_s^2+\partial_\varphi^2$. Taking real and imaginary
parts of the equations for the nonzero modes gives
\begin{align*}
 -\Delta U&=e^{-2hs}\Pi_{\ge1}\big(A(G_m)_0/h\big)
       +h^2\big(\lambda e^{-2hs}\Pi_{\ge1}(AU)-m^2U-2m V_\varphi\big),\\
 -\Delta V&=2mU_\varphi+h^2\big(\lambda e^{-2hs}\Pi_{\ge1}(AV)-m^2V\big).
\end{align*}
Subtracting the real equations and dividing by $h$ gives, with
$U,V$ now referring to $m=1$,
\begin{equation}\label{eq:regular-real-difference}
 \begin{aligned}
 -\Delta Z={}&e^{-2hs}\Pi_{\ge1}\left[
 A\left(\frac{(G_1)_0-(G_0)_0}{h^2}
 +h(\lambda_2(R_n)-\lambda_1(R_n))U+h^2\lambda_1(R_n)Z\right)\right]\\
 &-h(U+2V_\varphi).
 \end{aligned}
\end{equation}
The disk approximation $(d_1-d_0)/h^2$ to the first difference is
nonpositive. In the first harmonic it partially cancels the terms in $AU$
and $-V_\varphi$. To retain this cancellation we estimate the terms
together in Step 3.

Write $\mathcal D u=(u_{s\varphi},u_{\varphi\varphi})$. To express the linear
vanishing at zero and the exponential decay at infinity, we set
\[
 \mathcal X_j(u)=\sup_{s>0}\frac{e^{s/2}}s\|\partial_\varphi^j u\|_2,\qquad
 \mathcal X_*(u)=\sup_{s>0}e^{s/2}\|u_{\varphi\varphi}\|_2.
\]

The bounds for the individual modes in Lemma~\ref{lem:profile-bounds}
imply Lemma~\ref{lem:angular12}. We use the bounds for the difference $Z$
in the mixed estimate \eqref{eq:eff-phase-diff} in
Section~\ref{sec:couplings}.

\begin{lemma}[Angular derivatives]\label{lem:profile-bounds}
For $m=0,1$ and $s>0$, the hypotheses of Lemma~\ref{lem:angular-average}
hold with $K=1$, and
\[
 \|\partial_\varphi Y_m\|_2\le \tfrac{23}{25}se^{-s/2}.
\]
For the difference $Z=h^{-1}\Re(Y_1-Y_0)$ we have
\[
 9h\frac{e^{s/2}}s\|Z_\varphi\|_s\le0.8,\qquad
 9h e^{s/2}\|\mathcal D Z\|_s\le1.48 .
\]
\end{lemma}

\begin{proof}[Proof of Lemma~\ref{lem:angular12}]\phantomsection\label{pf:angular}
Since $\partial_\varphi G_m=h^3\lambda\partial_\varphi Y_m$, the first
assertion follows from Lemma~\ref{lem:profile-bounds}. Suppose that the
phase integral is at most $h$.
By \eqref{eq:transport-cancel} and \eqref{eq:transport-product}, the
increase in energy is finite. Passing from annuli to the disk as in
Section~\ref{sec:phase-transplant}, we obtain
\begin{equation}\label{eq:phase-energy-85}
 \|v_m\|_{\mathcal E}^2-1
 =2\lambda^2h^7\int_0^\infty\langle D\rangle\,\|\partial_\varphi Y_m\|_s^2\,ds
 \le 2h^8(\tfrac{23}{25}u_m)^2 .
\end{equation}
Let $\Pi_m$ be the projection onto frequency $m$ as in Section~\ref{sec:regularproofs}.
By \eqref{eq:phase-averages}, $\Pi_m v_m=\Pi_m v_m^0$.
Since $\Pi_m\phi_m=\phi_m$ and $v_m^0$ has unit energy, we have
\begin{align*}
 \|v_m-\phi_m\|_{\mathcal E}^2
 &=\|v_m\|_{\mathcal E}^2-1+\|v_m^0-\phi_m\|_{\mathcal E}^2\\
 &=\|v_m\|_{\mathcal E}^2-1
   +2h\mathcal E_{mh}((G_m)_0-d_m)+\|(I-\Pi_m)v_m^0\|_{\mathcal E}^2 .
\end{align*}
Lemma~\ref{lem:angular-average} with $K=1$ bounds the mean term by
$2h^7(5r_m/8)^2$. On the remaining frequencies,
\eqref{eq:radial-comparison} bounds the compression of $T_{R_n}$ by
$(n+2)^{-2}\le1/121$. Projection of the eigenvalue equation then gives
\[
 (1/u_m-1/121)\|(I-\Pi_m)v_m^0\|_{\mathcal E}
 \le\|(I-\Pi_m)T_{R_n}\Pi_m v_m^0\|_{\mathcal E}
 \le(1+r_mh^3)\sqrt{N_n}.
\]
Indeed, $(G_m)_0\le d_m+r_mh^3d_0\le(1+r_mh^3)s$.
Thus in the proof of \eqref{eq:regular-res} we may bound
the radial factor by $(1+r_mh^3)t$ in place of $t$, since $t=hs$ and the
Green kernels are nonnegative. It follows that
\[
 \|v_m-\phi_m\|_{\mathcal E}^2
 \le 2h^7(\tfrac58 r_m)^2+2h^8(\tfrac{23}{25}u_m)^2
       +\frac{(1+r_mh^3)^2N_n}{(1/u_m-1/121)^2}.
\]
The bound $N_n\le29/(20\cdot9^7)$ holds for all $n\ge9$
since $7\cdot13/5-8(207/20)h>0$ on $0<h\le1/9$.
Substituting this and $h\le1/9$ gives
\[
 \|v_0-\phi_0\|_{\mathcal E}^2<13\cdot10^{-6}<\left(\frac1{250}\right)^2,
 \qquad
 \|v_1-\phi_1\|_{\mathcal E}^2<96\cdot10^{-6}<\left(\frac{21}{2000}\right)^2 .
 \qedhere
\]
\end{proof}

We prove Lemma~\ref{lem:profile-bounds} at the
\hyperref[pf:profiles]{end of Section~\ref*{sec:angular12}}.
We first prove that the three weighted norms are finite and estimate the
Green kernel at high frequencies.

\smallskip\noindent\emph{Behavior at the two ends.}
The only singularity on the boundary is
at $(s,\varphi)=(0,0)$ modulo $2\pi$. Near this point,
$A=O((s+|\varphi|)^{-4h})\in L^4$ since $16h<2$.
The local substitution $u=e^{imh\varphi}G_m$ eliminates the first
derivative and gives $-\Delta u=\lambda h^2e^{-2hs}Au$ with zero trace on
$s=0$. Planar Sobolev embedding gives $u\in L^{12}$, whence $Au\in L^3$.
Boundary regularity yields $u\in W^{2,3}\subset C^1$. Thus $u=O(s)$ and
$\nabla(Au)=O((s+|\varphi|)^{-4h})\in L^4$. The right side is therefore
H\"older continuous by Morrey's inequality. Schauder estimates give
bounded second derivatives of $G_m$, and the zero trace implies
$\partial_\varphi G_m=O(s)$.
At the center $|m+jn|\ge n-1$ for $j\ne0$, so the Taylor polynomial
through degree $n-2$ contains only frequency $m$. Hence $Y_m$ and its
first two derivatives decay as $O(e^{-(1-h)s})$.

Let $U^0$ be the solution of zero angular mean obtained by keeping
only $e^{-2hs}\Pi_{\ge1}(A(G_m)_0/h)$ in the real equation. Thus we
remove the zero Fourier mode before applying the Green operator.
For $p\ge1$ we need the estimates
\begin{equation}\label{eq:even-odd-Green}
 0\le U^0_p\le U_p,\qquad -i V_p\ge 2mp\,\mathcal G_p U^0_p .
\end{equation}
We decompose the source in \eqref{eq:angular-source} into
$f=e^{-2hs}A_p(G_m)_0/h$ and a nonnegative remainder, which
is no smaller at $-p$ than at $p$. By Lemma~\ref{lem:binomial-seven},
\[
 (AY_m)_{-p}-(AY_m)_p=
 \sum_{j=1}^\infty (A_{p-j}-A_{p+j})\big((Y_m)_{-j}-(Y_m)_j\big)\ge0 .
\]
Since the kernel decreases in $a$, the remainder contributes
nonnegatively to both bounds. For the common source $f$ we use
$\cosh(mht)\ge1$ and $\sinh(mht)\ge mht$ in the kernel integral to obtain
\[
 \frac{\mathcal G_{p-mh}+\mathcal G_{p+mh}}2\ge\mathcal G_p,\qquad
 \frac{\mathcal G_{p-mh}-\mathcal G_{p+mh}}{2h}
 \ge -m\,\partial_p\mathcal G_p=2mp\,\mathcal G_p^2.
\]
Differentiation of the kernel equation with respect to $p$ gives zero
boundary values and removes the jump in the derivative. Hence
\[
 -\partial_p\mathcal G_p(s,y)=
 2p\int_0^\infty\mathcal G_p(s,t)\mathcal G_p(t,y)\,dt .
\]
Since $U^0_p=\mathcal G_p f$, this proves \eqref{eq:even-odd-Green}.

\smallskip\noindent\phantomsection\label{lem:angular-tail}\emph{The angular tail.}
Suppose $0\le(G_m)_0\le (1+3h^3)s$. Put
$t_j=jc_j/(2h)=\prod_{i=1}^{j-1}(1+2h/i)$ for $j\ge1$.
For $p\ge2$ we have
\begin{gather}\label{eq:primary20}
 2p e^{s/2}(U^0)_p\le s b_p(s),\qquad
 b_p(s)=C_p(1+ps)e^{-(p-1/2)s},\\
 C_p=(1+3h^3)p\sum_{j\ge p}\frac{c_{j-p}t_j}{j(j+h)^2}.\notag
\end{gather}
Each term $c_{j-p}c_j e^{-(2j-p)s}$ in $A_p$ leads to
$u=\mathcal G_p(y e^{-(p+v)y})$ with $v=2(j-p+h)$. Factoring the
differential operator gives
\begin{align*}
 u'(s)+pu(s)&=e^{ps}\int_s^\infty y e^{-(2p+v)y}\,dy,\\
 4(j+h)^2 e^{ps}u(s)
 &=\int_0^s(1+(2p+v)y)e^{-vy}\,dy
 \le\int_0^s(1+2py)\,dy=s(1+ps).
\end{align*}
Summing the expansion gives the first inequality. For the higher
harmonics we derive a rational recurrence. Write
$(a)_j=a(a+1)\cdots(a+j-1)$ with $(a)_0=1$. We retain the term $j=p$ in
$C_p$ and bound the remaining terms by
\[
 \frac{c_j}{(j+h)^2}\le\frac{(2h)_{j-1}}{(j+1)!},
 \qquad (j+h)^2-(j-1+2h)(j+1)=(1-h)^2 .
\]
Since $c_k=(2h)_k/k!$, shifting the remaining sum by $p$ gives
\[
 \frac{C_p}{1+3h^3}\le
 \frac{t_p}{(p+h)^2}+\frac{t_{p-1}(D_p-1)}{p^2-1},
 \qquad D_p=\sum_{k=0}^\infty c_k\frac{(p-1+2h)_k}{(p+2)_k}.
\]
Taking the ratios of successive summands $a_{p,k}$, we obtain
\[
 \frac{p+2-2h}{p+2}a_{p+1,k}-a_{p,k}
 =\frac{k a_{p,k}-(k+1)a_{p,k+1}}{p-1+2h},
 \qquad
 (k+4)a_{2,k+1}\le(k+4h)a_{2,k}.
\]
We sum the first identity over $k\ge0$, observing that $k a_{p,k}\to0$
since $a_{p,k}\le(p)_k/(p+2)_k$. In the second inequality we subtract
$(k+3)a_{2,k}$ and sum over $k\ge1$. Thus
\[
 D_{p+1}=\frac{p+2}{p+2-2h}D_p,\qquad
 D_2\le1+\frac{2h(1+2h)}{3-4h}\le1+h .
\]
By induction $D_p\le1+2h(p-1)$. Thus
\[
 \frac{p^2 C_p}{(1+3h^3)t_p}
 \le D_p+\frac{D_p-1}{p^2-1}-\frac{h(2p+h)}{(p+h)^2}
 \le D_p,
\]
since $2(p+h)^2\le(p+1)(2p+h)$. For $p\ge2$ we have
\[
 \log\frac{t_{p+1}D_{p+1}}{t_pD_p}
 \le 2h\left(\frac1p+\frac1{p+2-2h}\right)
 \le\frac{4h}{p+1/2}\le 4h\log\frac{p+1}p.
\]
Clearing denominators gives the middle inequality, and convexity at the
midpoint gives the last. In particular,
\begin{equation}\label{eq:primary-tail}
 C_p\le B(6/p)^{2-4h}\quad(p\ge6),\qquad
 B=\frac{(1+3h^3)t_6D_6}{36}\le\frac3{50},
\end{equation}
where we take $h=1/9$ and
$D_6\le(229/207)(18/17)(45/43)(27/26)(63/61)$.
This gives $B\le2283209005/38718842643<3/50$.

Monotonicity of the Green kernel yields a common estimate for all
harmonics $|j|\ge k$. For each integer $k\ge1$ put
\[
 \mathbf G_k(\mathfrak f)(s)=
 \int_0^\infty e^{(s-y)/2}\mathcal G_k(s,y)\mathfrak f(y)\,dy .
\]
Splitting the integral at $s$ gives the two terms
\[
 S_-(s)=\int_0^s e^{-(k-1/2)(s-y)}\mathfrak f(y)\,dy,\qquad
 S_+(s)=\int_s^\infty e^{-(k+1/2)(y-s)}\mathfrak f(y)\,dy .
\]
\begin{lemma}[Green kernel bound]\label{lem:common-angular-green}
Let $u$ solve $-\Delta u=f$ on the half-cylinder, with zero values
at $s=0$ and at infinity. If $f_j=0$ for $|j|<k$ and
$e^{s/2}\|f_\varphi\|_2\le \mathfrak f(s)$, then
\[
 e^{s/2}\big(\|u_\varphi\|_2,\|u_{\varphi\varphi}\|_2,\|\mathcal D u\|_2\big)
 \le\left(\mathbf G_k(\mathfrak f),\frac{S_-+S_+}2,
 \sqrt{\frac{(S_-+e^{-2ks}S_+)^2+S_+^2}2}\right).
\]
The inequality holds componentwise.
\end{lemma}
\begin{proof}
Each Fourier coefficient solves $-u_j''+j^2 u_j=f_j$.
For $p=|j|\ge k$ we have $\mathcal G_p\le\mathcal G_k$,
$2p\mathcal G_p\le e^{-p|s-y|}$ and
\[
 e^{p|s-y|}(p\mathcal G_p+\partial_s\mathcal G_p,\,
             p\mathcal G_p-\partial_s\mathcal G_p)
 =\begin{cases}
 (0,1-e^{-2py}),&y<s,\\
 (1,-e^{-2ps}),&y>s.
 \end{cases}
\]
The triangle inequality in $\ell^2$ gives the first two estimates. It
also bounds the weighted norms of $j(|j|u_j\pm u'_j)$ by $S_+$ and
$S_-+e^{-2ks}S_+$, respectively. The third estimate follows from the
parallelogram identity.
\end{proof}

\smhead{A sign criterion on the half-line}
The Green operators preserve finite sums of polynomials times
exponentials. We use the following sign criterion for such sums.

\begin{lemma}\label{cl:exponential-sign}
Let $P(s)=\sum_\nu p_\nu(s)e^{-\nu s}\ne0$ be a real exponential
polynomial. List the exponents in decreasing order, each $\nu$
occurring $1+\deg p_\nu$ times, and denote the list by
$\lambda_0,\ldots,\lambda_{d-1}$. Put
\begin{equation}\label{eq:exp-tail}
 P_0=P,\qquad P_{j+1}=(\partial_s+\lambda_j)P_j,\qquad
 b_j=P_j(0)\quad(0\le j<d).
\end{equation}
For $\sigma\ge\lambda_0$ define $C$ by
\[
 (Cv)_j=(\sigma-\lambda_j)v_j+v_{j+1},\qquad v_d=0.
\]
If for some integer $r\ge0$,
\[
 (C^k b)_0\ge0\quad(0\le k<r),\qquad C^rb\ge0
\]
componentwise, then all the Taylor coefficients of $e^{\sigma s}P(s)$
are nonnegative. In particular $P(s)>0$ for $s>0$.
\end{lemma}
\begin{proof}
Since $P_d=0$, the column $W=e^{\sigma s}(P_0,\ldots,P_{d-1})^t$
satisfies $W'=CW$ and $W(0)=b$. Thus $k![s^k]W_0=(C^kb)_0$. As $C$ has
nonnegative entries, the hypothesis gives the assertion for every $k$.
Since $P\ne0$, at least one coefficient is positive.
\end{proof}

As the exponents are at most nine, we may take $\sigma=13$ throughout. We
obtain $b$ from
\begin{equation}\label{eq:exp-polynomial}
 b_j=\sum_\nu p_\nu(0),\qquad
 p_\nu\longleftarrow p_\nu'+(\lambda_j-\nu)p_\nu.
\end{equation}
Starting with $b$, we take the first entry of each successive column
before multiplying it by $C$. After $r$ steps we append the entire final
column to these entries. This gives a quantitative bound. If the list
begins with $m\le r+d-1$ zeros and each subsequent entry is at least
$\delta>0$, then
\[
 P(s)\ge \delta e^{-13s}s^m/m!\qquad(s\ge0).
\]
Indeed, the final column is nonnegative. If $m\ge r$, its first $m-r$
entries vanish. Since $C$ has ones on the superdiagonal, $(C^mb)_0$
equals entry $m-r$ of that column, counting from zero. For $m<r$ this
coefficient is already in the list. The Taylor expansion in the lemma
gives the bound.

For rational data the calculation uses only rational arithmetic. For
$R=\mathbf G_k(f)$ put $a=k-1/2$ and $b=k+1/2$. Then
\begin{equation}\label{eq:green-recursion}
 (b-\partial_s)S_+=f,\qquad (\partial_s+a)R=S_+,\qquad R(0)=0.
\end{equation}
Indeed $2kR=S_-+S_+-e^{-as}S_+(0)$. For a summand
$p(s)e^{-\lambda s}$ of $f$, $\lambda\ge0$, the polynomial
coefficients of $S_+$ and a particular solution for $R$ are
successively
\[
 -\mathcal I_{-b-\lambda}p,\qquad
 \mathcal I_{a-\lambda}(-\mathcal I_{-b-\lambda}p),\qquad
 \mathcal I_d p=
 \begin{cases}
 \displaystyle\sum_{i=0}^{\deg p}(-1)^ip^{(i)}/d^{i+1},&d\ne0,\\
 \displaystyle\int_0^s p(t)\,dt,&d=0.
 \end{cases}
\]
To impose the boundary condition, subtract the value of the particular
solution at zero times $e^{-as}$. The formulas follow from
$(\partial_s+d)\mathcal I_d p=p$ and the integral representation of
$S_+$.
\proofmark{Estimates for the regular modes}{bb-profiles}
\begin{proof}[Proof of Lemma~\ref{lem:profile-bounds}]\phantomsection\label{pf:profiles}
We estimate the frequencies of order at least two together. For the first
frequency we apply $\mathbf G_1$ twice to estimate the even and odd
parts. In subtracting the two equations we keep the signs of both
contributions.
Put $h_*=1/9$, $\vartheta=h/h_*=9h$ and $Z^\sharp=\vartheta Z$. With
$V=h^{-1}\Im Y_1$ we also prove
\begin{equation}\label{eq:profile-auxiliary}
 [Y_m]\le\tfrac75se^{-s/2},\quad
 \vartheta\mathcal X_*(V)\le\tfrac72,\quad
 \mathcal X_0(Z^\sharp)<0.55,\quad\mathcal X_1(Z^\sharp)<0.62 .
\end{equation}
The other two bounds we need with this scaling are
\begin{equation}\label{eq:profile-small}
 \vartheta\mathcal X_1(Y_m)\le\tfrac{167}{200},\qquad
 \vartheta\mathcal X_1(V)\le\tfrac{21}{20}.
\end{equation}
Put $(b_U,b_V)=(79/200,47/100)$.
\begin{claim}[Interpolation of the bounds on the modes]
For $0\le\vartheta\le1$ define
\[
 \begin{aligned}
 x_U&=0.92(1-\vartheta)+0.835\vartheta,&
 w_U&=2.1(1-\vartheta)+1.6\vartheta,\\
 x_V&=1.3(1-\vartheta)+1.05\vartheta,&
 w_V&=5(1-\vartheta)+3.5\vartheta .
 \end{aligned}
\]
Each of these functions $c$ satisfies $\vartheta c(\vartheta)\le c(1)$.
\end{claim}
\begin{proof}[Proof of the claim]
Since $c$ is decreasing and affine, the product is concave.
Its derivative at $\vartheta=1$ is $2c(1)-c(0)>0$ in all four
cases. Thus the product is increasing.
\end{proof}
We may therefore compare the individual modes on the full interval
$0\le h\le1/9$. To estimate the mean and the other modes simultaneously,
let $K\ge1$ be the least constant for which the following inequalities
hold after division of both profiles by $K$. Here $u=U,V$.
\begin{gather*}
 (G_m)_0\le (1+3h^3)d_0,\qquad [Y_m]\le\tfrac75se^{-s/2},\qquad
 \mathcal X_1(u)\le x_u,\qquad \mathcal X_*(u)\le w_u,\\
 \max\{\mathcal X_1(\Pi_{\ge2}u),\mathcal X_*(\Pi_{\ge2}u)\}\le b_u .
\end{gather*}
Regularity at the endpoints ensures the existence of such a $K$. Indeed,
$d_0(s)/s\to1$ at zero, and $d_0$ tends to a positive limit at infinity,
where the regular profiles are bounded. The angular norms are finite and
Cauchy--Schwarz gives $[Y_m]\le(\pi/\sqrt3)\|\partial_\varphi Y_m\|_2$.
Thus the least $K$ is the maximum of one and the suprema of the ratios in
these inequalities.
Until we have proved $K=1$, the upper bounds in Steps~1 and~2 for the
angular modes refer to the profiles divided by $K$. The equations are
preserved by this scaling. The disk functions $d_m$ retain their original
normalization.
To prove $K=1$, it suffices to improve all the angular bounds by a common
factor strictly below one. If $K>1$, applying
Lemma~\ref{lem:angular-average} before rescaling gives a uniform
improvement in the bound on the mean as well,
\[
 (G_m)_0\le d_m+Kr_mh^3d_0\le(1+3Kh^3)d_0<K(1+3h^3)d_0.
\]
We could then decrease $K$, contrary to its choice.

\pdfbookmark[3]{Higher frequencies}{detail-8360}
\smallskip\noindent\emph{Step 1. Frequencies of order at least two.}
We first estimate the Fourier coefficients of the density $A$. Put
$\sigma=(1+2h)^2$. Since $(1+2h/i)^2\le1+(\sigma-1)/i$ for $i\ge1$,
\[
 \sum_{j=2}^\infty t_j^2q^{2j-2}\le(1-q^2)^{-\sigma}-1
 \le\sigma q^2(1-q^2)^{-\sigma}.
\]
Put $L=2\sqrt2\,s e^{-s/2}(1-q^2)^{-1/2-4h-2h^2}$.
The bound on $A_j$ and Parseval give
\[
 \frac{s e^{s/2}}h\|A_\varphi\|_2\le L,\qquad
 \frac{s e^{s/2}}h\|\Pi_{\ge2} A_\varphi\|_2\le (1+2h)qL .
\]
To estimate $Au$ we differentiate $u+(A-1)u$ and use $|A-1|\le A_+-1$ and
$\|u\|_\infty\le[u]$. Thus
\begin{gather*}
 2\|\Pi_{\ge2} u_\varphi\|_2\le\|\Pi_{\ge2}u_{\varphi\varphi}\|_2,\quad [U]=[Y_m],\quad [V]\le(\pi/\sqrt3)\|V_\varphi\|_2,\\
 e^{s/2}\|\Pi_{\ge2}\partial_\varphi(e^{-2hs}Au)\|_2\le e^{(1/2-2h)s}\big(\|\Pi_{\ge2}u_\varphi\|_2+(A_+-1)\|u_\varphi\|_2+[u]\|A_\varphi\|_2\big)\le T_u,\\
 T_u=e^{-2hs}\left(b_u\min(s,1/2)+(A_+-1)\min(x_us,w_u)+h c_u e^{-s/2}L\right),\quad c_U=\tfrac75,\quad c_V=\tfrac{91}{50}x_V .
\end{gather*}
Under the assumptions $\mathcal X_*(Z^\sharp)\le2$ and
$\mathcal X_1(Z^\sharp)\le0.64$ we shall also need the corresponding
bound for all frequencies of the differentiated product,
\[
 T_{Z^\sharp}=e^{-2hs}\left(A_+\min(0.64s,2)+1.82\cdot0.64h e^{-s/2}L\right).
\]
For $|j|\ge2$ we use the following bounds in
Lemma~\ref{lem:common-angular-green},
\[
 \begin{aligned}
 \Pi_{\ge2}(U-U^0)&\colon\quad h^2(\tfrac{1469}{100}T_U+2b_V),\\
 \Pi_{\ge2} V&\colon\quad 2b_U+h^2(\tfrac{1469}{100}T_V+b_V\min(s,1/2)).
 \end{aligned}
\]
The first line bounds the source in the real equation after omission of
$-m^2h^2 U$. Its Fourier coefficients are nonnegative since those of $AU$
and $-V_\varphi$ are nonnegative. By positivity of the Green kernel and
\eqref{eq:even-odd-Green}, each coefficient of $U-U^0$ lies between zero
and the corresponding coefficient of the larger solution. Parseval's
identity gives both estimates for the angular derivatives.

This comparison applies here only to the angular derivatives. To
integrate the two bounds explicitly, we use
\begin{equation}\label{eq:green-envelope}
 s(A_+-1)\le\tfrac{12}5h,\qquad
 e^{-s/2}L\le\sqrt2\,\frac{s}{\sinh s},\qquad
 T_U\le\tfrac{13}{20}e^{-2hs},\qquad
 T_V\le\tfrac{41}{50}e^{-2hs}.
\end{equation}
Concavity of $x^{8h}$ gives $s(A_+-1)\le8hs((1-e^{-s})^{-1/2}-1)$. To
bound the factor multiplying $8h$ by $3/10$, we square both sides. The
inequality reduces to
\[
 (60s+9)\frac{e^s-1}{s}-100s
 \ge 10s(s-1/2)^2+\tfrac{83}2s^2-38s+9>0,
\]
where we used $e^s\ge1+s+s^2/2+s^3/6$.
The second bound in \eqref{eq:green-envelope} follows from
$1/2+4h+2h^2\le1$. Thus
$e^{2hs}T_u\le b_u/2+12hx_u/5+\sqrt2 h c_u$.
Using $hx_U\le167/1800$ and $hx_V\le7/60$ gives the other two bounds.

Write $\mathcal X_j(u;s)$ for the quantity inside the supremum. By \eqref{eq:primary20},
\[
 \mathcal X_1(\Pi_{\ge2}U^0;s)^2\le \tfrac12\sum_{p=2}^\infty  b_p(s)^2,\qquad
 e^s\|\Pi_{\ge2} U^0_{\varphi\varphi}\|_2^2\le \tfrac12\sum_{p=2}^\infty (psb_p(s))^2.
\]
For $p\ge6$ put $x=ps$. Then
\[
 \max(1,ps)b_p(s)\le C_p\max(1,x)(1+x)e^{-11x/12}\le \tfrac{101}{100}C_p.
\]
The maximum of $(1+x)e^{-11x/12}$ is $(12/11)e^{-1/12}$. The maximum of
$x(1+x)e^{-11x/12}$ occurs at the positive zero of $11x^2-13x-12$, which
lies in $(39/22,9/5)$. Thus it is less than $(9/5)(14/5)e^{-13/8}<1$ by
the Taylor sum through degree six. We estimate $p=6$ separately. For
$p\ge7$ the integral of a convex function over $[p-1/2,p+1/2]$ bounds its
value at $p$. Hence
\eqref{eq:primary-tail} gives
\[
 \sum_{p=6}^\infty \frac{C_p}{p}\le B\left(\frac16+\frac{12/13}{2-4h}\right),
 \qquad
 \sum_{p=6}^\infty C_p^2\le B^2\left(1+\frac{6(12/13)^2}{3-8h}\right).
\]
Here we used $2-4h\ge1$ and $3-8h\ge2$ in the powers of $12/13$.

To obtain estimates for the higher modes uniform in $n$, we use the
recurrence for $D_p$ at $h=1/9$. This gives
\[
 C_2<\tfrac{311}{1000},\quad C_3<\tfrac{168}{1000},\quad C_4<\tfrac{108}{1000},\quad C_5<\tfrac{76}{1000},\quad \sum_{p=5}^\infty C_p^2<\tfrac{19}{1000}.
\]
Here $t_p/(p+h)^2$ increases with $h$ since $2/(1+2h)>2/(p+h)$.
For $x=ps$ the factor $(1+x)e^{-x+s/2}$ is at most
$(4/3)e^{-1/4}<26/25$.
\begin{numlemma}[A bound for the second derivative]
For $0\le s\le4/5$ we have
\[
 100ps(1+ps)e^{-ps+s/2}\le
 \begin{cases}126 &p=2,\\114 &p\ge3.\end{cases}
\]
For $s\ge4/5$ we have
\[
 100ps(1+ps)e^{-ps+s/2}\le
 \begin{cases}136 &p=2,\\111 &p=3,\\82 &p=4,\\55 &p\ge5.\end{cases}
\]
\end{numlemma}
\begin{proof}[Proof of the numerical lemma]
For fixed $x$ this expression decreases with $p$. For $p=2,3$ it attains
its maximum at the positive root of $3x^2-5x-4=0$ and at $2$,
respectively. The first root lies between $2.257$ and $2.258$.
For $s\le4/5$ the maximum at $p=2$ is therefore attained at
$s=4/5$. For $p\ge3$ we may use the unrestricted maximum at $p=3$.
For $s\ge4/5$ and $p\ge3$ we need only take $s=4/5$ since
$x\ge12/5$ and the maximum occurs at $x\le2$. We obtain the bounds from
$\sum_{j=0}^{12}t^j/j!\le e^t$ for $t\ge0$.
\end{proof}
On the two intervals we thus have the following upper bounds
for twice the squared norm of the second derivative, respectively,
\begin{align*}
 &(0.311\cdot1.26)^2+1.14^2(0.168^2+0.108^2+0.019),\\
 &(0.311\cdot1.36)^2+(0.168\cdot1.11)^2+(0.108\cdot0.82)^2+0.55^2\cdot0.019.
\end{align*}
Both are below $2(17/50)^2$. Similarly
$(26/25)^2(0.311^2+0.168^2+0.108^2+0.019)<2(3/10)^2$. Thus
\begin{equation}\label{eq:primary-uniform}
 \mathcal X_1(\Pi_{\ge2}U^0)<\tfrac3{10},\qquad
 \mathcal X_*(\Pi_{\ge2}U^0)<\tfrac{17}{50}.
\end{equation}

To integrate the remaining two sources we apply
\eqref{eq:green-recursion} with $a=k-1/2,\ b=k+1/2$ and
$R=\mathbf G_k(\mathfrak f)$.
For $k\ge2$, $g=0$ or $2h$ and $\mathfrak f(s)=e^{-gs}$, we have
\begin{gather*}
 S_-(s)=\frac{e^{-gs}-e^{-as}}{a-g},\qquad
 S_+(s)=\frac{e^{-gs}}{b+g},\\
 \frac{R(s)}s=\frac{e^{-gs}-e^{-as}}{s(a-g)(b+g)}
 =\frac1{b+g}\int_0^1 e^{-s(g+(a-g)t)}\,dt .
\end{gather*}
The last expression decreases from $1/(b+g)$. A constant source gives the
following formula, also used in Section~\ref{sec:fourier-remainder},
\begin{equation}\label{eq:green-constant}
 \frac{\mathbf G_k(1)(s)}{s}=\frac{1-e^{-as}}{a b s}
  \le\frac{1}{b(1+as/2)}.
\end{equation}
The inequality $(1-e^{-t})(1+t/2)\le t$ for $t\ge0$ follows by differentiation.

To complete Step~1 we estimate the two sources for $n\ge9$. When $k=2$,
the sources for $U-U^0$ and $V$ are bounded by $B+D(9h)^2e^{-2hs}$ with
the respective pairs of coefficients
\[
 (B,D)=\left(\frac{2b_V}{81},\frac{1469}{8100}\frac{13}{20}\right),
 \qquad
 \left(2b_U+\frac{b_V}{162},\frac{1469}{8100}\frac{41}{50}\right).
\]
Thus $R(s)/s\le(B+D)/b$, which is less than $52/1000$ and $378/1000$,
respectively. For $s\le8$ both integrals $S_-$ and $S_+$ attain their
maxima at $h=1/9$. Indeed, $h^2e^{-2hy}$ increases with $h$ for
$0\le y\le8$, and so does $h^2e^{-2hs}/(b+2h)$ since $s+1/(b+2h)<9$. At
$h=1/9$ put $g=2/9$ and $y=e^{-as}$. Then
\[
 S_-+S_+=\frac{16B}{15}+cy^{4/27}-dy,\qquad
 c=D\left(\frac1{a-g}+\frac1{b+g}\right),\qquad
 d=\frac Ba+\frac D{a-g}.
\]
The last two terms have maximum
$(23c/27)(4c/(27d))^{4/23}$. Raising both sides to the power $23$ shows that
the factor with fractional exponent is less than $76/100$ and $57/100$,
respectively. For $s\ge8$ we have
$(9h)^2e^{-2hs}\le e^{-16/9}<1/5$, so that
\[
 S_-+S_+\le\frac{16B}{15}+\frac D5\left(\frac1{a-g}+\frac1b\right).
\]
In both ranges the upper bounds for $(S_-+S_+)/2$ are strictly less than $51/1000$ and $465/1000$,
respectively. Together with \eqref{eq:primary-uniform} this gives
\begin{equation}\label{eq:high-harmonics}
 \max_{j\in\{1,*\}}\mathcal X_j(\Pi_{\ge2}U)<\tfrac{391}{1000}<b_U,
 \qquad
 \max_{j\in\{1,*\}}\mathcal X_j(\Pi_{\ge2}V)<\tfrac{465}{1000}<b_V.
\end{equation}

\pdfbookmark[3]{The first harmonic}{detail-8476}
\smallskip\noindent\emph{Step 2. The first harmonic.}
By Lemma~\ref{lem:binomial-seven} and the bounds on the two components,
\[
 0\le \sqrt2 e^{s/2}(U_1,-iV_1)\le (z,z_V),\qquad
 z=\min(x_Us,w_U),\quad z_V=\min(x_Vs,w_V).
\]
Put
\begin{align*}
 C_h&=(1-q^2)^{-2h},\quad L_0=2\sqrt2 e^{-(2h+1/2)s},\quad
 L_1=L_0\big(1+(1+2h)(C_h-1)/2\big),\\
 \mathcal R(z,x)&=\big(2h(C_h-1)+h(1+2h)q^2 C_h\big)z+(A_+-1)xs/2 .
\end{align*}
Since the binomial coefficients decrease,
\[
 L_0\le\sqrt2 e^{(1/2-2h)s}A_1/h\le L_1,\qquad  A_0-1+A_2\le2h(C_h-1)+h(1+2h)q^2 C_h.
\]
Evenness of $U$ and oddness of $V$ allow us to bound the contributions of
frequencies $1,-1$ by means of $A_0-1+A_2$. For the remaining
frequencies, $e^{s/2}\|\Pi_{\ge2}u\|_2\le b_us/2$ gives
$\sqrt2 e^{s/2}|u_j|\le b_us/2$ for $|j|\ge2$ since the functions are
real. Using $\sum_{j\ne0}A_j\le A_+-1$, we obtain
\[
 \sqrt2 e^{s/2}|((A-1)u)_1|\le \mathcal R(z_u,b_u)
 \qquad(u=U,V,\quad z_U=z).
\]
For both components take
\[
 \varepsilon_U=0.89,\qquad \varepsilon_V=1.08,\qquad
 e_h=0.84h(1/2+h).
\]
We claim that on the entire half-line
\[
 s(C_h-1)\le0.84h q,\qquad sq^2 C_h\le0.245,\qquad
 \mathcal R(z_u,b_u)\le\varepsilon_u h.
\]
In the series for $(1-y)^{-2h}$ each coefficient of degree at
least two is bounded by $h(1+2h)$. Thus
\[
 \frac{s(C_h-1)}{hq}\le\frac{s}{\sinh s}
       \big(1-\tfrac7{18}e^{-2s}\big)\le0.84 .
\]
For the last inequality we use $\sinh s/s\ge1+s^2/6$ and
$0.14s^2+(7/18)e^{-2s}>0.16$. The latter follows from the tangent to the
exponential at $0.7$. For the second assertion use
$sq^2 C_h\le se^{-2s}+0.094e^{-3s}$, with $s\le0.15$ or
$se^{-2s}\le1/(2e)$ for $s\ge0.15$. For the last assertion use
\[
 (1.68h+0.245(1+2h))x_u+1.2 b_u<\varepsilon_u
\]
at $h=h_*$. Indeed, each left side increases with $h$, as follows on
substituting the affine expressions for $x_U,x_V$.

\smhead{Two applications of the same kernel}
Set $B=1.41422>\sqrt2$. For $u\ge z$, $v\ge z_V$ put
\begin{equation}\label{eq:two-green}
 \begin{aligned}
 f&=2B(1+3h^3)(s+e_hq)e^{-(1/2+2h)s},\\
 \widehat u&=\mathbf G_1\big(f+h^2[(13.69u+14.69\varepsilon_U h)e^{-2hs}+2v]\big),\\
 \widehat v&=\mathbf G_1\big(2\widehat u+h^2(13.69v+14.69\varepsilon_V h)e^{-2hs}\big).
 \end{aligned}
\end{equation}
Since $\lambda e^{-2hs}-m^2\le13.69e^{-2hs}$ and
$sL_1\le 2\sqrt2\,e^{-(1/2+2h)s}(s+e_hq)$, we may apply positivity of the
kernel successively to the two real equations to obtain
\[
 \sqrt2 e^{s/2}(U_1,-i V_1)\le(\widehat u,\widehat v).
\]
Denote the resulting pair by $(u_a,v_a)$ for $(w_U,w_V)$ and by
$(u_s,v_s)$ for $(x_Us,x_Vs)$.

\smhead{Interpolation in $h$}
For $0\le t\le1$, $r>0$ and $y\ge0$, we have
\begin{equation}\label{eq:scaled-exponential}
 t^r e^{-ty}\le t e^{-y}+(1-t)e^{-r}.
\end{equation}
Indeed, for $0<t<1$ the maximum of the difference of the two
exponential terms occurs at $e^{-(1-t)y}=t^r$. Its value is
$(1-t)t^{r/(1-t)}\le(1-t)e^{-r}$.

Let $u^*,v^*$ denote either pair at $\vartheta=1$. Each affine bound $c$
satisfies $c(\vartheta)/c(1)\le1+(1-\vartheta)/2
\le\vartheta^{-1/2}$. Thus
$\vartheta^2(u,v)\le
\vartheta^{3/2}(u^*,v^*)$. For either component $w$ in
\eqref{eq:two-green} we claim that
\[
 w\le (1-\vartheta)w^{[0]}+\vartheta w^{[1]} .
\]
Here $w^{[1]}$ denotes the value at $h=h_*$. We define $w^{[0]}$ by
applying the same operators with
\[
 \begin{aligned}
 f^{[0]}&=2B\big(s+0.37(1+3h_*^3)e_{h_*}q\big)e^{-s/2},\\
 \widehat u^{[0]}&=\mathbf G_1\big(f^{[0]}+
  h_*^2(0.224\cdot13.69u^*+0.05\cdot14.69\varepsilon_Uh_*)\big),\\
 \widehat v^{[0]}&=\mathbf G_1\big(2\widehat u^{[0]}+
  h_*^2(0.224\cdot13.69v^*+0.05\cdot14.69\varepsilon_Vh_*)\big).
 \end{aligned}
\]
Indeed, $(1+3h^3)e^{-2hs}$ is convex in $h$ since
$4(1+3h^3)s^2-36h^2s+18h\ge0$. For the term containing $e_h$ we use
$e_h\le\vartheta e_{h_*}$ and \eqref{eq:scaled-exponential} with $r=1$.
For the other exponential terms we take $r=3/2,3$, respectively. The
three constants above bound $e^{-1},e^{-3/2},e^{-3}$. Finally
$h^2v\le\vartheta h_*^2v^*$. Integration proves the claim.

\smhead{Adding the harmonics}
Put $P=1+3s/4$, $g_j=(1+js)e^{-(j-1/2)s}$ and
$(c_2',c_3',c_4',c_5')=(0.311,0.168,0.108,0.076)$.
For $j=2,3$ the recurrence in Step~1 gives the refinement
\begin{equation}\label{eq:tail-chord}
 C_j\le (1-\vartheta)/j^2+\vartheta c_j' .
\end{equation}
Indeed, in the upper bound for $C_j$ we use the preceding estimate of
$D_2$ and, for $j=3$, the identity $D_3=4D_2/(4-2h)$. We subtract this
upper bound from the right side of \eqref{eq:tail-chord} and multiply by
$(j+h)^2(3-4h)(4-2h)^{j-2}$. The resulting polynomial has degree $j+5$
and nonpositive coefficients from degree two on. It vanishes at zero and
is positive at $h_*$.

We have $\sum_{j\ge6}C_j/j<0.0457$ by \eqref{eq:primary-tail}.
By \eqref{eq:green-constant} applied to the sources of Step~1,
\[
 \big(\mathcal X_1(\Pi_{\ge2}(U-U^0);s),
       \mathcal X_1(\Pi_{\ge2}V;s)\big)
 \le (d_U,d_V)/P,\qquad
 (d_U,d_V)=(0.052\vartheta,0.378).
\]
For $U-U^0$ we used $h^2\le\vartheta/81$. Define
\[
 \begin{aligned}
 H_1&=\sum_{j=2}^3\left(\frac{1-\vartheta}{j^2}+\vartheta c_j'\right)g_j/j
       +\sum_{j=4}^5 c_j'g_j/j+0.0457g_6,\\
 H_2&=\tfrac12\left(\sum_{j=2}^4(c_j'g_j)^2+0.019g_5^2\right),\qquad
 H_3=\tfrac65 H_2+6d_U^2/P^2 .
 \end{aligned}
\]
Since $g_j$ decreases with $j$, $H_1$ bounds $\sum_{j\ge2}b_j(s)/j$ and
$H_2$ bounds $\mathcal X_1(\Pi_{\ge2}U^0;s)^2$. Thus
$\mathcal X_1(\Pi_{\ge2}U;s)^2\le H_3$ by Cauchy's inequality.

Let $A_U,A_V$ interpolate between $(2.05,4.60)$ at zero and
$(1.50,3.40)$ at one.
\begin{claim}[The first harmonics and the sum of the higher harmonics]
With the preceding affine bounds the following inequalities hold.
\begin{equation}\label{eq:single-modes}
 \begin{aligned}
 (u_a,v_a)&<(A_U,A_V),\\
 B u_s/s+H_1+1.136d_U/P&<1.4,\\
 (u_s/s)^2+H_3+(h_*x_V(1))^2&<x_U^2,\qquad
 (v_s/s)^2+d_V^2/P^2<x_V^2.
 \end{aligned}
\end{equation}
\end{claim}
We explain why these inequalities suffice. Since $[Y_m]=[U]$,
Cauchy's inequality bounds the contribution of
the higher coefficients of $U-U^0$ to $e^{s/2}[U]/s$ by
$\sqrt{\pi^2/3-2}\,d_U/P<1.136d_U/P$. For the third line we use
Parseval's identity and orthogonality of the real and imaginary parts. In
the first sum of squares the imaginary part contributes at most
$h^2\mathcal X_1(V)^2$. The last inequality first gives
$\mathcal X_1(V)<x_V$, whence $h\mathcal X_1(V)\le h_* x_V(1)$.

\begin{proof}[Proof of the claim]
We replace the four components by their affine upper bounds and take
square roots in the last line. Each left side of \eqref{eq:single-modes}
is then convex in $\vartheta$, since it is affine or the Euclidean norm
of an affine vector. Each right side is affine. It suffices therefore to
consider $\vartheta=0,1$.

At each endpoint take the five differences in
\eqref{eq:single-modes}, subtracting the left sides from the right
sides without taking square roots. In order these correspond to
$u_a,v_a,[Y_m],\mathcal X_1(Y_m),\mathcal X_1(V)$. We leave the
first two differences unchanged, multiply the third by $sP$ and
the last two by $(sP)^2$. For $\vartheta=0$ we apply
Lemma~\ref{cl:exponential-sign} with $(r,d)$ equal successively to
\[
 (45,5),\quad (64,6),\quad (0,27),\quad (4,55),\quad (0,34).
\]
For $\vartheta=1$ we take
\[
 (26,6),\quad (42,7),\quad (1,33),\quad (0,87),\quad (2,64).
\]
At either endpoint the lists given by \eqref{eq:green-recursion} and
\eqref{eq:exp-polynomial} begin with $0,0,1,2,2$ zeros, respectively.
Omitting these zeros, multiplying the least remaining entries by
$1000$ and rounding down gives
\[
 (2050,4600,50,378,1965)\quad(\vartheta=0),\qquad
 (1500,3400,58,182,988)\quad(\vartheta=1).
\]
Hence $\delta=1/20$ is a common lower bound for all ten lists. For
instance, we obtain $u_a^{[0]}$ by applying $\mathbf G_1$ to a constant,
a multiple of $se^{-s/2}$ and a multiple of $e^{-3s/2}$. Including the
constant $2.05$ gives polynomial degrees $0,2,0$ and thus $d=5$.

The numbers of initial zeros agree with the orders of vanishing of the
factors at zero. Thus the quantitative bound remains strict in the limit
after division. At infinity the term of exponent zero has the same degree
as the factor. Its leading coefficient exceeds $3/8$ in each case by
\eqref{eq:green-recursion}. For the terms of exponent zero this also
follows from $\mathbf G_1(1)\le4/3$ and $\mathbf G_1(s)\le4s/3$.
\end{proof}
Finally,
\[
 \sqrt{A_U^2+0.391^2}<w_U,\qquad
 \sqrt{A_V^2+0.465^2}<w_V
\]
by convexity and evaluation at the same two endpoints. These inequalities
and \eqref{eq:high-harmonics} strictly improve all the angular bounds.
This proves $K=1$ and \eqref{eq:profile-small}. We return to the original
normalization of the modes.
\pdfbookmark[3]{Cancellation between the modes}{detail-8747}
\smallskip\noindent\emph{Step 3. Cancellation between the modes.}
In \eqref{eq:regular-real-difference} we take $U,V$ for $m=1$. We now
estimate the difference of the two normalized modes.
By \eqref{eq:regular-small}, Lemma~\ref{lem:disk-center-analytic},
Lemma~\ref{lem:angular-average} and
$|w(s)|\le\sqrt{s}\big(\int_0^s|w'(t)|^2\,dt\big)^{1/2}$ for $w(0)=0$, we obtain
\begin{gather*}
 \tfrac{889}{100}<\lambda_2(R_n)-\lambda_1(R_n)<\tfrac{223}{25},\qquad  0\le D_*=(d_0-d_1)/h^2\le\tfrac{33}{25}s^3,\\
 |(G_1)_0-(G_0)_0+h^2D_*|\le h^3s\min(4,\tfrac{5}{2\sqrt s}).
\end{gather*}
For the lower bound on the gap we use the coefficient
$2\zeta(5)<2.074$ in \eqref{eq:regular-small}. In fact
$0\le a_m-\lambda_{m+1}(R_n)<2.074\,a_m^2h^5$, and
\[
 14.68197-5.78319-2.074\,(14.69)^2/9^5>8.891 .
\]
The two bounds in the last minimum follow by adding the pointwise errors
$r_m h^3d_0$ and, respectively, the energy errors $(5/8)r_m h^3\sqrt s$
for $m=0,1$.
We need lower bounds for both first harmonics. For $x=e^{-hs}$ and $v=1-x^2$,
\eqref{eq:disk-polynomial-enclosures} gives
\begin{gather}\label{eq:profile-green-disk}
 s e^{-hs}\le d_0\le\min\left\{s,\frac v{2h}(1+v/2+v^2/9)\right\},
 \qquad d_1\ge\frac{vx}{2h}\ge s e^{-2hs},\\
 s^3e^{-2hs}(1+x/6)\le D_*
 \le\frac{33}{25}d_0\left(\frac{1-x}h\right)^2.\notag
\end{gather}
Indeed, by the proof of Lemma~\ref{lem:disk-center-analytic},
$(1-d_1/d_0)/(1-x)^2$ lies between $1+x(1/2-2(1+x)^2/25)\ge1+x/6$
and $33/25$. Also $1-x\ge hs e^{-hs/2}$.

To retain the signs of the terms involving $D_*$ and the first harmonics,
we use both the lower bounds in \eqref{eq:even-odd-Green} and the upper
bounds in Step~2.
In \eqref{eq:regular-real-difference} write
$\delta_\lambda=\lambda_2(R_n)-\lambda_1(R_n)$ and use
$(V_\varphi)_1=iV_1$. Separating the disk means, we obtain
\[
\begin{aligned}
 \frac{(-\Delta Z)_1}{h}
 &= (\delta_\lambda e^{-2hs}-1)U_1-2iV_1
 +e^{-2hs}\left(\delta_\lambda((A-1)U)_1-\frac{A_1}{h}D_*\right)\\
 &\quad+e^{-2hs}\left(\frac{A_1}{h^3}
   ((G_1)_0-(G_0)_0+h^2D_*)+h\lambda_1(R_n)(AZ)_1\right).
\end{aligned}
\]
The cancellation occurs in the first line. By convolution and Step~2 we
have $0\le\sqrt2 e^{s/2}((A-1)U)_1\le\mathcal R(z,b_U)$. For the positive
sign we subtract at least $L_0D_*$ after multiplication by
$\sqrt2 e^{s/2}$. For the negative sign we may omit the convolution term
and use the lower bounds for $U_1,-iV_1$.

In the second line we use the error estimate for the means.
By Parseval and the trial bounds for $Z^\sharp$,
\[
 \sqrt2 e^{s/2}|(AZ^\sharp)_1|\le A_+\min(0.64s,2).
\]
Put $z_1=\sqrt2 e^{s/2} U_1$ and
$v_1'=-i\sqrt2 e^{s/2}V_1$. We prove
\begin{equation}\label{eq:Z-major}
 \sqrt2 e^{s/2}|(\Delta Z^\sharp)_1|\le\mathfrak f_1,\qquad
 \mathfrak f_1=\min(1.6+7.7s,8.4)/9 .
\end{equation}

Let $B_-=1.41421<\sqrt2<B$ and take $u_s,u_a,v_a$ as defined in
\eqref{eq:two-green}. Put
\[
 u_-=\mathbf G_1\big(2s\sqrt q[B_-(2x^4-x^6)-3Bh^3]\big),
 \qquad v_-=2\mathbf G_1(u_-),\qquad x=e^{-hs}.
\]
By \eqref{eq:disk-polynomial-enclosures},
$d_1(s)/s\ge x^2(2-x^2)$. Indeed, $1-x^2\ge2hsx$ and
$\widetilde g_1(1-x^2)\ge2-x^2$. Using
$(G_1)_0\ge d_1-3h^3s$ and $A_1\ge2h q$ in the common
source, we obtain $z_1\ge u_-$, $v_1'\ge v_-$ by
\eqref{eq:even-odd-Green}. If the lower bound on the mean
is negative the estimate follows from positivity.

The second line of the equation for $(-\Delta Z)_1/h$, after
multiplication by $\sqrt2 e^{s/2}$, is bounded in modulus by
\[
 H=x^2\left[2B h\sqrt q\left(\tfrac54(1+s)+4e_hq\right)
             +5.79\cdot0.64 h_*(s+2.4h)\right].
\]
Here $hZ=h_*Z^\sharp$ and
$(s+e_h q)\min(4,2.5/\sqrt s)\le\tfrac54(1+s)+4 e_hq$.
By \eqref{eq:profile-green-disk}, the two signed upper bounds,
including $H$, are
\[
 \begin{aligned}
 P_+&=H+8.92x^2(u_s+0.89h)-u_-+2v_a
             -2 B_-\sqrt q\,s^3 x^4(1+x/6),\\
 P_-&=H+2B\cdot1.32\sqrt q\,x^2(s+e_hq)
            \big((1-x)/h\big)^2+u_a-8.89e^{-2h_*s}u_-(h_*)-2v_- .
 \end{aligned}
\]
\smhead{Interpolation for the difference}
We need to bound $\vartheta^2 P_\pm$ since
$\vartheta h=\vartheta^2/9$. Let a superscript $*$ denote
evaluation at $h=h_*$, including the input pairs in
\eqref{eq:two-green}. We claim
\begin{equation}\label{eq:chord-difference}
 \vartheta^2 P_\pm\le
 \vartheta^2 P_\pm^*+(1-\vartheta^2)\min(1.6+7.7s,8.4).
\end{equation}
In all the subtracted terms we may use the lower bounds at $h_*$. Indeed,
$2x^4-x^6$ increases for $0\le x\le1$, so $z_1\ge u_-^*$ and
$v_1'\ge v_-^*$. For the product we use
$x^2z_1\ge (x^*)^2z_1\ge (x^*)^2u_-^*$.

For a positive term $F$ write
$[F]_0=\vartheta^2(F-F^*)/(1-\vartheta^2)$ for $0<\vartheta<1$.
This operation is linear and commutes with integration against the Green
kernel. Any majorant we use for $F$ agrees with it at $\vartheta=1$, so
the subtracted term is unchanged. We use the following variant of
\eqref{eq:scaled-exponential}. For $y,r\ge0$ and $j=0,1$,
\begin{equation}\label{eq:chord-positive}
 [y^j\vartheta^r e^{-\vartheta y}]_0
 \le \tfrac12\max_{a\ge0}a^j(a-r)e^{-a}.
\end{equation}
In fact the numerator is
$\vartheta^2\int_\vartheta^1 t^{r-1}y^j(ty-r)e^{-ty}\,dt$.
Use $a=ty$, $t^{r-1-j}\le t^{-2}$ and
$\vartheta^2\int_\vartheta^1t^{-2}\,dt\le(1-\vartheta^2)/2$.
For $j=0$ the bound is $e^{-1-r}/2$. For $j=1$ we use
$2e^{-2}<0.271$ at $r=0$ and $9e^{-3}/4<0.113$ at $r=3/2$.

With $m=\min(1,s/2)$ the positive terms satisfy
\begin{align*}
 {}[H]_0&<0.57,\qquad [0.89h x^2]_0<0.007,\\
 {}[u_a]_0&\le0.4m,\quad [v_a]_0\le1.11m,\quad
 [x^2u_s]_0\le0.48m+0.02,\\
 \left[2B\cdot1.32\sqrt q\,x^2(s+e_hq)
               \big((1-x)/h\big)^2\right]_0
 &\le\min(1.52s,7.41).
\end{align*}
For $H$ we use $e_h\le e_{h_*}<0.058$ and $(1+s)\sqrt q\le2/\sqrt e$. By
\eqref{eq:chord-positive},
\[
 {}[H]_0\le h_*\left[
 2B\cdot0.068\left(\frac{5}{2\sqrt e}+4\cdot0.058\right)
 +5.79\cdot0.64\left(\frac{0.271}{2h_*}+2.4h_*\cdot0.184\right)\right].
\]
For the last line write $(1-x)/h=\int_0^s e^{-hy}\,dy$.
It suffices to bound
$2B\cdot1.32\cdot0.184\sqrt q\,s^2(s+0.058q)$,
using $\sup_{s\ge0}s^k e^{-as}=(k/(ae))^k$.

For the three Green integrals note that
\[
 \mathbf G_1(1)\le\tfrac43m,\qquad
 \mathbf G_1(s\sqrt q)=s(1+s)\sqrt q/4\le0.69m ,
\]
by \eqref{eq:green-recursion} and differentiation.
In $u_a$ and $x^2u_s$ the contribution of $f$ is at most $Dm$,
where
\[
 D=2B(1+3h_*^3)(0.184\cdot0.69+\tfrac43\cdot0.068\cdot0.058).
\]
The factor $x^2$ adds $2h_*s$ to $y$ in \eqref{eq:chord-positive}. For
each pair we use $\vartheta^2(u,v)\le\vartheta^{3/2}(u^*,v^*)$ as in
Step~2. With $b=\tfrac43 h_*^2$ and $d=0.113/(2h_*)$ we obtain
\[
\begin{aligned}
 {}[u_a]_0&\le m\big[D+0.042b(13.69\cdot1.6+14.69\cdot0.89h_*)\big],\\
 [v_a]_0&\le m\big[\tfrac83\cdot0.4+
                0.042b(13.69\cdot3.5+14.69\cdot1.08h_*)\big],\\
 [x^2u_s]_0&\le m\big[D+b(13.69\cdot0.835d+
               0.042\cdot14.69\cdot0.89h_*)\big]+2b\cdot1.05d .
\end{aligned}
\]
The term $2h^2v$ in $u_a$ gives no positive contribution. In the last
line, for the term proportional to the integration variable $t$ with
exponential factor $e^{-2h(s+t)}$ we use $t\le s+t$. For the other term
we use $\mathbf G_1(t)(s)\le4s/3$ before applying
\eqref{eq:chord-positive}. The constants $0.184,0.068,0.042$ bound
$e^{-1-r}/2$ for $r=0,1,3/2$, respectively.
Adding the bounds for each sign proves \eqref{eq:chord-difference}.

\begin{numlemma}[Upper bounds for both signs]
For either sign we have $P_\pm^*\le\min\{1.6+7.7s,8.4\}$.
\end{numlemma}
\begin{proof}[Proof of the numerical lemma]
For $1.6+7.7s-P_+^*$ and $1.6+7.7s-P_-^*$ we apply
Lemma~\ref{cl:exponential-sign} with $(r,d)=(3,23)$ and $(0,22)$,
respectively. For $8.4-P_+^*$ and $8.4-P_-^*$ we take
$(r,d)=(22,22)$ and $(0,21)$, respectively.
The recurrences for the Green operator and for exponential
polynomials give four lists with no initial zeros. Multiplying the least entries
by $1000$ and rounding down gives $143,89,6943,96$, respectively.
Thus $\delta=1/20$ again suffices, and all four differences are
positive.
\end{proof}
Together with the preceding interpolation this proves
\eqref{eq:Z-major} under the trial bounds of Step~3.
At higher frequencies the two functions
\[
 (\lambda_2(R_n)-\lambda_1(R_n))e^{-2hs}AU-2V_\varphi,\qquad
 U+e^{-2hs}A D_*/h
\]
enter with opposite signs and have nonnegative Fourier coefficients.
Hence their angular derivatives have nonnegative inner product by
Parseval's identity. On passing to $Z^\sharp$, all sources except the
term in $Z^\sharp$ acquire the common factor $\vartheta\le1$. Thus we may
bound the squared norm of the difference by the sum of the two squared
norms, obtaining
\begin{align*}
 \frac{e^{s/2}}h\|\Pi_{\ge2}\partial_\varphi\Delta Z^\sharp\|_2
 &\le\tfrac{579}{100}h T_{Z^\sharp}+hL e^{-2hs}\min(4,\tfrac{5}{2\sqrt s})\\
 &\quad+\sqrt{\big(\tfrac{223}{25}T_U+2b_V\big)^2+
      \big(b_U+\tfrac{33}{25}(1+2h)q Le^{-2hs}s^2\big)^2}=:\mathfrak f_2 .
\end{align*}
For the last source we claim
\begin{equation}\label{eq:green-z-envelope}
 \mathfrak f_2\le1.02+7.2e^{-2hs}.
\end{equation}
In the last norm we separate the vector $(2b_V,b_U)$, whose length is
less than $51/50$. Put $P=1+s/2+s^2/8$ and $Q=1+s^2/6+s^4/120$. Then
$e^{-s/2}\le1/P$ and $s/\sinh s\le1/Q$. Also,
\[
 h L\min(4,5/(2\sqrt s))\le\tfrac{4\sqrt2}{9}e^{25/128}<\tfrac{77}{100}.
\]
We use \eqref{eq:green-envelope} and $s/\sinh s\le1$ up to $s=25/64$.
Beyond that point $\sqrt s e^{s/2}/\sinh s$ decreases, since
$\coth s\ge\max(1,1/s)$. By \eqref{eq:green-envelope},
\[
 e^{2hs}T_{Z^\sharp}\le0.64\left(m+\tfrac4{15}+\tfrac{91\sqrt2}{450}\right),
 \qquad m=\min(s,25/8).
\]
Also $e^{2hs}T_U\le b_U/2+12 h x_U/5+7\sqrt2/(45Q)$. Hence
\[
 100e^{2hs}(\mathfrak f_2-1.02)
 \le100+42m+\sqrt{(375+200/Q)^2+(230s^2/(PQ))^2}<720 .
\]
For the strict inequality set
\[
 R(s,m)=(620-42m)^2P^2Q^2-P^2(375Q+200)^2-230^2s^4 .
\]
It suffices to expand
\[
 (1+y)^{14}R\left(\tfrac{25y}{8(1+y)},\tfrac{25y}{8(1+y)}\right),
 \qquad R(25/8+y,25/8).
\]
The coefficients in degrees $0$ through $14$ and $0$ through
$12$, respectively, are positive. This proves
\eqref{eq:green-z-envelope} for all $n\ge9$.

\smallskip\noindent\emph{Step 4. Integration of the difference.}
We first remove the assumption on $Z^\sharp$ made in Step~3.
Set
\[
 H_0=\max\{1,\mathcal X_1(Z^\sharp)/0.64,\mathcal X_*(Z^\sharp)/2\},
 \qquad Z_0=Z^\sharp/H_0 .
\]
In the equation for $Z_0$, the coefficient of the term linear in $Z_0$ is
unchanged, and all other terms have the common factor $1/H_0$. For the
first harmonic write $P_\pm=D_\pm+D_Z$, where
$D_Z=5.79\cdot0.64 h_*x^2(s+2.4h)$ bounds the linear term. Before
rescaling, $D_+,D_-$ bound the two signs of the remaining source, so
$\max(D_+,D_-)\ge0$. Hence after rescaling we may use
\[
 D_Z+H_0^{-1}\max(D_+,D_-)\le\max(P_+,P_-).
\]
Thus \eqref{eq:Z-major} remains valid for $Z_0$. In the higher harmonics
the two terms of opposite signs are also scaled together, so the bound
$h\mathfrak f_2$ still applies. We apply
Lemma~\ref{lem:common-angular-green} to $Z_0$ with $(1,\mathfrak f_1)$
and $(2,h\mathfrak f_2)$.

Put $L=0.9$ and $R=\mathbf G_1(\min(s,L))$.
We claim that $R(s)\le0.416s$.
Indeed, \eqref{eq:green-recursion} gives
\[
 R(s)=\begin{cases}
 \tfrac43s-\tfrac{16}9(1-e^{-s/2})
   -\tfrac29 e^{-3L/2}(e^{3s/2}-e^{-s/2}),&0\le s\le L,\\
 \tfrac43 L-2R'(L)e^{-(s-L)/2},&s\ge L ,
 \end{cases}
\]
where $9R'(L)=8(1-e^{-L/2})+1-e^{-2L}$.
We have $0.414<R'(L)<0.416$ and $R(L)<LR'(L)$.
On $(0,L)$ the function $e^{s/2}R''(s)$ decreases, and $R$ is concave
beyond $L$. Bounding the concave part by the tangent at $L$ and the
initial convex part by the chord from zero gives $R(s)\le sR'(L)$.

By \eqref{eq:Z-major} and \eqref{eq:green-z-envelope}, the two
sources are bounded by $M_1=8.4/9$ and $M_2=8.22/9$. After division
by $s$, their Green integrals are bounded by $0.475$ and $0.366$,
respectively.
Indeed, for the first use $\mathfrak f_1\le
(1.6+7.7\min(s,0.9))/9$ and $\mathbf G_1(1)\le2s/3$.
For the second use $\mathbf G_2(1)\le2s/5$.
It follows by orthogonality that
\[
 \mathcal X_1(Z_0)\le\sqrt{0.475^2+0.366^2}<0.62,\qquad
 \mathcal X_0(Z_0)\le\sqrt{0.475^2+0.366^2/4}<0.55 .
\]
The second component of the Green estimate gives
$\mathcal X_*(Z_0)^2\le(4M_1/3)^2+(8M_2/15)^2<4$.
If $H_0>1$, at least one of $\mathcal X_1(Z_0)=0.64$ and
$\mathcal X_*(Z_0)=2$ would hold. Hence $H_0=1$.

Finally, for a vector $f$ of zero mean, we pair each nonzero frequency
with the adjacent frequency farther from zero. This gives
\[
 \left|\sum_{j\in\mathbb Z}\Re(f_{j+1}\cdot\bar f_j)\right|
 \le\|\Pi_{\ge2}f\|_2\|f\|_2,\qquad
 \|f\|_s\le\|f\|_2+\frac q{1+q^2}\|\Pi_{\ge2}f\|_2 .
\]
With $f=Z^\sharp_\varphi$ the bound after multiplication by $e^{s/2}/s$
is $\sqrt{0.475^2+0.366^2}+0.366/2<0.8$. With
$f=\mathcal D Z^\sharp$ put $z=e^{-s/2}$. The last component in
Lemma~\ref{lem:common-angular-green} gives
\[
 e^{s/2}\|\mathcal D Z^\sharp\|_s\le
 \sqrt{\tfrac12 M_1^2\big((2-4z/3)^2+4/9\big)+b^2}
       +b z^2,\qquad b=M_2\sqrt{68/225}.
\]
Indeed, $S_-+e^{-2ks}S_+\le M_1(2-4z/3)$ for $k=1$, and the same
expression is at most $2M_2/3$ for $k=2$. The right side is convex in
$z$, being the sum of the norm of an affine vector and a positive
multiple of $z^2$. It is less than $1.48$ at $z=0,1$. This proves
Lemma~\ref{lem:profile-bounds}.
\end{proof}

\section{Mass gain and frequency interactions}\label{sec:interactions}
\subsection{The two mixed terms}\label{sec:couplings}
The estimate of the pairing with $\phi_0$ uses the choice of center in
Section~\ref{sec:nonconvexquad}. In \eqref{eq:eff-phase-diff} the extra
factor $h$ comes from subtracting the two mode equations before
estimating the terms.
\smallskip\noindent\emph{The change of mass.}
We retain the coordinates $\zeta=e^{-hs+i\theta}$, $0<s<\infty$,
$0\le\theta<2\pi$ and the circular averages of
Section~\ref{sec:phase-transplant}. Our normalization of the Fourier
coefficients is
\[
 [f]_j=\frac{1}{2\pi}\int_0^{2\pi} f(\theta)e^{-ij\theta}\,d\theta
 \qquad(j\in\mathbb Z).
\]
For the densities
$|F'|^2=e^{4h\Re f_s}$ and $A(s,\phi)=e^{4h\Re f_s^*}$, we compute the coefficients
of $A(s,\varphi)$ before substituting $\varphi=\phi(s,\theta)$.
Put $A_+(s)=(1-e^{-s})^{-4h}$. We need the integral of the angular
distortion both with and without the weight $A_+^2$. As in
Lemma~\ref{lem:one-tangent} we assume $M=8h^5J>0$. Set
$p=J_{\rm first}/J\in[0,1]$ and
\[
 (\Theta,\Theta^+)=\frac1J\int_0^\infty s^2e^{-s}
\langle D\rangle\big(1,A_+(s)^2\big)\,ds.
\]

Since $A_+\ge1$, we have $\Theta\le\Theta^+$. By Lemma~\ref{lem:phaseD}
and the proof of Proposition~\ref{prop:transport-energy},
\begin{equation}\label{eq:scale-theta}
 (9h)^2\Theta\le 2.75(1-3p/4),\qquad J\Theta<h .
\end{equation}
Indeed $(9h)^2\Gamma_0(h,r)\le2.75$ and $1/2<2.75/4$.
We also use the bounds $578<100/\mu_0<579$ and $1467<100/\mu_1<1469$ in
\eqref{eq:regular-small}. To separate the term of zero circular mean, we
write the difference of the two exponentials as
\[
 |F'|^2-A=4h\Re P_s+B_{\rm rem},\qquad
 B_{\rm rem}=4h\Re P_s\int_0^1\big(e^{4h\Re(f_s^*+tP_s)}-1\big)\,dt.
\]
Since $P_s$ extends analytically to the disk and vanishes at zero,
$2\|\Re P_s\|_2^2=\|P_s\|_2^2$. For either admissible exponent,
Lemma~\ref{lem:weighted-common} gives
\[
 16h^2\|L_\gamma(\Re P_s)\phi_0\|_{L^2(B)}^2
 =16h^5\int_0^\infty W(s)L_\gamma(s)^2\|P_s\|_2^2\,ds\le2C_\gamma M .
\]
For $\gamma=0$ the bound is $33M/10$. Henceforth take
$\gamma=5/8$, $b_*=3/4$ and $c_*=2/3$. We have
\begin{align*}
 |B_{\rm rem}|&
 \le4h L_\gamma|\Re P_s|
 \underbrace{\begin{cases}
 b_*,&s<1,\\
 h(\tfrac{19}2e^{-s}+\tfrac7{30}e^{-2s/9}+\tfrac1{60}),&s\ge1
 \end{cases}}_{b(s)\,\le\,b_*},\\
 |\mathcal T-1|&\le c_*L_\gamma .
\end{align*}
We integrate the inequality
\[
 |e^{(1-t)u+tv}-1|\le(1-t)(e^{|u|}-1)+t(e^{|v|}-1)
\]
with weights $1$ and $2(1-t)$, respectively, taking
$u=4h\Re f_s^*$ and $v=4h\Re f_s$. For $s\ge1$ use
\eqref{eq:point9} and $A_+-1\le6he^{-s}$. For $s<1$,
\eqref{eq:point9} and \eqref{eq:point10Y} give
\[
 (e^{|v|}-1,e^{|u|}-1)\le hL_\gamma(s)\,(9,4).
\]
This proves both estimates.

We now estimate the circular mean. By \eqref{eq:two-taylor},
\eqref{eq:sharp-phase-new}, \eqref{eq:lin12} and Cauchy--Schwarz,
\begin{equation}\label{eq:mean-cost}
 \begin{aligned}
 \int_0^\infty W(s)\frac{|\langle |F'|^2-A\rangle|}{4h^2}\,ds
 &\le J+\int_0^\infty W(s)\left|\frac{\langle |F'|^2-A\rangle}{4h^2}-\Delta_s\right|\,ds\\
 &\le J\left(1+\tfrac{35h}{16}+c_*\sqrt{\tfrac{33}{20}C_\gamma}\right)
 <\tfrac{13}{5}J .
 \end{aligned}
\end{equation}
Here we used $h\le1/9$ and $C_\gamma=5/2$.

\smallskip\noindent\emph{A common estimate along radii.}
The radial factors of the disk modes are $\phi_0$ and
$e^{-i\theta}\phi_1=|\phi_1|$. Their difference vanishes to higher order
at the boundary. We use this cancellation in the last estimate below.
\begin{claim}[Bounds along rays]\phantomsection\label{cl:rays}
We have $\|T-T_B\|\le1/65$ and, for every $y\in H^1_0(B)$,
\[
 \int_B |B_{\rm rem}y|\phi_0\,dA(\zeta)\le\tfrac3{20}\sqrt M\|y\|,
 \qquad \int_B |B_{\rm rem}y|(\phi_0-|\phi_1|)\,dA(\zeta)\le\tfrac1{200}\sqrt M\|y\| .
\]
\end{claim}
\begin{proof}
The boundary of the disk corresponds to $s=0$, where $y$ vanishes. Thus
on almost every ray Cauchy--Schwarz gives
\[
 |y(s,\theta)|^2=\left|\int_0^s y_t(t,\theta)\,dt\right|^2
 \le s\int_0^\infty |y_t(t,\theta)|^2\,dt .
\]
Integrating in $\theta$ and using
$\int_0^{2\pi}\big(\int_0^\infty |y_s(s,\theta)|^2\,ds\big)\,d\theta
\le h\|y\|^2$, we obtain for every nonnegative radial weight $f$
\[
 \int_B f(s)|y(\zeta)|^2\,dA(\zeta)\le I(f)\|y\|^2,\qquad
 I(f)=h^2\int_0^\infty se^{-2hs}f(s)\,ds .
\]
If $g(s)=e^{-2hs}f(s)$ is decreasing, we can improve the bound to
$8I(f)/\pi^2$. Indeed, on $(0,a)$ the Poincar\'e inequality with
$y(0,\theta)=0$ gives
\[
 \int_0^a |y|^2\,ds\le \frac{4a^2}{\pi^2}\int_0^a |y_s|^2\,ds .
\]
This follows by even reflection at $a$. The improved bound follows on
integrating against $-dg(a)$ and using
$\int_0^\infty a^2(-dg(a))=2\int_0^\infty s g(s)\,ds$.
For the operator norm we take $f=h\mathfrak a$, which is decreasing by
\eqref{eq:point9} and satisfies $\big||F'|^2-1\big|\le h\mathfrak a$. For
the remaining estimates we apply Cauchy--Schwarz to
$4hL_\gamma|\Re P_s|\phi_0$ and $b|y|$. In the last integral put
$w=1-e^{-hs}$. The polynomial comparison in
Lemma~\ref{lem:disk-center-analytic} gives
\[
 \left(1-\frac{|\phi_1|}{\phi_0}\right)^2
 \le (1.32-0.14w)^2w^4\le H(w):=1.7424 w^4-0.35w^5.
\]
In fact the derivative of
$1+x/2-9x(1+x)^2/200$ is at least $0.14$ for $0\le x\le1$.
We shall prove
\[
 I(h\mathfrak a)<\tfrac3{160}<\tfrac{\pi^2}{8\cdot65},\qquad
 I(b^2)<0.0043,\qquad 10^6 I(b^2H(w))<4.9 .
\]
This suffices since $2C_\gamma=5$.

All three integrals are largest at $n=9$. Indeed, setting $t=hs$
transforms the measure into $te^{-2t}\,dt$ and gives $w=1-e^{-t}$. With
$nt$ in place of $s$, the weights $h\mathfrak a(nt)$ and $b(nt)$ are
nonincreasing in $n$ on each piece and decrease at the two junctions.

On $(0,1)$ we use $e^{-2s/9}\le1-2s/9+2s^2/81$ in the first two integrals
and $w\le s/9$ in the last. Integration of powers, splitting the first
integral at $1/2$, bounds the three contributions by
\[
 0.00657,\qquad 0.00301,\qquad 0.31 ,
\]
respectively, including the factor $10^6$ in the third.
For $s\ge1$ the remaining integrals have the same form.
Define the linear functional
\[
 \mathcal I(e^{-ds})=\int_1^\infty s e^{-2s/9-ds}\,ds
     =e^{-a}(a^{-1}+a^{-2}),\qquad a=d+2/9 .
\]
At $h=1/9$, $w=1-e^{-s/9}$, expansion of the products gives
\[
 \mathcal I(h\mathfrak a)/81<0.01173,\qquad
 \mathcal I(b^2)/81<0.00121,\qquad
 10^6\mathcal I(b^2H(w))/81<4.28.
\]
Indeed, the exponents in $\mathfrak a,b$ are $0,2/9,1$. In the last
product we expand $\mathcal I(e^{-ds}w^k)$ as
$\sum_{j=0}^k(-1)^j\binom kj\mathcal I(e^{-(d+j/9)s})$ for $k=4,5$.
Adding the bounds on $(0,1)$ proves the claim.
\end{proof}

\smallskip\noindent\emph{The first harmonic.}
In the pairing of $v_1$ with a radial function, the factor
$e^{i\theta}$ selects one Fourier coefficient of the remaining
product. For any continuous $f$ on the circle,
\begin{equation}\label{eq:one16}
 \langle e^{-i\theta}f(\phi)\rangle=f_1 B_s'(0),\qquad
 |B_s'(0)|\le\frac{\sqrt{\langle D\rangle}}{\sqrt2(1-h)} .
\end{equation}
The positive powers $B_s^j$ vanish to order at least $j$ at zero. On the
unit circle the negative powers are their conjugates. Thus only $j=1$
contributes to the first Fourier coefficient. This proves the identity
for trigonometric polynomials and, by uniform approximation, for $f$. To
estimate $B_s'(0)$, we integrate $\partial_\theta(e^{-i\theta}B_s)$ over
the circle and use $-ih\partial_\theta B_s=\nu B_s$. Hence
\[
 (1-h)B_s'(0)=\langle(1-\nu)e^{-i\theta}B_s\rangle .
\]
Only the negative frequencies of the real function $1-\nu$ contribute,
since its mean vanishes and $e^{-i\theta}B_s$ has no negative
frequencies. The sum of their squared moduli is
$\langle(1-\nu)^2\rangle/2\le\langle D\rangle/2$. The bound follows by
Cauchy--Schwarz.

Applying \eqref{eq:one16} after subtraction of the logarithmic term, we
estimate the first harmonic of $|F'|^2$. The centering identity
\eqref{eq:quad-center} then bounds $b_1$.
\begin{claim}[First harmonic of the density]\phantomsection\label{cl:harmonic}
For $f$ radial with $|f|\le\phi_0^2$,
\[
 \left|\int_B(|F'|^2-1-2\log|F'|)fe^{\pm i\theta}\,dA(\zeta)\right|\le\frac{\sqrt M}{40}.
\]
\end{claim}
\begin{proof}
Since $F'(0)=1$, $F'-1$ and $\log F'$ have the same first
harmonic. By \eqref{eq:quad-E} and \eqref{eq:phase-averages},
\begin{gather*}
 [|F'|^2-1-2\log|F'|]_1=[|F'-1|^2]_1,\qquad e^{2hf_s^*}=(1-e^{-s}B_s)^{-2h},\\
 \|\phi_0(F'-1)\|_{L^2(B)}^2=E,\qquad
 \|\phi_0(e^{2hf_s^*}-1)\|_{L^2(B)}^2=E_*,\\
 F'-e^{2hf_s^*}=2hP_s\int_0^1 e^{2h((1-t)f_s^*+tf_s)}\,dt .
\end{gather*}
The last identity expresses the relation between the two derivatives in
terms of $P_s$. The chord estimate used for $B_{\rm rem}$ and
Cauchy--Schwarz give
\begin{align*}
 |F'-e^{2hf_s^*}|^2&\le4h^2|P_s|^2(1+b_*L_\gamma),\\
 \|\phi_0(F'-e^{2hf_s^*})\|_{L^2(B)}^2
 &\le M(\tfrac{33}{20}+b_*\sqrt{\tfrac{33}{20}C_\gamma})<(\tfrac95)^2 M,\\
 \int_B\phi_0^2\big||F'-1|^2-|e^{2hf_s^*}-1|^2\big|\,dA(\zeta)
 &\le\tfrac95(\sqrt E+\sqrt{E_*})\sqrt M .
\end{align*}
Since the binomial coefficients decrease, we have in the phase variable
\begin{align*}
 [|(1-e^{-s+i\varphi})^{-2h}-1|^2]_1
 &=\sum_{j=1}^\infty \frac{(2h)_j(2h)_{j+1}}{j!(j+1)!}e^{-(2j+1)s}\\
 &\le 2h^2(1+2h)\frac{e^{-3s}}{1-e^{-2s}}
 \le h^2(1+2h)e^{-2s}/s .
\end{align*}
By \eqref{eq:one16}, $W(s)\le s^2$ and Cauchy--Schwarz, we obtain
\begin{align*}
 \left|\int_B |e^{2hf_s^*}-1|^2 f e^{\pm i\theta}\,dA(\zeta)\right|
 &\le \frac{2h^5(1+2h)}{\sqrt2(1-h)}
 \int_0^\infty se^{-2s}\sqrt{\langle D\rangle}\,ds\\
 &\le \frac{2h^5(1+2h)}{\sqrt2(1-h)}\sqrt{J\Theta/3}.
\end{align*}
Since $E,E_*<52h^5/25$, the sum of the two bounds divided by $\sqrt M$ is at most
\[
 h^{5/2}\left(\tfrac{18}{5}\sqrt{\tfrac{52}{25}}
   +\frac{1+2h}{2(1-h)}\sqrt{\Theta/3}\right)<1/40 .
\]
Indeed, use $9h\sqrt\Theta\le\sqrt{2.75}$ and $h\le1/9$
by \eqref{eq:scale-theta}.
\end{proof}

As $[2\log|F'|]_1=|\zeta| b_1$, \eqref{eq:quad-center} gives
\[
 b_1K_0=\int_B C(|\zeta|)(1+2\log|F'(\zeta)|-|F'(\zeta)|^2)e^{-i\theta}\,dA(\zeta).
\]
Applying the \hyperref[cl:harmonic]{first harmonic bound} to $C/2$ and using \eqref{eq:radial-integers}, we obtain
\begin{equation}\label{eq:eff-phase-first}
0\le C/2\le\phi_0^2,\qquad
 |b_1|\le\frac{\sqrt M}{20K_0},\qquad
 D_1|b_1|^2\le\frac{D_1M}{(20K_0)^2}<\frac M{100}.
\end{equation}

\begin{proof}[Proof of the bound on the coupling with $\phi_0$ in Lemma~\ref{lem:one-tangent}]\phantomsection\label{pf:coupling}
The centering condition \eqref{eq:quad-center} allows us to subtract any
multiple of $Ce^{i\theta}$ from $\phi_1\phi_0$ in the integral with
weight $|F'|^2$. Taking the multiple $C_{\rm mix}/K_0$ also cancels the
first moment, since
\[
 \int_B\bar\zeta\left(\phi_1\phi_0-\frac{C_{\rm mix}}{K_0}Ce^{i\theta}\right)dA(\zeta)
 =C_{\rm mix}-\frac{C_{\rm mix}}{K_0}K_0=0 .
\]
Only frequency $-1$ of $1+2\log|F'|$ can contribute. This component is
$\overline{b_1}\bar\zeta$, so the preceding identity makes the pairing
vanish. Writing $v_1=\phi_1+(v_1-\phi_1)$ and using the disk equation, we
obtain
\begin{align*}
 \mathcal E((T-r_*\nu_0)v_1,\phi_0)
 &=\int_B(|F'|^2-1-2\log|F'|)\left(\phi_1\phi_0-\frac{C_{\rm mix}}{K_0}Ce^{i\theta}\right)dA(\zeta)\\
 &\quad+\int_B(|F'|^2-a_0r_*\nu_0)(v_1-\phi_1)\phi_0\,dA(\zeta).
\end{align*}
By Lemma~\ref{lem:disk-center-analytic} and the
\hyperref[cl:harmonic]{first harmonic bound}, the modulus of the first
integral is at most $37\sqrt M/40000$. In the second integral,
$|(G_1)_0-d_1|\le3h^3d_0$ and the same claim bound the contribution of
the mean by $3h^3(|b_1|/a_0+\sqrt M/40)$.

For the oscillatory part we write $|F'|^2-a_0r_*\nu_0=(A-a_0r_*\nu_0)+(|F'|^2-A)$.
Since $0.393<a_0r_*\nu_0<0.395<2^{-4h}\le A$ by
\eqref{eq:comparison-scale}, we can apply
$2|f_{\pm1}|^2\le\|f\|_2^2$ separately to the real and imaginary parts.
Let $x_U,w_U,x_V,w_V$ be the four affine functions in
the proof of Lemma~\ref{lem:profile-bounds}. By the angular
Poincar\'e inequality and the estimates there, we obtain
\begin{align*}
 \frac{\sqrt2\,e^{s/2}|[(A-a_0r_*\nu_0)Y_1]_{\pm1}|}{A_+-0.393}
 &\le\min\{(x_U+hx_V)s,w_U+hw_V\}\\
 &\le\sqrt2\min\{0.68s,1.5\}.
\end{align*}
Indeed $x_U+hx_V=0.92+0.535h-2.25h^2<0.96$ and
$w_U+hw_V=2.1+0.5h-13.5h^2<2.11$.
Concavity of $t^{8h}$ and $e^s-1\ge se^{s/2}$ give
\[
 A_+^2\le1+\frac{8h}{e^s-1},\qquad
 (A_+-0.393)^2\le 0.607^2+8he^{-s/2}/s .
\]
In the first term we use the constant bound $1.5$ and in the second the
bound $0.68s$. Since $\int_0^\infty se^{-ts}\,ds=1/t^2$ for $t>0$,
\[
 h\int_0^\infty e^{-4hs}(A_+(s)-0.393)^2\min(0.68s,1.5)^2\,ds
 \le\left(\frac{607\cdot150}{2\cdot10^5}\right)^2
    +\frac{8(0.68)^2}{(4+n/2)^2}<0.26.
\]
For $A-a_0r_*\nu_0$ we apply \eqref{eq:one16} and Cauchy--Schwarz with $\Theta$.
To estimate the term in $|F'|^2-A$, we use $\|Y_1\|_2\le\tfrac{23}{25}se^{-s/2}$ and
\[
 \|(|F'|^2-A)\phi_0\|_{L^2(B)}
 \le\big(\sqrt{33/10}+b_*\sqrt{2C_\gamma}\big)\sqrt M<\tfrac{18}5\sqrt M .
\]
Thus
\begin{align*}
 \frac{|\mathcal E((T-r_*\nu_0)v_1,\phi_0)|}{\sqrt M}
 &\le\tfrac1{1000}+\tfrac{3h^3}{40}\big(1+2/(a_0K_0)\big)\\
 &\quad+\tfrac{1469}{100}h^3\left(\frac{\sqrt{0.26\Theta}}{2(1-h)}
 +\tfrac{23}{25}\sqrt{\frac{4h^3}{(1+2h)^3}}\tfrac{18}5\right)
 <\tfrac{2}{125} .
\end{align*}
Here $K_0=(a_0+4)/(3a_0^2)$ and $a_0<6$ give
$1+2/(a_0K_0)<23/5$. By \eqref{eq:scale-theta},
\[
 9h\,\frac{\sqrt{0.26\Theta}}{2(1-h)}
 \le\frac9{16}\sqrt{0.26\cdot2.75}<0.476,\qquad
 \frac{23}{25}\frac{18}5\sqrt{\frac{4h^3}{(1+2h)^3}}
 \le\frac{23}{25}\frac{36}5\,11^{-3/2}<0.182 .
\]
\end{proof}

\proofmark{The mixed terms}{bb-difference}
\begin{proof}[Proof of \eqref{eq:eff-phase-diff} in Lemma~\ref{lem:one-tangent}]\phantomsection\label{pf:difference}
The preceding argument used a single harmonic. Here every harmonic of $w$
may contribute. We estimate first the change of angle and then the change
of density.

\emph{The change of angle.}
For $w_{\rm rad}$ the regular mass and energy in the zeroth sector cancel
by \eqref{eq:phase-averages}. Indeed,
$\langle\tau(G_0)_\varphi(s,\phi)\rangle=0$ and the substitution
preserves the means of $(G_0)_s$ and $AG_0$. We may thus test the zeroth
equation directly against $w_{\rm rad}$. Suppose first that $w_\perp$ is
smooth and supported away from the origin and the boundary. The chain
rule and the regular equation give
\begin{align*}
 (\partial_s,h\partial_\theta)G_m(s,\phi)
 &=\big((G_m)_s,(G_m)_\varphi\big)(s,\phi)+(\tau,\nu-1)(G_m)_\varphi(s,\phi),\\
 -(G_m)_{ss}-(\partial_\varphi+imh)^2G_m
 &=h^2e^{-2hs}AG_m/\mu_m .
\end{align*}
In the energy integral we integrate by parts only the terms involving
$((G_m)_s,(G_m)_\varphi)$. The second equation then cancels the regular
mass. Each remaining term from the chain rule contains either $\tau$ or
$\nu-1$. Evaluating the profiles at $(s,\phi)$, we obtain
\begin{align*}
 &\mathcal E((T-\mu_m)v_m,e^{im\theta}w_\perp)
 -\int_B(|F'|^2-A)e^{-im\theta}v_m w_\perp\,dA(\zeta)\\
 &\quad=-2\sqrt\pi h^3\int_0^\infty\!\Big\langle
 (Y_m)_\varphi\big(\tau \partial_s w_\perp+(\nu-1)h \partial_\theta w_\perp\big)\\
 &\hspace{39mm}
 -w_\perp\big(\tau(Y_m)_{s\varphi}+(\nu-1)
((Y_m)_{\varphi\varphi}+2imh(Y_m)_\varphi)\big)\Big\rangle\,ds .
\end{align*}
Since the two equations have the same leading part, subtracting them replaces
$\Re Y_1-Y_0$ by $hZ$. Thus the real part in
\eqref{eq:eff-phase-diff} is
\begin{align*}
 &\int_B(|F'|^2-A)\big[\Re(e^{-i\theta}v_1-v_0)w_\perp-v_0w_{\rm rad}\big]\,dA(\zeta)\\
 &\quad-2\sqrt\pi h^4\int_0^\infty\!\big\langle
 Z_\varphi[\tau \partial_s w_\perp+(\nu-1)h \partial_\theta w_\perp]-
 w_\perp[\tau Z_{s\varphi}+(\nu-1)(Z_{\varphi\varphi}-2(\Im Y_1)_\varphi)]
 \big\rangle\,ds .
\end{align*}
The subtraction gives the extra power of $h$ in the second integral. To
estimate this integral, write $w=w_\perp$. Integration by parts in $s$
gives
\[
 \int_0^\infty |w_s|^2\,ds
 =\int_0^\infty\left(\left|w_s-\frac{w}{2s}\right|^2+
                  \frac{|w|^2}{4s^2}\right)ds .
\]
In particular, the norm of $w/s$ is at most twice that of $w_s$.
Since $w$ has zero circular mean, Parseval gives
$\langle |w|^2\rangle\le\langle |w_\theta|^2\rangle$.
Let $x=hs$. The preceding identity therefore gives
\[
 \int_0^\infty\left\langle
 0.32\left(\left|w_s-\frac w{2s}\right|^2+h^2|w_\theta|^2\right)
 +\left(\tfrac14+0.68x^2\right)\frac{|w|^2}{s^2}
 \right\rangle ds
 \le \frac h{2\pi}\|w\|^2 .
\]
In the angular integral we replace $w_s$ by $w_s-w/(2s)$ and
$Z_{s\varphi}$ by $Z_{s\varphi}-Z_\varphi/(2s)$. The two additional terms
cancel. In the vector multiplying $w$, the corrections $-Z_\varphi/(2s)$
and $-2hV_\varphi$ occur in different components. Set $\vartheta=9h$. By
\eqref{eq:profile-auxiliary},
\eqref{eq:profile-small} and Lemma~\ref{lem:profile-bounds},
\[
 \vartheta e^{s/2}\|(Z_{s\varphi}-Z_\varphi/(2s),\,
                  Z_{\varphi\varphi}-2hV_\varphi)\|_s
 \le1.48+\sqrt{0.4^2+\min(7/9,2.1x)^2}.
\]
Here $\|V_\varphi\|_s\le\|V_\varphi\|_2$ since the coefficients
of $V_\varphi$ are nonpositive. By Cauchy's inequality and
\eqref{eq:phaseDav}, the angular integral with its prefactor
is bounded in absolute value by
\[
 2\sqrt\pi h^4\sqrt{J\Theta}\sqrt{h/(2\pi)}\,
 \frac{K}{\vartheta}\|w\|
 =\tfrac1{18}h\sqrt{M\Theta}\,K\|w\|,
\]
where
\[
 K^2=\sup_{x\ge0}\left\{\frac{0.8^2}{0.32}
 +\frac{(1.48+\sqrt{0.4^2+\min(7/9,2.1x)^2})^2}{1/4+0.68x^2}\right\}
 <4.27^2.
\]
Indeed, the maximum occurs at $x=10/27$. To the left the derivative has
the sign of $2.1^2/4-0.68(0.4^2+1.48\sqrt{0.4^2+2.1^2x^2})>0$. To the
right only the denominator increases. Thus \eqref{eq:scale-theta} gives,
for all $n\ge9$,
\[
 \tfrac7{160}\sqrt{(1-3p/4)M}\,\|w_\perp\|,\qquad
 \frac{4.27\sqrt{2.75}}{18\cdot9}<\frac7{160}.
\]
By density the estimate holds without the support restriction. Indeed, a
smooth test function minus its circular mean is $O(|\zeta|)$ near zero,
so a cutoff at radius $\varepsilon$ changes it by $O(\varepsilon)$ in the
energy norm.

\smallskip\noindent\emph{Density errors.}
For the first integral we use the improvement of the Poincar\'e constant
from $1/\sqrt{a_0}$ to $1/\sqrt{a_1}$ for functions of zero circular
mean. Applying this inequality to the linear term and the
\hyperref[cl:rays]{bounds along rays} to the remainder gives, for
$y\ne0$,
\[
\frac{\int_B |(|F'|^2-A)y|\phi_0\,dA(\zeta)}{\sqrt M\|y\|}
 \le\begin{cases}
 \tfrac{52}{125}\sqrt{33/10}+\tfrac{3}{20}<\tfrac{91}{100},&\langle y\rangle\ne0,\\
 \tfrac{131}{500}\sqrt{33/10}+\tfrac{3}{20}<\tfrac{63}{100},&\langle y\rangle=0 .
 \end{cases}
\]
We estimate the radial and nonradial parts of the density integral in
units of $\sqrt M\|w_{\rm rad}\|$ and $\sqrt M\|w_\perp\|$, respectively.
In the radial part the error in replacing $v_0$ by $\phi_0$ is at most
\[
 \tfrac{91}{100}\left(1+\tfrac{579}{100}\tfrac75\right)h^3
 <\tfrac{83}{10}h^3,\qquad d_0\ge se^{-hs}.
\]
Integration from the boundary gives
$|w_{\rm rad}|\le\sqrt{hs/(2\pi)}\|w_{\rm rad}\|$. Since
$\phi_0=hd_0/\sqrt\pi$, logarithmic convexity in $s$ and the two endpoint
values give
\[
 \frac{|w_{\rm rad}|}{\phi_0}\le
 \frac{e^{hs}}{\sqrt{2hs}}\|w_{\rm rad}\|
 \le\frac{227}{100\sqrt h}\|w_{\rm rad}\|
 \qquad (1/10\le s\le15).
\]
On this interval we apply \eqref{eq:mean-cost}. Outside the interval we
use $\langle\Re P_s\rangle=0$ and the ray estimate
$\|y\|_{L^2(s<1/10)}\le h\|y\|/(10\sqrt2)$. This bounds the radial error
by
\[
 \frac{83}{10}h^3+\frac{2951}{500}\sqrt{M/h}
 +\sqrt{2C_\gamma}\left(\frac{b_*h}{10\sqrt2}
              +\frac{52}{125}b(15)\right)
 <0.0632
\]
by \eqref{eq:masswindows}, since $M/h<2.2h^5$, $b_*=3/4$,
$b(15)<0.0028$ and $2C_\gamma=5$.

In the integral containing $w_\perp$ we retain
$4h(|\phi_1|-\phi_0)\Re P_s$. The relative error for the means is at most
$4h^3$ by Lemma~\ref{lem:angular-average}. For the other frequencies we
use $\Re Y_1-Y_0=hZ$, $[Y_1]\le 7se^{-s/2}/5$ and
$\|Z\|_\infty\le(\pi/\sqrt3)\|Z_\varphi\|_2$. Thus the corresponding
relative error is bounded by
\[
 h^3\frac{|\Re (Y_1/\mu_1-Y_0/\mu_0)|}{d_0}
 \le h^3(\tfrac{1561}{125}+6.6/9)e^{-(1/2-h)s},
 \qquad 5.79\,\tfrac{\pi}{\sqrt3}\cdot0.62<6.6.
\]
The mean contributes an error of at most $4h^3\cdot63/100$. For the
angular error we apply the ray bound $I(e^{-(1-2h)s})=h^2$ to the linear
term and bound the exponential in the remainder by one. Including
$B_{\rm rem}(|\phi_1|-\phi_0)$, we obtain a total error of at most
\[
 \tfrac1{200}+h^3\left[4\cdot\tfrac{63}{100}
 +\tfrac{133}{10}\big(\tfrac3{20}+h\sqrt{33/10}\big)\right]
 <0.015 .
\]

\smallskip\noindent\emph{Three frequency bands.}
It remains to estimate the term linear in $\Re P_s$. We separate the
first harmonics, compare the two logarithms on frequencies
$2\le |j|\le n/2$ and estimate their difference directly at the higher
frequencies. We shall prove
\begin{equation}\label{eq:phase-bands}
4h\left|\int_B(|\phi_1|-\phi_0)(\Re P_s)w_\perp\,dA(\zeta)\right|
 \le\sqrt M\left(\tfrac{1+\sqrt{1-3p/4}}{100}\|w_{\pm1}\|
 +\frac{\sqrt{19+39p}}{100}\|w_{\ge2}\|\right).
\end{equation}
Recall that $P_s=f_s-f_s^*$ and $hf_s=\sum_{j=1}^\infty m_j\zeta^j/j$, as
in Section~\ref{sec:log-projections}. Put $K=\lfloor n/2\rfloor$ and let
$\Pi_I$ denote the projection onto the frequencies in $I$. To bound the
integral against $w_\perp$ in terms of its Dirichlet norm, we estimate
the other factor in the dual norm
\[
 \|f\|_{H^{-1}(B)}=\sup_{\|y\|=1}
 \left|\int_B f(\zeta)\overline{y(\zeta)}\,dA(\zeta)\right|.
\]
By the radial formula of Section~\ref{sec:nonconvexquad}, the squared
dual norm of $\zeta^j(|\phi_1|-\phi_0)$ is $Z_{j0}$. The frequencies
$j$ and $-j$ are orthogonal and contribute equally. Thus
\eqref{eq:eff-phase-first}, \eqref{eq:quad-linear} and
Lemma~\ref{lem:uniform-radial} give
\begin{align*}
 &\big\|\Pi_{I\cup(-I)}(4h(|\phi_1|-\phi_0)\Re f_s)\big\|_{H^{-1}(B)}^2\\
 &\quad=8\sum_{j\in I}\frac{|m_j|^2 Z_{j0}}{j^2}
 =\sum_{j\in I}\frac{2Z_{j0}}{D_j}\frac{4D_j|m_j|^2}{j^2}\\
 &\quad\le\begin{cases}
 \displaystyle\frac{563}{578\cdot10^4}M<(1/100)^2M,&I=\{1\},\\
 \displaystyle\tfrac{50}{289}\max\left(\tfrac{76}{4900},\tfrac{27}{3500}\right)pM
 \le(13/250)^2pM,&I=\{2,\ldots,K\}.
 \end{cases}
\end{align*}

For the regular logarithm, \eqref{eq:one16} gives
$|(f_s^*)_1|=e^{-s}|B_s'(0)|$. For $I=\{2,\ldots,K\}$ we vary the radius
$a$ from zero to $e^{-s}$ with $B_s$ fixed. Put $f(a)=-\log(1-aB_s)$.
Since $-ih\partial_\theta B_s=\nu B_s$, we have
$-ih\partial_\theta f(a)=a\nu B_s/(1-aB_s)$. Taking the $j$th Fourier
coefficient and differentiating with respect to $a$ gives
\begin{gather*}
 \frac{d}{da}\big(a^{-hj}f_j(a)\big)
 =a^{-hj}\left[\frac{(1-\nu)B_s}{1-aB_s}\right]_j .
\end{gather*}
The squared circle norm of the function inside the brackets is at most $\langle D\rangle$
by \eqref{eq:phaseDav}, since $(1-\nu)^2\le D$ and
\[
 \frac1{2\pi}\int_0^{2\pi}\frac{|1-e^{-s+i\varphi}|^2}{|1-ae^{i\varphi}|^2}\,d\varphi
 =1+\frac{(e^{-s}-a)^2}{1-a^2}\le1+e^{-2s}\qquad(0<a\le e^{-s}).
\]
The equality follows by expanding the quotient before taking the squared
modulus. Since $hj\le1/2$ and $f_j(a)=O(a)$, the boundary term at zero
vanishes. Integrating in $a$ and applying first the triangle inequality
to the vector of Fourier coefficients and then Parseval's identity, we
obtain
\[
 \|\Pi_I f_s^*\|_2\le\sqrt{\langle D\rangle}
 \int_0^{e^{-s}}\left(\frac{e^{-s}}a\right)^{1/2}\,da
 =2e^{-s}\sqrt{\langle D\rangle}.
\]
Put $t=|\zeta|=e^{-hs}$. Since
$\phi_0-|\phi_1|\le\tfrac{33}{25}(1-t)^2hs/\sqrt\pi$, polar integration gives
\[
 \frac{\|4h\Re(\Pi_I f_s^*)(|\phi_1|-\phi_0)\|_{L^2(B)}}{\sqrt M}
 \le\tfrac{33}{25}\sqrt{2\Theta}\max_{0\le t\le1}t^{1+n/2}(1-t)^2
 \begin{cases}1/(\sqrt2(1-h)),&I=\{1\},\\2,&I=\{2,\ldots,K\}.\end{cases}
\]
Even after division by $h$ the maximum decreases for $n\ge9$. Indeed, it
occurs at $t=(n+2)/(n+6)$, where the logarithmic derivative of
$nt^{1+n/2}(1-t)^2$ is $1/n+\tfrac12\log t\le1/n-2/(n+6)<0$. Hence, in
view of \eqref{eq:scale-theta}, it suffices to take $n=9$ in both bounds.
The squared Poincar\'e constants on the two frequency
groups are at most $1/14.68$ and $1/26$, respectively, by
Lemma~\ref{lem:bessel}. Thus
\[
 \big\|4h\Re(\Pi_I f_s^*)(|\phi_1|-\phi_0)\big\|_{H^{-1}(B)}
 \le\sqrt{(1-3p/4)M}\begin{cases}
 1/100,&I=\{1\},\\9/500,&I=\{2,\ldots,K\}.
 \end{cases}
\]

For the highest frequencies we estimate $P_s$ directly. By the same
disk estimate and the inequality $2(1-t)\le hs(1+t)$, we have
\[
 \frac{t^2(\phi_0-|\phi_1|)^2}{hs\phi_0^2}
 \le \tfrac12\left(\tfrac{33}{25}\right)^2
 t^2(1-t)^3(1+t)<\tfrac{43}{1000}.
\]
The polynomial attains its maximum at $(\sqrt{13}-1)/6$.
Since $W(s)/s^2$ decreases, the mean of $s$ on $[0,a]$ with weight $W$ is
at most its mean with weight $s^2$, by the comparison of averages in
Lemma~\ref{lem:disk-order-Z}. Equivalently,
$\int_0^a sW(s)\,ds\le3\int_0^a(a-s)W(s)\,ds$.
By \eqref{eq:phase-energy}, Tonelli's theorem and \eqref{eq:allreflex-log},
\begin{gather*}
 \int_0^\infty sW(s)\|N^{1/2}P_s\|_2^2\,ds
 =2\int_0^\infty E_a\left(\int_0^a sW(s)\,ds\right)\,da\\
 \le6\int_0^\infty E_a\left(\int_0^a(a-s)W(s)\,ds\right)\,da=\tfrac32J .
\end{gather*}
For the remaining frequencies $|j|>K$, Parseval's identity gives
\[
 h(K+1)\|\Pi_{\ge K+1}P_s\|_2^2\le\|N^{1/2}P_s\|_2^2,\qquad
 (K+1)\|w_{>K}/t\|_{L^2(B)}\le\|w_{>K}\|.
\]
Hence, by Cauchy--Schwarz,
\begin{align*}
 &16h^2\left|\int_B (|\phi_1|-\phi_0)(\Re P_s)w_{>K}\,dA(\zeta)\right|^2
 \\
 &\quad\le M\|w_{>K}\|^2\tfrac{43}{500}
 \frac{\int_0^\infty sW(s)\|N^{1/2}P_s\|_2^2\,ds}{(K+1)^3J}
 \le M\|w_{>K}\|^2\tfrac{129}{125000}.
\end{align*}
At frequencies $2,\ldots,K$ we add the two bounds before squaring.
Orthogonality then allows us to add the squared bounds for the higher
frequencies. In units of $1/500^2$ the last estimate contributes at most
$500^2\cdot129/125000=258$. Thus
\[
 (26\sqrt p+9\sqrt{1-3p/4})^2+258
 \le \tfrac53\,26^2p+\tfrac52\,9^2(1-3p/4)+258
 \le 25(19+39p).
\]
The first inequality follows from Cauchy--Schwarz with $3/5+2/5=1$.
This proves \eqref{eq:phase-bands}.

\smallskip\noindent\emph{Combining the three groups of frequencies.}
Using $2000r_*<790$, \eqref{eq:phase-bands} and $\sqrt{1-3p/4}\le1-3p/8$
in the two estimates for the changes of angle and density, we obtain
\[
 790\cdot0.0632<50,\qquad
 790[0.04375(1-3p/8)+0.015]\le46.5-12p.
\]
Together with $7.9(1+\sqrt{1-3p/4})\le7.9(2-3p/8)$,
these bounds give precisely the four coefficients of
$\ell\cdot U$ in \eqref{eq:eff-phase-diff}.
\end{proof}

\subsection{The gain in the diagonal terms}\label{sec:diag-gain}
Since $\mu_1=r_*\mu_0$, inequality \eqref{eq:eff-phase-mix} is
equivalent to
\[
 \underbrace{\big(\mathcal E(Tv_1,v_1)-\mu_1\big)
 -r_*\big(\mathcal E(Tv_0,v_0)-\mu_0\big)}_{\text{gain in mass}}
 \ge \frac{(90+4p)M}{1000}
 +\underbrace{r_*\nu_0\big(\|v_1\|^2-\|v_0\|^2\big)}_{\text{cost in energy}} .
\]
We first compare the circular means. Lemma~\ref{lem:uniform-radial} gives
a positive contribution to this difference. We then subtract the
contributions of the oscillations about the means and of the change of
angle. At each step we take the difference before estimating its terms.
\smallskip\noindent\emph{The circular means.}
By \eqref{eq:phase-averages}, the transported mode still has mass
$\mu_m$ with respect to the density $A$. Thus
\begin{align*}
 \frac{\mathcal E(Tv_m,v_m)-\mu_m}{M}
 &=\frac1M\int_B(|F'|^2-A)|v_m|^2\,dA(\zeta)\\
 &=\frac1J\int_0^\infty W(s)\left[
 \frac{|(G_m)_0|^2\langle |F'|^2-A\rangle}{4h^2 d_0^2}+
 \frac{\langle(|F'|^2-A)(|G_m|^2-|(G_m)_0|^2)\rangle}{4h^2d_0^2}\right]\,ds .
\end{align*}
We subtract $r_*$ times the identity for $m=0$ from that for $m=1$. In
the first term we replace $(G_m)_0$ by $d_m$. Factoring the difference of
squares and applying Lemma~\ref{lem:angular-average} and
\eqref{eq:mean-cost}, we bound the resulting error by
\[
 \frac{13}{5}h^3\big[6+2r_*+(9+r_*)h^3\big]<18h^3
\]
since $r_*<0.395$ and $h\le1/9$.
For the contribution of $\Delta_s$ in \eqref{eq:two-taylor}, recall that
$W=e^{-2hs}d_0^2$ and $M=8h^5J$. Lemma~\ref{lem:uniform-radial}
and \eqref{eq:eff-phase-first} give
\begin{equation}\label{eq:gain-start}
 \frac{1000}{J}\int_0^\infty W(s)
 \left(\frac{d_1(s)^2}{d_0(s)^2}-r_*\right)\Delta_s\,ds
 \ge 484-162p+43J_{\rm diag}/J .
\end{equation}

Here $p=J_{\rm first}/J$ and $J-J_{\rm first}=J_{\rm pair}+J_{\rm diag}$.
We used $1000r_*+117D_1|b_1|^2/M<10^6/2537+1.17<396$.
We retain the positive diagonal term in the estimate below.

\smallskip\noindent\emph{The angular terms.}
The second terms in the two mass integrals measure the oscillations of
the profiles about their means. To estimate their difference, put
\[
 B^\circ=|G_1|^2-|(G_1)_0|^2-r_*\big(|G_0|^2-|(G_0)_0|^2\big),\qquad
 \frac{607}{1000}v=\left(\frac{d_1}{d_0}\right)^2-r_* .
\]
By \eqref{eq:phase-jensen}--\eqref{eq:two-taylor} the rest of the integrand, with weight $W(s)/J$, is
\begin{equation}\label{eq:jointang9}
 \frac{607}{1000}hv\Re\mathcal L
 +2\left\langle(\Re P_s)^2\left[\frac{607}{1000}v(\mathcal T-1)
 +\frac{B^\circ}{d_0^2}\mathcal T\right]\right\rangle
 +\frac{\langle(\Re P_s)AB^\circ\rangle}{h d_0^2}.
\end{equation}
We estimate the bracket pointwise and combine the two linear terms by
\eqref{eq:joint-projection}, using \eqref{eq:phase-linear} for the
remainder.
In the notation of Section~\ref{sec:angular12} we have
\begin{gather*}
 U=\Re Y_1,\qquad
 \ell=2\left(\frac{(G_1)_0}{\mu_1}-r_*\frac{(G_0)_0}{\mu_0}\right),\\
 \frac{B^\circ}{h^3}=\ell U+2r_* h\frac{(G_0)_0}{\mu_0}Z+
 h^3\left(\frac{|Y_1|^2}{\mu_1^2}-r_*\frac{|Y_0|^2}{\mu_0^2}\right).
\end{gather*}
By Lemma~\ref{lem:angular-average} and \eqref{eq:profile-auxiliary}, we have
\begin{gather*}
 |(G_m)_0-d_m|\le\tfrac1{200}d_0,\qquad
 |\ell|<\tfrac{251}{10}d_0,\qquad d_0\ge se^{-hs},\\
 [Y_m]\le\tfrac75se^{-s/2},\qquad
 h[Z]\le\frac{\pi h}{\sqrt3}\|Z_\varphi\|_2\le0.126se^{-s/2}
\end{gather*}
and substitution gives
\[
 |B^\circ|\le38h^3d_0^2 e^{-(1/2-h)s}.
\]

Let $L$ be given by \eqref{eq:angular-cost}.

\begin{claim}[Pointwise lower bound]
For $s>0$ the bracket in \eqref{eq:jointang9} satisfies
\[
 \frac{607}{1000}v(\mathcal T-1)+\frac{B^\circ}{d_0^2}\mathcal T
 \ge-\frac{607}{1000}hL .
\]
\end{claim}
\begin{proof}
We have $|v|\le1$ since $0\le d_1\le d_0$. If $0<s<6$,
then $x=e^{-hs}>0.51$. Thus Lemma~\ref{lem:disk-center-analytic}
gives
\[
 38h^3<\big(1-\tfrac{33}{25}(1-x)^2\big)^2-0.395
 \le0.607v\le\big(1-(1-x)^2\big)^2-0.393 .
\]
Thus $v$ is admissible in \eqref{eq:v-admissible}. Since the coefficient
of $\mathcal T$ in the bracket is positive, \eqref{eq:phase-jensen} and
\eqref{eq:lower-preliminary} with $X<Y_n$ allow us to use
$\mathcal T\ge e^{-4h\beta/3}=1-hD_h$. The upper bound on $v$ then gives
\eqref{eq:angular-cost} for the loss divided by $0.607h$.

For $s\ge6$ the chord bound in Section~\ref{sec:couplings}
gives
\[
 |\mathcal T-1|\le h(\mathfrak a(s)+12e^{-s})/3<0.08h .
\]
Now $(1+0.08h)e^{-6(1/2-h)}<1/10$ and hence
\[
 0.08+\frac{38000}{607}h^2(1+0.08h)e^{-6(1/2-h)}<\tfrac3{10}.
\]
These bounds prove the claim.
\end{proof}

In the last term of \eqref{eq:jointang9} we subtract $d_0^2P_\circ$ from
$B^\circ/h^3$. By \eqref{eq:angular-pair} the subtracted term contributes
$h^2\Re\mathcal L_\circ$. Since $\langle\Re P_s\rangle=0$, we may remove
the mean of the remainder before integration. Put
$f^\flat=f-\langle f\rangle$ and $C_{\rm ang}=1/(3h)$.

\begin{lemma}[The angular remainder]\label{lem:diag7}
For every $s>0$,
\begin{equation}\label{eq:diag7-point}
 \frac{e^{(1/2-h)s}}{s d_0 A_+}
 \left\|\left(A(B^\circ/h^3-d_0^2P_\circ)\right)^\flat\right\|_s\le C_{\rm ang} .
\end{equation}
\end{lemma}

We prove this lemma in \hyperref[pf:diag]{Section~\ref*{sec:fourier-remainder}}.
To apply it here, we use \eqref{eq:phase-linear} to introduce $1-\nu$ in the linear term. By Cauchy--Schwarz,
$(1-\nu)^2\le D$ and \eqref{eq:phaseDav},
\begin{equation}\label{eq:linear-weight}
 |\langle\Re P_s\,f(\phi)\rangle|
 =|\langle(1-\nu)\Re P_s\,f^\flat(\phi)\rangle|
 \le\|P_s\|_2\sqrt{\langle D\rangle/2}\,\|f^\flat\|_s .
\end{equation}
We apply this inequality with $f=A(B^\circ/h^3-d_0^2P_\circ)$. Since
$W=e^{-2hs}d_0^2$, it follows from \eqref{eq:diag7-point} that
\begin{align*}
 e^{-2hs}|\langle\Re P_s\,f(\phi)\rangle|
 &\le C_{\rm ang}\sqrt W\|P_s\|_2\,s e^{-s/2}A_+\sqrt{\langle D\rangle/2}\\
 &\le W\|P_s\|_2^2+\frac{C_{\rm ang}^2}{8}s^2e^{-s}A_+^2\langle D\rangle .
\end{align*}
Restoring the first two harmonics and integrating gives
\begin{align*}
 &\frac1h\int_0^\infty e^{-2hs}\langle\Re P_s\,(AB^\circ)(s,\phi)\rangle\,ds\\
 &\qquad\ge-h^2\left(\frac{C_{\rm ang}^2\Theta^+}{8}J+
 \int_0^\infty W(s)\big(\|P_s\|_2^2-\Re\mathcal L_\circ\big)\,ds\right).
\end{align*}

\proofmark{The diagonal terms}{bb-diagonal}
\begin{proof}[Proof of the diagonal estimate in Lemma~\ref{lem:one-tangent}]\phantomsection\label{pf:diagonal}
We compare the gain in \eqref{eq:gain-start} with the angular errors in
\eqref{eq:jointang9} and the increase in energy. Put
$x_m=e^{s/2}\|(Y_m)_\varphi\|_s/s$ and $y_m=9h x_m$. To estimate
$y_1^2-r_*^2 y_0^2$ we retain the difference of the profiles. By
\eqref{eq:profile-small} we have $y_1\le0.835$.
The squared norm is the sum of the squared norms of the real and
imaginary parts. Since $V_\varphi$ has nonpositive Fourier coefficients,
the imaginary part contributes at most $(1.05/9)^2$ to $y_1^2$. After
scaling, the difference of the real parts has norm at most $0.80/9$ by
Lemma~\ref{lem:profile-bounds}. Hence
\[
 y_0\ge\left(\sqrt{(y_1^2-(1.05/9)^2)_+}-0.80/9\right)_+ .
\]
It follows that $y_1^2-r_*^2y_0^2$ is bounded above by
\[
 y_1^2-0.393^2\left(\sqrt{(y_1^2-(1.05/9)^2)_+}-0.80/9\right)_+^2 .
\]
This expression increases with $y_1$ and at $0.835$ is less than $5/8$.
Since $\mu_0\ge1/a_0$, \eqref{eq:comparison-scale} yields
$\nu_0/\mu_0<1+3a_0/20000<1001/1000$. By $\mu_1=r_*\mu_0$
and \eqref{eq:phase-energy-85}, we have
\begin{align*}
 \frac{r_*\nu_0(\|v_1\|^2-\|v_0\|^2)}{M}
 &=\frac{\nu_0 h^2}{4\mu_0\mu_1J}
 \int_0^\infty s^2e^{-s}\langle D\rangle(x_1^2-r_*^2x_0^2)\,ds\\
 &\le\frac{1471}{400}\frac5{648}\Theta .
\end{align*}
We measure the loss in units of $M/1000$. Since
$2\langle(\Re P_s)^2\rangle=\|P_s\|_2^2$, the two estimates following
\eqref{eq:jointang9} give in these units
\[
 \begin{aligned}
 \text{angular loss}
 &\le\frac{1000}{72}\Theta^+
   +\frac{607h}{J}\int_0^\infty W\left[D_{h,1}\|P_s\|_2^2
    -v\Re\mathcal L-\frac{h}{0.607}\Re\mathcal L_\circ\right]\,ds\\
 &\le\frac{1000}{72}\Theta^++\frac{607}{20n}(83-31p)
 \end{aligned}
\]
by \eqref{eq:joint-projection} with $\chi=1$. Thus the total loss is at most
\begin{equation}\label{eq:joint-total}
 \frac{18000}{n^3}+\frac{607}{20n}(83-31p)
 +\frac{1000}{81}\left(\frac98\Theta^++\frac{1471}{640}\Theta\right).
\end{equation}

Use $r$ as in Lemma~\ref{lem:phaseD}. By that lemma and
\eqref{eq:distortion-price},
\[
 \begin{aligned}
 \frac{1000}{81}\left(\frac{1471}{640}\Theta+\frac98\Theta^+\right)
 -43\frac{J_{\rm diag}}J
 &\le22p+(1-p)H(h,r),\\
 H(h,r)&=(1-r)\big(A(h)(1.1175+0.47r)-43\big)+89r(1-r/2),\\
 A(h)&=109+241(1/9-h).
 \end{aligned}
\]
Indeed, $1000(1471\mathsf{a}_0/640+9\mathsf{a}_{8h}/8)/81\le A(h)$ by
comparison at $h=0,1/9$. For the other coefficient we use
$\mathsf{c}_0<1.76$ and $\mathsf{c}_{8h}<2.8$.

At $h=1/9$ the quadratic is
$H=78.8075+61.4225r-95.73r^2$, so
$H\le78.8075+61.4225^2/(4\cdot95.73)<89$.
Since $(1-r)(1.1175+0.47r)\le1.1175$, we have
\[
 H(h,r)\le89+270(1/9-h),\qquad
 270<\tfrac{607}{20}(83-31p).
\]
Thus in \eqref{eq:joint-total} the term linear in $h$ plus the phase
contribution, after subtraction of $43J_{\rm diag}/J$, is bounded by the
value of its majorant at $h=1/9$. The gain in \eqref{eq:gain-start} minus
the loss in \eqref{eq:joint-total} is therefore at least
\[
 484-162p-25-(280-104.5p)-89(1-p)-22p=90+9.5p .
\]
This proves \eqref{eq:eff-phase-mix}.
\end{proof}
\subsection{The first two harmonics of the regular modes}\label{sec:fourier-remainder}
It remains to justify the choice of $P_\circ$ in \eqref{eq:angular-pair}.
Since the two harmonics occur before multiplication by $A$, we need only
estimate the operator that multiplies by this density and then subtracts
the mean.

\begin{lemma}\label{lem:flat-multiplier}
For a real function $f$ on the circle,
\begin{equation}\label{eq:flat-multiplier}
 \frac{\|(Af)^\flat\|_s^2}{A_+^2}\le
 \mathcal B_h(q)\|f\|_2^2,\quad
 \mathcal B_h(q)=(1-9h)(1+3q)+9h(1+q/3-5q^2/6).
\end{equation}
\end{lemma}
\begin{proof}
Put $u=Af$, $\gamma=2q/(1+q^2)$. The weight in the squared
norm is $1-\gamma\cos\varphi$. Completing the square gives
\[
 \|u^\flat\|_s^2-\|u\|_s^2
 =2\gamma\langle u\rangle\langle u\cos\varphi\rangle-\langle u\rangle^2
 \le\gamma^2\langle u\cos\varphi\rangle^2
 \le\tfrac12\gamma^2\|u\|_2^2 .
\]
With $y=1-\gamma\cos\varphi$ the resulting multiplier of $f^2$
after division by $A_+^2$ is
\[
 \left(\frac{1-\gamma}{y}\right)^{4h}(y+\gamma^2/2).
\]
The multiplier is separately convex in $h$ and $\log y$. It therefore
suffices to consider $h=0,1/9$ and $y=1\pm\gamma$. At $h=0$ we use
$1+\gamma+\gamma^2/2\le1+3q$. At $h=1/9$ put $b=1+q/3-5q^2/6$. Concavity
gives $((1-q)/(1+q))^{8/9}\le1-16q/(9(1+q))$, so it suffices to verify
\[
 1-\gamma+\gamma^2/2\le b,\qquad
 \left(1-\frac{16q}{9(1+q)}\right)(1+\gamma+\gamma^2/2)\le b .
\]
On clearing denominators the two differences have numerators
\[
 \begin{aligned}
 &q(1-q)(14-3q+13q^2+3q^3+5q^4),\\
 &q(2-17q+53q^2+10q^3+8q^4-9q^5-15q^6)
      \ge q(2-17q+47q^2).
 \end{aligned}
\]
Both are nonnegative for $0\le q\le1$.
\end{proof}
\proofmark{The Fourier remainder}{bb-diag}
\begin{proof}[Proof of Lemma~\ref{lem:diag7}]\phantomsection\label{pf:diag}
If $f$ is real and even with nonnegative Fourier coefficients, then
\[
 \|(Af)^\flat\|_s\le\|(Af)^\flat\|_2\le A_+\|f\|_2.
\]
The Fourier coefficients of $Af$ are nonnegative. Subtracting the mean
changes only the zeroth coefficient, so the adjacent products in the
formula for $\|\cdot\|_s^2$ remain nonnegative. We apply this observation
to $U$, $P_\circ$ and $|Y_m|^2$. For $Z$ we use
$\|(AZ)^\flat\|_s\le\sqrt2\|(AZ)^\flat\|_2\le\sqrt2 A_+\|Z\|_2$.

\smallskip\noindent\emph{Reduction to the first two harmonics.}
Write \(X=e^{-hs}\), \(L=\ell/d_0\),
\(e_0=3h^3\), and \(e_1=e_0(14.69+0.395\cdot5.79)\).
By Lemmas~\ref{lem:disk-center-analytic} and~\ref{lem:angular-average},
\begin{equation}\label{eq:angular-L}
 \begin{aligned}
 L_-&=2[14.67(1-1.32(1-X)^2)-0.395\cdot5.79-e_1]\le L,\\
 L_+&=2[14.69(1-(1-X)^2)-0.393\cdot5.78+e_1]\ge L .
 \end{aligned}
\end{equation}
In particular $L_->0$ up to $s=8$. By
\eqref{eq:profile-auxiliary} and Lemma~\ref{lem:profile-bounds},
the terms containing $Z$ and the squares in $B^\circ/h^3$
contribute at most
\[
 E(s)=(3.58/9)X+300h^3\sqrt q
\]
to \eqref{eq:diag7-point}. Indeed $d_0\ge sX$,
$2\cdot0.395\cdot5.79\cdot1.005\sqrt2\cdot0.55<3.58$
and $(14.69^2+0.395\cdot5.79^2)1.4\cdot0.92<300$.

For $s\ge8$, \eqref{eq:single-modes} and
\eqref{eq:high-harmonics} give
$e^{s/2}\|U\|_2\le\sqrt{A_U^2+(0.391/4)^2}$.
With $\vartheta=9h$ this is at most $2.06-0.55\vartheta$.
Since
\[
 \vartheta(2.06-0.55\vartheta)
 \le0.8(1+8\vartheta/9+32\vartheta^2/81)
 \le0.8e^{8\vartheta/9},
\]
we have $hXe^{s/2}\|U\|_2\le0.8/9$ and $hX\le e^{-8/9}/9$.
Use $d_0\le s$, $|L|\le25.1$ and
$\|P_\circ\|_2=\sqrt2q(24^2+8^2q^2)^{1/2}<25\sqrt2q$.
The left hand side of \eqref{eq:diag7-point} times $h$ is at most
\[
 \frac{0.8\cdot25.1}{72}+\frac{e^{-8/9}}9\,25\sqrt{2q}+hE(s)<\frac13 .
\]
This proves \eqref{eq:diag7-point} in this range.

Let $0<s\le8$. Denote by $U_p$ the $p$th complex Fourier
coefficient of $U$ and put
\[
 v_j=L\sqrt2\,e^{s/2}U_j/s,\quad
 Z_*=\sqrt{2q}\,d_0/s,\quad
 e_j^*=v_j-p_j q^{j-1} Z_*\quad(j=1,2),\qquad
 N^2=\sum_{j\ge3}v_j^2 .
\]
Here $v_j$ is defined for every $j\ge1$. In the orthonormal cosine basis
the coefficients of $e^{s/2}(\ell U-d_0^2 P_\circ)/(sd_0)$ are
$e_1^*,e_2^*,v_3,v_4,\ldots$. Since $3hE(s)<1$,
Lemma~\ref{lem:flat-multiplier} reduces the estimate to
\begin{equation}\label{eq:comparison-angular}
 (1-3hE(s))^2-(3hX)^2\mathcal B_h(q)
      \big((e_1^*)^2+(e_2^*)^2+N^2\big)>0 .
\end{equation}
\smallskip\noindent\emph{Bounds from the Green kernel.}
We use the two elementary integrals
\[
 I_j(t)=\int_0^1 y^j e^{-ty}\,dy\quad(j=0,1),\qquad
 F_a(s)=\frac{I_0(as)}{(2+a)^2}+\frac{sI_1(as)}{2+a}.
\]
Let $P_a=\mathbf G_1(e^{-ay})(s)/s$ and $\mathcal M_a=-\partial_a P_a$.
By \eqref{eq:green-recursion},
\[
 P_a=\frac{e^{-s\min(a,1/2)}I_0(|1/2-a|s)}{3/2+a},\qquad
 \mathcal G_p\big(y e^{-(p+a)y}\big)(s)
       =\frac{s e^{-ps}}{p^2}F_{a/p}(ps).
\]
Here $\mathcal G_p$ acts by integration in $y$. Both formulas extend to
$s=0$ after division by the indicated powers of $s$.

Using $1.41421<\sqrt2<1.41422$, we claim
\begin{equation}\label{eq:angular-first}
 \begin{aligned}
 v_1/L&\ge 2\sqrt q\,[1.41421(2F_{4h}-F_{6h})-1.41422e_0F_0],\\
 v_1/L&\le 2\cdot1.41422\sqrt q\,[(1/2+e_0)F_{2h}+F_{4h}-F_{6h}/2]
       +2\cdot1.41422(1+e_0)e_hP_{3/2+2h}\\
 &\qquad+14.69\cdot0.89h^3P_{2h}
        +h^2(13.69\cdot0.92\mathcal M_{2h}+2.6\mathcal M_0),\\
 v_2/L&\ge \tfrac{1.41421}{4}(1+2h)q^{3/2}
             [F_{2h}(2s)-e_0F_0(2s)] .
 \end{aligned}
\end{equation}
At height $y>0$ set $w=1-e^{-2hy}$. By
\eqref{eq:disk-polynomial-enclosures},
\[
 (1-w)(1+w)\le d_1(y)/y\le1-w^2/2 .
\]
For the lower bound we use $\sinh(hy)\ge hy$ and
$\widetilde g_1(w)\ge1+w$. For the upper bound we multiply the polynomial
majorant of $\widetilde g_1$ by $1-w/2-w^2/8-w^3/16$. This gives
\[
 \sqrt{1-w}\,\widetilde g_1(w)
 \le 1+w/2-0.23w^2-0.29w^3
 \le(1-w^2/2)\sum_{j\ge0}w^j/(j+1).
\]
The last comparison holds coefficientwise since $1/(j+1)-1/(2(j-1))\ge0$
for $j\ge3$. Multiplication by $w/(-\log(1-w))$ gives the asserted upper
bound for $d_1(y)/y$. We insert both estimates and
$|(G_1)_0-d_1|\le e_0 y$ in the common source $e^{-2hy}A_p(G_1)_0/h$ of
\eqref{eq:even-odd-Green}.
For the lower bounds we retain $2he^{-y}$ in $A_1$ and $c_2e^{-2y}$ in
$A_2$. In the latter case we use $d_1(y)/y\ge e^{-2hy}$. Wherever a lower
estimate is negative the inequality follows from positivity. For the
upper bound on $v_1$ we apply \eqref{eq:two-green} with $u=0.92y$ and
$v=1.3y$, using the improved disk estimate in the leading term of $f$.
This gives \eqref{eq:angular-first}.

Put $g_j=(1+js)q^{j-1/2}$ as in the proof of
Lemma~\ref{lem:profile-bounds}. We have
\begin{equation}\label{eq:harmonic-tail-pair}
 \begin{aligned}
 v_2/L&\le 0.311\cdot1.41422g_2/4+2.1h^2I_0(3s/2),\\
 N&\le 1.21g_3+0.31I_0(5s/2)=:N_+ .
 \end{aligned}
\end{equation}
Indeed, $g_j$ decreases with $j$. By \eqref{eq:primary20},
the contribution of $U^0$ to $N$ is at most
\[
 \frac{25.1 g_3}{\sqrt2}
 \sqrt{(0.168/3)^2+(0.108/4)^2+0.019/25}<1.21g_3 .
\]
For $U-U^0$ we use the larger solution from Step~1 of the proof of
Lemma~\ref{lem:profile-bounds}. The weighted angular derivative of its
source has norm at most $(14.69\cdot0.65+0.94)h^2<10.5h^2$. On
frequencies $j\ge k$ this gives the bound
\[
 \frac{\mathbf G_k(10.5h^2)}s
   =\frac{10.5h^2}{k+1/2}I_0((k-1/2)s)
\]
for the scaled derivative. For $v_2/L$ take $k=2$ and divide
by $2$. For $N$ take $k=3$ and multiply by $25.1/3$.

\smhead{The quadratic comparison}
Multiply the lower and upper bounds for $v_j/L$ by $L_-,L_+$,
respectively, for $j=1,2$. For $Z_*$ use
\[
 1.41421\sqrt q\, I_0(2hs)\widetilde g_0^-(1-X^2)
 \le Z_*\le
 1.41422\sqrt q\, I_0(2hs)\widetilde g_0^+(1-X^2)
\]
by \eqref{eq:disk-polynomial-enclosures}. We subtract the upper bound for
$p_j q^{j-1}Z_*$ from the lower bound for $v_j$ and conversely to obtain
the endpoints for $e_j^*$. Since $\mathcal B_h(q)>0$, convexity of the
square reduces the estimate to the two endpoints for each $e_j^*$ with
$N=N_+$.

\begin{numlemma}[Uniform quadratic bound]
For each of the four endpoint choices the left side of
\eqref{eq:comparison-angular} is greater than $1/15$ throughout
$0\le s\le8$, $0\le h\le1/9$.
\end{numlemma}
\begin{proof}[Proof of the numerical lemma]
We split the interval in $s$ at $2$, where $p_1,p_2$ become constant. On
each rectangle we map both coordinates increasingly onto $[-1,1]^2$ and
apply the polynomial operations of Appendix~\ref{guide:B} with degrees
$(16,6)$ in that order.
For each separate exponential we use $e^{-t}=(e^{-t/8})^8$. We evaluate
the Taylor polynomial of degree $16$ for the inner exponential at $t/8$,
with error $(4/3)^{17}/17!$. Put $R=e^{-s/2}$, $q=R^2$ and
$q^{j-1/2}=q^{j-1}R$. For $I_j(t)$ we start at $u=t/16\le5/4$, using
\[
 I_j(u)=\sum_{k=0}^{16}\frac{(-u)^k}{(k+j+1)k!}+\epsilon,\qquad
 |\epsilon|\le\frac{(4/3)^{17}}{(18+j)17!}.
\]
We use the same degree $16$ approximation to $e^{-u}$ at $u$ itself,
squaring the exponential at each doubling. Both integrals at the new
argument depend only on the preceding values. Splitting the integral at
$1/2$ gives the following doubling identities, which we apply four times.
\[
 I_0(2u)=\tfrac12(1+e^{-u})I_0(u),\qquad
 I_1(2u)=\tfrac14\big[(1+e^{-u})I_1(u)+e^{-u}I_0(u)\big].
\]
For $a=0,2h$ we evaluate
\[
 \mathcal M_a=\frac{e^{-as}}{3/2+a}
 \left[\left(s+\frac1{3/2+a}\right)I_0\big((1/2-a)s\big)
       -sI_1\big((1/2-a)s\big)\right].
\]
For an affine denominator $D$ with central constant coefficient $d$, put
$t=1-D/d$. If $r$ is the coefficient norm of $t$ plus the error, we use
$d^{-1}\sum_{j=0}^{16}t^j$ with error $r^{17}/(d(1-r))$. The denominators
are $2+a$ for $a=2h,4h,6h$ and $3/2+a$ for $a=0,2h,3/2+2h$. Thus
$d\ge3/2$ and $r\le1/7$. We evaluate the geometric sum by Horner's rule.
Finally write $t=(s-s_0)/(s_1-s_0)$ on $[s_0,s_1]$ and $\xi=9h$.
For each choice of endpoints let $P=\sum p_{ij}t^i\xi^j$ be
the polynomial obtained for the left hand side of
\eqref{eq:comparison-angular} and let $e$ be its uniform error.
As in \eqref{eq:bernstein-positive} put
\[
 m=\min_{\substack{0\le r\le32\\0\le l\le6}}
 \sum_{i\le r,\,j\le l}p_{ij}
 \frac{\binom ri\binom lj}{\binom{32}i\binom6j}.
\]
Take the endpoints for $e_1^*,e_2^*$ in the order
$--,-+,+-,++$, where $-$ denotes the lower endpoint and
$+$ the upper one. Reading $m$ and $e$ as vectors in this order,
we obtain the componentwise bounds
\[
 \begin{aligned}
 10^4m&\ge(810,687,1058,820), &10^4e&\le(4,4,5,5) &&(0\le s\le2),\\
 10^4m&\ge(2990,2989,1133,1094), &10^4e&\le(223,223,105,105) &&(2\le s\le8).
 \end{aligned}
\]
Here we use
\[
 F_a=\frac1{2+a}\left(\frac{I_0(as)}{2+a}+sI_1(as)\right),
 \qquad F_0=(1+s)/4.
\]
We evaluate the profiles and Taylor
sums by Horner's rule and multiply from left to right within each pair of
parentheses, as in Appendix~\ref{guide:B}. For $P_a$ we form the
numerator before multiplying by the reciprocal. The convex hull property
in \eqref{eq:bernstein-positive} then gives the lower bound $m-e$.
Thus $10^4(m-e)\ge683$ on the first interval and $\ge989$ on the second. Both bounds
exceed $10^4/15$. At $h=0$ and $s=0$ the bounding expressions are
understood by continuity.
\end{proof}

The numerical lemma gives \eqref{eq:comparison-angular} on $0<s\le8$.
Together with the estimate on $s\ge8$ this proves
Lemma~\ref{lem:diag7} and completes the diagonal estimate in
Proposition~\ref{lem:corrections}.
\end{proof}

\section{Localization by the turning angles}\label{sec:location}
To prove Proposition~\ref{prop:joint-turns}, let $5\le n\le8$ and let
$P$ be a convex $n$-gon with $\rho(P)\ge\rho_-$. We use the
maximizing map and the notation of Section~\ref{sec:turns}. Put
\[
 f_j=[z^j]\mathcal F,\qquad
 \mathcal F=\frac{H}{1+H},\qquad H=\frac{zF''}{2F'} .
\]
We use two properties of $\mathcal F$. The coefficients of
$F'$, $1/F'$ and $\log F'$ satisfy a common recurrence in the
$f_j$. Also $\mathcal F$ is a Blaschke product of degree $n$.
The degree determines the first moment of $|f_j|^2$, and the constant
modulus on the circle gives an orthogonality relation between
adjacent coefficients. We use both identities to bound the same
sum of squares.

\subsection{Three families of coefficients}\label{sec:ratio-turns}
For $\tau=2,-2,0$ write
\[
 \frac{(F')^{\tau/2}-1}{\tau}
 =\sum_{j\ge1}\frac{u_j^{(\tau)}}{j}z^j,\qquad
 u_j=\begin{pmatrix}u_j^{(2)}\\u_j^{(-2)}\\u_j^{(0)}\end{pmatrix}
     =\begin{pmatrix}jb_j/2\\-jk_j/2\\m_j\end{pmatrix}.
\]
The quotient at $\tau=0$ is $\tfrac12\log F'$. Put
$\mathbf 1=(1,1,1)^\top$ and $T_j=\operatorname{diag}(1+2/j,1-2/j,1)$.
Applying $z\,d/dz$ and using $(1-\mathcal F)H=\mathcal F$, we obtain
\begin{equation}\label{eq:pent-common-recursion}
 u_j=\mathbf 1 f_j+\sum_{l=1}^{j-1}T_lu_l f_{j-l},\qquad j\ge1.
\end{equation}

To estimate the three families together we use the boundary
kernels \eqref{eq:boundary-kernels}. On their span let
$UK_i=\bar\xi_i K_i$, $e=\sum_iw_iK_i=1$. By orthogonality, $U$
is unitary and $\langle U^je,e\rangle=m_j$. For $j\ge0$ put
\[
 x_j^{(\tau)}=U^j e+\sum_{l=1}^j\frac{\tau}{l}u_l^{(\tau)}U^{j-l}e .
\]
Thus $x_j^{(\tau)}(\xi_i)$ is $\bar\xi_i^j$ times the sum of the first
$j+1$ terms in the power series of $(F')^{\tau/2}$ evaluated at
$\xi_i$. Comparing coefficients before multiplying by $1-\mathcal F$,
we obtain
\[
 u_j^{(\tau)}=m_j+\sum_{l=1}^{j-1}\frac{\tau}{l}u_l^{(\tau)}m_{j-l}
   =\langle Ux_{j-1}^{(\tau)},e\rangle,\qquad
 x_j^{(\tau)}=Ux_{j-1}^{(\tau)}+\frac{\tau}j u_j^{(\tau)}e .
\]
Let $X_j$ have columns $x_j^{(2)},x_j^{(-2)},x_j^{(0)}$. Put
$G_j=X_j^*X_j$ and $a_j=\bar u_j$. Separating the component along
$e$ gives
\begin{equation}\label{eq:gram-schur}
 \begin{aligned}
 G_0&=\mathbf 1\mathbf 1^\top,\qquad
 G_{j-1}-a_ja_j^*=X_{j-1}^*U^*(I-ee^*)UX_{j-1}\succeq0,\\
 G_j&=G_{j-1}-a_ja_j^*+T_j a_ja_j^*T_j .
 \end{aligned}
\end{equation}
Here $\succeq$ denotes the order of Hermitian forms.
In particular $(G_j)_{33}=1$ and
\begin{equation}\label{eq:pent-k-area}
 (G_j)_{22}=\sum_iw_i\left|\sum_{l=0}^jk_l\xi_i^l\right|^2
       =1-\sum_{l=1}^j(l-1)|k_l|^2=:\mathcal E_j .
\end{equation}
In fact $\mathcal E_j\to0$. For $0<a<1$ all nonconstant coefficients
of $(1-z)^a$ are negative. Letting $r\uparrow1$ in $1-(1-r)^a$
shows that their absolute values sum to one. Taking $a=2w_i$ and
multiplying the finitely many series, we obtain absolute convergence
of $1/F'=\prod_i(1-z/\xi_i)^{2w_i}$ on $\overline B$. This product vanishes at
all the prevertices. Thus
$\sum_{j\ge1}(j-1)|k_j|^2=1$.

\subsection{The two corrected modes}\label{sec:reciprocal-proofs}
We apply \eqref{eq:common-trials} to the disk modes. As in
Section~\ref{sec:circle-plane}, we correct the first mode and shift this
correction by one frequency for the second mode. Here we first
subtract a term involving $K=1/F'$, using the identity
\begin{equation}\label{eq:reciprocal-mean}
 \left\langle |F'|^2(1-\bar K)\right\rangle_\theta
 =\langle |F'|^2-F'\rangle_\theta
 =\sum_{j\ge1}|b_j|^2r^{2j},
\end{equation}
where $\langle\cdot\rangle_\theta$ denotes the mean on $|z|=r$.
This identity evaluates the corresponding part of the mixed
integral exactly.

For this subsection put $\rho=\rho_-(n)$, $\gamma=1/\rho$,
$s=s_P$, $t=\gamma s$, $A=A(F)$ and $h=1/n$.
We use $S,b,R_0,R_1$ from \eqref{eq:normalized-residuals}
and write $M(v)=\langle Sv,v\rangle$. Put
\[
 E_-=\frac{33((n+1)^2-6)}{16n^2(n+1)^5},\qquad
 \bar E=E_{\max},\qquad A_*=0.17292+\bar E,\qquad x=E/A .
\]
Write $\underline a_i=l_i$ and $\overline a_i=u_i$ for the endpoints
in \eqref{eq:disk-brackets}.

\begin{claim}[Uniform bounds for the two modes]
We have $E_-<E<\bar E$, $s<s_*$ and $t_P\le t$. Moreover,
\begin{equation}\label{eq:small-scale}
 \begin{gathered}
 0.393<\gamma<0.396,\quad 1\le s<1.003,\quad t<0.398,\quad
 x<0.005,\quad A\le A_*<0.174,\\
 |b-t|<\tfrac43x,\qquad \|R_0\|\le\sqrt{s-1}<0.055 .
 \end{gathered}
\end{equation}
\end{claim}
\begin{proof}
The bounds for $E,s$ are those in the proof of
Proposition~\ref{prop:betterE}. Since $M(\phi_0)=1$, we have
$s\ge1$ and $\|R_0\|^2\le s-1$ by Lemma~\ref{lem:weighted-gap}.
For the normalized mass operator we have
$t_P=s/\rho(P)\le s/\rho=t$. In this subsection the subscript denotes the
second eigenvalue itself, and the rightmost quantity is its upper bound.
The first line follows from $A=1/a_0+E$, $x\le\overline a_0\bar E$ and $2.52<\rho<2.54$.
By \eqref{eq:angular-compression}, $b-t\le2x^2/625$. In the
other direction, $x_1\le11x^2/(4+7x)$ in
Section~\ref{sec:nonconvexquad} gives
$b\ge1/\rho(B)+0.328x-0.33x^2$. Hence
\[
 \frac{t-b}{x}\le
 \frac{A_*(s_*\overline a_1-\rho\underline a_0)}{E_-\rho\overline a_1}
       -0.328+0.33\cdot0.005<\tfrac43 .
\]
Substitution of \eqref{eq:plus-mass-list} and \eqref{eq:regular-thresholds}
shows that the fraction is largest at $n=5$, where
$50 A_*(s_*\overline a_1-\rho\underline a_0)<83E_-\rho\overline a_1$.
\end{proof}

\smhead{The correction}
Write $g_i=g_i(-\log r)$ and $\mathcal I_j(v)=\int_0^1r^{2j+1}v(r)\,dr$.
Let
\begin{equation}\label{eq:one-zeta}
 \zeta(r)=\frac{1-r}{n^2}\left(\frac98+
                 \left(\frac{8n}{5}-1\right)r(1-r)\right),\qquad
 Z=\frac{2-K-\bar K}{\sqrt\pi}\,\zeta .
\end{equation}
This real function has mean zero on each circle. For the pair
$Z_j$ of frequencies $\pm j$ we have
\begin{equation}\label{eq:Z-harmonic}
 \|Z_j\|^2=4|k_j|^2\mathcal I_j((\zeta')^2),\qquad
 \mathcal B(Z_j,Z_j)=4|k_j|^2\mathcal I_{j-1}(\zeta^2).
\end{equation}
In fact for a real harmonic polynomial $u$ we have
\[
 \int_B\big(|\nabla(u\zeta)|^2-u^2(\zeta')^2\big)\,dA
 =\int_B\nabla u\cdot\nabla(u\zeta^2)\,dA=0
\]
since $\zeta(1)=0$. Applying this identity to $u=-2\Re(k_jz^j)/\sqrt\pi$
gives the two formulas above. Together with \eqref{eq:pent-k-area}
they imply convergence of $\sum_{j\ge1}Z_j$ in energy.

Put
\[
 \sigma_j=h-\frac1{2j},\qquad
 \kappa_1=5,\quad\kappa'_1=24,\qquad
 \kappa_j=3,\quad\kappa'_j=4\quad(j\ge2).
\]
Define $H_*=\rho^2-5\gamma$, $\delta_*=s_*(\rho(1+h^2)-\gamma)$ and
\begin{equation}\label{eq:reciprocal-weights}
 \begin{aligned}
 \delta_j&=\delta_*+\kappa'_j s_*^2 h^2\sigma_j^2(1+j^{-2})^2,\\
 C_j&=D_j^{(1)}-\frac{D_j}{\rho(B)}-2\kappa_j a_0 Z_{j0}
       +8\mathcal I_j\big((\rho g_1-\gamma g_0)\zeta+H_*\zeta^2\big),\\
 Q_j&=4A_*\big(\delta_j\mathcal I_j((\zeta')^2)
                  +\rho\big(s_*(1+h^2)-4jh\big)\mathcal I_{j-1}(\zeta^2)\big),\\
 M_j&=\frac{16H_*}{j^2}\mathcal I_j(\zeta^2).
 \end{aligned}
\end{equation}

\begin{lemma}[The reciprocal test]\label{lem:common-reciprocal}
Under the above assumptions,
\begin{equation}\label{eq:jointbound}
 \sum_{j\ge1}\big(C_j|b_j|^2-Q_j|k_j|^2-M_j|m_j|^2\big)
 \le A\left(\gamma-\frac1{\rho(B)}\right)+\frac43 a_0 E^2 .
\end{equation}
\end{lemma}

\begin{proof}\phantomsection\label{pf:reciprocal}
The first two eigenvalues of $S$ are $s$ and $t_P\le t<1=M(\phi_0)$.
By Lemma~\ref{lem:weighted-gap} we may normalize a real first eigenfunction
so that its projection onto the first disk mode is $\phi_0$.
Since $Z\perp\phi_0$, this eigenfunction has the form $\phi_0+Z+w$, $w\perp\phi_0$.
Write $w=w_{\rm rad}+\sum_{j\ge1}w_j=w_{\rm rad}+w_\perp$.
We specify the shift on these two parts separately.

\smhead{The radial part}
Let $\tau=-\log r$ and $f=w_{\rm rad}$. The radial isometry preceding
\eqref{eq:mass-load-kernel} identifies the energy spaces at frequencies zero
and one. Thus $Jf=y$ solves $y'+y=f'$, $y(0)=0$,
where the derivatives are taken with respect to $\tau$. We have
\[
 \|e^{i\theta}Jf\|=\|f\|,\qquad
 \|Jf\|^2=\langle Jf,f\rangle,\qquad
 \begin{cases}
 |\langle\phi_1,e^{i\theta}Jf\rangle|<0.14\|f\|,\\
 |\langle\phi_0,Jf\rangle|<0.05\|f\|
 \end{cases}
 \quad(f\ne0).
\]
The second identity follows from $\int_0^\infty y'y\,d\tau=0$, since
$y(0)=0$ and $y,y'\in L^2(0,\infty)$. In
$L^2((0,1),2\,dr/r)$ the images of $f$ and $e^{i\theta}Jf$ under
the respective isometries coincide and equal $\sqrt\pi f'(\tau)$. The
images of the disk modes are
\[
 u_m(r)=g_m'(\tau)+m g_m(\tau)
     =a_m r^{-m}\int_0^r z^{m+1}g_m(-\log z)\,dz .
\]
The second equality follows from the radial equation. Reversing
the order of integration, we find that the adjoint of
$f'\mapsto (Jf)'$ in this representation is $Lu=u-r^{-1}\int_0^r u(z)\,dz$.
The second identity above shows that it is a contraction.
Since $f\perp\phi_0$, it suffices to bound
$\|u_1-u_0\|_2$ and $\|Lu_0-3u_0/5\|_2$, respectively.
Substituting the lower and upper bounds for $a_m,g_m$ from
\eqref{eq:disk-brackets} and \eqref{eq:disk-polynomial-enclosures} in the integral
gives $u_m^\pm$. Squaring these polynomials and integrating, we obtain
\[
 \|u_m^+-u_m^-\|_2<\frac{1+m}{10^4},\qquad
 \|u_1^--u_0^-\|_2<0.132,\qquad
 \|Lu_0^--3u_0^-/5\|_2<0.042 .
\]
Here $Lr^k=kr^k/(k+1)$ and the inner product of $r^i,r^j$
is $2/(i+j)$. The triangle inequality gives the stated bounds.

\smhead{The shifted pairs}
Using \eqref{eq:pair-shifts}, put
\[
 Z_\#=\sum_{j\ge1}\mathcal U_{-h}Z_j,\qquad
 Vw=e^{i\theta}Jf+\sum_{j\ge1}\mathcal U_{\sigma_j}w_j,\qquad
 \widetilde w=Jf+w_\perp .
\]
The shifted pairs have disjoint frequencies $1\pm j$, all
different from $1$. Since $-h+\sigma_j=-1/(2j)$, the two
coefficients in \eqref{eq:pair-shifts} for the mixed term are
$1-h\sigma_j$ and $-h\sigma_j$. Consequently
\begin{equation}\label{eq:two-shifts}
 \begin{aligned}
 \|Z_\#\|^2&=(1+h^2)\|Z\|^2+
         \sum_{j\ge1}(1+h^2-4jh)\mathcal B(Z_j,Z_j),\\
 \big|\Re\langle Z_\#,Vw\rangle-\langle Z,w\rangle\big|
   &\le\sum_{j\ge1}h|\sigma_j|(1+j^{-2})\|Z_j\|\|w_j\|,\\
 \|Vw\|^2&\le1.16\|w\|^2 .
 \end{aligned}
\end{equation}
For the last inequality the factors multiplying the squares of
the radial and angular derivatives of $w_j$ are, respectively,
\[
 1+\sigma_j^2,\qquad
 1+\sigma_j^2+\frac{1+\sigma_j^2+4j\sigma_j}{j^2}
       =1+4h^2-(3-j^{-2})\sigma_j^2 .
\]
Both are at most $1.16$ since $|\sigma_j|\le3/8$ and $h\le1/5$. The estimates
for finite sums extend by density.

\smhead{The mass of the correction}
Since $\Re(e^{-i\theta}Vw)=\widetilde w$ and
$\Re(e^{-i\theta}Z_\#)=Z$, we may discard the square of the imaginary
part and complete the square in the real part. This gives
\begin{align*}
 M(\rho Z_\#+\gamma Vw)-\gamma M(Z+w)
 &\ge M(\rho Z+\gamma\widetilde w)-\gamma M(Z+w)\\
 &\ge H_*M(Z)-\gamma\,\mathcal Q_M,\\
 \mathcal Q_M&=M(w)-\gamma M(\widetilde w)
                         +\tfrac14 M(\rho\widetilde w-w).
\end{align*}
The square omitted in the second inequality is
$\gamma M(2Z+(\rho\widetilde w-w)/2)$. We claim that
\begin{equation}\label{eq:rec-mass}
 \mathcal Q_M\le0.52\|w\|^2 .
\end{equation}
The matrix defining $\mathcal Q_M$ in the two entries
$w,\widetilde w$ is positive definite,
\[
 B=\begin{pmatrix}5/4&-\rho/4\\-\rho/4&\rho^2/4-\gamma\end{pmatrix},
 \qquad 0<B_{22}<1.22<\rho/2 .
\]
Indeed $\det B=H_*/4>0$. For $M(v)=\|v\|^2$ the form is at
most $5\|w\|^2/4$ since
$\langle w,\widetilde w\rangle=\|\widetilde w\|^2$.
Projecting both entries onto $\phi_0^\perp$ preserves the bound
by positivity of $B$. On this space $S\le
s+t-1<0.401$ by
\eqref{eq:trace-gap}. The projection removes a component of norm at
most $0.05\|w\|$ from the second entry and leaves the first
unchanged. Using $M(\phi_0)=1$ and $\|R_0\|<0.055$ gives
\eqref{eq:rec-mass} since
\[
 0.401\cdot\tfrac54+1.22(0.05)^2
       +2\cdot0.055\cdot0.05(1.22+0.635)<0.52 .
\]

\smhead{Projection on the first disk mode}
Let $Y=\phi_1+\rho Z_\#+\gamma Vw$. We prove that
\begin{equation}\label{eq:rec-projection}
 |\langle(S-t)\phi_0,Y\rangle|
 \le\tfrac9{32}x+\gamma\big(0.38\|w_1\|+0.061\|w\|\big).
\end{equation}
Only the term $(1-\sigma_1)w_1^-$ of $e^{-i\theta}Vw$ contributes
to $\langle\phi_0,Vw\rangle$. As in Section~\ref{sec:comparison},
\[
 |\langle(S-t)\phi_0,Vw\rangle|
 \le (1-t)(1-\sigma_1)\sqrt{\frac{a_0}{2a_1}}\|w_1\|
                +\|R_0\|\|Vw\|
 \le 0.38\|w_1\|+0.061\|w\| .
\]

We estimate the two remaining terms together to use the
cancellation at the first frequency. Put
\[
 v=2a_0\mathcal I_{1/2}(g_0\zeta),\qquad
 p=(1+h)(1-x-t)\frac{Av}{K_0},\qquad B_0=-(1-r^2)g_0'(r).
\]
Here the derivative is in $r$, so $C=\phi_0^2 B_0/g_0$.
By \eqref{eq:quad-center},
$K_0b_1=-\int_B e^{-i\theta}C|F'-1|^2\,dA$.
From $\sqrt\pi Z_\#=e^{i\theta}(2-(1-h)K-(1+h)\bar K)\zeta$ we get
\[
 \sqrt\pi\,|F'|^2\overline{Z_\#}
 =e^{-i\theta}\zeta\big(2|F'|^2-(1-h)F'-(1+h)\overline{F'}\big).
\]
In the parentheses the linear term at frequency one is
$(1+h)b_1r$. Also $k_1=-b_1$ and $-\Delta\phi_0=a_0\phi_0$
give $\langle\phi_0,Z_\#\rangle=(1+h)vb_1$. Thus the terms linear in $b_1$
in $A\langle(S-t)\phi_0,Z_\#\rangle$ sum to $(1+h)(1/a_0-tA)vb_1$.
Using $1/a_0=A(1-x)$, we obtain
\begin{align*}
 A\langle(S-t)\phi_0,\phi_1+\rho Z_\#\rangle
   &=\int_B e^{-i\theta}|F'-1|^2\phi_0^2 L(r)\,dA,\\
 g_0 L&=g_1+2\rho\zeta-(C_{\rm mix}/K_0+\rho p) B_0 .
\end{align*}
Only adjacent products $b_{j+1}\bar b_j$, $j\ge1$, remain. We claim that
\begin{equation}\label{eq:adjacent-moment}
 \left|\int_0^1 r^{2j+2}g_0^2 L\,dr\right|
 \le \tfrac9{32}\int_0^1 r^{2j+2}g_0^2\,dr .
\end{equation}
The estimate suffices by Cauchy's inequality, since
$\sum_{j\ge1}|b_{j+1}b_j|\sqrt{D_{j+1}D_j}\le E$.

We first bound the coefficient in the radial weight by showing that
\[
 0.39h-0.025\le p\le0.056 .
\]
Both terms in
$\zeta=\tfrac85hr(1-r)^2+h^2(1-r)(9/8-r(1-r))$ are nonnegative.
Integrating \eqref{eq:disk-polynomial-enclosures} gives
\[
 \begin{aligned}
 0.139&<\frac{16a_0}5\int_0^1r^3(1-r)^2g_0(r)\,dr<0.140,\\
 0.367&<2a_0\int_0^1r^2(1-r)(9/8-r(1-r))g_0(r)\,dr<0.368 .
 \end{aligned}
\]
Hence $h(0.139+0.367h)<v<h(0.140+0.368h)$. Also
$0.097<K_0<0.098$ and $0.1729<A<0.174$, whence
$1.05<(1-x-t)A/K_0<1.09$ by \eqref{eq:small-scale}.
Taking $h=1/5$ in the majorant gives the upper bound.
For the lower bound, the four Bernstein coefficients of
$1.05h(1+h)(0.139+0.367h)-0.39h+0.025$ on $[1/8,1/5]$
exceed $0.00015$. Now $g_0\le1.61(1-r)$ by
\eqref{eq:disk-polynomial-enclosures}, while
$\zeta\ge(9/8)h^2(1-r)$. By Lemma~\ref{lem:disk-center-analytic},
$B_0/g_0\le2$ and
$|g_1-(C_{\rm mix}/K_0)B_0|\le0.037g_0$. Therefore
\[
 L\ge-0.037-2\cdot2.54\cdot0.056
       +\frac{2\cdot2.52\cdot9}{8\cdot64\cdot1.61}>-\tfrac9{32}.
\]

By the radial equation,
$B_0\ge l_0(1-r^2)r^{-1}\int_0^r s g_0^-(s)\,ds$.
Since $C_{\rm mix}/K_0>0.518$, the product $(L-9/32)g_0^2$
is bounded above by
\[
 \begin{aligned}
 P_h={}&g_0^+(g_1^++5.08\zeta)-\tfrac9{32}(g_0^-)^2\\
 &-\big(0.518+2.52(0.39h-0.025)\big)g_0^-
       \frac{l_0(1-r^2)}r\int_0^r s g_0^-(s)\,ds .
 \end{aligned}
\]
The polynomial is convex in $h$ since $9/8-r(1-r)>0$. Hence it suffices
to integrate it at $h=1/8,1/5$.
\begin{numlemma}[Signs of the two endpoint polynomials]
For $0\le k\le21$ we have
\[
 [u^k]\big((1+u)^{23}P_{1/8}(u/(1+u))\big)<0 .
\]
For $h=1/5$ the sign changes just once. More precisely,
\[
 [u^k]\big((1+u)^{23}P_{1/5}(u/(1+u))\big)
 \begin{cases}
 >0,&0\le k\le13,\\
 <0,&14\le k\le21 .
 \end{cases}
\]
\end{numlemma}
\begin{proof}[Proof of the numerical lemma]
For $0\le k\le21$ the coefficients divided by $\binom{23}k$ are
\[
 \sum_{i=0}^k\frac{\binom{k}i}{\binom{23}i}[r^i]P_h .
\]
Multiplication gives a lower bound of $1/1000$ for the positive
entries and an upper bound of $-1/1000$ for the negative entries.
The last two coefficients vanish since $(1-r)^2$ divides $P_h$.
\end{proof}
Thus at the first endpoint the polynomial is negative in the open interval.
In the second case the transformed polynomial has opposite signs
at zero and at infinity. By Descartes' rule of signs, $P_h$
changes sign exactly once in $(0,1)$, from positive to negative,
at some $r_0$. Hence
\[
 \int_0^1 r^{2j+2}P_{1/5}(r)\,dr
 \le r_0^{2j-2}\int_0^1 r^4P_{1/5}(r)\,dr
 <-\tfrac7{10^5}r_0^{2j-2},
\]
where the last integral is $\sum_k [r^k]P_{1/5}/(k+5)$.
This proves \eqref{eq:adjacent-moment} and \eqref{eq:rec-projection}.

\smhead{Eliminating $w$}
Set $g=\phi_0+Z+w$. We have $\phi_1\perp Z_\#$ and
$\phi_0\perp Z+w$ by the choice of the frequencies and the
normalization of $g$. In \eqref{eq:common-trials} with
$u=\phi_0$, $y=Y$ and $m=1$, the constant term is
$b-t-\gamma(1-s)=b-\gamma$. Denoting
$\langle(S-t)\phi_0,Y\rangle$ by $\Pi$, we have
\begin{align*}
 \gamma-b\ge{}&
 2\Re\big(\rho\langle R_1,Z_\#\rangle-\gamma\langle R_0,Z\rangle\big)
 -s\big(\rho\|Z_\#\|^2-\gamma\|Z\|^2\big)+H_*M(Z)\\
 &+\gamma s\big(\|w\|^2-\gamma^2\|Vw\|^2\big)
   -\gamma\mathcal Q_M-\frac{|\Pi|^2}{1-t}-2\gamma\mathcal L(w),\\
 \mathcal L(w)={}&
 \Re\big(\langle R_0,w\rangle-\langle(S-t)\phi_1,Vw\rangle
                  +s\langle Z_\#,Vw\rangle-s\langle Z,w\rangle\big).
\end{align*}
By Cauchy's inequality with weights $1/4,3/4$ in
\eqref{eq:rec-projection},
\[
 \frac{|\Pi|^2}{1-t}\le\frac{135}{256} x^2+
    \frac{0.441\gamma^2}{0.60\cdot0.75}
             \big(0.38\|w_1\|^2+0.061\|w\|^2\big).
\]
By \eqref{eq:two-shifts} and \eqref{eq:rec-mass} the remaining
quadratic terms in $w$ on the right are bounded below by
\[
 \gamma\left(\tfrac18\|w_1\|^2+
                0.26(\|w\|^2-\|w_1\|^2)\right).
\]
To see this put $c_0=1-1.16(0.396)^2-0.52$. After division by
$\gamma$ the respective coefficients are at least
\[
 c_0-\frac{0.396\cdot0.441}{0.60\cdot0.75}\,q,\qquad
 q=0.441,\ 0.061 .
\]
These bounds exceed $1/8$ and $0.26$, respectively.

For $f=w_{\rm rad}$, the distance estimate
\eqref{eq:quad-gamma-var} gives
\[
 |\langle R_0,f\rangle-\langle R_1,e^{i\theta}Jf\rangle|
 \le\tfrac14 x\|f\| .
\]
Thus $\mathcal L(f)\le(1/4+\tfrac43\cdot0.14)x\|f\|\le0.45x\|f\|$.
On $w_j$ the real part of the pairing with $R_1$ is independent
of $\sigma_j$ since $\Re(e^{-i\theta}\mathcal U_{\sigma_j}w_j)=w_j$.
In the notation of Lemma~\ref{lem:quad-variance}, the paired
loads therefore give
\[
 \mathcal L(w_j)\le
 \big(\|D_{{\rm lin},j}\|+\|D_{{\rm rem},j}\|
           +s_*h|\sigma_j|(1+j^{-2})\|Z_j\|\big)\|w_j\| .
\]
Apply $2\gamma ab\le k a^2+\gamma^2b^2/k$ to the three terms with
$k=\kappa_j,14,\kappa'_j$, respectively. The terms in $\|w_j\|^2$
are absorbed since
\[
 \gamma\left(\frac1{\kappa_j}+\frac1{14}+\frac1{\kappa'_j}\right)
 \le\begin{cases}1/8,&j=1,\\0.26,&j\ge2.\end{cases}
\]
For the radial part we complete the square in $\|f\|$.
Since $\|D_{\rm rem}\|\le3x/16$, the total loss in the coefficient
of $x^2$ is at most
\[
 \frac{135}{256}+\gamma\frac{0.45^2}{0.26}+14\left(\frac3{16}\right)^2
 <\frac43 .
\]
In the coefficient of $\mathcal B(Z_j,Z_j)$ we use
$s(1+h^2-4jh)\le s_*(1+h^2)-4jh$, since $1\le s\le s_*$.
Using \eqref{eq:two-shifts} once more we obtain
\begin{align*}
 \gamma-b\ge{}&
 2\Re\big(\rho\langle R_1,Z_\#\rangle-\gamma\langle R_0,Z\rangle\big)
       +H_*M(Z)-\tfrac43 x^2\\
 &-\sum_{j\ge1}\left(\kappa_j\|D_{{\rm lin},j}\|^2+
     \delta_j\|Z_j\|^2+\rho\big(s_*(1+h^2)-4jh\big)\mathcal B(Z_j,Z_j)\right).
\end{align*}
The sum of the last two terms in each parenthesis is at least
$(\delta_*-4\rho h^2)\|Z_j\|^2$. Indeed
$j^{-2}-4h/j\ge-4h^2$ and $j^2\mathcal B(Z_j,Z_j)\le\|Z_j\|^2$.
Since $\delta_*-4\rho h^2\ge\rho(1-3h^2)-\gamma>0$,
applying the same argument to the pair with $k_j=1$ gives
$Q_j>0$ for every $j$.

\smhead{Recovery of the coefficients}
Multiply by $A$. By \eqref{eq:Z-harmonic} and $A\le A_*$
the resulting sum of the last two terms in each parenthesis
is at most $Q_j|k_j|^2$. The linear load gives
$A\|D_{{\rm lin},j}\|^2=2Z_{j0}|b_j|^2/A\le2a_0Z_{j0}|b_j|^2$.
By \eqref{eq:reciprocal-mean},
\begin{align*}
 &2A\Re\big(\rho\langle R_1,Z_\#\rangle-\gamma\langle R_0,Z\rangle\big)
   =8\sum_{j\ge1}\mathcal I_j\big((\rho g_1-\gamma g_0)\zeta\big)|b_j|^2.
\end{align*}
Since $|F'|\Re K=\cos(\Im\log F')$ and the mean of $F'$ is one,
Parseval and $|\sin t|\le|t|$ give
\begin{align*}
 4\left\langle |F'|^2(1-\Re K)^2\right\rangle_\theta
 &=4\sum_{j\ge1}|b_j|^2r^{2j}-4\langle\sin^2(\Im\log F')\rangle_\theta\\
 &\ge\sum_{j\ge1}\left(4|b_j|^2-\frac8{j^2}|m_j|^2\right)r^{2j}.
\end{align*}
Multiplying by $2r\zeta^2$ and integrating gives a lower bound
for $AM(Z)$. All series are integrable term by term since
$F'\in L^2(B)$ and $|m_j|\le1$. Using
\[
 A\big(b-1/\rho(B)\big)=\sum_{j\ge1}\big(D^{(1)}_j-D_j/\rho(B)\big)|b_j|^2,
 \qquad Ax^2\le a_0 E^2,
\]
we obtain \eqref{eq:jointbound}.
\end{proof}

\subsection{A reduction to the first \texorpdfstring{$n+1$}{n+1} coefficients}
The squared moduli of the three components of $u_j$ enter
\eqref{eq:jointbound} with different signs. We sum the three terms together
by using the full Gram matrix in \eqref{eq:gram-schur}.

\begin{lemma}\label{lem:gram-tail}
Let $W_j,P_j$ be real symmetric matrices of order three. Suppose
that for $N<j\le J$,
\begin{equation}\label{eq:gram-order}
 P_{j-1}\succeq P_j,\qquad W_j+P_{j-1}-T_jP_jT_j\succeq0 .
\end{equation}
Then
\begin{equation}\label{eq:gram-telescope}
 \sum_{j=1}^J u_j^*W_ju_j-\operatorname{tr}(P_JG_J)
 \ge\sum_{j=1}^N u_j^*(W_j+P_N-T_jP_NT_j)u_j
             -\mathbf 1^\top P_N\mathbf 1 .
\end{equation}
\end{lemma}
\begin{proof}
Take $P_j=P_N$ for $0\le j<N$. Since $a_j=\bar u_j$, the quadratic
form of a real symmetric matrix takes the same value on $a_j$
and $u_j$. By \eqref{eq:gram-schur},
\begin{align*}
 u_j^*W_ju_j+\operatorname{tr}(P_{j-1}G_{j-1}-P_jG_j)
 &=\operatorname{tr}\big((P_{j-1}-P_j)(G_{j-1}-a_ja_j^*)\big)\\
 &\quad+a_j^*(W_j+P_{j-1}-T_jP_jT_j)a_j.
\end{align*}
Both terms are nonnegative for $j>N$, whereas for $j\le N$
the first vanishes. Summing gives the assertion.
\end{proof}

To obtain \eqref{eq:gram-order} for large $j$ we use the identity
\[
 \frac{1+2/j}{(j+1)(j+2)}=\frac1{j(j+1)}
\]
to cancel the first diagonal entry of $P_{j-1}-T_jP_jT_j$.
For the remaining $j$ we apply \eqref{eq:elimination} in the
direction of the regular polygon.

\smhead{Choice of weights}
We majorize $E^2$ by its chord on $[E_-,\bar E]$.
Using the endpoints in \eqref{eq:disk-brackets}, set
\[
 c=\tfrac43\overline a_0(E_-+\bar E),\qquad
 \Lambda=\frac{2(45+(n-6)^2)}{25n^5}.
\]
By \eqref{eq:circle-budget} with $\beta=0$, $k=n$, $r=\sqrt R$
and $j b_j(0)/2=m_j$,
\begin{equation}\label{eq:reflected-radius}
 \sum_{j\ge1}|m_j|^2R^j\ge\eta:=\frac{R^n}{1-R^n},
 \qquad R=\frac{3n+4}{3n+12}.
\end{equation}
To bound the first component of \eqref{eq:jointbound} put
\[
 D_j^+=2\mathcal I_j((g_0^+)^2),\qquad
 Z_{j0}^+=2\mathcal I_{j+1}\big((T_{2j+2}^{\rm rad}(g_0^+-g_1^-))^2\big),
 \qquad T_X^{\rm rad}(r^i)=\frac{r^i}{X+i}.
\]
The last operator is $T_X$ in the proof of Lemma~\ref{lem:quad-radial}.
Its positivity gives $Z_{j0}\le Z_{j0}^+$ since $0\le g_0-g_1\le g_0^+-g_1^-$.
Define $C_j^-$ by replacing in $C_j$ the profiles $g_1,g_0$
by $g_1^-,g_0^+$, $1/\rho(B)$ by $\overline a_0/\underline a_1$, and
$a_0 Z_{j0}$ by $\overline a_0 Z_{j0}^+$. Then $C_j^-\le C_j$.
Use $E^2\le(E_-+\bar E)E-E_-\bar E$ and
$E\le\sum_jD_j^+|b_j|^2$. Subtracting
$cE+\Lambda\sum_{j\ge1}|m_j|^2R^j$ from both sides of
\eqref{eq:jointbound} and using \eqref{eq:reflected-radius}, we obtain
\begin{equation}\label{eq:schur-weights}
 \begin{aligned}
 W_j&=\operatorname{diag}\left(\frac{4(C_j^--cD_j^+)}{j^2},
             -\frac{4Q_j}{j^2},-M_j-\Lambda R^j\right),\\
 \sum_{j\ge1}u_j^* W_j u_j&\le
 A_*\left(\frac1{\rho_-}-\frac{\underline a_0}{\overline a_1}\right)
       -\frac43\overline a_0 E_-\bar E-\Lambda\eta=:H^+ .
 \end{aligned}
\end{equation}
The series converges absolutely by $F'\in L^2(B)$,
\eqref{eq:pent-k-area} and $|m_j|\le1$.

\smhead{The tail beyond two periods}
Let $J=2n$, $N=n+1$ and set
\[
 U_j=4(j+1)^3(C_j^--cD_j^+),\quad V_j=4(j+1)^2Q_j,\quad
 L_j=j^2(j+1)(j+2)^2(M_j+\Lambda R^j).
\]
At the third multiple of $n$ the coefficient vector for the
regular polygon $\mathcal F=z^n$ is $w=T_{2n}T_n\mathbf 1$. With $j_0=J+1$, put
\begin{equation}\label{eq:gram-parameters}
 \begin{aligned}
 \beta&=\frac{11}{50}\frac{V_{j_0}}{j_0-1/2},&
 \chi&=\tfrac12 L_{j_0+2},\\
 t_2&=\tfrac45(J+2)\beta\, w_2/w_1,&
 t_3&=\tfrac{24}{25}\chi/w_1 .
 \end{aligned}
\end{equation}
For $j\ge J$ define
\begin{equation}\label{eq:gram-tail-form}
 \begin{aligned}
 S_j&=\frac{\operatorname{diag}(1,j+2,1)}{(j+1)(j+2)},\\
 P_j&=S_j
 \begin{pmatrix}
 9t_2^2/(8\beta)+t_3^2/\chi&-t_2&-t_3\\
 -t_2&\beta&0\\
 -t_3&0&\chi
 \end{pmatrix}S_j .
 \end{aligned}
\end{equation}
Here $\beta,\chi>0$ by \eqref{eq:reciprocal-weights} and
\eqref{eq:Z-harmonic}. We verify \eqref{eq:gram-order} for all $j>J$.
In the difference $P_{j-1}-P_j$ the terms involving $\chi,t_3$
form a nonnegative multiple of a square. For the other two
coordinates put $s_j=1/((j+1)(j+2))$ and $r_j=1/(j+1)$.
Completing the square reduces the assertion to
\[
 \frac{(s_{j-1}r_{j-1}-s_jr_j)^2}
 {(s_{j-1}^2-s_j^2)(r_{j-1}^2-r_j^2)}
 =\frac{(3j+2)^2}{4(2j+1)(j+1)}<\frac98 .
\]
This explains the factor $9/8$ in \eqref{eq:gram-tail-form}.

For the second inequality in \eqref{eq:gram-order} we multiply
the matrix on the left and on the right by
$j\,\operatorname{diag}((j+1)^{3/2},j+1,(j+1)^{1/2}(j+2))$. We obtain
\begin{equation}\label{eq:tail-arrow}
 \begin{pmatrix}
 U_j&-3t_2\sqrt{j+1}&-2t_3\\
 -3t_2\sqrt{j+1}&Y_{2,j}&0\\
 -2t_3&0&Y_{3,j}
 \end{pmatrix},\qquad
 Y_{2,j}=3(2j-1)\beta-V_j,\quad Y_{3,j}=4\chi-L_j .
\end{equation}
The last two diagonal entries and the determinant are positive
by Lemma~\ref{lem:integer-schur}. Applying
\eqref{eq:block-elimination} to the last two coordinates proves
the second inequality for $j>2n$.

\smhead{The second period}
For the regular polygon $\mathcal F=z^n$,
\eqref{eq:pent-common-recursion} gives $u_n=\mathbf1$,
$u_{2n}=v:=T_n\mathbf1$ and $u_j=0$ for $1\le j<2n$, $j\ne n$.
Thus $G_{j-1}=vv^\top$ for $n<j\le2n$ by \eqref{eq:gram-schur}.
We use this direction for $N<j\le J$. Starting from
\eqref{eq:gram-tail-form} at $j=J$, put
\begin{equation}\label{eq:gram-backward}
 B_j=W_j+P_j-T_jP_jT_j,\qquad
 P_{j-1}=P_j+\frac{(B_jv)(B_jv)^\top}{v^\top B_jv}-B_j .
\end{equation}
By Lemma~\ref{lem:integer-schur}, $v^\top B_jv>0$ and $B_j$ is
negative definite on $\{z_1=0\}$. Hence $P_{j-1}-P_j$ vanishes
on $v$ and is positive definite on this hyperplane. Since
$v_1\ne0$, $P_{j-1}\succeq P_j$. The other difference in
\eqref{eq:gram-order} is a single square.

In particular $P_j\succeq0$ for every $j\ge N$.
For $1\le j\le N$ put
\[
 \widehat W_j=W_j+P_N-T_jP_NT_j,\qquad
 h_N=H^++\mathbf 1^\top P_N\mathbf 1 .
\]
Apply Lemma~\ref{lem:gram-tail} up to any index greater than $J$.
Since the final trace is nonnegative, we may discard it and
pass to the limit in \eqref{eq:schur-weights} to obtain
\begin{equation}\label{eq:short-gram}
 H_N:=\sum_{j=1}^{n+1}u_j^*\widehat W_j u_j\le h_N .
\end{equation}

\subsection{The degree and the first Fourier coefficient}
To bound \eqref{eq:short-gram} from below, put
$x_j=|f_j|$. By Lemma~\ref{lem:schur-majorant}, $|\mathcal F|=1$
on $\partial B$. Taking the mean and the first Fourier
coefficient of $|\mathcal F|^2$ gives
\[
 \sum_{j\ge1}x_j^2=1,\qquad
 \sum_{j\ge2} f_j\bar f_{j-1}=0 .
\]
Taking $\Theta=\mathcal F$ and $j=k=1$ in
\eqref{eq:kernel-degree} gives
\begin{equation}\label{eq:blaschke-moment}
 \sum_{j\ge1}j x_j^2=n,\qquad
 \sum_{j>n}(j-n)x_j^2=\sum_{i<n}(n-i)x_i^2=:\sigma_{\rm deg} .
\end{equation}
All the series converge absolutely since $\mathcal F$ extends
analytically across the circle.

The bounds on the first coefficients follow from the recurrences. By
\eqref{eq:pent-common-recursion} and \eqref{eq:schur-pent},
\begin{equation}\label{eq:initial-f}
 \begin{aligned}
 f_1&=b_1/2=\alpha_1,\qquad
 f_2=b_2-3b_1^2/4=(1-|\alpha_1|^2)\alpha_2,\\
 f_3&=3b_3/2-5b_1b_2/2+9b_1^3/8.
 \end{aligned}
\end{equation}
Hence by \eqref{eq:quad-split},
\begin{equation}\label{eq:short-pent}
 |\alpha_1|\le E/K_0,\qquad
 |\alpha_2|\le\frac{13.65(1/\rho_--1/\rho(B))+10.53E+3(E/K_0)^2}
 {1-(E/K_0)^2}.
\end{equation}
\begin{claim}[Bounds for the first coefficients]
We have \eqref{eq:octsharpbox} and $x_j\le r_j$ for
\begin{equation}\label{eq:early-radii}
 r_1=L_1,\quad r_2=L_2,\quad
 r_3=\frac{3(9-n)}{20},\quad r_4=2r_3,\quad r_j=1\quad(j\ge5).
\end{equation}
\end{claim}
\begin{proof}
Put $a=\bar E/0.097$, $b=13.65(\gamma-\underline a_0/\overline a_1)
+10.53\bar E$ with
$\gamma=1/\rho_-$. Since $K_0>0.097$, it suffices to show that
\[
 p_1=\frac a{L_1},\qquad
 p_2=\frac{b+3L_1^2}{L_2(1-L_1^2)}
\]
are less than one, in this order. Then $x_i\le|\alpha_i|<L_i$
for $i=1,2$. For $j=3,4$ the first component of
\eqref{eq:pent-common-recursion} gives
\[
 x_j\le\frac j2|b_j|+\sum_{i=1}^{j-1}(1+i/2)|b_i|x_{j-i}.
\]
By \eqref{eq:disk-polynomial-enclosures},
$D_3>d_3:=0.0064$ and $D_4>d_4:=0.00347$, on integrating
$2r^{2j+1}(g_0^-)^2$. Thus $|b_i|\le b_i^+$ for $1\le i\le4$, where
\[
 b_1^+=2L_1,\qquad b_2^+=L_2+3L_1^2,\qquad
 b_i^+=10^{-3}\left\lceil10^3\sqrt{\bar E/d_i}\right\rceil
 \quad(i=3,4).
\]
Here $b_2^+$ follows from \eqref{eq:initial-f}, and the last two
bounds use $D_i|b_i|^2\le E$. For $j=3,4$ put
\[
 p_j=\frac{j b_j^++\sum_{i=1}^{j-1}(2+i)b_i^+ r_{j-i}}{2r_j}.
\]
Substituting \eqref{eq:plus-mass-list} and \eqref{eq:regular-thresholds},
we compute the two ceilings by squaring. Clearing positive
denominators then gives
\[
 \left(\max_{5\le n\le8}\lfloor10^3p_j\rfloor\right)_{j=1}^4
   =(996,991,950,861).
\]
Thus $x_j\le p_jr_j<r_j$ successively for $j=3,4$.
For $j\ge5$ use $\sum x_i^2=1$.
\end{proof}

\smhead{The mixed terms}
Write $\mathcal P_j$ for the partitions of $j$ into positive
parts, $f_\pi=\prod_{i\in\pi}f_i$ and $x_\pi=|f_\pi|$, with
multiplicities. By \eqref{eq:pent-common-recursion} we can write
\[
 u_j=\sum_{\pi\in\mathcal P_j} A_\pi f_\pi,\qquad
 A_{(j)}=\mathbf 1,\qquad
 A_\pi=\sum_{i\in\operatorname{supp}\pi}T_{j-i} A_{\pi\setminus\{i\}}
       \quad(\pi\ne(j)).
\]
The sum runs over the distinct values of $i$, and we remove one
occurrence of each part in the corresponding summand. For example, $A_{(1,1)}=T_1\mathbf1$ and
$A_{(1,2)}=(T_1+T_2)\mathbf1$. Put
\begin{equation}\label{eq:short-coefficients}
 c_{\pi\kappa}=A_\pi^\top\widehat W_j A_\kappa,\quad
 c_j=c_{(j),(j)},\quad d=c_n-c_{n+1},\quad
 b_*=c_{(n+1),(1,n)},\quad \Delta=h_N-c_n .
\end{equation}
For each $n$, $2d>c_n>0$ and
$c_{\pi\pi}\ge0$ when $\pi\ne(j)$, by Lemma~\ref{lem:integer-schur}.
By \eqref{eq:blaschke-moment},
\begin{equation}\label{eq:degree-tangent}
 \sum_{j=1}^{n+1}c_j x_j^2
 \ge c_n+\sum_{i<n}\big(c_i-c_n-d(n-i)\big)x_i^2 .
\end{equation}
In fact the affine function $c_n-d(j-n)$ takes the values
$c_n,c_{n+1}$ at $n,n+1$ and is negative for $j\ge n+2$.

For $2\le j\le n+1$ subtract $b_*$ from the two entries
$c_{(j),(1,j-1)}$ and $c_{(1,j-1),(j)}$. Write
$c'_{\pi\kappa}$ for the resulting off-diagonal entries, leaving
the other entries unchanged. The sum subtracted is
\begin{align*}
 2b_*\Re\sum_{j=2}^{n+1}f_j\bar f_{j-1}\bar f_1
 &=-2b_*\Re\sum_{j>n+1}f_j\bar f_{j-1}\bar f_1\\
 &\ge-|b_*|L_1\left(x_{n+1}^2+2\sum_{j>n+1}x_j^2\right)
 \ge-|b_*|L_1\sigma_{\rm deg} .
\end{align*}
This removes the product $f_{n+1}\bar f_n\bar f_1$. Each remaining mixed
product has at least two factors with indices less than $n$,
since only $(n)$, $(n+1)$ and $(1,n)$ contain a part
at least $n$.

Let $X=(x_1,\ldots,x_{n-1})^\top$. From each product $x_\pi x_\kappa$ with
$c'_{\pi\kappa}\ne0$ retain the two factors $x_i x_l$ whose indices
come first, counting multiplicities, in the order
\begin{equation}\label{eq:factor-order}
 n-2,n-3,\ldots,3,\ n-1,\ 2,\ 1,\ n,\ n+1.
\end{equation}
If the remaining indices are $s_1,\ldots,s_k$, use
\eqref{eq:early-radii} to bound
\[
 x_\pi x_\kappa\le V_{\pi\kappa}(X)
 :=x_i x_l\prod_{a=1}^k r_{s_a}.
\]
Define the real symmetric matrix $A$ by
\begin{align}
 X^\top AX={}&\sum_{i<n}
      \big(c_i-c_n-(d+|b_*|L_1)(n-i)\big)x_i^2\notag\\
 &-\sum_{j=2}^{n+1}\ \sum_{\substack{\pi,\kappa\in\mathcal P_j\\
      \pi\ne\kappa,\ c'_{\pi\kappa}\ne0}}
             |c'_{\pi\kappa}|\,V_{\pi\kappa}(X).
 \label{eq:control-matrix}
\end{align}
The pairs in the sum are ordered. By \eqref{eq:degree-tangent}
and the estimate of the mixed terms,
\begin{equation}\label{eq:control-form}
 X^\top AX\le H_N-c_n\le\Delta .
\end{equation}

\smhead{A convex sequence of weights}
Put $q=2n/(n-3)$ and define
\begin{equation}\label{eq:schur-price}
 \mu_i=q^{n-1-i}\quad(3\le i<n),\qquad
 \mu_2=2\mu_3-\mu_4,\qquad \mu_1=2\mu_2-\mu_3 .
\end{equation}
For each $n$ we need a single matrix comparison, proved in
Lemma~\ref{lem:integer-schur}.
\phantomsection\label{guide:cuts}
\begin{equation}\label{eq:schur-form}
 \Delta>0,\qquad A\succ
    \frac{\Delta}{L_*-L_*^2/2}\operatorname{diag}(\mu_1,\ldots,\mu_{n-1}).
\end{equation}

\begin{proof}[Proof of Proposition~\ref{prop:joint-turns}]
\phantomsection\label{pf:ellipsoid}
By \eqref{eq:control-form} and \eqref{eq:schur-form},
\begin{equation}\label{eq:short-ellipsoid}
 \sum_{i<n}\mu_i |f_i|^2<L_*-\tfrac12 L_*^2 .
\end{equation}
For $X=0$ this is immediate from $0<L_*<1$, and for $X\ne0$
strictness follows from the positive definite difference in
\eqref{eq:schur-form}. We transfer this estimate to the Schur parameters.
For $k<n$ put $\sigma_k=\sum_{i=1}^k(k+1-i)|f_i|^2$.
We claim that
\begin{equation}\label{eq:schur-det}
 \sigma_k\ge1-\prod_{i=1}^k(1-|\alpha_i|^2)^{k+1-i}.
\end{equation}
Let $T,U$ be the matrices of multiplication by
$\mathcal F^{[1]}=\mathcal F/z$ and $z\mathcal F^{[2]}$ on $1,z,\ldots,z^{k-1}$, respectively,
with higher powers discarded. The first multiplier has modulus
one on the circle, so $T$ is a contraction. The Schur identity
$T(I+\bar\alpha_1U)=\alpha_1I+U$ gives
\[
 (I+\bar\alpha_1 U)^*(I-T^*T)(I+\bar\alpha_1 U)
 =(1-|\alpha_1|^2)(I-U^*U).
\]
The triangular matrix $I+\bar\alpha_1U$ has determinant one. Deleting the
first row and last column of $U$, both zero, gives the corresponding
matrix for $\mathcal F^{[2]}$ in dimension $k-1$. Taking determinants
at each step and applying $\prod(1-t_i)\ge1-\sum t_i$ to the eigenvalues
of $T^*T$, we obtain
\[
 \prod_{i=1}^k(1-|\alpha_i|^2)^{k+1-i}
 =\det(I-T^*T)\ge1-\operatorname{tr}(T^*T)=1-\sigma_k .
\]

Extend $\mu$ by $\mu_n=\mu_{n+1}=0$. The second differences
$\delta_k^\mu=\mu_k-2\mu_{k+1}+\mu_{k+2}$ are
\[
 \delta_1^\mu=\delta_2^\mu=0,\quad
 \delta_k^\mu=(q-1)^2\mu_{k+2}\quad(3\le k\le n-3),\quad
 \delta_{n-2}^\mu=q-2,\quad\delta_{n-1}^\mu=1.
\]
Each nonzero difference is at least one since $q>3$.
Summing twice gives $\mu_i=\sum_{k=i}^{n-1}(k+1-i)\delta_k^\mu$.
Write $S_k=\sum_{i=1}^k(k+1-i)|\alpha_i|^2$. By \eqref{eq:schur-det}
we have $\sigma_k\ge1-e^{-S_k}$. The function $p(t)=1-e^{-t}$
is subadditive on $[0,\infty)$ and $p(bt)\le b p(t)$ for
$b\ge1$ by concavity. It follows that
\[
 \sum_{i<n}\mu_i |f_i|^2
 =\sum_{k<n}\delta_k^\mu\sigma_k\ge\sum_{k<n}\delta_k^\mu p(S_k)
 \ge p\left(\sum_{k<n}\delta_k^\mu S_k\right)
 =p\left(\sum_{i<n}\mu_i|\alpha_i|^2\right).
\]
Since $p$ increases and $p(L_*)\ge L_*-L_*^2/2$,
\eqref{eq:short-ellipsoid} proves \eqref{eq:all-turns}.
The first two estimates \eqref{eq:octsharpbox} follow from
the claim on the first coefficients.
\end{proof}

\section{Trial equations and endpoint estimates}\label{sec:trialproofs}

\subsection{Trial functions on the regular polygon}\label{sec:octlocal}
We take $5\le n\le8$ and $R_n$ of circumradius one as in
Section~\ref{sec:turns}. Put $\lambda_j=\lambda_j(R_n)$,
$\lambda_*=\lambda_1$ and $\mu_*=\lambda_2$.
We take the regular eigenfunctions as the constant terms of the trials
and determine the first and second corrections by two equations. At
$X=\nu=0$ the ground state residual vanishes, and rotation forces the
first variation of the mean to vanish. We use both cancellations before
estimating the errors.

By Lemma~\ref{lem:bessel} we may choose a real
$\mathcal E_n$-orthonormal system consisting of a ground state $u_0$ and
two second eigenfunctions $u_1,u_2$. We choose the signs as in
Lemma~\ref{lem:sector-brackets}. The ground state is invariant under all
symmetries of $R_n$ and
\[
 (u_1+iu_2)(\omega z)=\omega(u_1+iu_2)(z),\qquad
 (u_1+iu_2)(\bar z)=(u_1-iu_2)(z).
\]

\smallskip\noindent\emph{The splitting at the regular polygon.}
Rotation and relabelling replace $X(z)$ by $X' (z)=\omega X(\bar\omega z)$.
Our trials satisfy $f'_0(\omega z)=f_0(z)$ and $f'(\omega z)=\omega f(z)$,
where primes denote trials for $X'$. Changing variables gives
\[
 (X_k,\sigma)\longmapsto(\omega^{1-k}X_k,\omega^2\sigma),\qquad
 (\mathfrak q(f_0,f_0),p,h,c)\longmapsto(\mathfrak q(f_0,f_0),p,\omega^2h,\omega c).
\]
We call the exponent of $\omega$, taken modulo $n$, the weight. Weights
add under multiplication and change sign under conjugation. For example,
$X_3$ has weight $-2$, so $\bar X_3$ and $\sigma$ both have weight $2$.
We may therefore discard terms of the wrong weight before integration.
At $X=0$ the energy and mass entries are affine in $\sigma,\bar\sigma$.
Of the four entries only $h$ has weight $2$ or $-2$ for $n\ge5$.
Therefore $h(\mathcal E_\sigma)=\kappa\sigma$, with $\kappa$ real by
reflection.

To compute the splitting coefficient for an energy-orthonormal pair
$U=(u,v)$ with the stated symmetries and zero boundary values, take
$\sigma$ real. Then $S_\sigma=\operatorname{diag}(\sigma,-\sigma)$, so
the coefficient of $\sigma$ in $\mathcal E_\sigma(u,u)$ is
\begin{equation}\label{eq:curl-splitting}
 \kappa=\int_{R_n}(u_x(z)^2-u_y(z)^2)\,dA_n(z)
 =\frac12-\frac{\|v_x-u_y\|_2^2}{\|\nabla U\|_2^2}.
\end{equation}
Indeed, integration by parts gives
\[
 \|\operatorname{div}U\|_2^2+\|\operatorname{curl}U\|_2^2
 =\|\nabla U\|_2^2=2 .
\]
For $f=u+iv$, rotation gives
$\int_{R_n}(|f_x|^2-|f_y|^2)\,dA_n=0$ and
$\int_{R_n}(f_x+if_y)^2\,dA_n=0$, since $\omega^4\ne1$.
It follows that
\[
 4\int_{R_n}(u_x^2-u_y^2)\,dA_n
 =\Re\int_{R_n}(f_x-if_y)^2\,dA_n
 =\|\operatorname{div}U\|_2^2-\|\operatorname{curl}U\|_2^2 .
\]
This proves \eqref{eq:curl-splitting}.

\smallskip\noindent\emph{Polynomial approximations.}
Let $V_N$ be the space of continuous functions vanishing on
$\partial R_n$ whose restrictions to the triangles are polynomials of total
degree at most $N$. For all four polygons we take
\[
 N=5,\qquad s_j=\widehat\lambda_j(n)\quad (j=1,2)
\]
from \eqref{eq:rational-eigenvalues}. These parameters occur only in the
equations for the polynomial columns. We prescribe one moment to exclude
the zero function. In the mode and correction equations alone we extend
the forms by conjugate linearity in the test function. For $p,h,c$ we
retain the bilinear convention. Thus for $m=0,1$ we solve
\[
 \min\big\{(\mathcal E_n-s_{m+1}M_n)(v,v):v\in V_N,\ v(\omega z)=\omega^m v(z),\
 M_n(v,z^m)=1\big\}.
\]
We call the continuous piecewise affine function equal to one at the
center and zero at every vertex the central hat. Its product with $z^m$
is admissible after rescaling.

\begin{claim}[The constrained sector]
For $m=0,1$ and $n\ge5$, every variation $v$ in sector $m$
with $M_n(v,z^m)=0$ satisfies
\begin{equation}\label{eq:raised-frequency}
 \mathcal E_n(v,v)\ge j_{m+2,1}^2 M_n(v,v)
 \ge j_{2,1}^2 M_n(v,v).
\end{equation}
\end{claim}
\begin{proof}
Extend $v$ by zero to the unit disk. Every frequency other than $m$ has
modulus at least $n-m\ge m+2$. It remains to consider the component
$V(r)e^{im\theta}$, for which the moment condition gives
$\int_0^1 r^{m+1}V(r)\,dr=0$. Put
\[
 h(r)=r^{-m-1}\int_0^r s^{m+1}V(s)\,ds,\qquad
 W(r)=h'(r)-(m+1)h(r)/r .
\]
Then $h(1)=W(1)=0$, since $V=h'+(m+1)h/r$ and $V(1)=0$.
Suppose first that the disk function is smooth. At the origin
$h=O(r^{m+1})$ and $W=O(r^{m+2})$. We have
\[
 r(|V|^2-|W|^2)=2(m+1)(|h|^2)',\qquad
 V'-mV/r=W'+(m+2)W/r .
\]
Integrating the first identity and the squared modulus of the second, we
see that $W(r)e^{i(m+2)\theta}$ has the same mass and energy as
$V(r)e^{im\theta}$. Indeed, the cross terms in the second integral
reduce to boundary values of $m|V|^2$ and $(m+2)|W|^2$, both zero at the
endpoints. This proves \eqref{eq:raised-frequency} by the variational
principle on the disk.
To pass to the limit, project smooth compactly supported approximations
onto the sector. To restore the moment condition, subtract a multiple of
a fixed smooth compactly supported function of frequency $m$ with
nonzero moment. This multiple tends to zero.
\end{proof}

Conjugation gives the same estimate in sector $-1$. Since
\eqref{eq:disk-gaps} gives $j_{2,1}^2>26>s_2>s_1$, both constrained
problems have unique minimizers. We normalize their energies to one and
two, respectively, and denote the resulting functions by $U_0$ and
$U_1+iU_2$. Reflection symmetry follows from uniqueness, and the energy
orthonormality of $U_0,U_1,U_2$ follows from rotation.

\pdfbookmark[3]{The linear and quadratic corrections}{detail-15155}
\smallskip\noindent\emph{Two corrections from the same equations.}
For each $U_i$ the two corrections involve the same form
$\mathcal E_n-s_\ell M_n$. We use the projections and moment constraints
\begin{align*}
 \ell&=1,\quad \Pi v=\mathcal E_n(v,U_0)U_0,& M_n(v,1)&=0 && (i=0),\\
 \ell&=2,\quad \Pi v=\sum_{k=1}^2 \mathcal E_n(v,U_k)U_k,& M_n(v,z)&=M_n(v,\bar z)=0 &&(i=1,2).
\end{align*}
Here and below we use the complexification of $V_N$ in each sector. The
estimate for the two sets of moment conditions is uniform in $N\ge2$.
\begin{claim}[The two correction equations]
On the indicated space of variations, for every conjugate-linear
load $L$, the equation
$(\mathcal E_n-s_\ell M_n)(q,v)=L(v)$ has a unique solution.
Moreover
\[
 \|q-\Pi q\|_{\mathcal E_n}\le\|q\|_{\mathcal E_n}
 \le\frac92\sup_{\substack{v\text{ in the space of variations}\\
                         \|v\|_{\mathcal E_n}=1}}|L(v)|.
\]
\end{claim}
\begin{proof}
For $s_1$, the Rayleigh quotient $\mathcal E_n/M_n$ is at least $a_1>14$
by \eqref{eq:raised-frequency} and disk comparison. For $s_2$ the
quotient exceeds $26$ outside sector zero and on the mean-zero
hyperplane in sector zero. The central hat has quotient
$6/\cos^2(\pi/n)<10$ since its mean square is $1/6$ and its
gradient has length $1/\cos(\pi/n)$ on each triangle.
Thus the form shifted by $s_2$ has exactly one negative eigenvalue in
sector zero. By the min--max principle every eigenvalue of either
shifted form in the energy inner product has modulus at least
\[
 \min\{1-s_1/14,\,1-s_2/26,\,s_2/10-1\}>2/9 ,
\]
since $s_1<8$ and $16<s_2<20.11$. Inverting on the
space of variations gives the estimate, since $I-\Pi$ is
an orthogonal projection in the energy inner product.
\end{proof}

Since a common change of scale leaves the eigenvalue ratio unchanged, we
shift both eigenvalues by the same relative amount $\xi$. Write
\begin{align*}
 g_\xi&=(\mathcal E_\sigma-(1+\xi)\lambda_*M_X)(f_0,f_0),\\
 (p_\xi,h_\xi,c_\xi)&=(p,h,c)(\mathcal E_\sigma-(1+\xi)\mu_*M_X).
\end{align*}
Since $\theta=1+\xi+g_\xi/m_g$, substitution in $Q_e$ gives
\begin{equation}\label{eq:scale-change}
\begin{aligned}
 p(Q_e)&=p_\xi-g_\xi-(g_\xi/m_g)(m_p-m_g)+e m_p,\\
 (h(Q_e),c(Q_e))&=(h_\xi,c_\xi)-(g_\xi/m_g-e)(m_h,m_c).
\end{aligned}
\end{equation}
Consequently for $0\le e\le\varepsilon$ we have
\[
 \begin{aligned}
 |h(Q_e)-\kappa\nu|
 &\le |h_\xi-\kappa\nu|+(|g_\xi|/m_g+\varepsilon)|m_h|,\\
 |c(Q_e)|&\le |c_\xi|+(|g_\xi|/m_g+\varepsilon)|m_c|,\\
 p(Q_e)&\le p_\xi-g_\xi+\frac{|g_\xi|}{m_g}|m_p-m_g|+\varepsilon m_p .
 \end{aligned}
\]
Estimating the difference $p_\xi-g_\xi$ as a whole preserves the
cancellation under a common change of scale.

\smhead{Eliminating the first two terms of the splitting}
We determine the center of the strain and the corrections to the trials
one degree at a time. Write $[s^j]$ for the coefficient of $s^j$ after
replacing $X$ by $sX$ with $s$ real. This substitution multiplies each
homogeneous term of degree $k$ by $s^k$. Put
\[
 \kappa_N=\kappa(U_1,U_2),\quad
 f_i^{(0)}=U_i,\qquad F^{(j)}=f_1^{(j)}+if_2^{(j)} .
\]
As in \eqref{eq:curl-splitting}, the coefficient of $\sigma$
in the splitting for $F^{(0)}$ is $\kappa_N$. We have
$\kappa_N>47/100$ by the triangle moments below and
Lemma~\ref{lem:trial-integrals}.

For $j=1,2$ in this order, let $\sigma_{<j}=\sum_{k<j}T_k$,
starting with $\sigma_{<1}=0$. We set
\begin{equation}\label{eq:match-splitting}
 T_j=-\frac1{2\kappa_N}[s^j]
     (\mathcal E_{\sigma_{<j}}-s_2 M_X)(F^{(j-1)},F^{(j-1)}).
\end{equation}
Here we use the bilinear extension of \eqref{eq:best-direction}.
Replacing $\sigma_{<j}$ by $\sigma_{\le j}=\sigma_{<j}+T_j$ adds exactly
$\kappa_N T_j$ to the splitting of degree $j$, since only $F^{(0)}$
contributes to this change. Hence \eqref{eq:match-splitting} is the
unique choice that cancels this coefficient with the previous trial
fixed.

For each $i$ we then seek $q$ in the prescribed space of variations such
that for every $v$ in that space
\begin{equation}\label{eq:two-trial-loads}
 \begin{aligned}
 (\mathcal E_n-s_\ell M_n)(q,v)
 &=-[s^j](\mathcal E_{\sigma_{\le j}}-s_\ell M_X)
                    (f_i^{(j-1)},v-\Pi v),\\
 f_i^{(j)}&=f_i^{(j-1)}+q-\Pi q .
 \end{aligned}
\end{equation}
In these equations we conjugate the test argument. For real data,
conjugation preserves the equations, so uniqueness gives a real
solution. By stationarity in the constrained sectors and orthogonality
to the other sectors, $(\mathcal E_n-s_\ell M_n)(q,\Pi v)=0$. The right
side also vanishes on the range of $\Pi$. Thus the equation extends to
every $v\in V_N$. Indeed, $U_0$ has nonzero mean and the moments
of $U_1\pm iU_2$ against $z,\bar z$ form a nonsingular diagonal matrix.

The rotation and reflection rules at the beginning of this section now
follow by induction. Reflection sends each $X_k$ to $\bar X_k$ and
$\sigma$ to $\bar\sigma$ and conjugates the splitting. Under rotation
the right side of \eqref{eq:match-splitting} has weight two.
With this choice of strain, rotation preserves
\eqref{eq:two-trial-loads} up to the phase of the initial mode, so
uniqueness gives the induction step. Since $\bar X_3$ is the only linear
monomial of weight two, the center has the form
\begin{equation}\label{eq:explicit-strain}
 \sigma_c=T_1+T_2=l\bar X_3+T_2,\qquad l\in\mathbb R .
\end{equation}
These cancellations hold for the polynomial trials. For the exact modes
we include the errors of both degrees in the splitting estimate.

Write $f_i^{(2)}=U_i+W_i+W_i^{(2)}$, with corrections of degrees
one and two. The trials for Proposition~\ref{prop:trial-ends} are
\begin{equation}\label{eq:exact-shift}
 f_i=u_i+W_i+W_i^{(2)},\qquad
 \xi=[s^2](\mathcal E_{\sigma_c}-\lambda_1M_X)(f_0,f_0).
\end{equation}
In particular the constant terms are exact throughout
\eqref{eq:vertex-limits}. Since $\lambda_1M_n(u_0,u_0)=1$,
the degree-two term of $\xi\lambda_1M_X(f_0,f_0)$ is $\xi$.
It follows that $[s^2]g_\xi|_{\nu=0}=0$.

\subsection{Triangle moments and regular modes}\label{sec:moments}
On the triangle $0,1,\omega$ a polynomial in $V_N$ belonging to sector
$m$ has the Bernstein expansion
\begin{gather*}
 x+iy=a+b\omega,\quad c=1-a-b,\quad
 B^N_{ijk}=\frac{N!a^ib^jc^k}{i!j!k!},\\
 u=\sum_{i+j+k=N}u_{ij}B^N_{ijk},\qquad
 u_{0j}=\omega^m u_{j0},\qquad u_{ij}=0\quad(i+j=N).
\end{gather*}
The two conditions impose continuity across the radii and vanishing on
the boundary. In \eqref{eq:two-trial-loads}, a monomial of weight $j$ in
a trial starting in sector $m$ has a coefficient $b$ satisfying
$\omega^j b(\omega z)=\omega^m b(z)$. Hence we need only sector $m-j$.
An invariant product has the same integral on every triangle. On
$\triangle(0,1,\omega)$ we have $dA_n(z)=da\,db/2$. Applying the beta
integral twice gives, for nonnegative integers $i,j,k$,
\[
 \int_0^1\!\int_0^{1-a}a^ib^j(1-a-b)^k\,db\,da
 =\frac{i!j!k!}{(i+j+k+2)!}.
\]
Thus for triples $I,J$ we get
\begin{equation}\label{eq:triangle-moments}
 \frac n2\int_0^1\!\int_0^{1-a} B^N_I(a,b) B^N_J(a,b)\,db\,da
 =\frac{n(N!)^2}{2(2N+2)!}\prod_{j=1}^3\binom{I_j+J_j}{I_j},
 \qquad |I|=|J|=N.
\end{equation}
To raise the degree from $d-1$ to $d$, multiply by $a+b+c=1$.
The new entry at $(i,j)$ is
$(iu_{i-1,j}+ju_{i,j-1}+(d-i-j)u_{ij})/d$ with missing entries zero.
Differentiation lowers the degree by one and gives
\[
 (u_a,u_b)_{ij}=N(u_{i+1,j}-u_{ij},u_{i,j+1}-u_{ij}),\qquad
 u_x=u_a,\quad u_y=\frac{u_b-\Re(\omega)u_a}{\Im(\omega)}.
\]
Write $G_N$ for the matrix in \eqref{eq:triangle-moments} and let
$C,D_x,D_y$ map the independent coefficients to the full array and its
two derivative arrays, respectively. The sector matrices are
\begin{equation}\label{eq:finite-mode-matrices}
 M=C^*G_N C,\qquad E=D_x^*G_{N-1}D_x+D_y^*G_{N-1}D_y .
\end{equation}
The moment condition $M_n(u,p)=b$ applies only in the sector of $p$. For
$p=1,z,\bar z$ the row $L=p^*G_NC$ uses the coefficients
$1,(i+j\omega)/N,(i+j\bar\omega)/N$, respectively. We solve
\[
 \begin{pmatrix}E-s_\ell M&L^*\\ L&0\end{pmatrix}
 \binom{v}{\alpha}=\binom{f}{b}
\]
with $(f,b)=(0,1)$ for a regular mode. For a correction we take $b=0$
and the load in \eqref{eq:two-trial-loads}. The $k$th entry of this load
is the right side of that equation tested on column $k$ of $C$. In an
unconstrained sector we omit the last row and column. The moment
functions are $p=1$ for the ground mode and $p=z,\bar z$ for the second
pair.

\pdfbookmark[3]{Projection of the residual}{detail-15298}
\smallskip\noindent\emph{The residual as a projection.}
Restricting the tests to $V_N$ gives a lower bound on $\mathcal R$. For
an upper bound we use \eqref{eq:field-dual} with $Dv=\nabla v$, writing
the mass term as a divergence on each triangle. Let $g$ have degree at
most $N$ there and put $\widetilde g(z)=\int_0^1t g(tz)\,dt$. Applying
the fundamental theorem of calculus to $t^2g(tz)$ gives
\[
 \operatorname{div}(z\widetilde g)
 =(2+a\partial_a+b\partial_b)\widetilde g=g.
\]
The differentiation rule above and $aB^{N-1}_{i-1,j,k}=(i/N)B^N_{ijk}$
give the triangular recurrence
\begin{equation}\label{eq:radial-coeff}
 (i+j+2)\widetilde g_{ij}=g_{ij}+i\widetilde g_{i-1,j}+j\widetilde g_{i,j-1}.
\end{equation}
For any square integrable field $Y$ put $Z=Y+z\widetilde g$, where $z$
denotes the vector $(x,y)$. Even if $g$ jumps, the added field is
tangent to both radii. For a continuous piecewise polynomial $\psi$, the
field $\nabla^\perp\psi=(\psi_y,-\psi_x)$ is divergence free. Its normal
traces agree across each edge since both are tangential derivatives of
the common trace. Thus for $v\in H^1_0(R_n)$
\begin{equation*}
\begin{aligned}
 &\left|\int_{R_n}\big(Y(z)\cdot\nabla v(z)-g(z)v(z)\big)\,dA_n(z)\right|\\
 &\quad=\left|\int_{R_n}\big(Z(z)-\nabla^\perp\psi(z)\big)\cdot\nabla v(z)\,dA_n(z)\right|
 \le\|Z-\nabla^\perp\psi\|_2\|v\|_{\mathcal E_n}.
\end{aligned}
\end{equation*}
Denote by $Z^\perp$ the difference of least norm among potentials with
$\deg\psi\le N+2$ on each triangle and $\psi(0)=0$. We impose no
boundary condition on $\psi$ along the outer edges since $v$ vanishes
there.

The minimizing potential $\psi_Z$ is characterized by
\begin{equation}\label{eq:rot-normal}
 \langle\nabla\psi_Z,\nabla v\rangle
 =\langle Z,\nabla^\perp v\rangle,\qquad
 Z^\perp=Z-\nabla^\perp\psi_Z ,
\end{equation}
for every potential $v$ in this space. Here
$\langle Y,V\rangle=\int_{R_n}Y\cdot\overline V\,dA_n$.
The form on the left is positive definite, since the only constant
vanishing at the origin is zero. In particular, $Z^\perp$ is orthogonal
to every rotated gradient in this space.

In sector $j$ a field satisfies $Z(\omega z)=\omega^j O Z(z)$, where $O$
denotes rotation through $2\pi/n$. By the chain rule $\nabla^\perp\psi$
satisfies this identity if $\psi(\omega z)=\omega^j\psi(z)$. Thus
orthogonality of the sectors reduces \eqref{eq:rot-normal} to sector $j$
alone. The conditions $\psi_{00}=0$, $\psi_{0k}=\omega^j\psi_{k0}$ leave
$(N+2)(N+3)/2$ free coefficients, those with positive first index.
Let $b$ be the column of free coefficients and use the derivative
matrices of \eqref{eq:finite-mode-matrices} in degree $N+2$. Denote by
$r_x,r_y$ the moment columns of $Z_x,Z_y$ against the Bernstein
polynomials of degree $N+1$, integrating over the first triangle and
multiplying by $n$. The normal equation is
\begin{equation}\label{eq:potential}
 (D_x^*G_{N+1}D_x+D_y^*G_{N+1}D_y)b
 =D_y^*r_x-D_x^*r_y .
\end{equation}
For polynomial columns $Z_i$ of degree at most $N+1$ this
gives $r_i=G_{N+1} Z_i$. Conjugation exchanges
$j$ and $-j$, leaving only $1+\lfloor n/2\rfloor$ matrices.

\pdfbookmark[3]{Inner products of the residuals}{detail-15372}
\smallskip\noindent\emph{Inner products of the residuals.}
Polarizing \eqref{eq:field-dual} at the minimum in
\eqref{eq:rot-normal}, we obtain
\begin{equation}\label{eq:mixed-projection}
 \langle Z^\perp,V\rangle
 =\langle Z^\perp,V^\perp\rangle
 =\langle Z,V\rangle-\langle\nabla\psi_Z,\nabla\psi_V\rangle .
\end{equation}
Thus even for a mixed term it suffices to project one factor. For $V=Z$
any other choice of $b$ bounds the minimum squared norm from above. We
also use the contraction property $\|Z^\perp-V^\perp\|_2\le\|Z-V\|_2$.

\smallskip\noindent\emph{Reducing the degree.}
The remaining comparisons involve polynomials in
$\mathbf x=(|X_2|,\ldots,|X_{n-2}|)$. For a homogeneous polynomial
$P$ of degree $k\ge1$, differentiating $P(r\mathbf x)=r^kP(\mathbf x)$
at $r=1$ gives
\begin{equation}\label{eq:reduce}
 kP(\mathbf x)=\sum_{|\alpha|=k-1}\mathbf x^\alpha
 \big([\mathbf x^\alpha]\nabla P\big)\cdot\mathbf x .
\end{equation}

To maximize each linear form in \eqref{eq:reduce}, order the positive
coefficients and relabel the corresponding bounds in
\eqref{eq:vertex-limits} accordingly. Write $b_1\ge\cdots\ge b_m>0$ and
set $b_{m+1}=0$. Then
\[
 \max_{\substack{0\le x_i\le B_i\ (1\le i\le m)\\
                  \sum_{i=1}^m x_i\le R_*}}
 \sum_{i=1}^m b_i x_i
 =\sum_{j=1}^m(b_j-b_{j+1})
      \min\left\{R_*,\sum_{i=1}^j B_i\right\}.
\]
Summation by parts gives the upper bound. To attain it, increase the
coordinates in order up to their individual bounds or until their sum
reaches $R_*$. This attains every partial sum on the right. Set the
remaining coordinates to zero. If no coefficient is positive, the
maximum is zero. Dividing the resulting bounds by $k$ and adding them to
the coefficients of degree $k-1$ reduces the degree by one.

We stop at degree four to estimate the quadratic gain and continue to
degree zero when we need a uniform upper bound.

\smhead{Moments with a regular eigenfunction}
It remains to estimate the entries of the trial plane involving $u_0$
and $u_1+iu_2$. We use the same triangle and choose the signs as in
Lemma~\ref{lem:sector-brackets}.

\pdfbookmark[3]{Lemma 13.1. The first mode and the splitting}{detail-15473}
\begin{lemma}[The first mode and the splitting]\label{lem:pent-bounds}
For $5\le n\le8$ and $X$ as in \eqref{eq:vertex-limits}, we have
\[
 |m_g-1|<3/100,\qquad \kappa(u_1,u_2)>0.476 .
\]
\end{lemma}
\begin{proof}
Put $d_\pm=\partial_{\Re z}\pm i\partial_{\Im z}$.
In the coordinates of Appendix~\ref{guide:A} write
$C=\cos^2(\pi/n)$ and $S=1-C$. From
$z=1-x+xy(C+i\sqrt{CS})$ we have
\begin{equation}\label{eq:half-triangle}
 \begin{aligned}
 (a,b,c)&=(1-x+xy/2,\ xy/2,\ x(1-y)),\qquad dA_n=x\,dx\,dy/4,\\
 d_\pm v&=\frac{yv_y-xv_x}{x}
 \ \pm\ i\frac{Cxv_x+(1-Cy)v_y}{x\sqrt{CS}}.
 \end{aligned}
\end{equation}
The reflection $z\mapsto\omega\bar z$ interchanges $a,b$ and
sends $v_m,d_+v_m,d_-v_m$ to their conjugates multiplied by
$\omega^m,\omega^{m+1},\omega^{m-1}$, respectively.
Thus the moments of the two functions $v_m$ in
Lemma~\ref{lem:sector-brackets} against Bernstein polynomials and the
integrals of products of two modes or their derivatives reduce to
\[
 \frac n4\int_0^1\!\int_0^1 x^p y^q x\,dx\,dy
   =\frac n{4(p+2)(q+1)},\qquad p>-2,\quad q>-1.
\]
The factor $n$ is the same as in \eqref{eq:triangle-moments}.

For a Dirichlet function $v$ we have
$\|d_+v\|_2=\|d_-v\|_2=\|v\|_{\mathcal E_n}$ by integration by parts for
smooth functions of compact support and then by density. Hence the error
in either derivative is at most $\delta_m=10^{-9}\sqrt{1+m}$. For the
mass norm we divide this bound by $\sqrt6$, since $\lambda_1>6$. In
particular
\[
 \left|\kappa-\frac14\Re\int_{R_n}(d_-v_1)^2\,dA_n\right|
 \le\frac{2\sqrt2\,\delta_1}{4}.
\]
For the mass we substitute $f_0=u_0+W_0+W_0^{(2)}$ and obtain
\[
 m_g-1=\lambda_1\int_{R_n}\Big((\mathcal B-1)u_0^2+
     \mathcal B\big(2u_0(W_0+W_0^{(2)})+(W_0+W_0^{(2)})^2\big)\Big)\,dA_n .
\]
\begin{numlemma}[Mass and splitting]
Under the hypotheses of Lemma~\ref{lem:pent-bounds} we have
\[
 \begin{aligned}
 10^4\big(|m_g-1|\big)_{n=5}^8&<(270,171,110,89),\\
 10^4\big(\kappa(u_1,u_2)\big)_{n=5}^8&>(4771,4879,4927,4952).
 \end{aligned}
\]
Here and below we compare tuples componentwise, with the admissible
displacements chosen separately for each polygon.
\end{numlemma}
\begin{proof}[Proof of the numerical lemma]
Rotation eliminates the linear terms in the mass. We sum over
the triangles and collect like monomials before taking absolute
values. We then reduce to degree zero by \eqref{eq:reduce}.
The mass estimates in the proof of Lemma~\ref{lem:trial-integrals}
give upper bounds strictly smaller than the four stated ones.
For the splitting we divide the lower bounds there by ten and
take integer parts.
\end{proof}
Since $270/10^4<3/100$ and $4771/10^4>0.476$, the lemma follows.
\end{proof}

For products involving one or two regular modes we use
\eqref{eq:half-triangle} and estimate the errors by Cauchy--Schwarz. For
example, in the product of $d_\pm u^{[m]}$ with a polynomial $V$ in a
single sector, the error is at most $\delta_m\|V\|_2$, where
$u^{[0]}=u_0$, $u^{[1]}=u_1+iu_2$. For a product of derivatives of modes
$m,l$ the error is at most $\delta_m\sqrt{1+l}+\delta_l\sqrt{1+m}$, as
we see by replacing one factor at a time. For two undifferentiated modes
we divide by six. These estimates also hold with either factor
conjugated. They apply to $n$ times the integral over the first triangle
even before summation over rotations, since the squared norms are
equally distributed among the triangles.

\subsection{The two endpoints}\label{sec:poly-endpoints}
\smallskip\noindent\emph{Polynomial bounds.}
For fixed displacements put $t=|\nu|$. A hat denotes a polynomial upper
bound, and brackets around a mass entry denote a bound for its modulus.
In the part of the corrected mean independent of $t$ we keep the signs
of the diagonal quadratic and quartic terms in $\mathbf x$. This allows
us to apply \eqref{eq:reduce} before estimating the quadratic loss.

\begin{numlemma}[Range of the strain]
For $x_i=|X_i|$ under \eqref{eq:vertex-limits} one has
\[
 |\sigma_c|\le l x_3+\min\{2.1R^2,1/40\},\qquad
 |\sigma-\sigma_c|\le\tau=1/8 .
\]
More precisely, for the center in \eqref{eq:explicit-strain},
sum the moduli of the coefficients of $T_2$ contributing to
each $x_i x_j$. Let $b_*$ be the largest of
these sums after division by $2-\mathbf1_{\{i=j\}}$, the coefficient
of $x_ix_j$ in $R^2$. Then $|T_2|\le b_* R^2$, and the coefficients
in the two equations \eqref{eq:match-splitting} give the bounds
\begin{equation}\label{eq:small-center-bounds}
 \begin{aligned}
 0<(l)_{n=5}^8&<(0.02,0.55,0.91,1.15),\\
 (b_*)_{n=5}^8&<(0.6,1.6,1.6,2.1).
 \end{aligned}
\end{equation}
\end{numlemma}
\begin{proof}
The bound for the quadratic term follows by comparison of
coefficients. The estimates of $l$ and $b_*$ in the proof of
Lemma~\ref{lem:trial-integrals} give \eqref{eq:small-center-bounds}.
In particular,
\[
 (lB_3)_{n=5}^8<(0.0017,0.03025,0.0364,0.0368).
\]
Also $b_*R_*^2<1/40$ for each polygon since $R_*=7/(20(n-3))$. Thus
\[
 |\sigma-\sigma_c|\le 3/50+1/25+1/40=\tau .
\]
\end{proof}

We shall choose $t_0$ so that
\begin{equation}\label{eq:trial-t0-cap}
 0\le t_0\le R/14 .
\end{equation}
At $X=0$ this gives $\sigma_c=t_0=0$, as required in
\eqref{eq:strain-origin}.

\smallskip\noindent\emph{The area factor.}
Write $x_k=|X_k|$ and let $\alpha_k,\beta_k$ be the two moduli
in \eqref{eq:sector-sines}, so $\beta_k=\alpha_{n-k}$.
On the triangle with bisector at $\varphi=(2j+1)\pi/n$ put
$Y_k=X_ke^{i(k-1)\varphi}$. Then
\begin{gather*}
 a=\partial_zX=\sum_k\alpha_kY_k,\qquad
 b=\partial_{\bar z}X=-e^{2i\varphi}\sum_k\beta_kY_k,\\
 |a|\le u:=\sum_k\alpha_kx_k,\quad |b|\le v:=\sum_k\beta_kx_k .
\end{gather*}
The quadratic part of $\mathcal B=|1+a|^2-|b|^2$ is
\[
 \det\nabla X=\frac1{\sin(2\pi/n)}
 \sum_{k,j=2}^{n-2}\sin((k+j)\pi/n)Y_k\bar Y_j,
 \qquad |\det\nabla X|\le R^2/\sin(2\pi/n).
\]
This follows by taking the difference of the two products of
sines in \eqref{eq:sector-sines} and dividing by $\sin^2(2\pi/n)$.
\begin{claim}[Area and first eigenvalue]
Under \eqref{eq:vertex-limits}, $\theta_0>47/50$ and
\begin{equation}\label{eq:common-area}
 u,v\le 4/25,\qquad u+v<3/10,\qquad
 \mathcal B\ge\Delta:=69/100 .
\end{equation}
\end{claim}
\begin{proof}
For $n=6,7,8$ the sine ratios in \eqref{eq:sector-sines} are at most
$5/4,5/4,\sqrt2$, respectively. For $n=7$ the largest ratio is
$2\cos(2\pi/7)$, the positive zero of $x^3+x^2-2x-1$. This polynomial is
positive at $5/4$. Multiplying the three bounds by $7/60,7/80,7/100$,
respectively, gives $u,v<3/20$ and $\mathcal B\ge(1-u)^2-v^2>7/10$.

For $n=5$ put $p=(\sqrt5-1)/2$. Then
$u=x_2+p x_3$, $v=p x_2+x_3$ and $u+v=(1+p)R$.
Since $x_2\le0.132$, $x_3\le0.085$ and $R\le0.175$,
both $u$ and $v$ are at most $0.132+0.043p<4/25$ and
$u+v<3/10$. Moreover
\[
 \mathcal B\ge1-2u+p(x_2^2-x_3^2)
 =1-2pR-pR^2-2(1-p-pR)x_2>0.69 .
\]
Here $\det\nabla X=p(x_2^2-x_3^2)$ since the mixed coefficient
vanishes. The last expression decreases in both $x_2$ and $R$,
so it suffices to use their upper bounds.

To estimate the eigenvalue we apply the Faber--Krahn inequality to
$(I+S_\sigma)^{-1/2}(I+X)(R_n)$, whose first eigenvalue is $\Lambda_1$.
By rotation the linear and off-diagonal terms of $\mathcal B$ have zero
average over the triangles. Since $\det(I+S_\sigma)=1-|\sigma|^2$, we
obtain
\[
 \theta_0\ge
 \frac{a_0\pi\sqrt{1-|\sigma|^2}}
 {\lambda_1\,(n/2)\sin(2\pi/n)
 (1+\sum_{k=2}^{n-2}(\alpha_k^2-\beta_k^2)x_k^2)} .
\]
By the determinant formula above the sum is at most $c_nR_*^2$,
where $c_5=0.619$ and $c_6=c_7=c_8=1.42$. Let
\[
 10^6(s_5',s_6',s_7',s_8')=(951057,866026,781832,707107).
\]
The inequality $\sin(2\pi/n)<s_n'$ follows by squaring and using
$\sin^2(2\pi/n)=4T_0/(1+T_0)^2$ with the two bounds for $T_0$ in
Appendix~\ref{guide:A}. Combining \eqref{eq:regular-brackets} with
$5.78<a_0$ and $0.998198^2<1-(3/50)^2$ gives
\[
 \theta_0>
 \frac{5.78\cdot3.14159\cdot0.998198}
 {(\widehat\lambda_1(n)+10^{-11})(n/2)s_n'(1+c_n R_*^2)} .
\]
Multiplication by $10^5$ and integer division give the four
integer parts $94023,95652,97290,98136$, all greater than $94000$.
\end{proof}

\smhead{The common shift}
For $\xi$ we sum the moduli of the coefficients at each $x_i x_j$ as for
$T_2$. For the one-sided estimate we retain the sign of the coefficient
of $X_i\bar X_i$, discard the negative diagonal terms and use
$x_i\le B_i$. This gives
\begin{equation}\label{eq:common-shift}
 |\xi|\le4R^2,\qquad \xi<13/1000
\end{equation}
by Lemma~\ref{lem:trial-integrals}.

\smallskip\noindent\emph{Division by the area factor.}
The mass is polynomial in the displacements. The energy and the ground
state residual have the common denominator
$\mathcal B=1+\operatorname{div}X+\det\nabla X\ge\Delta$, so the same
recurrence gives both expansions. Write
$\sigma=l\bar X_3+\zeta$ with $\zeta=T_2+\nu$. For an integrand
or vector field $K$, denote its homogeneous part of degree $j$ by
$K_j$ and put $K_{\le k}=\sum_{j=0}^k K_j$. Set $K_j=0$ for $j<0$.
Comparing terms of equal degree in $\mathcal B K$ and subtracting $\mathcal B K_{\le k}$,
we obtain
\begin{equation}\label{eq:divide-area}
\begin{aligned}
 K_j&=(\mathcal B K)_j-(\operatorname{div}X)K_{j-1}-(\det\nabla X)K_{j-2},\\
 \mathcal B(K-K_{\le k})&=(\mathcal B K)_{>k}
 -(\operatorname{div}X)K_k-(\det\nabla X)(K_{k-1}+K_k).
\end{aligned}
\end{equation}
Both identities hold whether we assign degree one to $\zeta$ or keep it
fixed. Of the terms in the truncation, only those of degrees $k-1$ and
$k$ contribute to the remainder.

\smhead{The ground state equation on each triangle}
Let $\triangle_j=\triangle(0,\omega^j,\omega^{j+1})$.
If $b$ is constant on each $\triangle_j$, then
\begin{equation}\label{eq:exact-subtraction}
 \int_{R_n} b\,\nabla u_0\cdot\nabla V\,dA_n
 =\lambda_1\int_{R_n} b\,u_0 V\,dA_n
 \qquad(V\in H^1_0(R_n)).
\end{equation}
Indeed, cut $\triangle_j$ along its bisector and extend the restriction
of $V$ from either half to $R_n$ by successive even reflections across
the radial sides of the half triangles. The traces agree, and the
extension vanishes on $\partial R_n$. Testing the ground state equation
with this extension gives the identity on the half triangle, since the
$2n$ integrals on each side are equal. Multiplying by $b$ and summing
proves \eqref{eq:exact-subtraction}.

To remove the ground state from the mass term, take $b=\mathcal B$ and
write $P_0=f_0-u_0=W_0+W_0^{(2)}$. If $L$ denotes the functional in the
numerator of $\mathcal R$ before squaring, \eqref{eq:exact-subtraction}
and \eqref{eq:radial-coeff} give
\begin{equation}\label{eq:wide-eta}
 \begin{aligned}
 L(V)&=\langle G,\nabla V\rangle,\\
 G&=\big((1-\xi)\mathcal A_\sigma-\mathcal B I\big)\nabla u_0
       +(1-\xi)\mathcal A_\sigma\nabla P_0
       +\lambda_1\mathcal B z\widetilde P_0 .
 \end{aligned}
\end{equation}
Here $V$ is real and $\widetilde P_0(z)=\int_0^1rP_0(rz)\,dr$.
Thus the primitive is needed only for the two polynomial
corrections. The coefficient of $\nabla u_0$ vanishes at
$X=\nu=0$.

\smhead{The terms through degree three}
Substitute $\sigma=l\bar X_3+T_2+\nu$ and assign degree one
to $X_k,\nu$ and their conjugates. Set
\[
 W=I+\nabla X,\qquad \widetilde G=G_1+G_2+G_3,\qquad
 H=W(G-\widetilde G).
\]
Since $W\operatorname{adj}(W)=\mathcal B I$,
\[
 \begin{aligned}
 WG&=(1-\xi)(I+S_\sigma)\operatorname{adj}(W)^\top\nabla f_0
       -\mathcal B W\nabla u_0+\lambda_1\mathcal B Wz\widetilde P_0,\\
 G_0&=0,\qquad G_j=(WG)_j-\nabla X\,G_{j-1}\quad(1\le j\le3).
 \end{aligned}
\]
Thus $WG$ is a polynomial of degree at most seven in $X,\nu$ and their
conjugates, and only terms of degrees four to seven remain in $H$.

For a polynomial $\mathcal P=\sum_M M Z_M$ write
\[
 [\mathcal P]=\sum_M |M|\,\|Z_M\|_2,\qquad
 [\mathcal P]_j=\sum_{\operatorname{weight}(M)\equiv-j\bmod n}
                         |M|\,\|Z_M\|_2 .
\]
For scalar coefficients we use the modulus. We collect like monomials
before taking norms. The coefficient field of a monomial of weight $-j$
in $\widetilde G$ or $H$ belongs to sector $j$. Orthogonality of the
sectors gives $\|H\|_2^2\le\sum_{j=0}^{n-1}[H]_j^2$. The least stretch
of $W$ is bounded below by $1-u-v\ge7/10$.

Put $K=1+20v/7$.
\begin{claim}[Projected residual]
\begin{equation}\label{eq:orthogonal-residual}
 \frac{1-|\sigma|}K\mathcal R
 \le\mathcal J:=
 \tfrac76\big[\|\widetilde G^\perp\|_2^2\big]
 +\tfrac{100}7\sum_{j=0}^{n-1}[H]_j^2 .
\end{equation}
\end{claim}
\begin{proof}
The two stretches $|1+\partial_z X|\pm|\partial_{\bar z}X|$
of $W$ have product $\mathcal B$ and ratio at most
$1+2v/(1-u-v)\le K$. Since
$\mathcal A_\sigma=\mathcal B W^{-1}(I+S_\sigma) W^{-\top}$,
this gives $\|\mathcal A_\sigma^{-1}\|_\infty\le K/(1-|\sigma|)$.
Taking the minimizing potential in \eqref{eq:rot-normal} for
$\widetilde G$, we obtain from \eqref{eq:field-dual} and
\eqref{eq:wide-eta}
\[
 \left(\frac{1-|\sigma|}K\mathcal R\right)^{1/2}
 \le\|\widetilde G^\perp\|_2+\|W^{-1}H\|_2
 \le\|\widetilde G^\perp\|_2+\tfrac{10}7\|H\|_2 .
\]
Cauchy's inequality with weights $6/7$ and $1/7$ and the preceding
orthogonality estimate for $\|H\|_2^2$ give the assertion.
\end{proof}
To evaluate the first bracket put $Z_M=[M]\widetilde G$. The scalar
polynomial inside the bracket is
\[
 \sum_{j=0}^{n-1}
 \sum_{\substack{M,M'\\
 \operatorname{weight}(M),\operatorname{weight}(M')\equiv-j\bmod n}}
 M\overline{M'}\langle Z_M^\perp,Z_{M'}\rangle .
\]
By \eqref{eq:mixed-projection} only one factor needs to be projected.
The matrix on the left of \eqref{eq:rot-normal} is independent of
$X,\nu$, the shift and the eigenvalues.

\smhead{The scalar entries}
For the entries in \eqref{eq:scale-change} we keep
$\zeta$ fixed and expand the energy integrands through degree six in
$X$. As $\mathcal B$ is constant on each triangle, we may integrate
the numerator before taking absolute values. Thus
\[
 \left|\int_{R_n}(K-K_{\le6})(z)\,dA_n(z)\right|
 \le\frac1{\Delta}\sum_{j=0}^{n-1}
 \left[\int_{\triangle_j}\mathcal B(z)(K-K_{\le6})(z)\,dA_n(z)\right]_{|\zeta|=\tfrac1{40}+t}.
\]
We retain the full mass term and apply \eqref{eq:divide-area} to
\[
 g_\xi,\qquad c_\xi,\qquad h_\xi-\kappa\nu,\qquad
 p_\xi-g_\xi,\qquad \kappa=\kappa(u_1,u_2).
\]
Combine the numerators before division. In the retained terms
use \eqref{eq:triangle-moments}, \eqref{eq:half-triangle} and
substitute $\zeta=T_2+\nu$ before taking moduli.

We use \eqref{eq:elimination} once more in the last entry.
A product $X_i X_j$ with $i<j$ has weight zero only if
$i+j=n+2$. In the range $2\le i<j\le n-2$, the only possible
pair is $(4,n-2)$, which occurs for $n=7,8$. For this pair put
\[
 z=\bar X_4,\qquad y=\overline{X_2X_3},\qquad w=X_{n-2}.
\]
Each of these monomials has weight three. Let $a,b$ be the coefficients
of $y\bar z,w\bar z$ in the retained part of $p_\xi-g_\xi$. Reflection
makes both coefficients real. Before taking absolute values we use
\begin{equation}\label{eq:weight-three}
 2\Re\big(\bar z(ay+bw)\big)
 =\tfrac14|z|^2+4|ay+bw|^2-\tfrac14|z-4(ay+bw)|^2 .
\end{equation}
Dropping the last square eliminates both mixed terms in $z$ while
preserving the sign of $ab$ in the coefficient of $y\bar w$. We collect
like terms before taking moduli, retaining the signs of the coefficients
of $|X_i|^2$ and $|X_i X_j|^2$, including $i=j$. In the first three
entries we take the modulus of every coefficient. Adding the remainders
gives
\begin{gather*}
 |g_\xi|\le\widehat g,\qquad |c_\xi|\le\widehat c,\qquad
 |h_\xi-\kappa\nu|\le\widehat h,\qquad \widehat h\big|_{X=0}=0,\\
 p_\xi-g_\xi\le\widehat p .
\end{gather*}

By the weight rule, the terms linear in $\nu$ at $X=0$ vanish
in $g_\xi,c_\xi,p_\xi$. The only remaining linear strain coefficient in $h_\xi$
is $\kappa$, which we subtract exactly. Thus the values
of the polynomials at $\mathbf x=0$ are independent of $t$.

\smhead{The correction for the first eigenvalue}
We shall check that $5\theta^2/(3m_g)<11/6$.
Since $(1-|\sigma|)^{-1}\le1+50|\sigma|/47$,
\eqref{eq:orthogonal-residual} gives
\begin{equation}\label{eq:hept-young}
 \tfrac{11}{6}\mathcal R
 \le\tfrac{11}{6}(1+20v/7)
 \left(1+\tfrac{50}{47}(l|X_3|+\tfrac1{40}+t)\right)\mathcal J .
\end{equation}
We take $\varepsilon(t)$ to be the right side after the degree
reductions specified below.

By Lemma~\ref{lem:pent-bounds} we have $m_g>24/25$. Put
$\delta=25\widehat g/24+\varepsilon$. The three inequalities
following \eqref{eq:scale-change} give the majorants
\begin{align*}
 \mathcal S&=\widehat h+\delta[m_h],\\
 \mathcal M&=\widehat p+\frac{25\widehat g}{24}[m_p-m_g]+\varepsilon(1+[m_p-1])
        +\tfrac34\big(\widehat c+\delta[m_c]\big)^2 .
\end{align*}
Since the coefficients multiplying the error bound are nonnegative, the
estimates hold for every $0\le e\le\varepsilon$. The coefficients of all
positive powers of $t$ are nonnegative, so both bounds are nondecreasing
and convex on $t\ge0$. Let $\mathcal L_d$ denote the iteration of
\eqref{eq:reduce} in $\mathbf x$ until the degree is at most $d$,
separately for each power of $t$. In constructing
$\mathcal J,\varepsilon,\delta,\mathcal S,\mathcal M$
we first apply $\mathcal L_4$ to each mass bound and each
of $\widehat g,\widehat c,\widehat h,\widehat p$.
For every subsequent product we apply $\mathcal L_4$ after
each multiplication, starting with the innermost expressions.
In \eqref{eq:orthogonal-residual} the two reduced terms,
before their constant factors, are
\[
 \mathcal L_4\big([\|\widetilde G^\perp\|_2^2]\big),
 \qquad
 \sum_{j=0}^{n-1}\mathcal L_4\big((\mathcal L_4([H]_j))^2\big).
\]

For $\varepsilon$ we multiply the factors in \eqref{eq:hept-young} from
left to right. These reductions preserve monotonicity and convexity in
$t$. In comparisons involving the individual entries,
$\widehat g,\widehat c$ and the brackets around mass entries refer to
the original polynomials. We use rational upper bounds on the
coefficients only in Lemma~\ref{lem:trial-integrals}.

To ensure $\mathcal S(t)\le\kappa t$ on $[t_0,\tau]$, put
\[
 t_0=3\mathcal S(0).
\]
We evaluate $\mathcal M(t_0)$ by Horner's rule, reducing the degree in
$\mathbf x$ after each multiplication by $t_0$. Until we add
$\widehat p$ at the last step, every factor in every product has
nonnegative coefficients. Only the constant term in $t$ can have
negative coefficients in $\mathbf x$, so we add it after the last
multiplication. Denote the result by $\Phi$. Thus
\begin{equation}\label{eq:poly-mean}
 \mathcal M(t_0)\le\Phi(\mathbf x).
\end{equation}
At $\mathbf x=0$ we have $\mathcal S(0)=0$, so $t_0=0$.
At $(\mathbf x,t)=(0,0)$ the exact modes give
$m_g=m_p=1$, $m_h=m_c=0$ and $g_\xi=p_\xi=h_\xi=c_\xi=0$.
The right side of \eqref{eq:orthogonal-residual} has no terms of degree
less than two in $\mathbf x,t$. By rotation the mean and $g_\xi$ have no
linear terms. The bound in \eqref{eq:weight-three} also starts in degree
two. Thus
\begin{equation}\label{eq:trial-constant}
 \Phi(\mathbf x)=\Phi_2(\mathbf x)+\Phi_3(\mathbf x)+\Phi_4(\mathbf x),
 \qquad \Phi_j(r\mathbf x)=r^j\Phi_j(\mathbf x).
\end{equation}
We may therefore estimate the polynomial along each ray even for
arbitrarily small displacements.

\begin{claim}[The quadratic part]
Let $B^{[j]}$ denote total degree $j$ in $(\mathbf x,t)$
of a polynomial $B$, and set $t_1=3\widehat h^{[1]}(\mathbf x,0)$.
Then $t_1$ is a multiple of $x_3$ and
\[
 \Phi_2=\left.
 \left(\widehat p^{[2]}+\tfrac34(\widehat c^{[1]})^2+
 \tfrac{77}{36}(1+\tfrac5{188})[\|G_1^\perp\|_2^2]\right)
 \right|_{t=t_1}.
\]
The only possible mixed term is $x_4 x_{n-2}$ for $n=7,8$.
\end{claim}
\begin{proof}
The reduction $\mathcal L_4$ leaves every term of total degree
at most three unchanged. By rotation $\widehat c^{[1]}$ is
supported on $x_2$ and $\widehat h^{[1]}$ on $x_3$, since
$\kappa\nu$ has been removed. Both $\widehat g$ and $\delta$
start in degree at least two, and each mass difference has
zero constant term. Thus the linear part of $t_0$ is $t_1$.
The degree-two terms in \eqref{eq:orthogonal-residual} and
\eqref{eq:hept-young} give the last summand. The first two come from the
scalar entries of $\mathcal M$. Before we take moduli, a quadratic term
of weight zero with distinct indices must satisfy $i+j=n+2$. A product
of $\nu$ with a single displacement can involve only $X_3$ or its
conjugate. Substituting $t_1$ proves the assertion.
\end{proof}
\smhead{The endpoint bounds}
\begin{numlemma}[Estimates at the outer endpoint]
Under \eqref{eq:vertex-limits}, with $\tau=1/8$, we have
\begin{equation}\label{eq:outer-quantities}
 \begin{aligned}
 10^4\Big(\max_i [x_i]\mathcal L_1(t_0)\Big)_{n=5}^8
   &<(680,430,240,200),\\
 10^4\left(\frac{\mathcal S(\tau)-\mathcal S(0)}{\tau}\right)_{n=5}^8
   &<(1080,550,290,220),\\
 10^4\big(\widehat g(\tau)\big)_{n=5}^8&<(51,64,62,57),\\
 10^4\big(\varepsilon(\tau)\big)_{n=5}^8&<(74,39,27,22),\\
 10^4\big(\mathcal M(\tau)+t_0/6\big)_{n=5}^8&<(98,77,60,52),\\
 10^4\big([m_p-1]+[m_h]+3(\widehat c(\tau)+[m_c]/50)\big)_{n=5}^8
   &<(1560,920,760,650).
 \end{aligned}
\end{equation}
\end{numlemma}
\begin{proof}
In the first inequality $\mathcal L_1$ reduces $t_0$ to degree one
by \eqref{eq:reduce}. In the second we discard the constant term in $t$
before dividing by $\tau$. In the fifth we add $t_0/6$ before reducing
to degree zero. The proof of Lemma~\ref{lem:trial-integrals} gives
the integer parts of the six upper bounds in millionths. Adding one
and dividing by one hundred gives quantities smaller than the stated
upper bounds.
\end{proof}

\pdfbookmark[3]{Proof of Proposition 7.1}{detail-16406}
\begin{proof}[Proof of Proposition~\ref{prop:trial-ends}]
By \eqref{eq:outer-quantities}, $0\le t_0\le R/14<\tau$, which proves
\eqref{eq:trial-t0-cap}. Since $\widehat g$ and $\varepsilon$ are
nondecreasing in $t$, the third and fourth inequalities give
$\widehat g(t),\varepsilon(t)<1/125$ throughout this interval. Using
$m_g>24/25$, \eqref{eq:scale-change} and \eqref{eq:common-shift}, we
obtain
\[
 \frac{47}{50}<\theta_0\le\theta
 =1+\xi+g_\xi/m_g<1+\frac{13}{1000}+\frac{25}{24\cdot125}
 <\frac{41}{40},\qquad
 \frac{5\theta^2}{3m_g}<\frac{11}6 .
\]
This justifies \eqref{eq:hept-young} and proves \eqref{eq:wide-temple}.
The estimates \eqref{eq:strain-majorants} now follow for every
$0\le e\le\varepsilon(t)$. Moreover
$|g_\xi|/m_g+\varepsilon<1/50$, so the last inequality of
\eqref{eq:outer-quantities} proves \eqref{eq:trial-plane-mass}.

By Lemma~\ref{lem:pent-bounds}, $\kappa>0.476$. Convexity bounds the
majorant by its chord from $0$ to $\tau$, giving
\[
 \mathcal S(t)\le \mathcal S(0)+0.108t\le t_0/3+t/8
 \qquad(0\le t\le\tau).
\]
At the inner endpoint, \eqref{eq:poly-mean}, \eqref{eq:trial-constant}
and Lemma~\ref{lem:radial-quartic} give $\mathcal M(t_0)\le-R^2/1000$.
At the other endpoint the fifth inequality gives
\[
 \mathcal M(\tau)+t_0/6+R^2/1000
 <1/80+0.175^2/1000<1/48=\tau/6 .
\]
This proves \eqref{eq:two-endpoints}.
\end{proof}
\clearpage
\pdfbookmark[0]{Appendices}{appendices}
\appendix
\section{The first two modes of the regular polygon}\label{guide:A}
For $5\le n\le8$ we take the circumradius to be one. Estimates for the
two regular modes give both the lower bound for $\rho(R_n)$ in
Section~\ref{sec:location} and the bounds for the inner products in
Section~\ref{sec:trialproofs}.

\begin{lemma}[Bounds for the two regular modes]\label{lem:sector-brackets}
Take the rational parameters
\begin{equation}\label{eq:rational-eigenvalues}
 \begin{aligned}
 \big(\widehat\lambda_1(n),\widehat\lambda_2(n)\big)
 &=\begin{cases}
 (7.95708938935,20.10628164491),&n=5,\\
 (7.15533913393,18.13167786553),&n=6,\\
 (6.73509919669,17.08380720476),&n=7,\\
 (6.48493349372,16.45611903018),&n=8.
 \end{cases}
 \end{aligned}
\end{equation}
Write $u^{[0]}=u_0$ and $u^{[1]}=u_1+iu_2$ in the notation of
Section~\ref{sec:octlocal}. Thus $\|u^{[m]}\|_{\mathcal E_n}^2=1+m$.
For $m=0,1$ there is a function $v_m$ of the form specified below,
of the same symmetry and energy as $u^{[m]}$, such that, with a
suitable choice of sign,
\begin{equation}\label{eq:regular-brackets}
 |\lambda_{m+1}(R_n)-\widehat\lambda_{m+1}(n)|<10^{-11},\qquad
 \|u^{[m]}-v_m\|_{\mathcal E_n}<5\cdot10^{-10}\sqrt{1+m}.
\end{equation}
In particular,
\begin{equation}\label{eq:regular-thresholds}
 \begin{aligned}
 \rho(R_n)-\epsilon_n&>\rho_-(n)>\frac{518}{205},\\
 10^7(\rho_-(n))_{n=5}^8&=(25268384,25340066,25365338,25375925).
 \end{aligned}
\end{equation}
\end{lemma}

\begin{proof}
Consider the real space of functions satisfying
$f(\omega z)=\omega^m f(z)$ and $f(\bar z)=\overline{f(z)}$. Let $T$
represent the mass in the energy inner product. For $m=0$ we restrict to
real functions. By Lemma~\ref{lem:bessel} and
\eqref{eq:sector-separation}, the first Dirichlet eigenvalue in this
space is simple and the second is at least $\beta_m$, where
$\beta_0=30$, $\beta_1=49$.

For $f\ne0$ let $s$ be its Rayleigh quotient. If $s<\beta_m$, put
\[
 r=\frac{\|(I-sT)f\|_{\mathcal E_n}}{\|f\|_{\mathcal E_n}},\qquad
 d=\frac{r}{1-s/\beta_m}.
\]
By \eqref{eq:two-residuals} in the given sector,
\begin{equation}\label{eq:A-test}
 \frac{s}{1+rd}\le\lambda_{m+1}(R_n)\le s,\qquad
 1-\frac{|\mathcal E_n(f,\overline{u^{[m]}})|^2}
             {(1+m)\|f\|_{\mathcal E_n}^2}\le d^2 .
\end{equation}
Reflection makes the inner product in this formula real. For $d<1$ we
normalize the trial function to energy $1+m$ and choose its sign so that
the relative error in energy norm is at most $\sqrt{2-2\sqrt{1-d^2}}$.
It therefore suffices to bound $r$.

\smhead{The triangle and the two forms}
Write $\alpha=\pi/n$, $C=\cos^2\alpha$, $S=1-C$, $T_0=S/C$ and
$z_\alpha=e^{i\alpha}\cos\alpha$. We work on the triangle with
vertices $0,1,z_\alpha$. In sector $m$ we impose the reflection
symmetry $f(\bar z)=\overline{f(z)}$, with $f$ real throughout
for $m=0$. Hence the admissible functions vanish on $[1,z_\alpha]$
and take values in
$e^{im\theta}\mathbb R$ on the two radii $\theta=0,\alpha$.
Conversely, these trace conditions allow us to extend the function by
reflection and rotation to $H^1_0(R_n)$. Both forms acquire the same
factor $2n$. On the triangle we take the real part of each inner
product.

Use the coordinates
\[
 z=1-x+xy z_\alpha,\qquad 0<x,y<1,\qquad
 d\mu=\frac{dx\,dy}{x},\quad
 Df=\big(xf_x+(1-y)f_y,\ f_y\big).
\]
For $V=(V_1,V_2)$ put
$\|V\|_A^2=\int(C|V_1|^2+S|V_2|^2)\,d\mu$.
The Jacobian is $x\sqrt{CS}$. Thus, with the normalization
$dA_n=dA/(4\sqrt{CS})$ of Section~\ref{sec:trials}, we have
\[
 \|f\|_{\mathcal E_n}^2=\frac{n}{2CS}\|Df\|_A^2,\qquad
 M_n(f,\bar f)=\frac n2\int x^2|f|^2\,d\mu .
\]
We multiply both forms by $2CS/n$, leaving $T$ unchanged.

To bound the residual by \eqref{eq:field-dual} in these coordinates, put
\[
 If=x^2\int_0^y f(x,v)\,dv,\qquad
 J(V_1,V_2)=(V_2,-V_1).
\]
Take $\Re\psi(x,0)=0$ and $\Re(e^{-im\alpha}\psi(1,y))$
constant in $y$. For every admissible $v$ we have
\[
 CS\Re\int x^2 f\bar v\,d\mu
 =-CS\Re\int \big((0,If)+JD\psi\big)\cdot\overline{Dv}\,d\mu .
\]
Indeed, integration in $y$ gives the first term since $v(x,1)=0$. The
second integral reduces to
$\Re\int(\psi_y\bar v_x-\psi_x\bar v_y)\,dx\,dy$. The boundary terms
vanish by the trace conditions and the fact that the potentials $\psi$
constructed below vanish at $x=0$. One may first symmetrize smooth
compactly supported tests on the polygon and then pass to the limit by
density. Since
$J^\top A^{-1}J=A/(CS)$ for $A=\operatorname{diag}(C,S)$,
\eqref{eq:field-dual} applied to the residual gives
\begin{equation}\label{eq:matrix-signs}
 \begin{aligned}
 r^2&\le\frac{\|Df+sCS A^{-1}J(D\psi-(If,0))\|_A^2}{\|Df\|_A^2}\\
 &=\frac{s^2 CS\|D\psi-(If,0)\|_A^2}{\|Df\|_A^2}-1=:\mathcal H .
 \end{aligned}
\end{equation}
The cross term in the squared norm equals $-2s$ times the mass of $f$,
hence $-2\|Df\|_A^2$. The bound holds for every admissible potential.

\smhead{The expansion at a vertex}
Put $v=1-y$, $\gamma=n/(n-2)$ and $\lambda^*=\widehat\lambda_{m+1}(n)$.
Thus
\[
 D_1=x\partial_x-v\partial_v,\qquad D_2=-\partial_v,\qquad
 |1-z|^2=x^2\frac{T_0+v^2}{1+T_0}.
\]
The interior angle of the polygon is $\pi/\gamma$ at $1$. To choose the
powers in the trial function near this vertex, write the equation
$-\Delta f=\lambda^*f$ in these coordinates as
\[
 (D_1-1)D_1f+T_0 f_{vv}+\lambda^* S x^2 f=0.
\]
On $x^\nu H(v)$ the first two terms give $x^\nu$ times
\[
 (T_0+v^2)H''-2(\nu-1)vH'+\nu(\nu-1)H .
\]
The homogeneous Dirichlet harmonics at the vertex have degrees
$\nu=\ell\gamma$. Under reflection across the real axis they are even
for odd $\ell$ and odd for even $\ell$. This suggests using the two
parities for the real and imaginary parts of $f$, respectively. The
construction uses only a finite sum and requires no convergence theorem
for the expansion.

To choose rational coefficients, put
\[
 L=2^{128},\qquad \tau=\lfloor L T_0\rfloor/L,\qquad
 \mathcal R(a)=\lfloor La+1/2\rfloor/L.
\]
On polynomials $\mathcal R$ acts on the coefficients in $x^{1/(n-2)},v$.
For $\ell=1,\ldots,40$ take $\nu=\ell\gamma$ and let $H_\nu$ be
the odd polynomial of degree at most $67$ with $H_\nu'(0)=1$ and
\begin{equation}\label{eq:corner-angular}
 (\tau+v^2)H_\nu''-2(\nu-1)vH_\nu'+\nu(\nu-1)H_\nu
      =c\,\mathsf T_{67}(v),
\end{equation}
where $\mathsf T_j(\cos t)=\cos jt$. Thus all lower Chebyshev
coefficients cancel. Writing $H_\nu=\sum h_k v^k$ and taking $h_1=1$, we
obtain for $k=1,3,\ldots,67$
\[
 h_{k+2}=\frac{c[v^k]\mathsf T_{67}-(k-\nu)(k+1-\nu)h_k}
                   {\tau(k+1)(k+2)} .
\]
The coefficient of $c$ in $h_{69}$ exceeds $10^{16}$ in every case, as
follows from the recurrence with initial value zero for this
coefficient. Hence $h_{69}=0$ determines $c$.

Use the first thirteen terms of the radial series and put
\[
 F_\ell=\mathcal R\left(
 x^\nu H_\nu(v)\sum_{j=0}^{12}
 \frac{\big(-\lambda^* x^2(\tau+v^2)/(4(1+\tau))\big)^j}
      {j!(\nu+1)\cdots(\nu+j)}\right).
\]
For real coefficients $a_\ell$ let
$A_*=\sum_{\ell\ {\rm odd}}a_\ell F_\ell$ and
$B_*=\sum_{\ell\ {\rm even}}a_\ell F_\ell$, using $1\le\ell\le40$
and omitting the even indices if $m=0$. At $x=1$ the direction
of $D_1$ is $z_\alpha-1$, perpendicular to the radius.
For $m=1$ the trace of $e^{-i\alpha}(a+i\sqrt{T_0}b)$ is real
precisely when $a=b$, and its real part is
$\cos\alpha\,(a+T_0 b)$. For $m=0$ only the normal derivative
of $a$ enters. These conditions suggest minimizing
\begin{equation}\label{eq:corner-fit}
 \int_0^1\left(
 |D_1(A_*+\tau B_*)(1,v)|^2+400m|(A_*-B_*)(1,v)|^2\right)dv
       +L^{-1}\sum_\ell a_\ell^2
\end{equation}
subject to $a_1=1$. The last term makes the quadratic form strictly
convex, and the normal equations have order $19$ or $39$, respectively.
In both sums we replace each $a_\ell$ by $\mathcal R(a_\ell)$. To impose
the trace conditions exactly, we take
\[
 \begin{aligned}
 b(x,v)&=B_*(x,v)-v B_*(x,1),\\
 a(x,v)&=A_*(x,v)-m x^\gamma\big(A_*(1,v)-b(1,v)\big),\\
 f&=a+i\sqrt{T_0}\,b .
 \end{aligned}
\]
Indeed $a=b=0$ at $v=0$, $b=0$ at $v=1$, and $a=b$ at
$x=1$ if $m=1$.

\smhead{The potential}
Write $\psi=T_0 p+i\sqrt{T_0}\,q$. First take
\[
 \begin{aligned}
 p_v&=\frac{(1+\tau)D_1a}{\lambda^*\tau^2},& p(x,1)&=0,\\
 q_v&=\frac{(1+\tau)D_1b}{\lambda^*\tau},&
 xq_x(x,1)&=-\frac{(1+\tau)^2 b_v(x,1)}{\lambda^*\tau}.
 \end{aligned}
\]
We use only positive powers of $x$. The equations cancel the first
component of the field in \eqref{eq:matrix-signs} at
$(s,T_0)=(\lambda^*,\tau)$ and the imaginary part of the second
component at $v=1$. To impose the remaining trace condition we replace
$p$ by
\[
 p(x,v)-x^\gamma\big(p(1,v)+m(q(1,v)-q(1,1))\big).
\]
Then $p(x,1)=0$ and $p(1,v)+m q(1,v)$ is constant, so both trace
conditions on $\psi$ hold.

\smhead{Three polynomial inequalities}
Let $\|\cdot\|_\mu$ denote the norm in $L^2(d\mu)$. Put
\[
 \begin{aligned}
 e(t)&=\|D_1 a\|_\mu^2+t\|D_2 a\|_\mu^2
                +t\|D_1 b\|_\mu^2+t^2\|D_2 b\|_\mu^2,\\
 m_*(t)&=\|xa\|_\mu^2+t\|xb\|_\mu^2,\\
 h(t)&=\|tD_1p-Ia\|_\mu^2+t^3\|D_2p\|_\mu^2
                +t\|D_1q-Ib\|_\mu^2+t^2\|D_2q\|_\mu^2 .
 \end{aligned}
\]
At $t=T_0$ we have
\[
 s=\frac{(1+t)e(t)}{t m_*(t)},\qquad
 \mathcal H=\frac{e(t)h(t)}{t m_*(t)^2}-1 .
\]
\begin{numlemma}[Rayleigh quotient and residual]
For the two modes we have
\[
 \big(10^{12}|s-\lambda^*|,10^{20}\mathcal H\big)_{n=5}^8
 <\begin{cases}
 \big((1,1),(4,1),(6,1),(3,3)\big),&m=0,\\
 \big((2,1),(1,1),(1,1),(5,6)\big),&m=1 .
 \end{cases}
\]
\end{numlemma}
\begin{proof}[Proof of the numerical lemma]
Each pair of bounds reduces to the signs of three polynomials. We first
fix the trial coefficients, including the rounding in the normal
equations. We then estimate the quotient and the residual, treating
$T_0$ as a variable.
The number $T_0$ is the unique root in $(0,1)$ of
$\mathsf B_n(t)=\sum_j(-1)^j\binom n{2j+1}t^j$, as we see by taking the
imaginary part of $(1+i\sqrt t)^n$. Let $b_\ell$ be the coefficient of
$c$ in $h_{69}$ in \eqref{eq:corner-angular}. For the initial
interval of the root we obtain
\[
 L\tau=\begin{cases}
 179622826645203897727178342759255301935,&n=5,\\
 113427455640312821154458202477256070485,&n=6,\\
 78916283457215030028267162173109341282,&n=7,\\
 58383224090797344209988732384804406659,&n=8 .
 \end{cases}
\]
Indeed, $\mathsf B_n(\tau)>0>\mathsf B_n(\tau+1/L)$.
To bound the coefficient in the angular recurrence we start at
zero and use, for odd $k$,
\[
 [v^k]\mathsf T_{67}=
 (-1)^{(67-k)/2}\frac{67\cdot2^k}{67+k}
 \binom{(67+k)/2}{k}.
\]
The minimum occurs at $\ell=40$ for each polygon and
\[
 \left(\left\lfloor 10^{-16}\min_{1\le\ell\le40} b_\ell
       \right\rfloor\right)_{n=5}^8=(2,8,36,193).
\]

For the indices in \eqref{eq:corner-fit} put $\eta_\ell=1$ for odd
$\ell$ and $\eta_\ell=\tau$ otherwise. We use the two rows of
coefficients in $v$ of the polynomials
\[
 U_\ell=\eta_\ell(D_1 F_\ell)(1,v),\qquad
 V_\ell=20m(-1)^{\ell+1}F_\ell(1,v).
\]
Since the degree is at most $91$, the matrix
\[
 G_{\ell r}=L^4(n-2)^2\operatorname{lcm}(1,\ldots,183)
 \left(\sum_{k=0}^{182}
 \frac{[v^k](U_\ell U_r+V_\ell V_r)}{k+1}
          +\frac{\delta_{\ell r}}{L}\right)
\]
has integer entries, and its quadratic form is a positive multiple of
\eqref{eq:corner-fit}. Let $\Delta$ be the determinant obtained by
deleting the first row and column. For $\ell>1$ let $\Delta_\ell$ denote
the same determinant with column $\ell$ replaced by $(-G_{r1})_{r>1}$.
Since $\Delta>0$, the determinant formula for the solution gives the
rounded integer $L\mathcal R(a_\ell)$ as
$\lfloor(2L\Delta_\ell+\Delta)/(2\Delta)\rfloor$.

For $w=x^\beta v^k$ use
\[
 D_1w=(\beta-k)w,\qquad D_2w=-kx^\beta v^{k-1},\qquad
 Iw=x^{\beta+2}\frac{1-v^{k+1}}{k+1}.
\]
In each squared norm, the product of entries indexed by
$(\beta,k),(\beta',k')$ has weight $1/((\beta+\beta')(k+k'+1))$. For the
pair $(i,j)$ of upper bounds for the given polygon and mode put
\begin{equation}\label{eq:corner-signs}
 \begin{aligned}
 P_\pm&=i t m_*\ \pm\ 10^{12}\big((1+t)e-\lambda^* t m_*\big),\\
 P_0&=(10^{20}+j)t m_*^2-10^{20}e h .
 \end{aligned}
\end{equation}
These polynomials have degree at most five. For $P=\sum p_k t^k$
write
\[
 \mathcal B(P)=\sum_{p_k>0}p_k\tau^k+
                 \sum_{p_k<0}p_k(\tau+1/L)^k .
\]
We list the values for $m=0$ and $m=1$ in that order, with
$n=5,6,7,8$ in each group. The monomial product formula gives
\[
 \begin{aligned}
 \big(\lfloor10^5\tau m_*(\tau)\rfloor\big)_{m,n}&=\big((1619,1269,1013,824),(517,446,372,310)\big),\\
 \left(\left\lfloor \frac{10^3\mathcal B(P_+)}{\tau m_*(\tau)}\right\rfloor\right)_{m,n}
 &=\big((458,55,923,5911),(431,1646,826,9077)\big),\\
 \left(\left\lfloor \frac{10^3\mathcal B(P_-)}{\tau m_*(\tau)}\right\rfloor\right)_{m,n}
 &=\big((1541,7944,11076,88),(3568,353,1173,922)\big),\\
 \left(\left\lfloor \frac{10^3\mathcal B(P_0)}{\tau m_*(\tau)^2}\right\rfloor\right)_{m,n}
 &=\big((999,999,996,588),(995,999,991,193)\big).
 \end{aligned}
\]
The first line gives $m_*(\tau)>0$. For each monomial the sign of the
coefficient determines which endpoint gives the lower bound.
Thus $P(T_0)\ge\mathcal B(P)>0$ for each of the
three polynomials. The first two signs bound the error in $s$ and
the third bounds $\mathcal H$.
\end{proof}

In particular, $s<\beta_m$, $1-s/\beta_m>0.58$ and $d<4.3\cdot10^{-10}$.
Applying \eqref{eq:A-test} gives
\[
 0\le s-\lambda_{m+1}(R_n)\le srd
 <21\cdot6\cdot10^{-20}/0.58,\qquad
 \sqrt{2-2\sqrt{1-d^2}}=d\sqrt{\frac2{1+\sqrt{1-d^2}}}
 \le\tfrac{21}{20}d .
\]
Since $|s-\lambda^*|<6\cdot10^{-12}$, this proves
\eqref{eq:regular-brackets} on normalizing $f$ to
$\|Df\|_A^2=2(1+m)CS/n$ and extending to $R_n$.
To prove \eqref{eq:regular-thresholds} we use integer division in
\[
 10^7\rho_-(n)=\left\lfloor10^7\left(
 \frac{10^{11}\widehat\lambda_2(n)-1}{10^{11}\widehat\lambda_1(n)+1}
 -\epsilon_n\right)\right\rfloor .
\]
The assertion follows from the strict bounds in \eqref{eq:regular-brackets}.
\end{proof}

\section{The two tail integrals}\label{guide:B}
\begin{claim}[The two weighted tails]
The inequalities \eqref{eq:two-densities} hold for the following
choices in the proof of Lemma~\ref{lem:weighted-common}. As before,
$q=e^{-s}$, $h=1/n$, and $\beta$ is given by \eqref{eq:beta16}.
We denote the choices for \eqref{eq:sharp-phase-new} and \eqref{eq:lin12}
by W and L, respectively. For \eqref{eq:joint-projection} we write I when
$\chi=0$ and II when $\chi=1$. In the latter two cases
$\Psi_j=vV_j+\kappa H_j^\circ$ with $\kappa=\chi h/0.607$.
For I and II we take $(C_+,C_-)=(2.2,1.1)$ and $(4.15,2.6)$,
respectively. The corresponding choices of $\tau$ are
\[
 (\tau_{\rm I},\tau_{\rm II})=
 \begin{cases}
 (4,12),&0\le s<2,\\
 (3/2,8),&2\le s<4,\\
 (1,2),&s\ge4 .
 \end{cases}
\]
\end{claim}
\begin{proof}
We may replace $d$, the coefficient of $\|P_s\|_2^2$, by any upper bound.
For $s<6$ we take
\begin{align*}
 Y&=(1-e^{-hs})^2,\qquad
 b=\tfrac43(\beta_f+2q-\tfrac{15}{16}q^2+\tfrac38q^3),\\
 d_{\rm I}&=b(1-hb/2+h^2b^2/6),\\
 d_{\rm II}&=\big[((1-Y)^2-0.393)d_{\rm I}
                  +38h^2e^{(h-1/2)s}(1-hd_{\rm I})+h\big]/0.607 .
\end{align*}
The function $2q-15q^2/16+3q^3/8-2\log(1+q)$ vanishes at zero and has
derivative $q(1-3q)^2/(8(1+q))$. Hence $4\beta/3\le b\le13/4$. Taylor's
inequality gives $1-e^{-4h\beta/3}\le1-e^{-hb}\le hd_{\rm I}$. This
substitution also increases the second coefficient, since
$(1-Y)^2-0.393-38h^3 e^{(h-1/2)s}>0$ by $Y<0.24$. Thus
$d_{\rm II}\ge L+h/0.607$.
For $s\ge6$ use $d_{\rm I}=0.2$, $d_{\rm II}=0.3+h/0.607$,
since $\tfrac43(e^{-2}+2e^{-6})<0.2$.

For $0<s<6$ take $H$ from \eqref{eq:projection-H}.
Denote the lower bound for $v$ in \eqref{eq:v-admissible} by
$v_0>0$. With $R=d+\tau/2$ and $u=2R$ take
\[
 \ell=(1-q)\sum_{j=1}^8(v_0\underline V_j+\kappa\underline H_j^\circ+u/j)q^{j-1}-q\sigma .
\]
Indeed, we have
\[
 T_{\Psi+ug}(w)=(1-w)\sum_{j\ge1}(vV_j+\kappa H_j^\circ+u/j)w^{j-1}.
\]
All coefficients of degree at least two are nonpositive. Indeed,
$V_j-\mathcal C_j$ decreases for every $j$, so $v(V_3-V_2)\le4h/3<u/6$,
and $V_j$ decreases from $j=3$ on. Also $H_j^\circ$ decreases from $j=1$
on. Hence the real part of each such term on $|w|\le q$ is least at
$w=q$. The linear coefficient is at most $2-u/2$, so moving away from $q$
can decrease the real part by at most $2q(2-u/2)_+$. At $q$ the summands
before multiplication by $1-q$ are positive, and we may truncate the sum.
We take $\sigma=0$ when $u\ge4$, except that on $4\le s<6$ in II we take
$\sigma=2$ throughout since $u\ge2$.
In I on $2\le s<6$ take $\sigma=4-u$, since
$d_{\rm I}\le b\le b(2)<0.85$. In all other ranges
$u\ge\tau\ge4$.

\smallskip\noindent\emph{The half-line $s\ge6$.}
We shall need two boundary values at $6$. Put
$B_C=I(W(R-C))$.
\begin{numlemma}[Bounds on the half-line]
For $s\ge6$ the following choices of $H$ and $\ell$ are admissible
in the projection estimate. With the indicated value of $M$ the
boundary inequalities below imply that both integrands are
negative for $s>6$.
\[
 (H,\ell,M)=
 \begin{cases}
 (100/21,2.82,49/50)&\text{in W},\\
 (10^{-4},-0.01,-1)&\text{in L},\\
 (1.1,1.37,0)&\text{in I},\\
 (2+106h,2.55+42h,20h)&\text{in II}.
 \end{cases}
\]
\end{numlemma}
\begin{proof}[Proof of the numerical lemma]
For W use $c\le1$, $b\ge1-q$ and $R=10/7$.
For the other three cases $q<1/400$. Using $d_1=1$,
$d_2\le11/18$ and $d_j\le1$ gives
\[
 V_1\le4q^2\big(11/18+q^2/(1-q^2)\big)<3q^2,\qquad
 V_j\le\mathcal C_3+4q^2/(1-q^2)<3\quad(j\ge2).
\]
Thus $|T_{v\sum V_jw^j}(w)|\le(1+q)(3q^2+3q/(1-q))<4q$
for $|w|\le q$, even for complex $v$ with $|v|\le1$. In II we have
$24\le H_1^\circ\le24+18q^2$ by \eqref{eq:shifted-harmonics},
since $a_0\le1+8q^2/45$ and $a_j\le2/5$ for $j\ge1$.
The remaining $H_j^\circ$ are decreasing, so the corresponding
lower bound for the real part is $24\kappa(1-q)$.
With $U=u+24\kappa$, it suffices to have
\[
 \ell\le U(1-q)-4q,\qquad
 2\tau H\ge (U+7q^2)^2+q^2(3+U+7q^2)^2 .
\]
Here $U=0,1.4,2.6+26h/0.607$ for L, I and II, respectively. Indeed,
$3+18\kappa<7$ and the geometric tail from $j=2$ has total weight $q^2$.
Both inequalities are weakest at $q=1/400$. At this value the right side
minus the left in the first inequality is at least $0,0.016,0.033$ for L,
I and II, respectively. The left side minus the right in the second
exceeds $10^{-4},0.23,0.95$, respectively. In II the first difference is
affine and the second concave in $h$, so it suffices to take $h=0,1/9$.
It remains to prove the sign assertion under the boundary
inequalities
\begin{equation}\label{eq:boundary-six}
 B_C(6)<M W(6),\qquad Q_C(6+)<-3W(6).
\end{equation}
Since $-2h\le W'/W\le2/s-2h$, we obtain
\[
 \begin{aligned}
 (B_C-MW)'/W&\le R-C+2hM_++(-M)_+/3<-1/300,\\
 Q_C'/W&\le(1/3-2h)H-2\ell+4M<-1/8 .
 \end{aligned}
\]
For the first inequality it suffices to take $C=C_-$ and $h=1/9$. The
negative derivative and the first boundary value imply $B_C<MW$
throughout the half-line. This gives the second inequality, whose right
side decreases with $h$ in W, L and I. In II completing the
square gives $-133/30+82h/3-212h^2<-1/8$. Thus the second boundary value
and the sign of the derivative imply $Q_C<0$ on this half-line.
\end{proof}

\smallskip\noindent\emph{The interval $0<s<6$.}
A single polynomial comparison gives bounds uniform in $h$. In all four
cases we take $0\le h\le1/9$ and interpret the quotients at $h=0$ by
continuity.
Put $\delta=2\gamma$ in W and zero in the other cases.
On each interval $l<s<l+1$, $l=0,\ldots,5$, put $a=\delta$ if $l=0$ and
$a=0$ otherwise. Define
\[
 z=1-e^{-2hs},\qquad f^\pm=e^{-2hs}
 \left(\frac{1-e^{-2hs}}{2hs}\right)^2
 \widetilde g_0^\pm(z)^2,
\]
where we use \eqref{eq:disk-polynomial-enclosures}. Thus
$s^2 f^-\le W\le s^2 f^+$.
Choose polynomials $A,B,C_1,D$ with
\begin{equation}\label{eq:four-polys}
 \begin{aligned}
 A&\ge f^+s^aH, & C_1&\ge f^+s^aR, &D&\le f^-,\\
 B&\le f^\sharp s^a\ell, & f^\sharp&=
   \begin{cases}f^+&\text{in L},\\f^-&\text{otherwise}.\end{cases}
 \end{aligned}
\end{equation}
The choice of $f^\sharp$ depends on the sign of $\ell$. In I and II we
have $\ell>0$. Indeed, for $\sigma=4-u$ the lower bound is $u-4q>0$, and
for $\sigma=2$ it is $2-4q>0$. In W the factors $s^a$ cancel the negative
powers in $R$. With the polynomial bounds specified below we obtain
\begin{equation}\label{eq:common-U}
 Q_C\le U:=s^{2-a}A-2I(s^{2-a}B)
              +4I^2(s^{2-a}C_1-Cs^2D).
\end{equation}
The primitives agree at the common endpoints of the six intervals. On
$(0,1)$ write $U=s^{2-\delta}F+s^4P$. With $b=3-\delta$ and
$T_b(s^j)=s^j/(b+j)$ we have
\[
 F=A-2sT_b B+4s^2T_{b+1}T_b C_1,\qquad P=-4CT_4T_3D .
\]
On the other five intervals $U$ itself is a polynomial. We claim that
\begin{equation}\label{eq:all-short-tails}
 \int_z^6 s^i\eta(s)U(s)\,ds\le-\frac{6-z}{10000}
 \qquad(0\le z\le6)
\end{equation}
for $(i,C)=(0,C_+),(2,C_-)$, taking only $i=0$ when the
constants agree. Together with \eqref{eq:boundary-six}, which we
verify at the end of the proof, this gives \eqref{eq:two-densities}.

\smhead{A change of weight}
By the monotonicity argument in Lemma~\ref{lem:projection-comparison}, it
suffices to find a positive weight $\psi$ such that $\eta/\psi$ increases
from one and
\begin{equation}\label{eq:comparison-weight}
 \int_z^6 \big(s^i\psi(s)U(s)+10^{-4}\big)\,ds\le0
 \qquad(0\le z\le6).
\end{equation}
Indeed, multiplication of the integrand by the increasing function
$\eta/\psi$ preserves the inequality for every $z$. Since this factor is
at least one, we obtain \eqref{eq:all-short-tails}.

For $l\le s\le l+1$ put $r_l=1$ if $l=0$ and $r_l=s$ otherwise.
Write
\[
 D_*(s)=\sum_{j=0}^{25}\frac{(2s)^j}{(j+1)!}.
\]
Let $G_l$ be the polynomial of degree at most seven which takes the
values of
\[
 \left(1-\frac{s}{2000}\right)
 \frac{1+2sD_*(s)}{2r_lD_*(s)^2}
 \qquad\text{at }s=l+j/7,\quad j=0,\ldots,7.
\]
Set $F_l=r_lG_l$ and $\psi=F_l/s$. Thus $s\psi$ is continuous and has
value $1/2$ at zero. The identity $s\eta=2s^2e^{2s}/(e^{2s}-1)^2$
suggests the choice of interpolant.

\begin{claim}[Monotonicity of the weight ratio]
The comparison weight is positive and the ratio of the original
weight to the comparison weight increases from one. On each of the
six intervals we have
\begin{equation}\label{eq:eta-order}
 G_l>\frac1{15000},\qquad
 \frac{(sF_l'+2(s-1)F_l)D_*+2F_l}{s}<-\frac1{30000}.
\end{equation}
\end{claim}
\begin{proof}[Proof of the claim]
Denote the second expression on the left by $-J_l$. Since its
numerator vanishes at zero, $J_l$ is a polynomial. Put $t=s-l$
and denote the eight prescribed values of $G_l$ by $g_{lj}$.
Lagrange interpolation gives
\[
 G_l(l+t)=\sum_{j=0}^7g_{lj}
     \frac{(-1)^{7-j}}{j!(7-j)!}\prod_{0\le k\le7,\,k\ne j}(7t-k).
\]
We take degree seven for $G_l$, degree $32$ for $J_0$ and degree $33$ for
$J_l$ when $l>0$. A monomial $t^k$ contributes
$\binom ik/\binom dk$ to the Bernstein coefficient of index $i\ge k$
in degree $d$. Thus for $l=0,\ldots,5$ the integer parts of $10^6$
times the least Bernstein coefficients are
\[
 (361849,75945,14924,2680,452,73)\quad\text{for }G_l,\qquad
 (249,38,991,1499,1988,1024)\quad\text{for }J_l .
\]
The Bernstein basis is nonnegative and sums to one. Since
$73/10^6>1/15000$ and $38/10^6>1/30000$, we obtain
\eqref{eq:eta-order}.
Since $e^{2s}-1\ge2sD_*$, we have
\[
 s\left(\log\frac{\psi}{\eta}\right)'
 =s\frac{F_l'}{F_l}+2(s-1)+\frac{4s}{e^{2s}-1}
 \le s\frac{F_l'}{F_l}+2(s-1)+\frac2{D_*}<0 .
\]
The ratio is continuous at the common endpoints and tends to one at
zero. This proves the claim.
\end{proof}

\smhead{The tail integrals}
Put $K_6=0$ and integrate from the right,
\[
 K_l(u)=K_{l+1}(0)+\int_{l+u^d}^{l+1}s^i\psi(s)U(s)\,ds
                       +\frac{1-u^d}{10000}\qquad(l=5,\ldots,0),
\]
where $d=4$ if $l=0$ and $\delta=5/4$, and $d=1$ otherwise. For $l=0$ the
integrand is $G_0(s)(s^{1+i-\delta}F+s^{3+i}P)$, and for $l\ge1$ it is
$s^iG_l(s)U(s)$. Hence each $K_l$ is a polynomial.

\smhead{Polynomial bounds}
For both \eqref{eq:all-short-tails} and \eqref{eq:boundary-six} we use
the coordinates $x=2(s-l)-1$ and $y=18h-1$.
Write $T_j^*(\cos t)=\cos(jt)$ for the Chebyshev polynomials.
We associate with each polynomial $P=\sum c_{ij}T_i^*(x)T_j^*(y)$ an
absolute error $e$ and put $|P|_1=\sum|c_{ij}|$. For a sum we add the
errors. For the product of $P,Q$ with errors $e,d$ we use
\[
 2T_i^*T_j^*=T_{i+j}^*+T_{|i-j|}^*,\qquad
 e|Q|_1+d|P|_1+ed .
\]
In each product we first collect like terms. We then discard the terms
with $i>16$ or $j>6$ and add the sum of the absolute values of their
coefficients to the error. This is valid since $|T_j^*|\le1$. All
coefficients and errors remain rational.
We obtain an upper or lower bound by adding the error to the constant
term or subtracting it. We do this only for \eqref{eq:four-polys} and the
values of $f^\pm$ at $6$.

For $0\le t\le4/3$ we take the Taylor polynomials at zero of degree $16$
for $e^{-t}$ and $(1-e^{-t})/t$, with errors $(4/3)^{17}/17!$ and
$(4/3)^{17}/18!$. For $e^{hs}$ we use the same degree with error
$2(2/3)^{17}/17!$. In $e^{-s},e^{-s/2}$ we first factor out the value at
$l$, leaving the variable $s-l$ or $(s-l)/2$. For a constant $e^{-t}$ we
use degree $45$ and error $t^{46}/46!$. We evaluate the Taylor
polynomials and the profiles by Horner's rule. We use
\[
 d_1=1,\quad\mathcal C_1=0,\qquad
 d_{j+1}=\frac{(j+2h)d_j}{j+1},\quad
 \mathcal C_{j+1}=\frac{j\mathcal C_j+4d_j}{j+1}.
\]
We continue these recurrences through index $15$. In
\eqref{eq:shifted-harmonics} we use $c_j=2hd_j$ for $1\le j\le15$ and
$c_{j+1}=(j+2h)c_j/(j+1)$ for $j=15,16$.
For $m\ge1$ we form $w^{2m}=(w^m)^2$ and $w^{2m+1}=w^{2m}w$. In the sums
for $\underline a_j$ we use powers of $q^2$, and in
\eqref{eq:proj-coef-series} and \eqref{eq:projection-H} we use powers of
$q$. In $d_{\rm I}$ we write $(hb)^2$ and in $d_{\rm II}$ we write
$e^{-s/2}e^{hs}$ for the exponential. We multiply the factors from left
to right in the displayed order, cancelling the power $s^a$ in W before
multiplication.

After \eqref{eq:four-polys} we work with ordinary polynomials in
$s-l,\xi$, where $\xi=9h$. For the two integrals in \eqref{eq:common-U}
we use
\[
 B_*'=s^{2-a}C_1-Cs^2D,\qquad Z'=4B_*-2s^{2-a}B,\qquad
 U=s^{2-a}A+Z .
\]
We start with $B_*(0)=Z(0)=0$. On the first interval we use the formulas
for $F,P$ above. On each subsequent interval we integrate the powers of
$s-l$, taking the values of $B_*,Z$ at the preceding right endpoint as
the constants of integration. In particular, $\deg_s F\le18$,
$\deg_s P\le16$ and $\deg_s U\le20$ on the intervals with $l\ge1$.

\smhead{The signs of the integrals}
Put
\[
 N_l=\begin{cases}d(27+i)&l=0,\\28+i&l\ge1,\end{cases}
 \qquad
 V_l(u,\xi)=du^{d-1}\big[s^i\psi(s)U(s)+10^{-4}\big]_{s=l+u^d}.
\]
Then $V_l=-\partial_u K_l$ has bidegree at most $(N_l-1,6)$.
Let $a^{(l)}_{rj}$ and $k^{(l)}_{rj}$ be the Bernstein
coefficients of $V_l$ and $K_l$ in $(u,\xi)$, taken in
bidegrees $(N_l-1,6)$ and $(N_l,6)$, respectively. More explicitly,
if $V_l=\sum v_{pm}u^p\xi^m$, then
\[
 a^{(l)}_{rj}=\sum_{p\le r,\,m\le j}v_{pm}
 \frac{\binom rp\binom jm}{\binom{N_l-1}p\binom6m}.
\]
Differentiating the Bernstein polynomials gives the following recurrence.
We begin with $k^{(6)}_{0j}=0$ and proceed in the order $l=5,\ldots,0$.
\[
 k^{(l)}_{N_l,j}=k^{(l+1)}_{0j},\qquad
 k^{(l)}_{rj}=k^{(l)}_{r+1,j}+\frac{a^{(l)}_{rj}}{N_l}
 \qquad(r=N_l-1,\ldots,0).
\]
\begin{numlemma}[Signs of the integrated polynomials]
For each choice of $i$ and $C$ in \eqref{eq:all-short-tails}, we have
\[
 k^{(l)}_{rj}\le-8\cdot10^{-5}\quad
 (0\le l\le5,\ 0\le r<N_l,\ 0\le j\le6).
\]
The same bound holds at $r=N_l$ for $l<5$, and $k^{(5)}_{N_5,j}=0$.
\end{numlemma}
\begin{proof}[Proof of the numerical lemma]
We multiply the coefficient rows by the binomial ratios above,
then sum backwards from the right endpoint. For each $l$ we take
the integer part of
\[
 -10^5\max_{0\le r<N_l,\,0\le j\le6}k^{(l)}_{rj}.
\]
In W, for $i=0$ and $(\gamma,C)=(0,33/20),(5/8,5/2)$, the resulting
integers in the order $l=0,\ldots,5$ are
\[
 (352,36038,20736,4397,655,8),\qquad
 (70,82629,39581,10666,2097,33),
\]
respectively. In L, for $i=0$ and $C=3/2$, we obtain
$(1606,64129,40788,15267,3830,63)$. In I, for
$(i,C)=(0,11/5),(2,11/10)$, we obtain respectively
\[
 (6202,90547,38437,13083,3186,53),\qquad
 (144666,180489,75351,28190,8634,193).
\]
In II, for $(i,C)=(0,83/20),(2,13/5)$, we obtain respectively
\[
 (3356,166117,83340,22702,4870,80),\qquad
 (695467,765850,474913,120758,22854,452).
\]
For instance, the last integer in W for $\gamma=0$ follows from
$-90<10^6 k^{(5)}_{27,6}=10^6V_5(1,1)/28<-89$.
Every entry is at least eight. Thus for $l<5$ all coefficients, including
the row obtained from the next interval, are at most $-8\cdot10^{-5}$.
For $l=5$ the last row vanishes. Applying \eqref{eq:bernstein-positive}
with $z=l+u^d$, we obtain
\[
 K_l(u)\le-8\cdot10^{-5}
 \begin{cases}
 1,&l<5,\\
 1-u^{N_5},&l=5
 \end{cases}
 \ \le-\frac{6-z}{75000}.
\]
This proves \eqref{eq:comparison-weight} with a uniform
margin up to $z=6$.
\end{proof}

It remains to check the boundary inequalities. Put $W_\pm=36 f^\pm(6)$,
using the indicated outward errors from the interval $l=5$.

\begin{numlemma}[Bounds at the common endpoint]
Take $C=C_-$ and use the left limits at $6$ except in $H(6+)$.
The Bernstein coefficients in $9h$ of
$B_*(6)-M_+W_-+(-M)_+W_+$ are bounded above by
$-0.2,-25,-0.23,-1$ in W, L, I and II, respectively.
For $Z(6)+H(6+)W_++3W_+$ the corresponding upper bounds
are $-17,-227,-3.4,-25$.
We use degree six in W, L and I and degree seven in II.
\end{numlemma}
\begin{proof}[Proof of the numerical lemma]
We evaluate the two primitives at the right endpoint of the last
finite interval. For the first expression we use the lower endpoint of
the weight when the multiplier being subtracted is positive, and
the upper endpoint otherwise. The second expression uses the upper
endpoint throughout. Converting powers to Bernstein coefficients by
the same binomial ratios as above gives the two upper bounds.
\end{proof}

All eight bounds are negative. Increasing the constant subtracted in the
first primitive can only decrease that primitive and its integral.
Thus \eqref{eq:boundary-six} holds for both constants since $C_+\ge C_-$.
Combining the finite interval and the half-line proves the two
tail inequalities.
\end{proof}

\section{From turning angles to vertices}\label{guide:C}

Section~\ref{sec:turns} bounds the turning angles in terms of the Schur
parameters. To pass to the vertex bounds of Section~\ref{sec:trials}, we
normalize $F(0)=0$, $F'(0)=1$ and integrate along the radius ending at
each prevertex $\xi_j$. Thus
\[
 \mathcal F(\xi_j)=1,\qquad
 Z_j=F(\xi_j)=\xi_j\int_0^1 F'(r\xi_j)\,dr
 \qquad(0\le j<n).
\]
A single polynomial in the parameters approximates all these integrals.
We keep the phases until the discrete Fourier transform separates the
vertex displacements into modes.
\begin{lemma}[From turns to vertices]\label{lem:schur-to-vertices}
Let $5\le n\le8$ and let $P$ be a convex $n$-gon.
The two inequalities \eqref{eq:all-turns} and \eqref{eq:octsharpbox}
imply \eqref{eq:vertex-limits}.
\end{lemma}

\begin{proof}
The bounds in \eqref{eq:vertex-limits} are invariant under cyclic
shifts, so we may choose the initial vertex. For $\omega=e^{2\pi i/n}$
and a radius $R_{\circ}>0$ to be chosen below, we write the
displacements relative to the regular polygon with vertices
$R_{\circ}\omega^j$ in Fourier coordinates,
\[
 d_l=\frac1n\sum_{j=0}^{n-1}\left(\frac{F(\xi_j)}{R_{\circ}}-\omega^j\right)\omega^{-jl}
 \qquad(0\le l<n).
\]
We will choose $R_{\circ}$ so that
\begin{equation}\label{eq:vertex-fourier}
\begin{aligned}
 |d_{n-1}|+\tfrac{3}{100}|d_1|&<\tfrac{3}{100},\\
 \sum_{l=2}^{n-2}|d_l|+R_*(|d_1|+|d_{n-1}|)&<R_*,\\
 |d_l|+B_l|d_1|+B_{n-l}|d_{n-1}|&<B_l
   \qquad(2\le l\le n-2).
\end{aligned}
\end{equation}
Since $\widehat Z_1=R_{\circ}(1+d_1)$ and
$\widehat Z_l=R_{\circ}d_l$ for $2\le l<n$, the first inequality gives
$|\sigma|\le2|d_{n-1}/(1+d_1)|<3/50$. By \eqref{eq:all-affine-shapes},
\[
 |d_l|=|(1+d_1)X_l+d_{n-1}\bar X_{n-l}|
 \ge(1-|d_1|)|X_l|-|d_{n-1}||X_{n-l}|\quad(2\le l\le n-2).
\]
Summing and applying the second inequality gives $R<R_*$. To use the
individual bounds, choose $l$ maximizing $|X_l|/B_l$. Then
\[
 |d_l|\ge\big(B_l(1-|d_1|)-B_{n-l}|d_{n-1}|\big)|X_l|/B_l ,
\]
and the last inequality of \eqref{eq:vertex-fourier} gives $|X_l|/B_l<1$.

\smhead{The prevertices}
We apply the Schur algorithm first on the circle and then along a
radius. Fix $\xi=\xi_j$ and put $\gamma_k=\alpha_{n-k}$. Starting with
$\tau_1=\xi$, set
\[
 \varphi_k=\arg(1+\gamma_k/\tau_k),\qquad
 \tau_{k+1}=\xi\frac{\tau_k+\gamma_k}{1+\bar\gamma_k\tau_k}
           =\xi\tau_k e^{2i\varphi_k}\qquad(1\le k<n).
\]
We have $|\tau_k|=1$, $|\varphi_k|<\pi/2$ and
$\tau_n=\mathcal F(\xi)=1$ by \eqref{eq:schur-pent}.
Consequently we may write
\[
 \xi_j=\omega^je^{i\delta},\qquad n\delta=-2\sum_{s=1}^{n-1}\varphi_s.
\]
Indeed, replace $\alpha_i$ by $t\alpha_i$ for $0\le t\le1$. The $n$
roots on the circle remain simple since the argument of each Blaschke
factor has positive derivative. We may thus follow the root starting at
$\omega^j$. The product of the $j$th root with $e^{-i\delta}$ is
continuous and takes values among the $n$th roots of unity, so it is
constant. This gives the labeling and preserves the cyclic order.

To make the radial recurrence linear in each new pair of parameters, put
\[
 \eta_k=\frac{e^{-i\varphi_k}\gamma_k}{\tau_k\cos\varphi_k},
 \qquad x_k=\Im\eta_k=\tan\varphi_k .
\]
The last equality follows by taking imaginary parts in
$e^{-i\varphi_k}(1+\gamma_k/\tau_k)>0$. We have
\begin{equation}\label{eq:prevertex-angle}
 \gamma_k\omega^{-jk}
 =\eta_k\cos\varphi_k
  \exp\!\left(i\left(k\delta+2\sum_{s<k}\varphi_s+\varphi_k\right)\right).
\end{equation}
Along the radius, divide the $k$th iterate at $r\xi$ by its boundary
value $\tau_k$. Writing the quotient as $u/v$, we start with
$(u,v)=(r,1)$. Substitution gives the next pair
\[
 (u^+,v^+)=(ru_*,v_*),\qquad
 u_*=(1-ix_k)u+\eta_k v,\qquad v_*=(1+ix_k)v+\bar\eta_k u .
\]
Write $u=rN$ and $v-u=(1-r)Q$. Since $v_*-u_*=(1-\Re\eta_k)(v-u)$, we
obtain, starting with $N=Q=1$,
\begin{equation}\label{eq:vertex-expansion}
 \begin{aligned}
 N^+&=r(1+\Re\eta_k)N+(1-r)\eta_kQ,\\
 Q^+&=N^++(1-\Re\eta_k)Q .
 \end{aligned}
\end{equation}
Thus $N,Q$ are polynomials of degree at most one in each pair
$\eta_k,\bar\eta_k$. At the last step $u/v=\mathcal F(r\xi)$, whence
\[
 (1-r)\frac{d}{dr}\log F'(r\xi)
 =\frac{2(1-r)}r\,\frac{\mathcal F(r\xi)}{1-\mathcal F(r\xi)}
 =\frac{2(1-r)}r\,\frac u{v-u}
 =\frac{2N}Q .
\]

\smallskip\noindent\emph{The full parameter range.}
By \eqref{eq:all-turns} and \eqref{eq:octsharpbox} we have
\begin{gather*}
 |\gamma_k|\le C_k y_k,\qquad
 |\eta_k|\le D_k y_k,\qquad D_k=C_k/\sqrt{1-C_k^2},\qquad
 \sum_{k=1}^{n-3}y_k^2\le1,\qquad y_{n-2}=y_{n-1}=1,\\
 C_k=\sqrt{L_*}\left(\frac{n-3}{2n}\right)^{(k-1)/2},
 \quad y_k=|\gamma_k|/C_k\quad(k\le n-3),\qquad
 (C_{n-2},C_{n-1})=(L_2,L_1).
\end{gather*}
Here $|\sin\varphi_k|\le|\gamma_k|$ by the definition of $\varphi_k$.
Thus the free variables $\mathbf y=(y_1,\ldots,y_{n-3})$ are nonnegative
and $|\mathbf y|\le1$. For the regular polygon the recurrence
\eqref{eq:vertex-expansion} gives $N=r^{n-1}$ and
$Q=S_n=1+r+\cdots+r^{n-1}$.

\smallskip\noindent\emph{Control along a radius.}
To control the possible singularity of $F'$ near a vertex, we prove that
for every prevertex $\xi$ and every $0\le r<1$
\begin{equation}\label{eq:vertex-growth}
 |F'(r\xi)|\le(1-r)^{-\beta_n},\qquad
 \frac{S_n}{|Q|}\le 2-(1-r)^2,\qquad \beta_n=\frac6{3n-4}.
\end{equation}
Put $e_k=|\gamma_k|$. First we show
\[
 \sum_{k=1}^{n-1}ke_k
 \le\left(\sum_{k=1}^{n-3}k^2 C_k^2\right)^{1/2}
     +\frac{129n-234}{n^5}<\frac23 .
\]
The first inequality follows from Cauchy--Schwarz. For $n=5$ the middle
expression equals $\sqrt{9/35}+411/3125$. For $n\ge6$ the last summand
is at most $540/6^5<1/12$. Putting $q=(n-3)/(2n)$ and summing the
infinite series gives
\[
 \sum_{k=1}^{n-3} k^2 C_k^2
 \le\frac{1+q}{(2n-3)(1-q)^3}
 =\frac{12n^2(n-1)}{(2n-3)(n+3)^3}<\frac13 .
\]
In fact $(2n-3)(n+3)^3-36n^2(n-1)$ has coefficients
$81,189,117,27,2$ in increasing powers of $n-6$.
This proves the bound since $1/\sqrt3<7/12$.

We now use the identity
\[
 |v_*|^2-|u_*|^2=\frac{1-e_k^2}{\cos^2\varphi_k}(|v|^2-|u|^2),
\]
which gives $|u|\le r|v|$ at each step, with $v\ne0$. Using
$(|v_*|+|u_*|)\cos\varphi_k\le(1+e_k)(|v|+|u|)$, we obtain
\[
 (|v_*|-|u_*|)\cos\varphi_k\ge(1-e_k)(|v|-|u|),\qquad
 |v_*|\cos\varphi_k\ge(1-re_k)|v|.
\]
Before step $k$ we have
\[
 r(|v|-|u|)\ge\ell_k(1-r)|u|,\qquad
 \ell_1=1,\qquad\ell_{k+1}=1+\frac{1-e_k}{1+e_k}\ell_k .
\]
Equality holds initially. Since $0<\ell_k\le k$, we have
$\ell_ke_k<2/3$. The bound $|u_*|\cos\varphi_k\le |u|+e_k|v|$ gives
\[
 \ell_k(1-r)|u_*|\cos\varphi_k
 \le\big(r(1+e_k)+(1-r)\ell_ke_k\big)(|v|-|u|)
 \le(1+e_k)(|v|-|u|).
\]
Combining this estimate with the lower bound for $|v_*|-|u_*|$ gives
\[
 |v_*|-r|u_*|\ge(1-r)|u_*|
 \left(1+\ell_k\frac{1-e_k}{1+e_k}\right).
\]
Multiplication by $r$ completes the induction since $u^+=ru_*$. Summing
the recurrence gives
\[
 \frac{n-\ell_n}{2}
 =\sum_{k=1}^{n-1}\frac{\ell_k e_k}{1+e_k}
 \le\sum_{k=1}^{n-1}k e_k<\frac23 .
\]
Thus $\ell_n>n-4/3$. Since $(1-r)|Q|\ge|v|-|u|$ and $u=rN$, we obtain
$|N/Q|\le1/\ell_n$ for $0<r<1$. Integration now gives
\[
 \log|F'(r\xi)|=\int_0^r\Re\frac{2N(t)}{(1-t)Q(t)}\,dt
 \le-\beta_n\log(1-r).
\]

For $0\le s\le r$ combine the bounds for $|v_*|-|u_*|$ and $|v_*|$ with
weights $s$ and $1-s$, respectively. Using $\cos\varphi_k\le1$, we
obtain
\[
 |v_*|-s|u_*|\ge (1-e_k)(|v|-s|u|)
          +(1-s)(1-r)e_k|v|
 \ge(1-(2r-r^2)e_k)(|v|-s|u|).
\]
The last step uses $(1-s)(1-r)\ge(1-r)^2$. We iterate this inequality
backwards, starting with $|v|-|u|$ at the final step. Each application
replaces $s$ by $rs$ at the preceding step. Thus the successive
multipliers of $|u_*|$ are $r,r^2,\ldots,r^{n-1}$, and the initial
difference is $1-r^n$. Dividing by $1-r$ gives
$S_n/|Q|\le\prod_{k=1}^{n-1}(1-(2r-r^2)e_k)^{-1}$.
By Cauchy--Schwarz and the geometric series,
\[
 \sum_{k=1}^{n-1}e_k\le
 \sqrt{\frac{2n}{(2n-3)(n+3)}}+\frac{129}{n^5}
 \le\sqrt{\frac5{28}}+\frac{129}{5^5}<\frac12 .
\]
For $t=2r-r^2$ we have $\prod_k(1-te_k)\ge1-t/2$, so $Q$ never vanishes
for $0\le r<1$. Since $(1-t/2)^{-1}\le1+t$ on $[0,1]$, this proves
\eqref{eq:vertex-growth}.

\smallskip\noindent\emph{Approximating the radial integral.}
We seek a polynomial for which $-(1-r)F'(r\xi)Y(r)$ approximates a
primitive of $F'(r\xi)$. For a polynomial $Y$ put
\[
 U=Y-(1-r)Y'-1,\qquad \mathcal R_Y=QU-2NY .
\]
The product $(1-r)F'(r\xi)Y(r)$ vanishes at $1$ by
\eqref{eq:vertex-growth}. Differentiating and integrating gives
\begin{align*}
 \frac d{dr}\big((1-r)F'(r\xi)Y(r)\big)&=-F'(r\xi)(1+\mathcal R_Y/Q),\\
 F(\xi)/\xi&=Y(0)-\int_0^1 F'(r\xi)\frac{\mathcal R_Y(r)}{Q(r)}\,dr.
\end{align*}
By the arithmetic and geometric mean inequality
$S_n=1+r+\cdots+r^{n-1}\ge nr^{(n-1)/2}$.
Thus $1/S_n=1-r+r^n/S_n\le1-r+r^3/n$ for $n\ge5$. By \eqref{eq:vertex-growth},
\begin{equation}\label{eq:vertex-dual}
 \left|\frac{F(\xi)}{\xi}-Y(0)\right|
 \le2\int_0^1|\mathcal R_Y(r)|W(r)\,dr,\qquad
 W(r)=\frac{2-(1-r)^2}{2}(1-r)^{-\beta_n}(1-r+r^3/n).
\end{equation}

To reduce the residual $\mathcal R_Y$, we use the rapid decay of the
parameter bounds $C_k$. We may therefore assign greater weight to powers
of $\eta_k$ with larger $k$ in the truncation.
For two lists of nonnegative integers $m^+,m^-$ of length $n-1$,
write $m=(m^+,m^-)$ and set
\[
 \eta^m=\prod_{k=1}^{n-1}\eta_k^{m_k^+}\bar\eta_k^{m_k^-},\qquad
 \varpi_k=\lceil k/2\rceil,\quad w(m)=\sum_{k=1}^{n-1}\varpi_k(m_k^++m_k^-).
\]
For example, $\eta_1\bar\eta_3$ has weight three.
The brackets $[p]_{\le b}$ retain the terms of weight at most $b$,
and similarly for $[p]_{>b}$. When a variable $t$ records the
weight, the selected terms are evaluated at $t=1$.

We take degree at most six in $r$ and weight at most six in
$\eta,\bar\eta$. The seven moment conditions determining $Y$ are
\[
 \int_0^1 r^i[\mathcal R_Y]_{\le6}\,dr=0\qquad(0\le i\le6).
\]
We solve the moment equations in order of increasing weight. At weight
zero, $Q=S_n$ and $N=r^{n-1}$. Hence the part of the residual linear in
$Y$ is
\[
 \mathcal Ly=(S_n-2r^{n-1})y-(1-r^n)y'.
\]
Consequently the same matrix
$M_0=(\int_0^1r^i\mathcal L(r^j)\,dr)_{0\le i,j\le6}$ occurs at every
weight. By \eqref{eq:vertex-expansion} all coefficients in the
integrands are polynomials in $r$, so the only moments needed are
$\int_0^1r^k\,dr=1/(k+1)$.
For every nonzero real polynomial $y$, integration by parts and
$S_n\ge nr^{n-1}$ give
\[
 \int_0^1 y(r)(\mathcal Ly)(r)\,dr=\tfrac12y(0)^2+
 \int_0^1\big(S_n-(2+n/2)r^{n-1}\big)y(r)^2\,dr>0 .
\]
Thus $M_0$ is invertible. Starting with $Y=0$ and $\mathcal R_Y=-Q$, we
set, for each monomial with $w(m)\le6$ in the indicated order,
\[
 (h_j)_{j=0}^6=-M_0^{-1}
 \left(\int_0^1 r^i[\eta^m]\mathcal R_Y\,dr\right)_{i=0}^6,\qquad
 h(r)=\sum_{j=0}^6h_jr^j .
\]
We add $\eta^m h$ to $Y$ and $\eta^m((Q-2N)h-Q(1-r)h')$ to
$\mathcal R_Y$, retaining terms through weight six for the error
estimate below. At $\eta^m$ the coefficient of the residual changes by
$\mathcal Lh$, so all seven moments vanish. The coefficients already
determined remain unchanged, which also proves uniqueness.

We take $R_{\circ}=[Y(0)]_{\le0}$.
To see that this radius is positive set $e=[Y]_{\le0}-1$. Testing
the moment equations with $e$ gives
$\int_0^1 e\mathcal Le\,dr=2\int_0^1 r^{n-1}e\,dr$.
Since $S_n-(2+n/2)r^{n-1}\ge(n-4)r^{n-1}/2$, completing the square gives
\[
 (R_{\circ}-1)^2=e(0)^2
 \le\frac4{n-4}\int_0^1 r^{n-1}\,dr=\frac4{n(n-4)}<1 .
\]
\smhead{The radial error}
For nonnegative $D_k,y_k$ write
$(D\mathbf y)^m=\prod_k(D_ky_k)^{m_k^++m_k^-}$. For a polynomial
$p$ in $r,\eta,\bar\eta$ put
\[
 \|f\|_W^2=\int_0^1|f(r)|^2W(r)\,dr,\qquad
 p^\#(t)=\sum_m t^{w(m)}(D\mathbf y)^m\big\|[\eta^m]p\big\|_W .
\]
Here and below we collect like terms before taking norms. The moments
are rational since
\[
 \int_0^1 r^j(1-r)^{-\beta_n}\,dr
       =\frac{j!}{\prod_{k=1}^{j+1}(k-\beta_n)} .
\]
Take $V=[\mathcal R_Y]_{\le6}$. Then \eqref{eq:vertex-dual} gives
\begin{align*}
 \left|\frac{F(\xi)}{R_\circ\omega^j}
           -e^{i\delta}\frac{Y(0)}{R_\circ}\right|
 &\le\epsilon(\mathbf y),\\
 \epsilon(\mathbf y)
 &=\frac{2}{R_\circ}\left(\|1\|_W V^\#(1)
                   +[Q^\#U^\#+2N^\#Y^\#]_{>6}\right).
\end{align*}
Indeed, through weight six we apply Cauchy--Schwarz with $1$ to each
coefficient of $V$. At higher weights we apply the same inequality to
the two factors in each product of $QU-2NY$, keeping both $N$ and $Q$ in
full.

\smhead{The angular error}
For the angular error we use $\gamma_k$, which is independent of $j$.
Put $a_s=m_s^++m_s^-$, $b_s=m_s^+-m_s^-$ and $\chi(m)=\sum_s s b_s$. By
\eqref{eq:prevertex-angle},
\begin{align*}
 W_m&=e^{-i\delta}\gamma^m\omega^{-j\chi(m)}
     =\eta^m\prod_{s=1}^{n-1}g_{\nu_s,a_s}(x_s),\\
 \nu_s&=\frac{2(1-\chi(m))}{n}+b_s+2\sum_{k>s} b_k,\qquad
 g_{\nu,a}(x)=\frac{e^{i\nu\arctan x}}{(1+x^2)^{a/2}} .
\end{align*}
Indeed the phase multiplying $\eta^m\prod_s(\cos\varphi_s)^{a_s}$
is $(\chi(m)-1)\delta+\sum_s(b_s+2\sum_{k>s} b_k)\varphi_s$.
Substitution of $n\delta=-2\sum_s\varphi_s$ gives $\nu_s$.
The leading term of each $W_m$ is $\eta^m$, and all remaining terms have
higher weight. This determines unique coefficients $\kappa_m$ such that
\[
 \frac{Y(0)}{R_\circ}
   =\left[\sum_{w(m)\le6}\kappa_m W_m\right]_{\le6}.
\]
In order of increasing weight take
\[
 \kappa_m=[\eta^m]\left(\frac{Y(0)}{R_\circ}
                      -\sum_{w(l)<w(m)}\kappa_l W_l\right).
\]
In particular $\kappa_0=1$.

A first-order equation also gives the angular error. Write $g=g_{\nu,a}$
and $P_p(x)=\sum_{j=0}^p A_j(ix)^j$, where
\[
 A_{-1}=0,\qquad A_0=1,\qquad
 (j+1)A_{j+1}=\nu A_j+(j-1+a)A_{j-1}.
\]
Since $(1+x^2)g'=(i\nu-ax)g$, the residual of $P_p$ is
\[
 (i\nu-ax)P_p-(1+x^2)P_p'
   =\big(i(p+1)A_{p+1}-(p+a)xA_p\big)(ix)^p .
\]
We integrate the equation for $g-P_p$ from $0$ to $x$. Since
$|g(x)/g(u)|\le1$ for $|u|\le|x|$, we obtain for $|x|\le t$
\[
 |g(x)-P_p(x)|\le \mathcal T_p(t)
 :=|A_{p+1}|t^{p+1}+\frac{p+a}{p+2}|A_p|t^{p+2}.
\]
In particular $P_p$ is the Taylor polynomial of $g$.

For fixed $m$ let $E_{s,r}$ bound the error in retaining terms of weight
at most $r$ in $\prod_{k=s}^{n-1}g_{\nu_k,a_k}(x_k)$. Put $E_{n,r}=0$.
Taking $t=D_s y_s$, $p=\lfloor r/\varpi_s\rfloor$ and the coefficients
above for $(\nu_s,a_s)$, set
\[
 E_{s,r}=\mathcal T_p(t)+\sum_{j=0}^p |A_j|t^j E_{s+1,r-j\varpi_s}.
\]
Since $|g_{\nu_k,a_k}|\le1$, the first term bounds the error in the
first factor. Its term of degree $j$ leaves weight $r-j\varpi_s$ for the
remaining factors. Substituting $ix_s=(\eta_s-\bar\eta_s)/2$ in the
retained polynomials gives rational coefficients in the recursion for
$\kappa_m$. The factor $\eta^m$ leaves weight $6-w(m)$ for the product,
and multiplication by $e^{i\delta}$ preserves the error. It follows that
\begin{align*}
 \left|\frac{F(\xi)}{R_\circ\omega^j}
      -\sum_{w(m)\le6}\kappa_m\gamma^m\omega^{-j\chi(m)}\right|&\le e,\\
 e&=\epsilon(\mathbf y)+\sum_{w(m)\le6}
     |\kappa_m|(D\mathbf y)^m E_{1,6-w(m)} .
\end{align*}
We multiply by $\omega^j$, subtract the regular term $m=0$ and group
powers modulo $n$. Indeed,
$n^{-1}\sum_{j=0}^{n-1}\omega^{j(1-\chi(m)-l)}$ equals one if
$1-\chi(m)\equiv l\pmod n$ and zero otherwise. Parseval's identity
therefore gives
\[
 \sum_{l=0}^{n-1}|d_l-\mathcal P_l|^2\le e^2,\qquad
 \mathcal P_l=\sum_{\substack{1\le w(m)\le6\\1-\chi(m)\equiv l\pmod n}}
     \kappa_m\gamma^m .
\]

\smhead{A scalar bound for every Fourier mode}
For any row of \eqref{eq:vertex-fourier} write $w_l$ for
the coefficient of $|d_l|$ and $b$ for the right side.
Using $\|\sum_m p_m\gamma^m\|_{C\mathbf y}=\sum_m|p_m|(C\mathbf y)^m$,
we obtain by Cauchy--Schwarz
\[
 \frac1b\sum_{l=0}^{n-1}w_l|d_l|\le
 G(\mathbf y):=\frac1b\left(|w|e+\sum_{l=0}^{n-1}w_l
                                 \|\mathcal P_l\|_{C\mathbf y}\right).
\]
The resulting polynomial has nonnegative coefficients and degree at most
eleven. Indeed, the radial products have degree at most $6+n-3$, while
$E_{s,r}$ has degree at most $r+2$ and the angular error has degree at
most eight. Here $y_{n-2}=y_{n-1}=1$ throughout. To bound each
homogeneous part we apply Cauchy--Schwarz with the multinomial
coefficients in the $n-3$ free variables. Since
$\sum_{k=1}^{n-3} y_k^2\le1$, we obtain
\begin{equation}\label{eq:vertex-scalar}
 G(\mathbf y)\le\sum_{d=0}^{11}g_d,\qquad
 g_d=\left(\sum_{|\alpha|=d}
       \frac{|[\mathbf y^\alpha]G|^2}{\binom d\alpha}\right)^{1/2}.
\end{equation}
Indeed $\sum_{|\alpha|=d}\binom d\alpha\mathbf y^{2\alpha}=|\mathbf y|^{2d}$.

\begin{numlemma}[Bounds for the homogeneous parts]
For every inequality in \eqref{eq:vertex-fourier} we have
\[
 \sum_{d=0}^{11}g_d\le\frac{9874}{10^4}<\frac{79}{80}.
\]
More precisely, with upward rounding as specified below, the
ceilings of $10^4\sum_{d=0}^{11}g_d$ in cases I and II and then
for $l=2,\ldots,n-2$ are
\[
 \begin{cases}
 (9061,9655,9866,9632),&n=5,\\
 (6765,9544,9600,9874,9232),&n=6,\\
 (6718,9487,9707,9762,9037,7062),&n=7,\\
 (6382,9576,8979,9560,8952,8895,8201),&n=8 .
 \end{cases}
\]
Cases I and II refer to the first and second lines of
\eqref{eq:vertex-fourier}. The index $l$ refers to the third.
\end{numlemma}
\begin{proof}[Proof of the numerical lemma]
For example, when $n=6$, $l=3$, we have $B_3=11/200$ and
\[
 G=\frac{\sqrt{1+2B_3^2}}{B_3}e+\|\mathcal P_1\|_{C\mathbf y}
 +\|\mathcal P_5\|_{C\mathbf y}+\frac{200}{11}\|\mathcal P_3\|_{C\mathbf y}.
\]
The ceilings of $10^5$ times $g_0,g_1,\sum_{d\ge2}g_d$ are
$7294,71688,19751$, respectively. The corresponding sums for
all the other cases are given in the proof of
Lemma~\ref{lem:finite-entries}.

There are $660,773,890,928$ monomials of weight at most six, as we see
by summing the coefficients through degree six in
$\prod_{k=1}^{n-1}(1-t^{\varpi_k})^{-2}$. For $N,Q$ we use
\eqref{eq:vertex-expansion} with $\Re\eta_k=(\eta_k+\bar\eta_k)/2$. Each
polynomial has at most $3^{n-1}$ terms. The same matrix $M_0$ of order
seven determines every monomial coefficient in $Y$.

We round $C_k$ for $k\le n-3$ upwards to a multiple of $2^{-32}$. With
these enlarged values we compute $D_k$ and round all $D_k$ in the same
way. We also round upwards in each norm, including $|w|$ before division
by $b$, and in each $g_d$. For $\sqrt{p/q}$ with integral $p\ge0$ and
$q>0$ the numerator is the least integer $a\ge0$ satisfying
$qa^2\ge2^{64}p$. After taking norms, each quantity rounded upwards
occurs with nonnegative coefficients. In particular, we compute $N,Q,Y$
and the $\kappa_m$ exactly before taking absolute values.
By Lemma~\ref{lem:finite-entries}, adding the integer numerators for
the constant term, the linear terms and the remaining degrees before
taking the ceiling gives the stated entries.
\end{proof}
It follows from \eqref{eq:vertex-scalar} that every left side of
\eqref{eq:vertex-fourier} is at most $79/80$ times the corresponding
right side. This proves
\eqref{eq:vertex-fourier} and hence \eqref{eq:vertex-limits}.
\end{proof}

\section{The quadratic gain along a ray}\label{guide:D}
By \eqref{eq:trial-constant} it suffices to bound a single quartic form.
After homogenization we separate the terms of degree at least three in
the last one or two coordinates. This leaves a quadratic in those
coordinates to which we apply \eqref{eq:block-elimination}.

\pdfbookmark[2]{Lemma D.1. Bounds along rays}{detail-20246}
\begin{lemma}[Bounds along rays]\label{lem:radial-quartic}
For $\mathbf x\ge0$ and $R=\sum x_i\le R_*$ we have
\begin{equation}\label{eq:two-ray-bounds}
 \Phi(\mathbf x)\le-R^2/1000 .
\end{equation}
\end{lemma}
\begin{proof}
For $k=2,3,4$ let $U_k$ be the upper polynomial for $\Phi_k$ in
Lemma~\ref{lem:trial-integrals}, with coefficients given in
\eqref{eq:ray-data}. The comparison holds coefficientwise, so it applies
on the entire positive orthant even though the reductions leading to
$\Phi$ used the individual bounds $B_i$. For $R>0$ put $u=\mathbf x/R$.
Since $U_3,U_4\ge0$ on the positive orthant, we obtain
\[
 -1000\Phi(\mathbf x)/R^2-1\ge P(u),
 \qquad P=-1000\big(s^2U_2+R_*sU_3+R_*^2U_4\big)-s^4 ,
\]
where $s=\sum u_i=1$ homogenizes the polynomial.
For $R=0$ the assertion follows from \eqref{eq:trial-constant}.

Put $k=\min\{n-3,4\}$ and write
$y=(u_2,\ldots,u_k)$, $z=(u_{k+1},\ldots,u_{n-2})^\top$.
Thus $z$ has one entry for $n=5,6,7$ and two for $n=8$. Write
\begin{equation}\label{eq:quartic-tangent}
 \begin{aligned}
 P(u)&=H(y,z)+z^\top A(y)z+2b(y)^\top z+c(y),\\
 M(y)&=\begin{pmatrix} A(y)&b(y)\\ b(y)^\top&c(y)\end{pmatrix},
 \end{aligned}
\end{equation}
where $H$ contains all terms of degree at least three in $z$.
For $n=5,6,7$ put $W=0$. For $n=8$, writing $(a,b_0,c_0)=y$, set
\[
 W=625000\,a(a+2c_0)(a+4c_0)
            (a-2b_0)^2(a+2b_0)(a^2+3ab_0+3b_0^2).
\]
The square accounts for the five negative coefficients of $\det M$ when
$n=8$. Indeed, the product of the last three factors has coefficients
$1,1,-7,-10,12,24$ in increasing powers of $b_0$.

\begin{numlemma}[Positivity of the coefficients]
All coefficients of $H$ in degree four with $z$-degree at least
three are positive. The same holds for all coefficients of the
leading principal minors of $A$ and of $\det M-W$ in their
respective degrees. More precisely, for $n=5,6,7,8$ the integer
parts of the least coefficients are
\[
 \begin{aligned}
 &(583,712,1058,304) &&\text{for }H,\\
 &(435,641,901,181) &&\text{for }A_{11},\\
 &(37850,22904,14699,63822) &&\text{for }\det M-W.
 \end{aligned}
\]
For the octagon $A$ has order two. The integer part of the least
coefficient of $A_{11}A_{22}-A_{12}^2$ is $35527$.
\end{numlemma}
\begin{proof}[Proof of the numerical lemma]
Lemma~\ref{lem:trial-integrals} gives these minima by clearing
denominators before forming the minors. For the octagon we
subtract $W$ from $\det M$ before comparing coefficients.
\end{proof}
It follows that $H\ge0$ for $y,z\ge0$. Each leading principal
minor of $A$ is homogeneous in $y$, and all
coefficients of its degree are strictly positive. For $y\ne0$ the
leading minors of $A(y)$ are therefore positive, and $\det M(y)>0$ since
$W(y)\ge0$. Completing the square gives
\[
 P(u)\ge(z+A^{-1}b)^\top A(z+A^{-1}b)+\frac{\det M}{\det A}>0 .
\]
If $y=0$, only $H$ remains. This proves \eqref{eq:two-ray-bounds}.
\end{proof}

\section{Finite comparisons}\label{guide:E}
The scalar inequalities in Part~II follow from polynomial and rational
bounds. For the small polygons we also need the mixed products of
Section~\ref{sec:moments}.

\begin{numlemma}[Number of comparisons]
For each $n=5,6,7,8$ there are six signs to check in
\eqref{eq:corner-signs} (p.~\pageref{eq:corner-signs}), one Schur
inequality in \eqref{eq:schur-form} (p.~\pageref{guide:cuts}) and
$n-1$ vertex estimates in \eqref{eq:vertex-scalar}
(p.~\pageref{eq:vertex-scalar}). The six common blocks $A_\pm$
on p.~\pageref{eq:reflection-schur} give
$3(1+\lfloor n/2\rfloor)$ matrices $\Sigma_m$ in
\eqref{eq:reflection-schur}, counting conjugate sectors only once.
The number of coefficients in \eqref{eq:ray-data}
(p.~\pageref{eq:ray-data}) for a given polygon is
\[
 \sum_{k=2}^4\binom{n+k-4}{k}
 =\binom{n+1}4-n+2.
\]
The matrix $M$ in \eqref{eq:quartic-tangent}
(p.~\pageref{guide:D}) has order two for $5\le n\le7$ and
order three for $n=8$.
\end{numlemma}
\begin{proof}
Each of the two regular modes requires three polynomial signs.
For each polygon we compare two quadratic forms once.
Besides the first two vertex bounds we need one for each of
the $n-3$ free modes.
Each of the two shifted systems and the potential system splits
into two reflection blocks. Eliminating them leaves three matrices
for each $m=0,\ldots,\lfloor n/2\rfloor$, hence $9,12,12,15$ matrices,
respectively. Counting the monomials of degrees two through four in
$n-3$ variables gives $12,31,65,120$ coefficients, respectively.
Finally $M$ is obtained by adjoining one row and one column to the
quadratic block, whose order is $\max\{1,n-6\}$.
\end{proof}

The last comparison involves two distinct calculations. Once the rounded
coefficients in \eqref{eq:ray-data} are known, clearing denominators
reduces the signs of the minors in Appendix~\ref{guide:D} to integer
inequalities. To derive the coefficients themselves, we start from
\eqref{eq:rational-eigenvalues} and \eqref{eq:master-moment}, solve the
systems of Lemma~\ref{lem:trial-systems} and apply the bounds of
Lemma~\ref{lem:trial-integrals}.
\pdfbookmark[2]{Lemma E.1. Scalar and vertex bounds}{detail-20419}
\begin{lemma}[Scalar and vertex bounds]\label{lem:finite-entries}
For the two polynomial profiles in
\eqref{eq:disk-polynomial-enclosures}, the ratios for
$T_9,P_9$ and the five entries for $S_1$ in the proof of
Lemma~\ref{lem:uniform-radial} satisfy the stated strict bounds.
The moment recursions in Appendix~\ref{guide:C} give the integer entries
in the numerical lemma following \eqref{eq:vertex-scalar}.
\end{lemma}

\begin{proof}
\smallskip\noindent\emph{Elementary arithmetic for the radial and vertex comparisons.}
For the integrals of polynomials we use their coefficients in ascending
order of degree, with a common positive denominator and integer
numerators. Products correspond to convolution, and integration over
$[0,1]$ divides each coefficient by one plus its degree. This suffices
for the integrals in Section~\ref{sec:phase-estimates} and the
polynomial calculations in Appendix~\ref{guide:C}. For the rational
bounds in Section~\ref{sec:mass-proofs} we apply
\eqref{eq:short-radial-product} to the profile coefficients in ascending
powers of $r$. In \eqref{eq:frequency-budget} the weights in
\eqref{eq:one-window} are the same for all $n\ge9$.
In Appendix~\ref{guide:C} we can obtain the moment matrix directly.
Applying $\mathcal L$ to $r^j$ and integrating gives
\[
 (M_0)_{ij}=\sum_{l=0}^{n-1}\frac1{i+j+l+1}
    +\frac{j-2}{i+j+n}
    -\begin{cases}j/(i+j),&j>0,\\0,&j=0,\end{cases}
 \quad 0\le i,j\le6 .
\]
In particular the integer parts of $10^{26}\det M_0$ for $n=5,6,7,8$ are
respectively
\[
 19124228,\quad35017892,\quad54921013,\quad78105095.
\]
At weight zero the coefficient column of $Y$ is
$M_0^{-1}(\sum_{l=0}^{n-1}1/(i+l+1))_{i=0}^6$. Hence the integer
parts of $10^7R_\circ$ are
\[
 11744526,\quad11129110,\quad10794391,\quad10590760 .
\]
By construction, all seven moments of the residual vanish at each
monomial of weight at most six. To verify \eqref{eq:vertex-expansion} we
compute $(u,v)$ and compare the resulting polynomials with
$rN,(1-r)Q+rN$, respectively. For the phase factors we compare
$\sum_{j=0}^7 A_j z^j$ with the first eight terms of
$(1+z)^{(\nu-a)/2}(1-z)^{(-\nu-a)/2}$. For the bounds following
\eqref{eq:vertex-scalar}, we first form $G$ as in Appendix~\ref{guide:C},
rounding every square root up to and including $|w|$ upwards to a
multiple of $2^{-32}$. We collect equal powers of $\mathbf y$ before
squaring their coefficients. For $G=\sum c_\alpha\mathbf y^\alpha$ put
\[
 a_d=\min\left\{m\in\mathbb Z_{\ge0}:
 d!\,m^2\ge 2^{64}\sum_{|\alpha|=d}c_\alpha^2\prod_i\alpha_i!\right\}.
\]

\begin{numlemma}[Sum of the rounded norms]
For every case of \eqref{eq:vertex-scalar} we have
\[
 \sum_{d=0}^{11}g_d\le 2^{-32}\sum_{d=0}^{11}a_d
 \le\frac{4240494521}{2^{32}}<\frac{79}{80}.
\]
Equality in the second inequality holds precisely for $n=6$ and $l=3$.
\end{numlemma}
\begin{proof}[Proof of the numerical lemma]
The first bound follows from the factorial weights defining $g_d$.
For each degree we clear denominators in the inequality defining
$a_d$. If $a_d>0$, we check also that $a_d-1$ fails the inequality.
The following integers give the constant, linear and higher degree
contributions separately. We use $\sigma$ to distinguish cases
$\mathrm I,\mathrm{II}$ and the values of $l$ in Appendix~\ref{guide:C}.
{\small\setlength{\arraycolsep}{2pt}
\[
\begin{array}{cc|rrr@{\qquad}cc|rrr}
 n&\sigma&a_0&a_1&\sum_{d=2}^{11}a_d&n&\sigma&a_0&a_1&\sum_{d=2}^{11}a_d\\\hline
 5&{\rm I}&1788197094&787158191&1316179046&7&2&127008267&3565766474&476332892\\
 5&{\rm II}&495989212&2993919899&656578603&7&3&219201452&3192292871&781159215\\
 5&2&318418063&3338055257&580854950&7&4&69183470&2980699640&831461725\\
 5&3&559678216&2791100467&786054676&7&5&91731801&2157576732&783406836\\
 6&{\rm I}&559006069&1408419145&937941565&8&{\rm I}&133890203&1911150354&695580944\\
 6&{\rm II}&277772077&3121386308&699678212&8&{\rm II}&146932904&3141303613&824462165\\
 6&2&173925910&3433790598&515044978&8&2&91681234&3325624454&439005747\\
 6&3&313252898&3078955048&848286575&8&3&163480193&3169590755&772602567\\
 6&4&66077775&3121531645&777435484&8&4&73593350&2911687233&859325192\\
 7&{\rm I}&245483114&1860928164&778707528&8&5&113025266&2633006631&1074070078\\
 7&{\rm II}&190981726&3129520257&754105086&8&6&124610345&2306234853&1091212261\\
\end{array}
\]
}
For example, when $n=6$ and $l=3$, the integers $a_2,\ldots,a_{11}$
are
\[
\begin{gathered}
591236895,\quad 86560652,\quad 36794958,\quad 25323950,\quad 34392514,\\
58003865,\quad15971498,\quad2243,\quad0,\quad0 .
\end{gathered}
\]
The last ten integers sum to $848286575$. Thus
\[
 \sum_{d=0}^{11}a_d=313252898+3078955048+848286575=4240494521.
\]
Adding the three contributions in every other case gives a smaller
integer. Multiplication by $10^4/2^{32}$ followed by rounding upwards
gives the integers in Appendix~\ref{guide:C}.
\end{proof}

\smallskip\noindent\emph{Bounds for elementary functions.}
To bound $\pi$ we use
\[
 \frac{\pi}{4}=4\arctan(1/5)-\arctan(1/239).
\]
Indeed the right side lies in $(0,\pi/2)$ and has tangent one by the
addition formula. The partial sums of the alternating series with terms
$(-1)^jx^{2j+1}/(2j+1)$ through $j=9,10$ give
$3.14159265358979<\pi<3.14159265358980$. For the exponentials and
logarithms in Sections~\ref{sec:mass-proofs}--\ref{sec:interactions} and
Appendix~\ref{guide:B} we proceed as follows. For $x\ge0$ let
$m=\max(1,\lceil x\rceil)$, and for $1\le y\le2$ let $v=(y-1)/(y+1)$.
Then
\begin{align*}
 \left(\sum_{j=0}^{49}\frac{(-x/m)^j}{j!}\right)^m
 &\le e^{-x}\le
 \left(\sum_{j=0}^{50}\frac{(-x/m)^j}{j!}\right)^m,\\
 0\le\log y-2\sum_{j=0}^{49}\frac{v^{2j+1}}{2j+1}
 &\le\frac{2v^{101}}{101(1-v^2)}.
\end{align*}
The first bounds follow by alternation. For the second, integrate
the geometric series for $2/(1-v^2)$ from zero to $v\le1/3$.
Use reciprocals for $e^x$ and $\log(2^ky)=k\log2+\log y$
for the remaining logarithms. We compare rational powers of
positive numbers by raising both sides to a common power or
by $x^b=\exp(b\log x)$. On $[0,2]$ the Taylor sums for
$\sin x$ through degrees $23$ and $25$ give lower and upper
bounds, respectively. For $x\ge0$ enclose $\sqrt x$ between
$2^{-160}j$ and $2^{-160}(j+1)$ with $j^2\le2^{320}x<(j+1)^2$.
In these pointwise comparisons the endpoints for the exponential
and logarithm may also be rounded outwards to multiples of
$2^{-160}$, including before taking the $m$th power.
On intervals we use the interpolation and remainder estimates
in the respective sections.

For the radial ratios it is convenient to integrate in $z=1-r^2$. Denote
by $\alpha_i$ the coefficient of $z^i$ in $\widetilde g_m^\pm$, keeping
the same sign throughout each functional. The integral of the square of
$r^m z\widetilde g_m^\pm(z)/2$ gives
\[
 \frac{D_j^{(m),\pm}}{j^2}=
 \frac{1}{4j^2}\sum_{i,l=0}^4
 \alpha_i\alpha_l\frac{(i+l+2)!}
 {\prod_{k=1}^{i+l+3}(j+m+k)} .
\]
Here $D_j^{(0),\pm}=D_j^\pm$. Integration by parts applied to
$(1-z)^{j+m}z^{i+l+2}$ gives the fraction above. The linear combinations
defining the radial ratios now involve only rational numbers.

\begin{numlemma}[Radial coefficient ratios]
For the two differences of moments we have
\[
 \left\lfloor10^5\frac{T_9(D^{(1),-})}{T_9(D^+)}\right\rfloor=92392,
 \qquad
 \left\lfloor10^5\frac{P_9(D^{(1),-})}{P_9(D^+)}\right\rfloor=88125 .
\]
At the initial frequencies we have
\[
 \left\lfloor10^5\,
 \frac{L_j(D^-)-L_{2n-j}(D^-)-(n-j)T_n(D^-)}{L_j(D^+)}\right\rfloor
 =\begin{cases}
 99856 &(j,n)=(1,9),\\
 98652 &(j,n)=(2,9),\\
 71924 &(j,n)=(3,6).
 \end{cases}
\]
For $n=9$ the other two integer parts are
\[
 \left\lfloor10^5\left(1-
 \frac{L_j(D^+)-L_j(D^{(1),-})}
 {L_j(D^-)-L_{18-j}(D^-)-(9-j)T_9(D^-)}
 \right)\right\rfloor
 =\begin{cases}
 60146 &j=1,\\
 71852 &j=2.
 \end{cases}
\]
\end{numlemma}
\begin{proof}[Proof of the numerical lemma]
Substitute the profile coefficients in the preceding moment formula
and form the indicated linear combinations before taking the ratios.
If the scaled ratio is $p/q$ with $q>0$, the integer $m$ displayed
in each case satisfies $mq\le p<(m+1)q$.
These comparisons use only integer products and differences.
\end{proof}

For \eqref{eq:poisson-endpoint} we evaluate $\mathfrak N$ at
$3/8,13/16,1$.
The two Bernstein expansions following \eqref{eq:poisson-window} then
give the bounds on the full intervals.
\end{proof}

\pdfbookmark[2]{Lemma E.2. The Gram and Schur inequalities}{detail-20479}
\phantomsection\label{guide:integer-schur}
\begin{lemma}[The Gram and Schur inequalities]\label{lem:integer-schur}
For $j>2n$ both $Y_{2,j},Y_{3,j}$ and the determinant in
\eqref{eq:tail-arrow} are positive. For $n+1<j\le2n$ the matrix
$B_j$ in \eqref{eq:gram-backward} is negative definite on
$\{z_1=0\}$ and $v^\top B_jv>0$.
The coefficients in \eqref{eq:short-coefficients} satisfy
$2d>c_n>0$ and $c_{\pi\pi}>0$ for $\pi\ne(j)$.
The comparison \eqref{eq:schur-form} holds for $5\le n\le8$.
\end{lemma}

\begin{proof}
To evaluate the weights in \eqref{eq:schur-weights} we use
\eqref{eq:regular-thresholds}, \eqref{eq:plus-mass-list} and the
identity $\mathcal I_j(r^i)=1/(2j+2+i)$.

\smhead{All $j>2n$}
Write $j=j_0+x$, $j_0=2n+1$. Once we square the off-diagonal entries in
\eqref{eq:tail-arrow}, the only term that is not rational in $j$ is
$R^j$. The binomial theorem gives
\[
 R^j\le\frac{R^{j_0}}{F(x)},\qquad
 F(x)=\sum_{k=0}^5\binom{x}{k}(R^{-1}-1)^k,\qquad x=0,1,\ldots .
\]
Since $0<R<1$, every term in the expansion of $R^{-x}$ is nonnegative
for integral $x\ge0$ and $F(x)\ge1$. The term containing $R^j$ occurs
with a minus sign in $Y_{3,j}$, so substitution of the upper bound gives
a lower bound $\widetilde Y_{3,j}$. Put
\begin{align*}
 d_1&=\prod_{i=2}^{26}(2j+i)\prod_{i=2}^{13}(2j+i),&
 d_2&=j^6\prod_{i=1}^6(2j+i),&
 d_3&=F(x)\prod_{i=2}^8(2j+i),\\
 A&=d_1 U_j,& B&=d_2Y_{2,j},& C&=d_3\widetilde Y_{3,j}.
\end{align*}
To see that these expressions are polynomials in $x$, consider for
example $g_0^+-g_1^-=\sum u_i r^i$. The term involving $Z_{j0}^+$ is
obtained from
\[
 d_1 Z_{j0}^+=2\sum_{i,k=0}^{11}
 \frac{u_i u_k d_1}{(2j+2+i)(2j+2+k)(2j+4+i+k)} .
\]
The last factor in the denominator is distinct from the first
two, which coincide only when $i=k$. The factor $j^6$ in $d_2$
comes from $\delta_j$ in \eqref{eq:reciprocal-weights}.
The degrees of $A,B,C$ are at most $37,13,12$, respectively.
Indeed, for $P$ divisible by $(1-r)^2$ we have
$\mathcal I_j(P)=O(j^{-3})$. This applies to the products in
$U_j$ and to $\zeta^2$ in $V_j,L_j$. Also $Z_{j0}^+=O(j^{-3})$
by the displayed sum and $\mathcal I_j((\zeta')^2)=O(j^{-1})$.
Thus $U_j=O(1)$, $Y_{2,j}=O(j)$ and $\widetilde Y_{3,j}=O(1)$.

For polynomials $P,Q$ write $P\prec Q$ if all coefficients of $Q-P$
through the stated degree are positive. Multiplication gives $0\prec A$,
$0\prec B$ and $0\prec C$ through degrees $37,13,12$, respectively.
Through degree $62$ we obtain
\begin{equation}\label{eq:tail-coefficients}
 9t_2^2(j+1)d_1d_2 C+4t_3^2d_1d_3 B
       \prec \tfrac{99}{100}ABC .
\end{equation}
We give the coefficient calculation. Multiplication of a list $(p_i)$ by
$2j+k$ replaces $p_i$ by $(2j_0+k)p_i+2p_{i-1}$, where missing entries
are zero. We cancel the denominator of each moment before forming the
list. For instance, the constant term in $\mathcal I_{j-1}(\zeta^2)$
contributes $\zeta(0)^2 j^5\prod_{i=1}^6(2j+i)/2$ after multiplication
by $d_2$. The summands of $F$ are obtained from $1$ by successive
multiplication by $(x+1-k)(R^{-1}-1)/k$. Products of the resulting lists
are convolutions.
If $E_i$ and $G_i$ denote the coefficients of the left side
and of $ABC$, respectively, the integer parts of
$10^4\min_{0\le i\le62}(1-E_i/G_i)$ are
\[
 134,\quad417,\quad416,\quad113\qquad(n=5,6,7,8).
\]
In particular $U_j,Y_{2,j},\widetilde Y_{3,j}>0$. On dividing
\eqref{eq:tail-coefficients} by $d_1d_2d_3$ we see that the determinant
with $\widetilde Y_{3,j}$ is at least
$U_jY_{2,j}\widetilde Y_{3,j}/100$. Increasing the last diagonal entry
preserves positive definiteness.

\smhead{The second period}
\begin{numlemma}[Signs in the backward recurrence]
For $n+2\le j\le2n$, the restriction of $-B_j$ to $\{z_1=0\}$
is strictly diagonally dominant. More precisely,
\[
 \min\big\{-(B_j)_{22}-|(B_j)_{23}|,\,
           -(B_j)_{33}-|(B_j)_{23}|,\,v^\top B_jv\big\}
 \ge 3\cdot10^{-8}.
\]
\end{numlemma}
\begin{proof}[Proof of the numerical lemma]
We start with $P_{2n}$ in
\eqref{eq:gram-tail-form}. Write $P_j=\Pi/l$, $W_j=\Omega/m$ with
integral numerators and positive common denominators. With $a=nv$, put
\[
 C=lj^2\Omega+m\big(j^2\Pi-(jT_j)\Pi(jT_j)\big).
\]
Since $jT_j$ has integral entries, \eqref{eq:gram-backward} gives
\[
 B_j=\frac{C}{lmj^2},\qquad
 P_{j-1}=\frac{(a^\top Ca)(mj^2\Pi-C)+(Ca)(Ca)^\top}
 {lmj^2(a^\top Ca)}.
\]
To bound the minimum in the lemma, we take the least of
\[
 -n^2(C_{22}+|C_{23}|),\qquad -n^2(C_{33}+|C_{23}|),\qquad a^\top Ca.
\]
We multiply this integer by $10^8$ and divide by the common
denominator $lmj^2n^2$, taking the integer part.
Only this last operation involves rounding. We cancel common
factors and retain the exact entries in the recurrence.
In descending order $j=2n,\ldots,n+2$, the integer parts of
$10^8$ times the minimum in the lemma are
\[
 \begin{aligned}
 n=5&\qquad(273,494,828,1539),\\
 n=6&\qquad(76,129,197,330,572),\\
 n=7&\qquad(26,40,56,89,146,241),\\
 n=8&\qquad(6,3,9,23,41,68,110).
 \end{aligned}
\]
For example, when $n=8$ and $j=15$,
\[
 F=\lfloor10^{10}B_j\rfloor=
 \begin{pmatrix}
 -13921&-220&20109\\
 -220&-1614&621\\
 20109&621&-27770
 \end{pmatrix},\qquad a=(10,6,8)^\top .
\]
Here and below we take floors entrywise. All entries of $a$ are
positive, so $23172=a^\top Fa\le10^{10}a^\top B_j a
<23172+24^2$.
Division by $100\cdot8^2$ puts $10^8v^\top B_{15}v$ between
$3$ and $4$. Both scaled diagonal differences exceed $4$.
This gives the least integer in all four lists.
\end{proof}

\smhead{The last quadratic form}
Let $M$ denote the difference of the two matrices in
\eqref{eq:schur-form}. We obtain its entries by starting with the
diagonal
\[
 c_i-c_n-(d+|b_*|L_1)(n-i)-\frac{\Delta\mu_i}{L_*-L_*^2/2}.
\]
For $j=1,\ldots,n+1$ we start with $A_{(j)}=\mathbf 1$ and all other
columns for $j$ equal to zero. For each $1\le l<j$ and each partition
$\pi$ of $l$, we add $T_l A_\pi$ to the column indexed by the sorted
list $\pi\sqcup\{j-l\}$. There are at most $30$ columns, with the
largest number occurring at $j=9$. We then compute $c_{\pi\kappa}$ from
\eqref{eq:short-coefficients} and subtract $b_*$ in the two positions
specified after \eqref{eq:degree-tangent}.
For each unordered pair of distinct partitions of $j$ with
$c'_{\pi\kappa}\ne0$ we order the combined parts as in
\eqref{eq:factor-order}, say $i,l,s_1,\ldots,s_k$. We subtract
$|c'_{\pi\kappa}|r_{s_1}\cdots r_{s_k}$ from both $M_{il}$ and $M_{li}$,
counting this subtraction twice in $M_{ii}$ when $i=l$.

\begin{numlemma}[A positive lower bound for the Schur form]
For $5\le n\le8$ we have $X^\top MX\ge 3\cdot10^{-7}|X|^2$.
The scalar bounds, in increasing order of $n$, are
\[
 \begin{aligned}
 \big(\lfloor10^6 c_n\rfloor\big)_{n=5}^8&=(137,63,31,16),\\
 \big(\lfloor10^7(2d-c_n)\rfloor\big)_{n=5}^8&=(631,177,50,12),\\
 \left(\left\lfloor 10^6\!
 \min_{\substack{1\le j\le n+1\\\pi\in\mathcal P_j,\ \pi\ne(j)}}
 c_{\pi\pi}\right\rfloor\right)_{n=5}^8&=(227,282,41,43),\\
 \big(\lfloor10^7\Delta\rfloor\big)_{n=5}^8&=(286,67,21,7).
 \end{aligned}
\]
\end{numlemma}
\begin{proof}[Proof of the numerical lemma]
Integer division in the partition recurrence gives the four
identities. For $n=5,6,7,8$, respectively, choose $w^\top$ to be
\[
 (1,5,19,52),\quad (1,1,3,6,32),\quad
 (1,1,4,7,12,60),\quad (1,2,13,25,34,61,197).
\]
Taking integer parts entrywise gives the following upper triangles of
the symmetric matrices $\mathsf Z_n=\lfloor10^7 M\rfloor$.
{\footnotesize\setlength{\arraycolsep}{1.7pt}
\[
\mathsf Z_5=\left(\begin{array}{rrrr}
634055&-3354&-313&-8746\\
&81920&-10874&-3616\\
&&3718&-295\\
&&&642
\end{array}\right),\quad
\mathsf Z_6=\left(\begin{array}{rrrrr}
498089&-1116&-2&-44&-2962\\
&75704&-531&-3716&-1317\\
&&5236&-1384&-133\\
&&&1761&-35\\
&&&&164
\end{array}\right).
\]
\[
\mathsf Z_7=\left(\begin{array}{rrrrrr}
396583&-447&-1&-1&-9&-1189\\
&68434&-195&-114&-1510&-640\\
&&4817&-1434&-643&-1\\
&&&1457&-181&-23\\
&&&&510&-6\\
&&&&&38
\end{array}\right),\quad
\mathsf Z_8=\left(\begin{array}{rrrrrrr}
320748&-205&-1&-1&-1&-3&-539\\
&62238&-80&-49&-6&-726&-335\\
&&7437&-1481&-679&-557&-1\\
&&&1295&-342&-14&-1\\
&&&&630&-43&-6\\
&&&&&182&-2\\
&&&&&&11
\end{array}\right).
\]
}
Multiplication gives $\mathsf Z_n w>3w$ componentwise. For instance, the
last row of $\mathsf Z_8$ gives $594>3\cdot197$. Since $M_{il}\le0$ for
$i\ne l$ and $10^7Mw\ge \mathsf Z_n w$, it follows for every
$X\in\mathbb R^{n-1}$ that
\[
 X^\top MX=\sum_i\frac{(Mw)_i}{w_i}X_i^2
 +\sum_{i<l}(-M_{il})w_iw_l
       \left(\frac{X_i}{w_i}-\frac{X_l}{w_l}\right)^2
 \ge 3\cdot10^{-7}|X|^2.
\]
\end{proof}
This proves \eqref{eq:schur-form} and the lemma.
\end{proof}

\pdfbookmark[2]{Lemma E.3. The trial systems}{detail-20625}
\begin{lemma}[The trial systems]\label{lem:trial-systems}
Put $g_d=n(d!)^2/(2(2d+2)!)$. In the independent
coordinates of Section~\ref{sec:moments}, $M\ge g_N I$. On the space of
variations in each sector the compression of $E-s_\ell M$ has
no eigenvalue in $(-5g_N,5g_N)$. The matrix in
\eqref{eq:potential} is bounded below by
$g_{N+1}I/(N+3)$.
\end{lemma}

\begin{proof}
Write $\binom IK=\prod_{i=1}^3\binom{I_i}{K_i}$ for triples,
with a zero factor if $K_i>I_i$. Vandermonde's identity in
\eqref{eq:triangle-moments} gives
\[
 (G_d)_{IJ}/g_d
 =\sum_{|K|\le d}\binom IK\binom JK
 =\delta_{IJ}+\sum_{|K|<d}\binom IK\binom JK .
\]
The last sum is a Gram matrix. Since the full array contains all
independent entries, it follows that $M=C^*G_N C\ge g_N I$.

For the shifted forms we use the subspaces in the proof of
\eqref{eq:raised-frequency} and in the gap estimate that follows it. On
the positive subspaces the forms are bounded below by $5M$ since
$14-s_1>5$ and $26-s_2>5$. On the central hat the form for $s_2$ is
bounded above by $-6M$. The min--max principle and $M\ge g_N I$ now give
the gap in coefficient space. Testing on the hat multiplied by
$1,z,\bar z$, respectively, shows that the moment rows are onto. The
bordered systems are therefore invertible as well.

For the potential put $d=N+2$. We join the central coefficient, which is
zero, to $(i,j)$ by a path of length $i+j\le d$, taking all steps in the
first index before those in the second. The difference at each step is a
coefficient of the derivative along $1$ or $\omega$ divided by $d$. No
coefficient of either derivative occurs twice along the path. Cauchy's
inequality gives
\[
 |b_{ij}|^2\le\frac{i+j}{d^2}
 \big(\|D_x b\|_2^2+\|\Re(\omega)D_xb+\Im(\omega)D_yb\|_2^2\big)
 \le\frac2d\big(\|D_x b\|_2^2+\|D_y b\|_2^2\big).
\]
The norms here are Euclidean norms on the full derivative arrays.
Summing over the $d(d+1)/2$ free entries and using $G_{d-1}\ge g_{d-1}I$
proves the last assertion.
\end{proof}

\smallskip\noindent\emph{One elimination for the trials and the projections.}
The system matrices are determined by $n$, the degree and shifts in
Section~\ref{sec:octlocal} and the moments \eqref{eq:triangle-moments}.
The independent trial entries are $u_{ij}$ with $i>0$, $j\ge0$, $i+j<N$,
together with $u_{00}$ in sector zero. Thus before bordering there are
$N(N-1)/2$ entries and one more in sector zero. The potential has
$(N+2)(N+3)/2$ entries. For each $0\le m\le\lfloor n/2\rfloor$ we form
the two shifted matrices, adjoining the moment rows of
Section~\ref{sec:moments} when required, and one potential matrix.
Conjugation gives all remaining sectors.

Let $H$ be any of these matrices. Given a block $B$ of load columns and
a square matrix $D$ of order equal to the number of loads, we have by
elimination
\begin{equation}\label{eq:moment-equations}
 \begin{pmatrix}
 H&B\\ -I&0\\ B^*&D
 \end{pmatrix}
 \quad\longmapsto\quad
 \begin{pmatrix}
 H^{-1}B\\ D-B^*H^{-1}B
 \end{pmatrix}.
\end{equation}
For Hermitian $H,D$ the last block represents the reduced form in
\eqref{eq:elimination}, since fixing the second coordinate $v$ gives
$-H^{-1}Bv$ as the stationary first coordinate. If we need only the
solutions, the last row of blocks may be omitted.

\smhead{Reflection in a triangle}
We can reduce the inversions in \eqref{eq:moment-equations} to real
blocks over a field of degree at most three, even when the assembled
inverse has complex entries. The reason is that only the columns on the
radii and the moment row depend on the sector.

Put $x=\omega+\bar\omega$ and $K=\mathbb Q(x)$. For $n=5,6,7,8$
the minimal polynomials of $x$ are, respectively,
\[
 X^2+X-1,\qquad X-1,\qquad X^3+X^2-2X-1,\qquad X^2-2 .
\]
On the full triangle array let $A$ and $B$ denote differentiation
in $a$ and $b$, respectively. By \eqref{eq:finite-mode-matrices},
\[
 E_d=\frac{4(A^\top G_{d-1}A+B^\top G_{d-1}B)
          -2x(A^\top G_{d-1}B+B^\top G_{d-1}A)}{4-x^2}.
\]
Both $E_d$ and $G_d$ commute with the interchange of $i$ and $j$. We
apply this symmetry to $E_d-s_\ell G_d$ for $d=N$ and to $E_d$ for
$d=N+2$.

Consider first the entries $i,j>0$, with $i+j<d$ for the trials and
$i+j\le d$ for the potentials. Let $P_+,P_-$ have columns
$e_{ij}\pm e_{ji}$ for $i>j$ in these coordinates, and include $e_{ii}$
in $P_+$. The restrictions $A_\pm$ of the form to the two bases are
positive definite. Indeed, a trial vanishing on the radii extends by
rotation to sector two, where disk comparison gives a Rayleigh quotient
of at least $j_{2,1}^2>26$. For a potential the only constant vanishing
on the radii is zero.

Set $y=\omega^m$, $\chi_\pm=(1\pm y)/2$. Each free column on
the radii has the decomposition
\[
 e_{i0}+y e_{0i}=\chi_+(e_{i0}+e_{0i})+\chi_-(e_{i0}-e_{0i}).
\]
The coefficient $(i+yj)/N$ of the moment $z$ or $\bar z$ admits the same
decomposition. The central entry and the constant moment occur only for
$y=1$. Hence in the new bases the system matrix is
\[
 \begin{pmatrix}
 A_+&0&\chi_+B_+\\
 0&A_-&\chi_-B_-\\
 \bar\chi_+B_+^\top&\bar\chi_-B_-^\top&
                      \sum_\pm|\chi_\pm|^2D_\pm
 \end{pmatrix}.
\]
To obtain $B_\pm,D_\pm$ we take $e_{i0}\pm e_{0i}$ for each free radius
column. For the border corresponding to $z$ or $\bar z$ we use the array
$(i\pm j)/N$ in the mass pairing and set the corner entry to zero. The
central entry and the constant moment, when present, belong to the plus
block alone. Opposite reflection parities make the cross terms vanish. A
block with $\chi_\pm=0$ contributes nothing to the remaining equations.
Eliminating the first two blocks gives
\begin{equation}\label{eq:reflection-schur}
 \Sigma_m=\sum_\pm\frac{2\pm c_m}4
       (D_\pm-B_\pm^\top A_\pm^{-1}B_\pm),\qquad
 c_0=2,\quad c_1=x,\quad c_{m+1}=xc_m-c_{m-1},
\end{equation}
since $c_m=y+\bar y$. By Lemma~\ref{lem:trial-systems} this matrix is
invertible. To return to the original coordinates, put
$V=\sum_\pm\chi_\pm P_\pm A_\pm^{-1}B_\pm$. Then
\[
 H^{-1}=
 \begin{pmatrix}\sum_\pm P_\pm A_\pm^{-1}P_\pm^\top&0\\0&0\end{pmatrix}
 +\binom{-V}{I}\Sigma_m^{-1}\binom{-V}{I}^{\!*}.
\]
The orders of $(A_+,A_-)$ are $(4,2)$ and $(12,9)$, respectively,
independent of $m$. The remaining matrices $\Sigma_m$ have orders at
most $6$ and $7$. Thus for all four polygons there are $24$ common
blocks and $48$ matrices of the form \eqref{eq:reflection-schur}. To
invert a matrix over $K$ we expand each entry of its inverse in the
basis $1,x,\ldots,x^{[K:\mathbb Q]-1}$. Equating coefficients in the
product with the given matrix reduces the calculation to a rational
system. Multiplication modulo the corresponding minimal polynomial
verifies each inverse.

\pdfbookmark[2]{Lemma E.4. Trial functions and rays}{detail-20701}
\phantomsection\label{guide:trial-test}
\begin{lemma}[Trial functions and rays]\label{lem:trial-integrals}
The two bounds in the proof of Lemma~\ref{lem:pent-bounds},
$\kappa_N>47/100$, \eqref{eq:small-center-bounds},
\eqref{eq:common-shift} and \eqref{eq:outer-quantities} hold.
For $k=2,3,4$ the coefficients of $10^4\Phi_k$ are bounded
above by the corresponding integers in \eqref{eq:ray-data}.
The coefficients of $H$, the leading minors of $A$ and
$\det M-W$ in Appendix~\ref{guide:D} have the stated minima
after taking integer parts.
\end{lemma}

\begin{proof}
The two trial equations have degree $N=5$ and rational shifts as in
\eqref{eq:rational-eigenvalues}. The potentials have degree $N+2=7$. In
evaluating the mixed moments for the trial plane and the residual we
specify the order of the cancellations, since it affects the interval
bounds.

\smhead{The two coordinates of a field}
Put $x=\omega+\bar\omega$. For $z=a+b\omega$ we retain both coordinates
$Z_\pm=Z_1\pm iZ_2$ of a field, even when its entries are complex. Then
\begin{equation}\label{eq:field-coordinates}
 d_\pm u=u_x\pm iu_y=u_a\pm\frac{x u_a-2u_b}{\omega-\bar\omega},
 \qquad 2 Z\cdot V=Z_+V_-+Z_-V_+ .
\end{equation}
The Hermitian product is half the sum of the Hermitian products in the
two coordinates. In these coordinates the matrices of $W$ and
$I+S_\sigma$ are
\[
 \begin{pmatrix}C&D\\\bar D&\bar C\end{pmatrix},\qquad
 \begin{pmatrix}1&\sigma\\\bar\sigma&1\end{pmatrix},
 \qquad
 C=1+\sum_{k=2}^{n-2}\frac{\omega^k-\bar\omega}{\omega-\bar\omega}X_k,
 \quad D=1+\sum_{k=2}^{n-2}X_k-C .
\]
Indeed the map $Wz=Cz+D\bar z$ is determined by the images of
$1,\omega$. For the bilinear pairing in \eqref{eq:field-coordinates}
transposition interchanges the diagonal entries and leaves the
off-diagonal entries fixed. In particular
\[
 \operatorname{adj}(W)=
 \begin{pmatrix}\bar C&-D\\-\bar D&C\end{pmatrix},\qquad
 \operatorname{adj}(W)^\top=
 \begin{pmatrix}C&-D\\-\bar D&\bar C\end{pmatrix}.
\]
In \eqref{eq:potential} we multiply each rotated gradient in the
complexified potential basis by $i$. This gives the coordinates
$(d_+\psi,-d_-\psi)$ without changing the span. In each coordinate we
adjoin $d_+v_0,d_-v_0$ to the Bernstein basis of degree $N+1$. With the
factor $n$ on the first triangle, the resulting Gram matrix is
\[
 G'=\begin{pmatrix}G_{N+1}&V^*\\ V&J\end{pmatrix},\qquad
 V_{\pm,I}=n\int_{\triangle_0}\overline{d_\pm v_0}\,B_I^{N+1}\,dA_n,\qquad
 J=\begin{pmatrix}1&o\\ \bar o&1\end{pmatrix},
\]
where $o=n\int_{\triangle_0}(d_-v_0)^2\,dA_n$. Energy normalization
gives the diagonal entries of $J$. We compute these moments below.
Extending each derivative array of the potentials by two zeros, we let
$A$ consist of the resulting rotated gradients multiplied by $i$. For
field columns $Z$ in the same sector and
$G=\operatorname{diag}(G',G')/2$, the residual after projection is
\[
 Y=Z-A\big((A^*GA)^{-1}(A^*GZ)\big).
\]
Since $A^*GY=0$,
\[
 Y^*GZ=Y^*GY=Z^*GZ-(A^*GZ)^*(A^*GA)^{-1}(A^*GZ).
\]
The width of the intervals depends on the order of evaluation. We first
form $Y$ and then use $Y^*GZ$. Since the inner product is linear in the
first argument, the $(M',M)$ entry multiplies $\overline{M'}M$ in
\eqref{eq:orthogonal-residual}.

\smhead{The trial columns}
For the unit moment in sectors zero and one we use the matrices in
\eqref{eq:finite-mode-matrices} and solve \eqref{eq:moment-equations}.
We normalize the solutions to energies one and two, respectively, and
form $\Pi$ from the normalized columns. In a complex sector of the
second pair we project onto $U_1+iU_2$ or its conjugate, dividing the
energy pairing by two.
From $F^{(0)}$ we obtain $\kappa_N$ by \eqref{eq:curl-splitting}. At
step $j$ we determine $T_j$ from \eqref{eq:match-splitting} using the
known coefficients of $F^{(j-1)}$. Only weight two enters. At $j=1$ this
gives $l$, and at $j=2$ we sum the moduli at each $x_ix_k$ as in
\eqref{eq:small-center-bounds}. The new strain $\sigma_{\le j}$
determines the next load. All products of coefficients here are
convolutions in the independent symbols $X_k,\bar X_k$. Complex
conjugation acts on the coefficients and interchanges the two symbols
for each $k$. Reflection implies that the coefficients of $T_j$ are
real.

For each shift let $A_j$ represent the degree-$j$ part of
$\mathcal E_{\sigma_c}-s_\ell M_X$, with value $v^*A_j u$ on $(u,v)$. We
use the triangle moments for the mass with factor $\mathcal B$ and for
the energy with matrix
\[
 (I+\operatorname{adj}\nabla X)
 \left((I+S_{\sigma_c})\sum_{j=0}^2(-\nabla X^\top)^j\right)
\]
through degree two. Indeed $\mathcal B$ cancels against the determinant
in the right adjugate, and
$\operatorname{adj}(I+\nabla X)=I+\operatorname{adj}\nabla X$ in
dimension two. In \eqref{eq:two-trial-loads} write $P=I-\Pi$. In a
constrained sector with normalized column $U$ and energy matrix $E$ we
have
\[
 P=I-\frac{UU^*E}{U^*EU},\qquad P^*=I-\frac{EUU^*}{U^*EU},
 \qquad U^*EU=1\ \text{or}\ 2 .
\]
In every other sector $P=I$. Starting from the normalized mode $U$, we
obtain the successive loads before adjoining a zero moment as
\[
 -P^*(A_1U),\qquad -P^*(A_2U+A_1(Pq_1)),
\]
where $q_1$ denotes the trial part of the first solution. For each
monomial of weight $j$ in a trial starting in sector $m$, the
corresponding column lies in sector $m-j$ modulo $n$. We use the first
block of \eqref{eq:moment-equations} and apply $P$ to the trial part of
each solution.

To specify the order of evaluation, let $V$ be a column of full
degree-$N$ coefficients on the first triangle, and let $D_\pm$ be the
matrices of $d_\pm$ on the full arrays. Denote by $K$ the energy matrix
of order two displayed above. For the terms of degree $d$ in the
displacements the load on the full triangle basis is given by
\[
 s_\ell\mathcal B^{[d]}(G_N V)
 -\frac12\sum_{\alpha,\beta\in\{+,-\}}
 K_{\alpha\beta}^{[d]}\big((D_\alpha^* G_{N-1})(D_\beta V)\big).
\]
The superscript denotes the homogeneous part. We sum all columns
contributing to a given monomial before multiplying by $C^*$, where $C$
is the extension in \eqref{eq:finite-mode-matrices} for the receiving
sector. If the sector is constrained, for a load $f$ and a solution $q$
we use
\[
 P^*f=f-(EU)(U^*f)/(U^*EU),\qquad
 Pq=q-U\big((U^*E)q\big)/(U^*EU).
\]
The factor $1/2$ in a field pairing is applied after adding
the two coordinate products.
\smhead{One Gram matrix for the two approximations}
The constant column of the trial is $u^{[m]}$. One rational matrix gives
all the products with its approximation $v_m$, including $V,J$ in the
matrix $G'$ above. Denote by $\mathfrak a_m,\mathfrak b_m$ the functions
$a,b$ of Appendix~\ref{guide:A} before normalization. Thus
$\mathfrak b_0=0$. On the half-triangle we take the following $37$ real
functions,
\[
 x B_I^6\quad(|I|=6),\qquad
 xq,\ D_1q,\ D_2q\quad(q=\mathfrak a_0,\mathfrak a_1,\mathfrak b_1).
\]
We form their Gram matrix $\mathcal K$ with respect to the measure
$(n/4)\,dx\,dv/x$. Indeed, for $u=n-2$,
\begin{equation}\label{eq:master-moment}
 \mathcal K(x^{k/u}v^i,x^{l/u}v^j)
   =\frac{nu}{4(k+l)(i+j+1)} \qquad (k+l>0).
\end{equation}
This is the moment of Appendix~\ref{guide:A}. The factor $x$
on each undifferentiated column gives $n\,dA_n$ in
\eqref{eq:half-triangle}. The first $28$ columns use
\[
 (a,b,c)=\big(1-x(1+v)/2,\ x(1-v)/2,\ xv\big).
\]
Reflection interchanges the first two Bernstein indices in both factors.
Adding the reflected moments thus gives $G_6$. The last nine diagonal
entries yield $(n/4)e(t)$ and $(n/4)m_*(t)$ for both modes by the sums
in Appendix~\ref{guide:A}.

Put $f=\mathfrak a_m+i\sqrt{T_0}\,\mathfrak b_m$. By \eqref{eq:half-triangle},
\[
 x d_\pm f=(-1\pm i/\sqrt{T_0})D_1 f+(1\pm i\sqrt{T_0})D_2 f,
 \qquad v_m=\left(\frac{2(1+m)T_0}{n(1+T_0)e(T_0)}\right)^{1/2} f .
\]
Thus \eqref{eq:master-moment} applies before we take any square roots.
We raise all lower polynomial degrees to six. For $V=v_m,d_+v_m,d_-v_m$
the reflected part of the moment with $B^6_{ijk}$ equals $\omega^l$
times the conjugate of the moment with $B^6_{jik}$, where $l=m,m+1,m-1$,
respectively. For a product of two such functions the exponents add. We
choose the signs of the modes as in \eqref{eq:regular-brackets}.
For each scalar product involving an exact mode we enlarge both the real
and the imaginary part by the corresponding error in
Section~\ref{sec:moments}. With a polynomial column $V$ the error for
the mixed mass and derivative products is bounded by $\delta_m\|V\|_2$,
where $V$ is taken in the corresponding order of differentiation. For
two mode columns we add the derivative errors weighted by the opposite
energy norms, dividing by six for the mass. In the field projection we
retain the moments of $v_0$ in $G'$ and bound the error after projection
as explained below.
We enclose $\lambda_j$ by \eqref{eq:regular-brackets}. For $\xi$ we take
the terms of degree two in \eqref{eq:exact-shift}, including the
contributions from both arguments. In the one-sided bound we retain the
positive part on $X_i\bar X_i$.

\smhead{The four scalar entries}
Denote the weight of a monomial $M$ by $w(M)$. For a scalar entry of
weight $j$ the sum over rotations multiplies the coefficient on the
first triangle by
\[
 \sum_{k=0}^{n-1}\omega^{(j-w(M))k}
   =n\mathbf1_{\{w(M)\equiv j\pmod n\}}.
\]
The triangle moments already contain the factor $n$ in
\eqref{eq:triangle-moments}. For the remainder in
\eqref{eq:divide-area}, the coefficient has the same modulus on all $n$
triangles. With this normalization we therefore use the full coefficient
on the first triangle and omit the indicator.
We take the pairs $(f_0,f_0),(f_0,f),(f,f),(f,\bar f)$ with weights
$0,1,2,0$, dividing by two for the last two pairs. In the energy
numerator we contract the two gradient columns with
$\operatorname{adj}(W)(I+S_{l\bar X_3+\zeta})\operatorname{adj}(W)^\top$
using the bilinear pairing in \eqref{eq:field-coordinates}.
For each scalar entry we combine the numerators before division by
$\mathcal B$ and in the fourth entry subtract $g_\xi$. Applying
\eqref{eq:divide-area} with $\zeta$ fixed through degree six, we retain
weights $0,1,2,0$ in the four quotients and the corresponding full mass
terms. We multiply the mass terms by $1+\xi$ before subtraction and use
the factors $\lambda_1,\lambda_2,\lambda_2,\lambda_2$ in the four
entries, respectively, before taking the fourth difference.
On substituting $\zeta=T_2+\nu$ we see that the constant terms of the
first and fourth entries vanish. In the first entry the quadratic terms
at $\nu=0$ also vanish by \eqref{eq:exact-shift}. In the third we cancel
$\kappa\nu$ exactly. In the fourth we apply \eqref{eq:weight-three} to
each distinct pair of indices with sum $n+2$. The coefficients of
$y\bar z,w\bar z$ and their conjugates then vanish. In the remainder we
retain all weights and bound the reciprocal determinant by $1/\Delta$
and $|\zeta|$ by $1/40+t$.

\smhead{The ground state residual}
In \eqref{eq:wide-eta} the radial primitive of $P_0$ is given by
\eqref{eq:radial-coeff}. We first compute $WG$. Since $G_0=0$, the terms
through degree three determine the remainder by
$H_4=(WG)_4-\nabla X\,G_3$ and $H_j=(WG)_j$ for $5\le j\le7$.

For each monomial $M$ in $\widetilde G$ or $H$, its column
on the first triangle has the form
\[
 Z_M=Y_M+C_M\nabla u_0,
\]
where $Y_M$ has degree at most $N+1$ in the space variables and $C_M$ is
a constant two by two matrix. We use $\nabla v_0$ in place of
$\nabla u_0$ in these columns, keeping all coefficients, including
$\xi$, fixed. Denote the result by $Z_M^0$. The enlarged Gram matrix
gives all products of the $Z_M^0$ and of their projections. The squared
norm of each column is the same on every triangle, so
\[
 \|Z_M-Z_M^0\|_2\le\eta_M:=\delta_0
             \left(\sum_{i,j}|(C_M)_{ij}|^2\right)^{1/2}.
\]
The change of basis in \eqref{eq:field-coordinates} is unitary up to a
scalar and hence leaves this sum unchanged. Put
$b_M=\|(Z_M^0)^\perp\|_2$. Since orthogonal projection is a contraction,
the error in the projected inner product for $M,M'$ is at most
\[
 b_M\eta_{M'}+b_{M'}\eta_M+\eta_M\eta_{M'} .
\]
We thus avoid estimating the inverse of the matrix in
\eqref{eq:potential}. For $b_M$ we take the square root of the
nonnegative upper endpoint of the real diagonal of $Y^*GZ$. We enlarge
both the real and the imaginary part of the $(M',M)$ entry by the error
above, then sum all pairs giving the same monomial $\overline{M'}M$
before taking the modulus. For $H$ we use $\|Z_M^0\|_2+\eta_M$ and group
the terms by sector before squaring.

To compute the last norm, let $F$ have columns $d_+v_0,d_-v_0$ and, for
each polynomial coefficient function $P$ of $P_0$, the four functions
$d_+P,d_-P,z\widetilde P,\bar z\widetilde P$. To express the two
coordinates of $Z_M^0$ as $F r_+$ and $F r_-$, we expand $WG$ and apply
the recurrence for $G_j$ to the coefficient vectors. With
$J_F=(F^*G')F/2$ we evaluate
\[
 \|Z_M^0\|_2^2=\sum_{s=\pm}
 \Re\sum_i\overline{r_{s,i}}\left((J_F)_{ii}r_{s,i}+
                     2\sum_{k<i}(J_F)_{ik}r_{s,k}\right).
\]
Here we have paired the conjugate off-diagonal terms in the Hermitian
quadratic form. We take the upper endpoint before extracting the square
root.
\smhead{Passage to rational bounds}
The entries in \eqref{eq:master-moment} are rational, and we invert the
matrices in \eqref{eq:reflection-schur} over $K$ before evaluating their
entries. For the remaining products let $L=2^{128}$ and denote by
$\tau_n=\lfloor L T_0\rfloor/L$ the lower endpoint in
Appendix~\ref{guide:A}. Thus $\tau_n\le T_0\le\tau_n+1/L$. We use
\[
 \omega=\frac{1-T_0+2i\sqrt{T_0}}{1+T_0}.
\]
We evaluate the polynomials in $\omega+\bar\omega$ by Horner's rule and
enclose each real and imaginary part between multiples of $1/L$,
rounding the left endpoint down and the right endpoint up. The extreme
values of the four endpoint products bound the product of two scalar
intervals. For a square the lower endpoint is zero whenever the interval
contains zero. For the square root of a nonnegative endpoint $a/L$ we
divide the floor and ceiling of $\sqrt{aL}$ by $L$. In particular the
upper bound for the modulus of $(I+iJ)/L$, with integer intervals $I,J$,
is
\[
 L^{-1}\left\lceil\sqrt{(\max_{a\in I}|a|)^2+
                         (\max_{b\in J}|b|)^2}\right\rceil .
\]
These operations use only integers.

For division by an interval excluding zero we round the extreme endpoint
quotients outwards. In matrix multiplication we keep the midpoints and
radii exact until the product is formed. If two real matrices lie
entrywise in $A\pm R$ and $B\pm S$, with midpoint matrices $A,B$, then
their product lies in
\[
 AB\pm\big(R|B|+(|A|+R)S\big),
\]
where absolute values are taken entrywise. This follows by expansion and
the triangle inequality. For complex matrices the same estimate applies
to the four real products. We combine the midpoints with the appropriate
signs and add the radii before rounding outwards. Products are
associated from the left unless parentheses indicate otherwise. To check
the change of coordinates, we multiply the inverses by the original
matrices. The resulting intervals enclose the identity, with the sum of
the absolute errors in each row below $2^{-64}$.

We keep two-sided intervals in the trial equations, the projection, the
shift and the completion of the square. In the mass differences we use
the exact constant terms $m_g=m_p=1$ at $X=0$. For each remaining
monomial we round upwards to $10^{-11}\mathbb Z$ at the following
stages. In the scalar entries we round the upper modulus, or the signed
upper endpoint for terms retained with their sign. We do this separately
for the truncation through degree six
after substitution and for its remainder before multiplying by
$1/40+t$ or $1/\Delta$. For the residual we round the upper modulus of
each coefficient of the squared projected norm and the upper bound
$\|Z_M^0\|_2+\eta_M$ for each remainder column. In both cases the
rounding precedes the identification of conjugate moduli. In
\eqref{eq:hept-young} we round $l$ and the coefficients of $v$ upwards,
keeping the coefficient of $|X_3|$ equal to one by
\eqref{eq:sector-sines}. All subsequent calculations are rational.

The validity of this rounding for all subsequent comparisons follows
from monotonicity. In \eqref{eq:reduce} each new coefficient is the
maximum of a linear form on a fixed set of nonnegative vectors, divided
by the degree. It is therefore nondecreasing in each input. All factors
in the products have nonnegative coefficients, and the signed terms of
$\widehat p$ enter only by addition. Thus the upper bounds on the inputs
remain upper bounds coefficientwise, irrespective of their precision.

\begin{numlemma}[Splitting, shift and mass]
In increasing order $n=5,6,7,8$, we have
\[
 \begin{aligned}
 \big(\lfloor10^5\kappa_N\rfloor\big)_{n=5}^8&=(47726,48813,49287,49529),\\
 \big(\lfloor10^5\kappa\rfloor\big)_{n=5}^8&=(47711,48797,49278,49528),\\
 \big(\lfloor10^5l\rfloor\big)_{n=5}^8&=(1580,54508,90280,114847).
 \end{aligned}
\]
None of the twelve scaled quantities is an integer. Moreover,
componentwise,
\[
 \begin{aligned}
 10^5(b_*)_{n=5}^8&\le(53190,155625,138133,201948),\\
 10^5\big(|\xi|/R^2\big)_{n=5}^8&\le(170451,286728,315400,359326)
       &&(R>0),\\
 10^5(\xi)_{n=5}^8&\le(1232,530,310,243),\\
 10^4\big(|m_g-1|\big)_{n=5}^8&\le(268,170,109,88).
 \end{aligned}
\]
At $R=0$ the quadratic term $\xi$ vanishes.
\end{numlemma}
\begin{proof}[Proof of the numerical lemma]
For each of $\kappa_N,\kappa,l$ we retain both endpoints of the
enclosure obtained from the mixed moments. Multiplication by $10^5$
places them strictly between the indicated integer and its successor.
For $|\xi|$ we sum the moduli of the coefficients contributing to
each $x_i x_j$ and divide by $2-\mathbf1_{\{i=j\}}$, as in the
calculation of $b_*$ in \eqref{eq:small-center-bounds}. The maximum
of these quotients bounds $|\xi|/R^2$ for $R>0$. To bound $\xi$ from
above we discard the negative diagonal terms and substitute $B_i$
for $x_i$. For the mass we apply
\eqref{eq:reduce} down to degree zero. The resulting inequalities
give the bounds of Lemma~\ref{lem:pent-bounds}, $\kappa_N>47/100$,
\eqref{eq:small-center-bounds} and \eqref{eq:common-shift}.
\end{proof}

\begin{numlemma}[Signs of the mixed terms]
The coefficients in \eqref{eq:weight-three} satisfy
\[
 \begin{aligned}
 -71883&\le 10^6 a\le-71880,&
 -170404&\le 10^6 b\le-170403 &&(n=7),\\
  655354&\le 10^6 a\le 655357,&
 -476019&\le 10^6 b\le-476018 &&(n=8).
 \end{aligned}
\]
In particular $ab>0$ for the heptagon and $ab<0$ for the octagon.
\end{numlemma}
\begin{proof}[Proof of the numerical lemma]
We collect the two signed coefficients in the moment calculation
before completing the square. Multiplying the endpoints of the
resulting enclosures by $10^6$ and comparing with the indicated
integers gives the four inequalities. We use the original enclosures
when forming the square.
\end{proof}

\begin{claim}[The outer endpoint]
At $\tau=1/8$ all six bounds in \eqref{eq:outer-quantities}
are strict.
\end{claim}
\begin{proof}[Proof of the claim]
We apply the reductions $\mathcal L_d$ of
Section~\ref{sec:poly-endpoints} to the six endpoint comparisons.
For the reduced polynomials $\mathcal S,\mathcal M,\varepsilon$ and
$t_0=3\mathcal S(0)$, we obtain the following integer parts for $n=5,6,7,8$
\[
 \begin{aligned}
 \left(\left\lfloor10^6\max_i [x_i]\mathcal L_1(t_0)\right\rfloor\right)_{n=5}^8
   &=(67424,42792,23493,19063),\\
 \left(\left\lfloor10^6\mathcal L_0\left(
 \frac{\mathcal S(\tau)-\mathcal S(0)}{\tau}\right)\right\rfloor\right)_{n=5}^8
   &=(106767,54717,28509,21796),\\
 \left(\left\lfloor10^6\mathcal L_0(\widehat g(\tau))\right\rfloor\right)_{n=5}^8
   &=(5013,6282,6036,5584),\\
 \left(\left\lfloor10^6\mathcal L_0(\varepsilon(\tau))\right\rfloor\right)_{n=5}^8
   &=(6760,3602,2461,2009),\\
 \left(\left\lfloor10^6\mathcal L_0\big(\mathcal M(\tau)+t_0/6\big)
 \right\rfloor\right)_{n=5}^8
   &=(9104,7471,5683,4950).
 \end{aligned}
\]
For the last comparison,
\[
 \begin{aligned}
 &\left(\left\lfloor10^6\mathcal L_0\big([m_p-1]+[m_h]
          +3(\widehat c(\tau)+[m_c]/50)\big)\right\rfloor\right)_{n=5}^8\\
 &\hspace{36mm}=(154911,91317,75368,64504).
 \end{aligned}
\]
In the second comparison we discard the terms of degree zero in $t$
before setting $t=\tau$. In the third and sixth we start from the
original scalar and mass bounds without first reducing them to
degree four. Adding one to each integer and dividing by $10^6$
gives the strict upper bounds in \eqref{eq:outer-quantities}.
\end{proof}

\smhead{The coefficients on the inner boundary}
After the reductions write $\mathcal M=\sum_{j=0}^{d}M_j t^j$. Starting
from $F_{d+1}=0$, put
\[
 F_j=M_j+\mathcal L_4(t_0 F_{j+1}),\qquad j=d,d-1,\ldots,0.
\]
This is Horner's rule applied to \eqref{eq:poly-mean}. The signed terms
occur only in $M_0$. Hence $F_0$ bounds $\Phi$ coefficientwise, and the
terms of degrees zero and one vanish by \eqref{eq:trial-constant}. For
fixed $n,k$ list
\[
 I=(i_1,\ldots,i_k),\qquad 2\le i_1\le\cdots\le i_k\le n-2,
\]
in lexicographic order, starting at $j=1$. For $I=I_j$ write $x_I=x_{i_1}\cdots x_{i_k}$
and let $c_I$ be the upper coefficient obtained for $x_I$ after
the last reduction. Put
\[
 c_I'=\begin{cases}c_I& k=2,\\ (c_I)_+& k=3,4,\end{cases}
 \qquad q_{n,k,j}=\lceil10^4c_{I_j}'\rceil,\qquad
 U_k=10^{-4}\sum_{j}q_{n,k,j}x_{I_j}.
\]
\begin{claim}[A coefficientwise majorant]
We have $\Phi_k\le U_k$ coefficientwise. In particular, for $n=5$
the quadratic upper polynomial has no mixed term.
\end{claim}
\begin{proof}[Proof of the claim]
At each reduction the coefficient bounds are preserved by
monotonicity. Taking the positive part in the two higher degrees
and rounding upwards preserves them once more. For the pentagon
we apply the formula for $\Phi_2$ in Section~\ref{sec:poly-endpoints}.
Retaining only degrees one and two in the products above gives
$t_1\le0.00241813 x_3$. Coefficientwise,
\[
 \begin{aligned}
 10^6\widehat p^{[2]}(\mathbf x,t_1)&\le-103026x_2^2-623784x_3^2,\\
 10^6\cdot\tfrac34\big(\widehat c^{[1]}(\mathbf x,t_1)\big)^2&\le x_2^2,\\
 10^6\varepsilon^{[2]}(\mathbf x,t_1)&\le2022x_2^2+6322x_3^2 .
 \end{aligned}
\]
Adding these upper polynomials gives $-101003x_2^2-617462x_3^2$.
Dividing the coefficients by $100$ and rounding upwards gives
$10^4 U_2=-1010x_2^2-6174x_3^2$. In general $\binom{n+k-4}k$
coefficients occur in $U_k$.
\end{proof}
\clearpage
\begin{numlemma}[Rounding of the coefficients]
If $c'_{I_j}=0$, then $q_{n,k,j}=0$. Otherwise
\[
 737\le 10^6\big(q_{n,k,j}-10^4c'_{I_j}\big)\le996486.
\]
\end{numlemma}
\begin{proof}[Proof of the numerical lemma]
Divide the scaled numerator by the positive denominator, taking
the remainder to be nonnegative even for a negative coefficient.
A zero remainder gives zero error. Otherwise the error is one minus
the ratio of the remainder to the denominator. For each $n,k$ we
compare these fractions by cross multiplication. We take the floor
of the minimum and the ceiling of the maximum after multiplication
by $10^6$, omitting only the terms with $c'_{I_j}=0$.
In increasing order of $n$ the resulting pairs are
{\small
\[
 \begin{aligned}
 k=2&\quad (49198,632270),\ (116716,955875),\ (127269,984221),\ (44342,398351),\\
 k=3&\quad (5673,954323),\ (55177,996486),\ (16069,998162),\ (84652,961502),\\
 k=4&\quad (98525,948140),\ (4885,994877),\ (17740,976677),\ (737,956297).
 \end{aligned}
\]}
The least positive difference occurs for $n=8$ at $I=(3,3,5,5)$, the
$43$rd term of degree four. Thus
\[
 737\le10^6(187918-10^4c'_I)<738.
\]
We list the coefficients of $10^4 U_k$ in each row starting at index $j$.

{\small\renewcommand{\arraystretch}{1.24}\setlength{\arraycolsep}{3.1pt}
\begin{equation}\label{eq:ray-data}
\begin{array}{ccr|*{10}{r}}
 n&k&j&\multicolumn{10}{c}{q_{n,k,j},\ q_{n,k,j+1},\ \ldots}\\\hline
 5&2&1&-1010&0&-6174\\
 5&3&1&36&3365&4314&182\\
 5&4&1&3557&28460&46619&40536&9560\\\hline
 6&2&1&-412&0&0&-2007&0&-7854\\
 6&3&1&20&1503&40&73&30164&218&1024&146&453&436\\
 6&4&1&2971&14801&39297&29153&60906&129245&17729&114126&82821&27804\\
 6&4&11&13897&23096&195981&34450&49308\\\hline
 7&2&1&-192&0&0&0&-885&0&0&-750&92&-10835\\
 7&3&1&17&819&38&38&47&134&33257&635&14638&19814\\
 7&3&11&112&3969&9253&246&349&198&231&559&514&186\\
 7&4&1&2271&12194&9221&40350&46633&34682&95033&1150&32125&28405\\
 7&4&11&52829&62395&69388&38689&190638&195590&8417&31402&47094&17638\\
 7&4&21&4088&16549&20536&48419&207946&144182&19341&93992&206681&40544\\
 7&4&31&3695&47892&171872&101906&29527\\\hline
 8&2&1&-94&0&0&0&0&-443&0&0&0&-473\\
 8&2&11&0&46&-3302&0&-4781\\
 8&3&1&20&525&47&50&47&46&170&0&22979&78\\
 8&3&11&5996&71&115&37846&63&119&110&13222&110&1244\\
 8&3&21&0&7268&301&0&39813&187&202&357&278&185\\
 8&3&31&321&301&278&163&151\\
 8&4&1&2646&15030&22061&6962&49784&103403&37535&71633&49593&25348\\
 8&4&11&25978&84770&0&28919&60750&17357&157025&32549&267847&38351\\
 8&4&21&246207&89147&33436&406111&56538&26044&33317&151416&30080&85143\\
 8&4&31&273953&8195&35773&58968&21055&55231&16330&23837&22405&47565\\
 8&4&41&43049&208629&187918&43954&80535&16955&131687&49920&49803&451385\\
 8&4&51&68654&19492&52528&376347&22821&0&16023&52802&79297&54798\\
 8&4&61&169498&14318&340347&67458&113294&46777&15021&294080&26573&42674\\
\end{array}
\end{equation}
}
\end{proof}
\clearpage
\smhead{The minors in Appendix~\ref{guide:D}}
It remains to compute the minors by integer arithmetic. Put $d=20(n-3)$,
so that $R_*=7/d$. Starting from $-10d^2s^4$ we subtract for each term
$10^{-4}q u^\alpha$ in $U_k$ the quantity
\[
 q\,7^{k-2}d^{4-k}s^{4-k}u^\alpha .
\]
This gives $10d^2P$. The terms of degree at least three in $z$ form
$10d^2H$. From the remaining terms we obtain $20d^2 M$ in
\eqref{eq:quartic-tangent} by placing the coefficient of $z_i z_j$ for
$i\ne j$ in both symmetric positions and twice the coefficient of
$z_i^2$ on the diagonal. Here we append $1$ as the last coordinate of
$z$.

We take the leading minors in increasing order. The minor of order $i$
has the common factor $(20d^2)^i$. For the last minor we subtract
$(20d^2)^i W$ before taking the least coefficient. When $n=8$ the three
minors have $6,15,45$ coefficients, corresponding to degrees $2,4,8$ in
three variables. Dividing the minima by the respective factors and
taking integer parts gives the minima in the numerical lemma of
Appendix~\ref{guide:D}.

For instance, when $n=5$ the coefficients $p_j$ of $u_2^{4-j}u_3^j$ in
$16000P$ are
\[
 (1415627,\ 821180,\ 6963949,\ 16447656,\ 9343000).
\]
The last two terms give $16000H$. The other three give
\[
  32000 M=\begin{pmatrix}
       2p_2 u_2^2&p_1u_2^3\\
       p_1u_2^3&2p_0u_2^4
       \end{pmatrix}.
\]
Hence the coefficient of $u_2^6$ in $\det M$ is
\[
 \frac{4p_0p_2-p_1^2}{4\cdot16000^2}
 =\frac{38759080331692}{1024000000}.
\]
Thus the integer parts of the three minima for the pentagon are
$583,435,37850$.

\begin{numlemma}[The determinant for the octagon]
For $n=8$ all $45$ coefficients of $\det M-W$ are positive. The
smallest is the coefficient of $a^7c_0$, with integer part $63822$.
\end{numlemma}
\begin{proof}[Proof of the numerical lemma]
Expand the determinant of $20d^2 M$ and subtract $(20d^2)^3 W$
before dividing by $(20d^2)^3$. The only negative coefficients of
$\det M$ occur at the monomials
\[
 a^6 b_0^2,\qquad a^5 b_0^3,\qquad a^5 b_0^2 c_0,\qquad
 a^4 b_0^3 c_0,\qquad a^4 b_0^2 c_0^2 .
\]
Since $W$ has integral coefficients, we may take integer parts
before subtracting them. For these five monomials we obtain
\[
 \begin{aligned}
 &(-949206,-4295994,-25515643,-32034270,-34110183)\\
 &\quad-(-4375000,-6250000,-26250000,-37500000,-35000000)\\
 &\qquad=(3425794,1954006,734357,5465730,889817).
 \end{aligned}
\]
Comparison of the integer numerators over all monomials of degree
eight gives the asserted minimum.
\end{proof}
This gives the required minima for all four polygons and proves the lemma.
\end{proof}

\par\medskip
\pdfbookmark[1]{AI use declaration}{ai-use}
\noindent\emph{AI use declaration.}\enspace
We used OpenAI's ChatGPT and Codex to edit the text and to develop
the quantitative stability estimate in Theorem~\ref{thm:stability}, the examples
showing sharpness at the \hyperref[pf:sharpness]{end of Section~\ref*{sec:trials}},
the estimate for the rescaled means in Lemma~\ref{lem:angular-average},
the Schur parameter estimates in Section~\ref{guide:cuts} and
the residual estimates by rotation sector in Section~\ref{sec:poly-endpoints}.
We used the same tools for the weighted estimates in Appendix~\ref{guide:C}
and the polynomial bounds in Appendix~\ref{guide:D}. We also used them
to derive recurrences, check finite calculations by rational and
interval arithmetic and prepare the examples in Appendix~\ref{guide:E}.

\end{document}